\documentclass[11pt,reqno]{amsart}

\usepackage[a4paper,textwidth=6.5in,top=25mm,bottom=25mm,headheight=12pt,headsep=12pt]{geometry}
\usepackage{iftex}
\ifPDFTeX\usepackage[utf8]{inputenc}\fi
\usepackage{amsmath,amssymb,amsfonts,mathrsfs,mathtools}
\usepackage{enumitem}
\usepackage{array}
\usepackage{float}
\usepackage{microtype}
\usepackage{xcolor}
\usepackage{booktabs}
\usepackage{needspace}
\usepackage{pgfplots}
\pgfplotsset{compat=1.18}
\usepgfplotslibrary{groupplots}
\usetikzlibrary{arrows.meta}
\usepackage{cite}
\makeatletter
\def\hyper@nopatch@thm{}
\makeatother
\usepackage[colorlinks=true,citecolor=blue,linkcolor=blue,urlcolor=black]{hyperref}

\allowdisplaybreaks[2]
\setlist{topsep=4pt plus 1pt minus 1pt,itemsep=2pt,parsep=0pt}
\numberwithin{equation}{section}

\newtheorem{theorem}{Theorem}[section]
\newtheorem{lemma}{Lemma}[section]
\newtheorem{proposition}[lemma]{Proposition}
\theoremstyle{definition}
\newtheorem{definition}[lemma]{Definition}
\theoremstyle{remark}
\newtheorem{remark}[lemma]{Remark}

\title[Visibility and Invisibility in the Calder\'on Problem]{Revisiting the Borderline Between Visibility and Invisibility in the Calder\'on Problem}

\author{Lu Chen}
\address[Lu Chen]{Key Laboratory of Algebraic Lie Theory and Analysis, Ministry of Education, School of Mathematics and Statistics, Beijing Institute of Technology, Beijing 100081, PR China}
\email{chenlu5818804@163.com}

\author{Yan Jiang}
\address[Yan Jiang]{Department of Mathematics, City University of Hong Kong, Hong Kong SAR, China}
\email{yjian24@cityu.edu.hk}

\author{Hongyu Liu}
\address[Hongyu Liu]{Department of Mathematics, City University of Hong Kong, Hong Kong SAR, China}
\email{hongyu.liuip@gmail.com, hongyliu@cityu.edu.hk}

\author{Longyue Tao}
\address[Longyue Tao]{Department of Mathematics, City University of Hong Kong, Hong Kong SAR, China}
\email{sdyctly@163.com, longyue.tao@my.cityu.edu.hk}

\date{}
\hypersetup{
  bookmarksdepth=3,
  hypertexnames=false,
  pdfauthor={Lu Chen, Yan Jiang, Hongyu Liu, and Longyue Tao},
  pdftitle={Revisiting the Borderline Between Visibility and Invisibility in the Calder\'on Problem}
}
\begin{document}
\raggedbottom
\setlength{\abovedisplayskip}{7pt plus 2pt minus 2pt}
\setlength{\belowdisplayskip}{7pt plus 2pt minus 2pt}
\setlength{\abovedisplayshortskip}{0pt plus 2pt}
\setlength{\belowdisplayshortskip}{4pt plus 2pt minus 2pt}

\begin{abstract}
For the isotropic Calder\'on problem on bounded Lipschitz domains in \(n\ge3\)
dimensions, we prove uniqueness from boundary energies for
\(\log\gamma\in\dot W^{1,n}\) without uniform ellipticity. We construct
indistinguishable pairs of smooth conductivities vanishing on a null set
and pairs bounded below with logarithms in every \(\dot W^{1,p}\), \(1\le p<n-1\).
Under uniform ellipticity, the full Dirichlet-to-Neumann map determines
\(C^{0,1/2}\) conductivities, hence also \(W^{s,p}\) conductivities for
\(s-n/p\ge1/2\), \(0<s<1\). In three dimensions mixed Green kernels and
response estimates give uniqueness for \(s>S(1/p)\) and on part of the boundary.
We deduce counterexamples for every \(sp<2\) from the first-order examples in our companion paper.
\end{abstract}

\maketitle
\vspace{-2\baselineskip}

\section{Introduction}\label{sec:introduction}
\subsection{The inverse problem and main results}\label{sec:problem}
Let \(\Omega\subset\mathbb R^n\), \(n\ge3\), be a bounded Lipschitz domain.
For a real scalar conductivity satisfying
\begin{equation}\label{eq:ellipticity}
 0<\gamma_{\min}\le\gamma\le\gamma_{\max}<\infty\quad\text{a.e. in }\Omega,
\end{equation}
let \(u\in H^1(\Omega)\) solve \(\operatorname{div}(\gamma\nabla u)=0\)
with trace \(\varphi\in H^{1/2}(\partial\Omega)\)~\cite{mclean2000strongly}.
Calder\'on's problem~\cite{calderon2006inverse} asks whether \(\gamma\) is
determined by the full Dirichlet-to-Neumann map
\begin{equation}\label{eq:dn-intro}
  \langle\Lambda_{\gamma,\Omega}\varphi,\psi\rangle
  =\int_\Omega\gamma\nabla u\cdot\nabla v\,\mathrm dx ,
  \qquad v\in H^1(\Omega),\quad\operatorname{tr}v=\psi .
\end{equation}
The weak equation makes this pairing independent of the lift \(v\).
In \(W^{1,p}\) uniqueness holds for \(p\ge2\)~\cite[Theorem~1.2]{chenW12uniqueness}
and fails for \(1\le p<2\)~\cite[Theorem~1.1]{chenCompanionCells}.
We now relax ellipticity or lower the order of differentiation.

\subsubsection{Logarithmic regularity without uniform ellipticity}
Write \(\dot W^{1,p}\) for locally integrable functions with gradient in \(L^p\).
Under~\eqref{eq:ellipticity}, \(\gamma\in W^{1,n}\) if and only if \(\log\gamma\in\dot W^{1,n}\).
Following a question of Haberman~\cite{haberman2015uniqueness}, we retain only this
scale-invariant drift bound. For general drift terms, \(L^n\) is critical
for weak unique continuation~\cite{wolff1992property,koch2002sharp}.

\Needspace{7\baselineskip}
\begin{definition}\label{def:variational-boundary-energy}
For a measurable conductivity \(\gamma:\Omega\to(0,\infty)\) and a voltage \(\varphi\in H^{1/2}(\partial\Omega)\), the variational boundary energy is
\begin{equation}\label{def:logarithmic-class}
E_{\gamma,\Omega}(\varphi)
=\inf_{\substack{v\in W^{1,1}(\Omega)\\ \operatorname{tr}v=\varphi}}
  \int_\Omega\gamma|\nabla v|^2\,\mathrm{d}x
\ \in[0,+\infty].
\end{equation}
\end{definition}

\begin{theorem}\label{thm:overview-hlf}
Let \(n\ge3\) and take the energies of Definition~\ref{def:variational-boundary-energy}.
\begin{enumerate}[label=\textup{(\roman*)},leftmargin=2em]
\item On a bounded Lipschitz domain \(\Omega\), let \(0<\gamma_j<\infty\) almost everywhere and \(\log\gamma_j\in\dot W^{1,n}(\Omega)\).
If the energies agree for every boundary voltage, then \(\gamma_1=\gamma_2\) almost everywhere.
\item On \(B=B(0,3)\) there are distinct \(\gamma_j\in\dot W^{1,n-1}(B)\), positive almost everywhere, with \(\gamma_j-1\in C_c^\infty(B)\) and identical finite energies for all voltages.
\item On the same ball another pair, bounded below by a positive constant and equal to one near \(\partial B\), has identical finite energies for every voltage and satisfies
\[
    \log\gamma_1,\ \log\gamma_2\in
    \bigcap_{1\le p<n-1}\dot W^{1,p}(B),\qquad
    |\{\gamma_1\ne\gamma_2\}|>0 .
\]
\end{enumerate}
\end{theorem}

\begin{remark}[Logarithmic regularity]\label{rem:logrange}
For \(\log\gamma\in\dot W^{1,p}\), uniqueness holds for \(p\ge n\) and fails for \(1\le p<n-1\).
The endpoint \(p=n-1\) remains open since \textup{(ii)} concerns \(\gamma\) itself.
\end{remark}

\begin{remark}[Subcritical logarithmic regularity]\label{rem:pstar}
Under the three hypotheses in Section~\ref{sk:log}, Theorem~\ref{thm:overview-hlf}\textup{(i)}
extends to \(\log\gamma_j\in\dot W^{1,p}\) for \(n=3,4\) and
\(p_\star=n-(3-\sqrt5)/2<p<n\). See~\eqref{eq:logthresholds} for sharper bounds and \(n=5\).
\end{remark}

\subsubsection{Fractional nonuniqueness}
Under~\eqref{eq:ellipticity}, Section~\ref{sk:triangle} applies the Slobodeckij
seminorm to the examples of~\cite[Theorem~1.1]{chenCompanionCells}.

\begin{theorem}[Fractional counterexamples]\label{thm:overview-counterexample}
Let \(\Omega\subset\mathbb R^n\) be a bounded Lipschitz domain, \(n\ge3\).
For every open ball \(B_*\Subset\Omega\) and
\begin{equation}\label{eq:lowercurve}
 0<s<1,\qquad 1\le p<\infty,\qquad sp<2,
\end{equation}
there are real scalar conductivities satisfying~\eqref{eq:ellipticity} with
common bounds, equal to one outside a compact subset of \(B_*\), such that
\[
 \gamma_j-1\in W^{s,p}(\mathbb R^n),\qquad
 \Lambda_{\gamma_1,\Omega}=\Lambda_{\gamma_2,\Omega},\qquad
 |\{\gamma_1\ne\gamma_2\}|>0 .
\]
Extend each coefficient by one outside \(\Omega\). For each fixed \(1\le q<2\), a single pair
works for all \(0<s<1\), \(1\le p<\infty\) with \(sp<q\).
\end{theorem}

\subsubsection{Fractional uniqueness}
Set \(x=1/p\), with \(1/\infty=0\) and \(W^{s,\infty}=C^{0,s}\).
The three-dimensional boundary \(S(x)\) is given in~\eqref{eq:front}.

\begin{theorem}[Fractional uniqueness]\label{thm:overview-fractional}
Let \(n\ge3\) and let \(\Omega\subset\mathbb R^n\) be a bounded Lipschitz domain.
Suppose the real scalar conductivities \(\gamma_1,\gamma_2\) satisfy~\eqref{eq:ellipticity} and
\(\Lambda_{\gamma_1,\Omega}=\Lambda_{\gamma_2,\Omega}\).
Then \(\gamma_1=\gamma_2\) almost everywhere in \(\Omega\) in each of the following cases.
\begin{enumerate}[label=\textup{(\roman*)},leftmargin=2.3em]
\item \(\gamma_j\in W^{s,p}(\Omega)\), \(0<s<1\), \(2<p<\infty\), and
\begin{equation}\label{eq:half-embedding}
 s\ge \tfrac12+n/p .
\end{equation}
\item \(\gamma_j\in W^{1/2,\infty}(\Omega)=C^{0,1/2}(\overline\Omega)\).
\item \(n=3\) and \(\gamma_j\in W^{s,p}(\Omega)\), where \(0<s<1\),
\(2<p\le\infty\), and
\begin{equation}\label{eq:region-unique}
 s>S(x)\quad\text{or}\quad
 \bigl(s=S(x)\ \text{and}\ x\in\{0\}\cup(6/29,1/2)\bigr).
\end{equation}
\end{enumerate}
\end{theorem}

\begin{figure}[!htbp]
\centering
% Fractional regularity in dimension three. The top edge is excluded.
\begingroup
\definecolor{regionU}{HTML}{B9E3DC}

\definecolor{regionN}{HTML}{F6BF8D}
\definecolor{regionO}{HTML}{E4ECF5}
\begin{tikzpicture}[x=14.2cm,y=8.4cm,font=\small,line join=round,line cap=round,
  border/.style={line width=.84pt},strict/.style={border,dash pattern=on 3pt off 1.8pt},
  title/.style={font=\small\sffamily\bfseries,inner sep=1.3pt},
  pointmark/.style={circle,inner sep=0pt,minimum size=4.4pt,draw=black,line width=.65pt}]
\def\LeftArc{(0.0000000000,0.5000000000)--
 (0.1428571429,0.5714285714)--
 (0.1764705882,0.5972850679)--
 (0.1788235294,0.5988109737)--
 (0.1811764706,0.6003624943)--
 (0.1835294118,0.6019430211)--
 (0.1858823529,0.6035565721)--
 (0.1882352941,0.6052079430)--
 (0.1905882353,0.6069029057)--
 (0.1929411765,0.6086484693)--
 (0.1952941176,0.6104532305)--
 (0.1976470588,0.6123278506)--
 (0.2000000000,0.6142857143)--
 (0.2068965517,0.6206896552)}
\def\ThreeArc{(0.2068965517,0.6206896552)--
 (0.2451975000,0.7355925000)--
 (0.2500000000,0.7355925000)--
 (0.2516250000,0.7361754975)--
 (0.2532500000,0.7367671000)--
 (0.2551625000,0.7382866108)--
 (0.2570750000,0.7398341602)--
 (0.2589875000,0.7414092781)--
 (0.2609000000,0.7430114944)--
 (0.2626625000,0.7448242263)--
 (0.2644250000,0.7466264619)--
 (0.2661875000,0.7484184640)--
 (0.2679500000,0.7502004955)--
 (0.2696189265,0.7527372948)--
 (0.2712878530,0.7552524636)--
 (0.2729567795,0.7577462405)--
 (0.2746257060,0.7602188642)--
 (0.2762946325,0.7626705736)--
 (0.2779635590,0.7651016074)--
 (0.2784000000,0.7651016074)--
 (0.2803636364,0.7678279187)--
 (0.2823272727,0.7705237648)--
 (0.2842909091,0.7731896582)--
 (0.2862545455,0.7758261113)--
 (0.2882181818,0.7784336366)--
 (0.2901818182,0.7810127464)--
 (0.2921454545,0.7835639533)--
 (0.2941090909,0.7860877697)--
 (0.2960727273,0.7885847079)--
 (0.2980363636,0.7910552806)--
 (0.3000000000,0.7935000000)--
 (0.3018750000,0.7961917844)--
 (0.3037500000,0.7988692625)--
 (0.3056250000,0.8015324344)--
 (0.3075000000,0.8041813000)--
 (0.3090418033,0.8065940805)--
 (0.3105836066,0.8089932255)--
 (0.3121254098,0.8113787352)--
 (0.3125000000,0.8113787352)--
 (0.3144654088,0.8144535238)--
 (0.3164308176,0.8174475267)--
 (0.3183962264,0.8203827781)--
 (0.3203616352,0.8232760921)--
 (0.3223270440,0.8261399049)--
 (0.3242924528,0.8289830263)--
 (0.3262578616,0.8318113072)--
 (0.3282232704,0.8346282290)--
 (0.3301886792,0.8374354190)--
 (0.3321540881,0.8402330986)--
 (0.3341194969,0.8430204685)--
 (0.3360849057,0.8457960360)--
 (0.3380503145,0.8485578902)--
 (0.3400157233,0.8513039274)--
 (0.3419811321,0.8540320342)--
 (0.3439465409,0.8567402293)--
 (0.3459119497,0.8594267713)--
 (0.3478773585,0.8620902337)--
 (0.3498427673,0.8647295527)--
 (0.3518081761,0.8673440505)--
 (0.3537735849,0.8699334374)--
 (0.3557389937,0.8724977966)--
 (0.3577044025,0.8750375544)--
 (0.3596698113,0.8775534386)--
 (0.3616352201,0.8800464276)--
 (0.3636006289,0.8825176933)--
 (0.3655660377,0.8849685402)--
 (0.3675314465,0.8874003418)--
 (0.3694968553,0.8898144782)--
 (0.3714622642,0.8922122746)--
 (0.3734276730,0.8945949441)--
 (0.3753930818,0.8969635357)--
 (0.3773584906,0.8993188883)--
 (0.3793238994,0.9016615929)--
 (0.3812893082,0.9039919632)--
 (0.3832547170,0.9063100159)--
 (0.3852201258,0.9086154604)--
 (0.3871855346,0.9109077002)--
 (0.3891509434,0.9131858445)--
 (0.3911163522,0.9154487306)--
 (0.3930817610,0.9176949581)--
 (0.3950471698,0.9199229331)--
 (0.3970125786,0.9221309230)--
 (0.3989779874,0.9243171215)--
 (0.4009433962,0.9264797220)--
 (0.4029088050,0.9286170000)--
 (0.4048742138,0.9307274013)--
 (0.4068396226,0.9328096377)--
 (0.4088050314,0.9348627859)--
 (0.4107704403,0.9368863897)--
 (0.4127358491,0.9388805629)--
 (0.4147012579,0.9408460920)--
 (0.4166666667,0.9427845351)--
 (0.4167018662,0.9428641805)--
 (0.4186556406,0.9445072939)--
 (0.4206094150,0.9461358530)--
 (0.4225631893,0.9477498577)--
 (0.4245169637,0.9493493080)--
 (0.4264707381,0.9509342040)--
 (0.4284245125,0.9525045457)--
 (0.4303782868,0.9540603330)--
 (0.4323320612,0.9556015659)--
 (0.4342858356,0.9571282445)--
 (0.4362396100,0.9586403688)--
 (0.4381933843,0.9601379387)--
 (0.4401471587,0.9616209542)--
 (0.4421009331,0.9630894154)--
 (0.4440547075,0.9645433223)--
 (0.4460084819,0.9659826748)--
 (0.4479622562,0.9674074729)--
 (0.4499160306,0.9688177167)--
 (0.4518698050,0.9702134061)--
 (0.4538235794,0.9715945412)--
 (0.4557773537,0.9729611220)--
 (0.4577311281,0.9743131483)--
 (0.4596849025,0.9756506204)--
 (0.4616386769,0.9769735381)--
 (0.4635924512,0.9782819014)--
 (0.4655462256,0.9795757104)--
 (0.4675000000,0.9808549650)--
 (0.4694230769,0.9821242142)--
 (0.4713461538,0.9833791176)--
 (0.4732692308,0.9846191089)--
 (0.4751923077,0.9858436219)--
 (0.4771153846,0.9870520903)--
 (0.4790384615,0.9882439481)--
 (0.4809615385,0.9894186288)--
 (0.4828846154,0.9905755663)--
 (0.4848076923,0.9917141944)--
 (0.4867307692,0.9928339469)--
 (0.4886538462,0.9939342575)--
 (0.4905769231,0.9950145600)--
 (0.4925000000,0.9960742881)--
 (0.4943750000,0.9970798548)--
 (0.4962500000,0.9980726932)--
 (0.4981250000,0.9990442360)--
 (0.5000000000,1.0000000000)}
\def\UpperArc{\LeftArc --\ThreeArc}
\def\LowerArc{(0,0)--(.5,1)}
\fill[regionO] (0,0) rectangle (1,1);
\fill[regionU] \UpperArc --(0,1)--cycle;

\fill[regionN] \LowerArc --(1,1)--(1,0)--cycle;
\foreach \t in {.25,.5,.75}{
 \draw[black,opacity=.13,line width=.32pt] (\t,0)--(\t,1);
 \draw[black,opacity=.13,line width=.32pt] (0,\t)--(1,\t);
}
\draw[black!65,line width=.5pt] (0,0) rectangle (1,1);
\draw[strict] \LowerArc;
\draw[strict] \LeftArc;
\draw[border,line width=1.08pt] \ThreeArc;

\foreach \t/\lab in {0/0,.25/{\tfrac14},.5/{\tfrac12},.75/{\tfrac34},1/1}{
 \draw (\t,0)--++(0,-.012) node[below=2pt] {$\lab$};
 \draw (0,\t)--++(-.007,0) node[left=2pt] {$\lab$};
}
\node[below=4pt] at (.878,0) {\(x=1/p\)};
\node[left=9pt] at (0,.88) {\(s\)};
\node[title,fill=regionU] at (.137,.834) {Uniqueness};
\node[fill=regionU,inner sep=1pt] at (.137,.769) {\(s>S(x)\)};
\node[title,fill=regionO] at (.107,.421) {Undecided};
\node[title,fill=regionN] at (.681,.489) {Nonuniqueness};
\node[fill=regionN,inner sep=1pt] at (.681,.422) {\(sp<2\)};
\node[rotate=49.79,below=3pt,inner sep=1.5pt,font=\footnotesize] at (.319,.638) {\(sp=2\)};
\node[pointmark,fill=black] at (0,.5) {};
\node[right=3pt,inner sep=.6pt,font=\footnotesize] at (0,.483) {\(H\)};
\node[pointmark,fill=regionO] at (.2068965517,.6206896552) {};
\node[below right=2pt,inner sep=.5pt,font=\footnotesize] at (.2068965517,.6206896552) {\(B\)};
\node[pointmark,fill=black] at (.2451975,.7355925) {};
\node[below right=2pt,inner sep=.5pt,font=\footnotesize] at (.2451975,.7355925) {\(C\)};
\end{tikzpicture}
\endgroup
\caption{Fractional regularity in dimension three, \(x=1/p\), \(0<s<1\).
The green region and its solid boundary, including \(H\) and excluding \(B\), give
uniqueness by Theorem~\ref{thm:overview-fractional}\textup{(iii)}.
The point \(C\) marks the junction of \(3x\) and \(V(1-2x)\).
Orange gives the counterexamples of Theorem~\ref{thm:overview-counterexample}.
The intervening region, including the dashed boundaries except at \(H\), is undecided here.}
\label{fig:regions}
\end{figure}
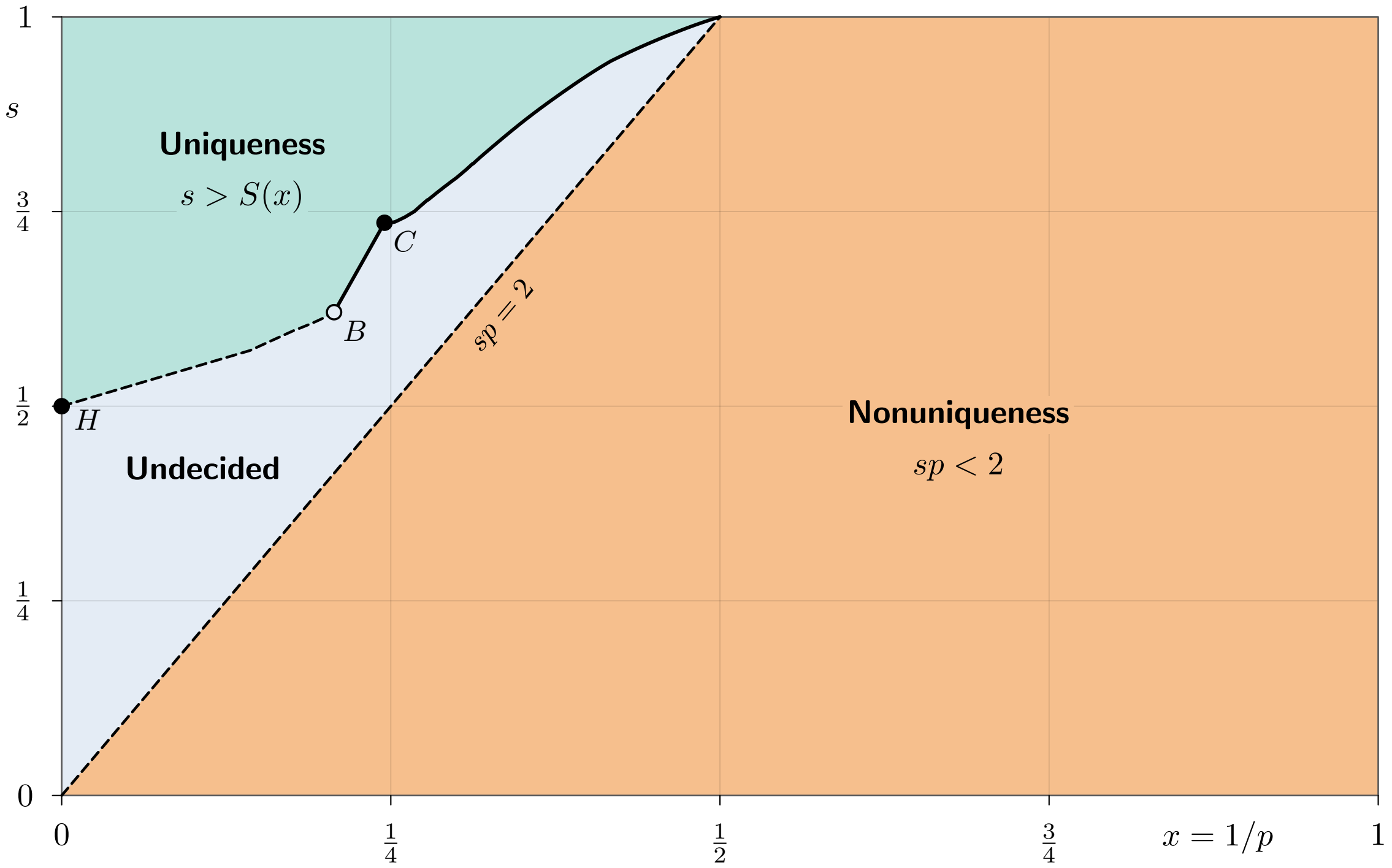

Part \textup{(ii)}, point \(H=(0,1/2)\) in Figure~\ref{fig:regions}, requires
no smallness or vanishing of the H\"older seminorm. It implies \textup{(i)}, including
equality in~\eqref{eq:half-embedding}, by
\(W^{s,p}(\Omega)\hookrightarrow C^{0,s-n/p}(\overline\Omega)\)~\cite[Theorem~8.2]{dinezza2012hitchhiker}.

For comparison, in dimensions \(n\ge4\) the further weighted and response estimates discussed in Sections~\ref{sk:geometry} and~\ref{sk:response} would yield
\begin{equation}\label{eq:linear}
s>\min\left\{\frac12+\frac{3n-2}{4p},\ \frac{127}{250}+\frac{15n-18}{20p}\right\}.
\end{equation}
In dimension three a simpler sufficient condition implied by~\eqref{eq:region-unique} is
\begin{equation}\label{eq:twosite}
             s>\max\left\{\frac12+\frac{3}{4p},\ \frac3p\right\}.
\end{equation}

\begin{remark}[Reading the three-dimensional boundary]\label{rem:three-d-refinement}
In particular, Theorem~\ref{thm:overview-fractional}\textup{(iii)} gives uniqueness for
\[
 s>\max\left\{\frac{1+x}{2},\ \frac{6+10x}{13},\ 3x\right\}
 \quad\text{or}\quad \bigl(s=3/p,\ 3<p<29/6\bigr).
\]
For \(6/29<x<1/2\), the sufficient order in~\eqref{eq:region-unique} is
\(\min\{3x,V(1-2x)\}\), with \(V\) defined in~\eqref{eq:front-table}.
For instance, \(p=3\) gives uniqueness for \(s\ge2356800334757/2799360000000\).
The point \(B=(6/29,18/29)\) is excluded.
\end{remark}

\subsection{Related work and organization}\label{sec:history}\label{sec:organization}
In the plane, early results~\cite{sylvester1986uniqueness,nachman1996global,brown1997uniqueness}
led to uniqueness for bounded uniformly elliptic conductivities with full
data~\cite{astala2006calderon} and with local data~\cite{harrach2026planar}.
For degenerate weights see~\cite{astala2016borderlines} on integrability
and~\cite{carstea2018uniqueness,nachman2020nonlinear} on logarithmic regularity.

For \(n\ge3\), the results for piecewise analytic~\cite{kohn1985determining} and smooth
conductivities~\cite{sylvester1987global} were extended to less regular coefficients~\cite{brown1996global,paivarinta2003complex,brown2003uniqueness}.
Uhlmann~\cite{uhlmann2009electrical} surveys these developments.

Haberman and Tataru~\cite{haberman2013uniqueness} treated \(C^1\) conductivities and
Lipschitz conductivities with small \(\|\nabla\log\gamma\|_\infty\).
Caro and Rogers~\cite{caro2016global} removed the smallness assumption.
Haberman~\cite{haberman2015uniqueness} reached \(W^{1,n}\) for \(n=3,4\).
For results in higher dimensions see the bilinear restriction estimates~\cite{ham2021uniqueness,ponce2021bilinear}
and boundary recovery~\cite{ponce2020reconstruction}.
Under uniform ellipticity, the averaged trace norm method
reaches \(W^{1,2}\) for all \(n\ge3\)~\cite[Theorem~1.2]{chenW12uniqueness}.

In three dimensions, uniqueness fails for uniformly elliptic \(L^\infty\)
conductivities on a ball~\cite[Theorem~1.1]{openai2026nonuniqueness}.
Liu~\cite[Theorem~1.1]{liu2026boundary} proved uniqueness in \(C^{0,\alpha}\)
for \((37-2\sqrt{134})/17<\alpha\le1\).
For the direct equation in \(n\ge3\), the sharp criterion for weak continuation
with concave modulus \(\omega\) is \(\int_0^1\omega(r)^{-2}\,\mathrm dr=\infty\)~\cite[Theorem~1.1]{liu2026sharp}.
Our argument continues a mixed kernel in both media simultaneously.

Sections~\ref{sec:boundary-reduction}--\ref{sec:nonuniqueness-construction}
treat boundary reduction and logarithmic weights.
Appendices~\ref{app:response-bounds}, \ref{app:sketches} and~\ref{app:half}
give the quadratic response identity, the ranges in Figure~\ref{fig:regions}
and the half-order proof, respectively.

\Needspace{13\baselineskip}
\section{Boundary reduction and free response operators}\label{sec:boundary-reduction}
Let \(B\) be a ball containing \(\overline\Omega\), and write \(h_j=\tfrac12\log\gamma_j\).
We use real functions in variational energies, complex bilinear duality
and inner products linear in the first variable.

\subsection{Common extensions}\label{sec:common-extension}
\begin{lemma}\label{lem:common-extension}
Suppose \(\gamma_j\in W^{s,p}(\Omega)\), \(2<p\le\infty\), \(1/p<s<1\), satisfy
\eqref{eq:ellipticity} and have equal Dirichlet-to-Neumann maps.
Then the \(h_j\) have bounded \(W^{s,p}(\mathbb R^n)\) extensions supported
in a common \(K\Subset B\), equal outside \(\Omega\), with
\begin{equation}\label{eq:uef-outer-data}
 \Lambda_{\exp(2h_1),B}=\Lambda_{\exp(2h_2),B}.
\end{equation}
\end{lemma}
\begin{proof}
For finite \(p\), boundary determination~\cite{brown2001recovering,ponce2020reconstruction}
gives equal traces since \(s>1/p\). See also \href{https://arxiv.org/pdf/1908.08427v1\#page=2}{Theorem~1(A) in the preprint of Ponce-Vanegas}.
For \(p=\infty\), use \(C^{0,s}\subset W^{t,q}\) for \(1/q<t<s\) and finite \(q\).
For finite \(p\), extend \(h_1\) and add the zero extension of
\(h_2-h_1\)~\cite[Theorems~2.30, 3.10(ii) and 3.19]{ern2021finite}.
For \(p=\infty\) use the metric \(|X-Y|^s\) and boundary vanishing.
Truncate both to common bounds and cut off in \(B\).
Gluing as in~\cite[Lemma~2.2]{chenW12uniqueness} gives~\eqref{eq:uef-outer-data}
by ellipticity and exterior agreement.
\end{proof}

\begin{proposition}\label{prop:log-boundary-extension}
For \(\log\gamma\in\dot W^{1,n}(\Omega)\) there are voltages
\(\varphi_{x,r}\in H^{1/2}(\partial\Omega)\) supported in \(B(x,2\sqrt r)\)
and independent of \(\gamma\) such that, almost everywhere on \(\partial\Omega\),
\begin{equation}\label{eq:log-energy-trace}
 \operatorname{tr}(\log\gamma)(x)=
 \lim_{r\downarrow0}\log\frac{E_{\gamma,\Omega}(\varphi_{x,r})}
                               {E_{1,\Omega}(\varphi_{x,r})}.
\end{equation}
More generally, if \(h_j\in\dot W^{1,p}(\Omega)\), \(n-1<p\le n\),
and the energies agree for every voltage, then the traces agree.
There are \(W^{1,p}(\mathbb R^n)\) extensions of \(h_j\), supported in
\(K\Subset B\) and equal outside \(\Omega\), with equal boundary energies on \(B\).
\end{proposition}
\begin{proof}
Poincar\'e's inequality on truncations with means controlled on an interior ball gives \(W^{1,p}\).
For \(p=n\) extend \(h=\tfrac12\log\gamma\) with compact support.
Write \(bh\), \(b\in\mathbb R\), as a smooth bounded function plus a remainder
small in \(\dot W^{1,n}\), hence in BMO. John--Nirenberg~\cite{john1961functions}
controls the two exponential averages of the centered remainder, proving
\(e^{bh}\in A_2\) since the means cancel. Thus \(e^{b|h|}\in L^1_{\rm loc}\)
for every \(b>0\). As \(e^{2|h|}\nabla h\in L^2(\Omega)\), exponentiating truncations
gives \(\gamma^{\pm1}\in H^1(\Omega)\) with traces \(e^{\pm2\operatorname{tr}h}\).

Choose an exterior cone point \(y_r\) with \(|x-y_r|=r\),
\(\operatorname{dist}(y_r,\Omega)\gtrsim r\). Put \(U=|\cdot-y_r|^{2-n}\),
\(v=(U-r^{(2-n)/2})_+\) and \(\varphi_{x,r}=\operatorname{tr}v\).
Harmonicity fixes \(\int_\Omega\nabla U\cdot\nabla v\) for all \(W^{1,1}\)
competitors of this trace. Cauchy--Schwarz and the trial function \(v\) give
\[
 \frac{(\int_\Omega\nabla U\cdot\nabla v)^2}{\int_\Omega\gamma^{-1}|\nabla U|^2}
 \le E_{\gamma,\Omega}(\varphi_{x,r})\le\int_\Omega\gamma|\nabla U|^2 .
\]
The cone bounds give \(I=\int_\Omega|\nabla U|^2\asymp r^{2-n}\) and
\(|\nabla U(y)|^2/I\lesssim r^{n-2}(r+|y-x|)^{2-2n}\).
The cutoff loses \(O(r^{(2-n)/2})=o(I)\) in the numerator before squaring.
The normalized integrals of \(\gamma^{\pm1}\) tend to their traces at boundary
Lebesgue points, since the mean errors on balls of radius \(2^kr\) have
summable weights \(O(2^{-k(n-2)})\). This proves~\eqref{eq:log-energy-trace},
also for continuous uniformly elliptic coefficients at every boundary point.

For \(n-1<p<n\) extend the \(h_j\) separately in \(W^{1,p}\)
\cite[Theorem~2.30]{ern2021finite}. At almost every boundary point \(x\),
\(\Omega_r=(\Omega-x)/r\) tends locally in measure to a half-space \(H\),
and \(h_j(x+r\,\cdot)\to c_j=\operatorname{tr}h_j(x)\) in \(W^{1,p}\)
on each fixed cube centered at zero. Indeed,
\(r^{p-n}\int_{B(x,Cr)}|\nabla h_j|^p\to0\) by differentiation against
surface measure, and Poincar\'e's inequality applies at trace Lebesgue points.

On each such cube Fubini and the slice embedding \(W^{1,p}\hookrightarrow C^0\)
in dimension \(n-1\) give levels \(y_i\in G_i\), with complement of length \(o(1)\),
on which both errors are uniformly \(o(1)\). Set \(P_i(y)=\int_0^{y_i}\mathbf1_{G_i}(t)\,dt\).
Then \(P\to I\) uniformly and \(DP\to I\) in \(L^2\).
For a smooth scalar \(v\) and smooth skew matrix \(A\) supported inside the cube, let
\(v_r=v\circ P\), \(J_r=\operatorname{div}(A\circ P)\) row by row, extended by zero.
The fields \(\nabla v_r,J_r\) vanish where every level is bad. Elsewhere
\(\gamma_{j,r}=\gamma_j(x+r\,\cdot)\to e^{2c_j}\) uniformly up to null sets.
The bounded divergence-free field \(J_r\) pairs equally with the gradients of
all \(W^{1,1}\) competitors of this trace. By equal energies and Cauchy--Schwarz,
\[
 \left|\int_{\Omega_r}J_r\cdot\nabla v_r\right|^2
 \le\int_{\Omega_r}\gamma_{1,r}^{-1}|J_r|^2
      \int_{\Omega_r}\gamma_{2,r}|\nabla v_r|^2 .
\]
Passing to the limit by strong \(L^2\) convergence gives
\(e^{2c_1}|\int_H J\cdot\nabla v|^2\le e^{2c_2}\|J\|_2^2\|\nabla v\|_2^2\)
on \(H\), with \(J=\operatorname{div}A\). For \(\Phi=|\cdot-z|^{2-n}\),
\(z\notin\overline H\), use \(v=\partial_1\Phi\),
\(A_{ik}=\partial_i\Phi\,\delta_{k1}-\delta_{i1}\partial_k\Phi\), cut off near
\(z\) outside \(\overline H\) and at radius \(R\) in expanding cubes.
Both fields on \(H\) tend in \(L^2\) to \(\nabla\partial_1\Phi\ne0\), with
squared cutoff error \(O(R^{-n})\). Interchanging the weights gives \(c_1=c_2\).

Extend one \(h_j\) compactly in \(B\) and add the zero extension of their
difference~\cite[Theorems~3.10(ii) and 3.19]{ern2021finite}. For bounded outer data truncate
a finite-energy competitor \(u\) for \(e^{2h_1}\) to the data bound. Then
\(u_M=u\min(1,(h_1+M+1)_+)\in H^1(B)\) has the same outer trace and
converging energy. Indeed \(e^{h_1}\ge e^{-M-1}\) on the positive cutoff set,
and differentiating the cutoff costs at most \(e^{-M}\|u\|_\infty\|\nabla h_1\|_2\)
in weighted norm. Fix \(u_M\) outside \(\Omega\) and take the inner infimum
at its \(H^{1/2}\) trace. Gluing in \(W^{1,1}\), passing to the limit and
minimizing gives \(E_{\exp(2h_2),B}\le E_{\exp(2h_1),B}\), and conversely.
A lift in the outer collar bounds both square-root seminorms by
\(C\|\cdot\|_{H^{1/2}}\), giving equality by density.
\end{proof}

\Needspace{4\baselineskip}
\subsection{Harmonic tests and compression}\label{sec:moving-compressed-response}
\begin{definition}\label{def:response-averages}
Use the conventions of~\cite[Definitions~2.4, 2.6 and 2.7]{chenW12uniqueness}.
For \(\tau\ge2\), average \(a\) uniformly on \(\mathbb S^{n-1}\), writing
\(\mathbb E_a\) for this average.
On the transverse sphere \(\mathbb S(a^\perp)\) with normalized measure
\(\sigma_a\), set \(\mathcal E_ag(x)=\int e^{\mathrm i\tau b\cdot x}g(b)\,d\sigma_a(b)\).
For a compactly supported distribution \(s\), the response
\((\mathcal Q_sg,k)=\langle s,(\mathcal E_ag)\overline{\mathcal E_ak}\rangle\)
has smooth kernel~\cite[Lemma~2.5]{chenW12uniqueness}
\begin{equation}\label{eq:free-response-kernel}
 \mathcal Q_s(b,c)=\langle s,e^{\mathrm i\tau(c-b)\cdot x}\rangle
 =(2\pi)^{n/2}\widehat s(\tau(b-c))
\end{equation}
for the unitary Fourier transform with negative phase.
Write \(\mathfrak S_p\) for the Schatten classes. With \(D=-\mathrm i\nabla\) use
\begin{equation}\label{eq:box4-incident}
 d_a(\xi)=|\xi|^2-\tau^2-2\mathrm i\tau a\cdot\xi,\quad
 \mathcal A=|d_a(D)|^{-1/2},\qquad \mathcal T_0=d_a(D)/|d_a(D)|.
\end{equation}
\end{definition}

For bounded \(h_j\) supported in \(K\Subset B\) satisfying~\eqref{eq:uef-outer-data},
suppress \(j\) and use~\cite[Section~5.1]{chenW12uniqueness} with a smooth even
compactly supported mollifier \(\eta_\varepsilon\).
\[
 H=\eta_\varepsilon*h,\quad a_\varepsilon=e^{2(h-H)}=1+r,\quad
 G=a_\varepsilon\nabla H,\quad V=a_\varepsilon|\nabla H|^2,\quad
 q_\varepsilon=\operatorname{div}G+V .
\]
Enlarge \(K\Subset B\) to contain the supports of \(H,r,G,V\). For fixed small \(\varepsilon\),
\(e^{-H}\) preserves \(H^1(B)\) and traces. Thus~\cite[(5.5)--(5.6)]{chenW12uniqueness}
applies for bounded \(h\), giving equality of
\(\mathcal B_j(w,z)=\int_B a_{j,\varepsilon}\nabla w\cdot\nabla z+
\langle q_{j,\varepsilon},wz\rangle\) on solution pairs.
On harmonic pairs \(2\nabla w\cdot\nabla z=\Delta(wz)\), so
\((\mathcal B_1-\mathcal B_2)(w,z)=\langle f_\varepsilon,wz\rangle\) with
\(f_\varepsilon=q_{1,\varepsilon}-q_{2,\varepsilon}+\tfrac12\Delta(r_1-r_2)\).
Conjugating by \(e^{\pm\tau a\cdot x}\) gives \(d_{\pm a}(D)+\mathcal R^\pm\), where
\begin{equation}\label{eq:box4-moving-perturbation}
 \langle\mathcal R^\pm u,\bar v\rangle
 =\int_B r(\nabla u\pm\tau au)\cdot(\nabla\bar v\mp\tau a\bar v)
 +\langle q_\varepsilon,u\bar v\rangle .
\end{equation}
These forms are adjoint. Put \(\mathcal T_j=\mathcal T_0+\mathcal A\mathcal R_j^+\mathcal A\),
\(\mathcal C_j^\pm=\mathcal A\mathcal R_j^\pm\mathcal E_a\).
The local bounds of~\cite[Lemma~3.1]{chenW12uniqueness} give bounded
\(\mathcal T_j\) and Hilbert--Schmidt sources, since the source kernel
depends continuously on \(b\) in \(L^2\).

\begin{proposition}\label{prop:moving-compressed-response}
Let \(\mathcal F_j\) have finite rank and
\(\mathcal W_j=(\mathcal T_j-\mathcal F_j)^{-1}\) exist.
For any orthogonal projection \(\mathcal P\) onto a subspace of the common kernel of
\(\mathcal F_1\mathcal W_1\mathcal C_1^+\) and
\(\mathcal F_2^*\mathcal W_2^*\mathcal C_2^-\), one has, with
\(\mathcal Q_\varepsilon=\mathcal Q_{f_\varepsilon}\),
\begin{equation}\label{eq:box4-moving-compression}
 \mathcal P\mathcal Q_\varepsilon\mathcal P
 =\mathcal P(\mathcal N_1-\mathcal N_2)\mathcal P,\qquad
 \mathcal N_j=(\mathcal C_j^-)^*\mathcal W_j\mathcal C_j^+ .
\end{equation}
The full common kernel has codimension at most \(\sum_j\operatorname{rank}\mathcal F_j\).
\end{proposition}
\begin{proof}
The rank estimate is immediate. For \(g,k\) in the kernel,
\(z_1=\mathcal W_1\mathcal C_1^+g\) and \(z_2=\mathcal W_2^*\mathcal C_2^-k\)
satisfy \(\mathcal T_1z_1=\mathcal C_1^+g\),
\(\mathcal T_2^*z_2=\mathcal C_2^-k\).
These are the compatibility equations of~\cite[(3.24)]{chenW12uniqueness}.
As in the proof of Proposition~3.6 there, subtracting \(\mathcal A z_j\) from the free
factors gives exact conjugated solutions. The two form identities above give
the hypotheses (3.26)--(3.27) of Lemma~3.7 there, whose cancellation
(3.30)--(3.31) yields~\eqref{eq:box4-moving-compression}.
\end{proof}

Such perturbations exist at every fixed scale. Split at frequency \(R\tau\).
For \(z\) in the high block and \(v=\mathcal A z\), ellipticity gives
\(\Re(\mathcal T_jz,z)\ge c\|\nabla v\|_2^2 -C(\tau^2+\|G_j\|_\infty^2)\|v\|_2^2\).
Thus for \(R\) large compared with \(1+\|G_j\|_\infty/\tau\) the high block
has uniformly bounded inverse, as in Step~1 of the proof of
\cite[Proposition~5.4]{chenW12uniqueness}. Combine it with \(\mathcal T_0\)
on low frequencies. The difference from \(\mathcal T_j\) is Hilbert--Schmidt,
since the localized low factors \(\mathcal A,\nabla\mathcal A\) have
square-integrable kernels by local integrability of \(|d_a|^{-1}\).
If the reference inverse has norm at most \(C\), removing the singular values
of the difference above \(1/(2C)\) gives \(\|\mathcal W_j\|\le2C\) by a Neumann series. Borel spectral calculus gives measurable
choices, including the common kernel projection, after identifying the
spheres by measurable rotations.

\section{Recovery for logarithms with critical regularity}\label{sec:step7-fixed}\label{sec:steps9-10}
\subsection{The finite-energy class}\label{sec:hlf-gauge}
Let \(h\in W^{1,n}(\mathbb R^n)\) be real and supported in \(K\Subset B\),
\(\gamma=e^{2h}\). Write \(D_hw=\nabla w-w\nabla h\) and
\(a_h(w,z)=\int_B D_hw\cdot D_hz\).

\begin{proposition}\label{prop:hlf-gauge}
For each \(\varphi\in H^{1/2}(\partial B)\), \(w=e^hu\) identifies the
finite-energy competitors in Definition~\ref{def:variational-boundary-energy}
with the \(H^1(B)\) functions of trace \(\varphi\), and \(D_hw=e^h\nabla u\).
The form \(a_h\) is continuous on \(H^1(B)\) and coercive on \(H^1_0(B)\).
\end{proposition}
\begin{proof}
Multiplication by \(\nabla h\) maps \(H^1\) compactly into \(L^2\) by
Sobolev embedding, bounded approximation in \(L^n\) and Rellich's theorem.
Truncating \(h\) in the product rule and using the exponential integrability
proved above gives \(e^{-h}w\in W^{1,r}(B)\) with gradient \(e^{-h}D_hw\)
for \(w\in H^1(B)\), \(1<r<2\). Hence \(D_h\) is injective on \(H^1_0\) and
\begin{equation}\label{eq:hlf-coercivity}
 \|w\|_{H^1}\lesssim_h\|D_hw\|_2,\qquad w\in H^1_0(B).
\end{equation}
Otherwise a normalized null sequence would have a strongly convergent
subsequence of gradients by \(\nabla w=D_hw+w\nabla h\), contradicting injectivity.

Subtract a lift \(E\varphi\in H^1\) supported where \(h=0\) near \(\partial B\)
from a finite-energy competitor \(u\), and put \(z=u-E\varphi\).
For truncation \(T_m\) to \([-m,m]\), \(w_m=e^hT_m(z)\in H^1_0\) and
\(D_hw_m=e^h\mathbf1_{\{|z|<m\}}\nabla z\to e^h\nabla z\) in \(L^2\).
Indeed, first truncate \(h\) in the product rule. The two terms are dominated
by \((1+e^h)|\nabla z|\in L^1\) and \(me^{|h|}|\nabla h|\in L^2\), with both
limits in \(L^2\). By~\eqref{eq:hlf-coercivity}, \(w_m\to e^hz\) in \(H^1_0\).
Restoring the lift proves the identification.

This also gives the usual weighted energy space~\cite{fabes1982local}.
Its zero-trace norm is equivalent to \(\|w\|_{H^1}\). To approximate
\(\psi\in C_c^\infty(B)\) by images of smooth competitors, take
\(u_\varepsilon=e^{-\eta_\varepsilon*h}\psi\).
Jensen's inequality and exponential integrability give
\(e^{h-\eta_\varepsilon*h}\to1\) in every finite \(L^b(B)\).
Since \(\nabla(\eta_\varepsilon*h)\to\nabla h\) in \(L^n\), H\"older's inequality
gives \(e^h u_\varepsilon\to\psi\) in \(H^1\), proving density.
\end{proof}

Expanding the form, with \(q_h=\Delta h+|\nabla h|^2\), gives
\begin{equation}\label{eq:hlf-schrodinger-form}
 a_h(w,z)=\int_B\nabla w\cdot\nabla z+\langle q_h,wz\rangle ,
\end{equation}
where \(\nabla h\in L^n\), \(|\nabla h|^2\in L^{n/2}\) ensure continuity
of the pairing by~\cite[(2.5)--(2.6)]{chenW12uniqueness}.
Thus every \(H^1\) solution of \((-\Delta+q_h)w=0\) minimizes \(a_h\)
at its trace for real data. Polarizing the boundary minima and using
symmetry gives an Alessandrini-type identity~\cite{alessandrini1988stable} for
equal energies and every pair of solutions, also by complexification,
\begin{equation}\label{eq:hlf-integral-identity}
 \langle q_1-q_2,w_1w_2\rangle=0,\qquad q_j=q_{h_j}.
\end{equation}

\subsection{The fixed potentials}\label{sec:step7b}
\begin{proof}[Proof of Theorem~\ref{thm:overview-hlf}\textup{(i)}]
Propositions~\ref{prop:log-boundary-extension} and~\ref{prop:hlf-gauge}
give~\eqref{eq:hlf-integral-identity} on \(B\).
We use the potential estimates of~\cite{chenW12uniqueness} in every
dimension \(n\ge3\). They require no bounds on \(e^{\pm h_j}\) once the
integral identity is available.

For either potential write \(q=\operatorname{div}F+V\), with
\(F=\nabla h\in L^n\), \(V=|\nabla h|^2\in L^{n/2}\), supported in \(K\).
Then \(q\in H^{-1}\) by Sobolev embedding, and
\[
 \Gamma_q(\tau)=\int_{\mathbb R^n}
  \frac{|\widehat q(\xi)|^2}{|\xi|^2+\tau|\xi|}\,d\xi
 \le\|q\|_{\dot H^{-1}}^2<\infty,\qquad \Gamma_q(\tau)\to0
\]
by~\cite[Lemma~4.1]{chenW12uniqueness}.
Put \(\mathcal K_q=\mathcal A q\mathcal A\),
\(\mathcal C_q=\mathcal A q\mathcal E_a\) and
\(\mathcal L=\mathbf1_{\{|\xi|\le3\tau\}}(D)\). Then
\[
 \tau^{2-n}\sup_a\|\mathcal L\mathcal K_q\|_{\mathfrak S_2}^2
 +\mathbb E_a\|\mathcal C_q\|_{\mathfrak S_2}^2\lesssim\Gamma_q(\tau).
\]
Indeed~\cite[Lemma~5.2, (5.13)]{chenW12uniqueness} gives this bound for
bounded truncations of \(F,V\). Truncation converges in \(L^n,L^{n/2}\),
hence in form norm and in \(\dot H^{-1}\) for \(q\), using
\(F\in L^2\), \(V\in L^{2n/(n+2)}\) by compact support.
Lemma~3.1 there gives operator norm convergence at fixed \(a,\tau\).
Lower semicontinuity and Fatou's lemma prove the bound.
Only these operator estimates use truncated potentials.

With \(\mathcal H=I-\mathcal L\), the high block
\(\mathcal H\mathcal K_q\mathcal H\) tends to zero in norm uniformly in \(a\).
Indeed for \(v=\mathcal A\mathcal H z\),
\(\tau\|v\|_2+\|\nabla v\|_2+\|v\|_{2n/(n-2)}\lesssim\|z\|_2\).
Thus bounded parts of \(F,V\) cost \(O(\tau^{-1})\) in the form on \(v\)
and the tails cost their \(L^n,L^{n/2}\) norms, as in the proof of
\cite[Proposition~4.3]{chenW12uniqueness}. This argument also works in
dimension three. Since \(\mathcal K_q\) is self-adjoint, the remaining
blocks have total squared Hilbert--Schmidt norm at most
\(2\|\mathcal L\mathcal K_q\|_{\mathfrak S_2}^2\).

Set \(\Gamma=\Gamma_{q_1}+\Gamma_{q_2}\), \(s=q_1-q_2\).
For large \(\tau\) the reference operator
\(\mathcal T_0+\mathcal H\mathcal K_q\mathcal H\) has inverse norm at most two.
Apply~\cite[Propositions~3.3, 3.6 and Lemma~3.7]{chenW12uniqueness}
to the original potentials, with identity normalization. The required
comparison is~\eqref{eq:hlf-integral-identity} after cancelling the
exponentials, and the free pairing is \(\mathcal Q_s\). We obtain
\[
 \operatorname{rank}(I-\mathcal P)\lesssim\tau^{n-2}\Gamma,\qquad
 \|\mathcal P\mathcal Q_s\mathcal P\|_{\mathfrak S_1}
 \le4\sum_j\|\mathcal C_{q_j}\|_{\mathfrak S_2}^2 .
\]
Weight the kernel of \(\mathcal Q_s\) by \(\omega(b,c)=(1+b\cdot c)/2\) to include \(n=3\).
By~\cite[Lemma~5.6]{chenW12uniqueness},
\(\mathbb E_a\|\mathcal Q_s^\omega\|_{\mathfrak S_2}^2
\lesssim\tau^{2-n}\|s\|_{\dot H^{-1}}^2\).
On the subspace \(g,b_1g,\ldots,b_ng\in\operatorname{ran}\mathcal P\)
the same compression bound holds by (5.29)--(5.30) there, using
\(\sum b_\ell^2=1\). The codimension increases by at most a factor \(n+1\).
The discarded part has rank at most twice this codimension and Hilbert--Schmidt norm
at most \(\|\mathcal Q_s^\omega\|_{\mathfrak S_2}\)~\cite[proof of (4.22)]{chenW12uniqueness}.
Cauchy--Schwarz gives
\[
 \mathbb E_a\|\mathcal Q_s^\omega\|_{\mathfrak S_1}
 \lesssim\Gamma+\sqrt\Gamma\,\|s\|_{\dot H^{-1}}\longrightarrow0 .
\]
The fixed distribution \(s\) therefore vanishes by
\cite[Proposition~2.8]{chenW12uniqueness}, since \(\omega(b,b)=1\).
By~\eqref{eq:hlf-schrodinger-form} the forms \(a_{h_j}\) agree.
Both \(e^{h_j}\) belong to \(H^1(B)\), have trace one and satisfy
\(D_{h_j}e^{h_j}=0\). Their difference has zero energy in the common
form, so~\eqref{eq:hlf-coercivity} gives \(e^{h_1}=e^{h_2}\).
Squaring proves the theorem.
\end{proof}

\section{Two mechanisms for equal variational energies}\label{sec:nonuniqueness-construction}
We prove Theorem~\ref{thm:overview-hlf}\textup{(ii)--(iii)} on \(B=B(0,3)\). Write \(B_r=B(0,r)\).
All weights can be redefined to be one on exceptional null sets.

\begin{proof}[Proof of part \textup{(ii)}]
Take a smooth radial weight \(w\) equal to \((|x|-1)^2\) near \(\partial B_1\), positive off that sphere and equal to one outside a thin annulus about it.
Set \(\gamma_1=w\) and \(\gamma_2=w+\psi\) with \(0\le\psi\in C_c^\infty(B_{1/2})\) nonzero.
A collar lift bounds both square roots of the boundary energies by \(C\|\varphi\|_{H^{1/2}}\).
These are seminorms, so it suffices to treat bounded voltages.
Truncate competitors for \(w\) at the bound of the voltage and cut them off to zero inside \(B_{1+\epsilon}\), with the transition on \(1+\epsilon<|x|<1+2\epsilon\).
The cutoff gradient has squared weighted norm \(O(\epsilon)\), and the modified competitors have the same energy for both weights.
Taking the limit gives \(E_{\gamma_2,B}\le E_{\gamma_1,B}\). Monotonicity gives the reverse inequality.
The normal derivative of \(\log w\) is \(2/(|x|-1)\) near the sphere.
\end{proof}

\begin{proof}[Proof of part \textup{(iii)}]
Put \(m=n-1\). We match the exterior potentials of two disjoint connected unions
of segments to force equal traces of minimizers on them.

\smallskip\noindent\emph{Matching the exterior potentials.}
Let \(\mu_+\) be uniform probability on a nontrivial segment \(I_0\subset B_{1/2}\).
We construct a probability \(\mu_-=\sum_{j\ge1}\lambda_j\mathcal H^1|_{I_j}\) on segments in \(B_2\setminus\overline B_{3/4}\) joined by finite chains, such that
\begin{equation}\label{eq:matchline}
 \int f\,d\mu_-=\int f\,d\mu_+,\qquad
 \sum_{j\ge1}\lambda_j^\theta<\infty\quad(\theta>0)
\end{equation}
for all \(f\) harmonic near \(\overline B_2\).

Sweep \(\mu_+\) onto the unit sphere by the Poisson kernel. Starting with this probability, repeat the following step on the spheres of radii \(r_k=2-1/k\).
On \(\partial B_{r_k}\) replace half the current mass by a segment measure of the same mass.
Use a maximal separated net of mesh \(\epsilon_k=c k^{-L}\), spreading each cell mass uniformly on an inward radial segment of that length.
Reserve a fraction \(\epsilon_k\) of the replacement for connectors, distributed uniformly by length.
Join neighboring vertices by short chords and link consecutive nets along a fixed ray included in all nets.
Sweep the residual signed measure onto the next sphere.

After normalization to mass one, the new density differs from the sweep of the preceding probability by \(O(\epsilon_k k^{2n+2})\).
Indeed, all but the reserved fraction moves by \(O(\epsilon_k)\), and the Poisson kernel and its source gradient are \(O(k^{2n+2})\) by the gap between the spheres.
Choose \(L\) large and \(c\) small so that the errors sum to less than the initial minimum density.
Sweeping preserves normalized surface measure, hence positivity persists.
Summing the replacements gives the moment identity by telescoping. Their masses are \(2^{-k}\), while the number of segments and their reciprocal lengths grow only polynomially, proving~\eqref{eq:matchline}.

\smallskip\noindent\emph{Weights and regularity.}
Let \(P_j\) be the Newtonian potential of the \(j\)-th positive segment measure, normalized by \(-\Delta P_j=\lambda_j\mathcal H^1|_{I_j}\), with index zero for \(\mu_+\). Write \(a_j=\lambda_j|I_j|\) for its mass.
Set \(U=P_0-\sum_{j\ge1}P_j\). The sum converges absolutely in \(W^{1,1}(B)\) by local integrability of the kernel and its gradient.
By~\eqref{eq:matchline}, \(U=0\) outside \(\overline B_2\), and separation of the two groups gives \(1+|U|\asymp 1+\sum_{j\ge0}P_j\).
Put
\[
 A(t)=\begin{cases}\exp(t^2),&m=2,\\(1+t^2)^2,&m>2,\end{cases}
 \quad R(t)=1+\varepsilon\int_0^t\frac{du}{A(u)},\qquad
 \gamma_1=A(U),\quad \gamma_2=A(U)R(U)^2.
\]
Fix \(\varepsilon>0\) small enough that \(1/2<R<3/2\). These weights differ on a set of positive measure near the first segment, where \(U\) tends to infinity.

Write \(d_j=\operatorname{dist}(x,I_j)\).
For \(m=2\), integration along the line gives
\(P_j\lesssim\lambda_j\log(2+1/d_j)\) and \(|\nabla P_j|\le C\lambda_j/d_j\).
Consequently \(U\in L^q(B)\) for every finite \(q\) and \(\nabla U\in L^p(B)\) for \(p<2\).
H\"older's inequality gives the same gradient range for \(U^2\).
For \(m>2\), comparison of the Newtonian kernel and its derivative gives
\(\frac{|\nabla P_j|}{1+P_j}\le C\min(d_j^{-1},a_jd_j^{-m})\).
The tube \(\{d_j<t\}\) has volume at most \(Ct^m\) for \(t<1\).
Splitting at \(a_j^{1/(m-1)}\), the \(p\)-th power of the \(L^p\) norm is at most \(C_p a_j^{(m-p)/(m-1)}\) for \(1<p<m\).
Since \(|(\log A)'|+|(\log R)'|\le C/(1+|t|)\) in this case, summation gives the desired gradients, including \(p=1\) by inclusion.
The endpoint fails on the interior of \(I_0\), where direct integration gives \(|\partial_r\log\gamma_i|\asymp r^{-1}\) for \(m>2\) and \(\asymp r^{-1}\log(1/r)\) for \(m=2\) at transverse distance \(r\).

\smallskip\noindent\emph{Traces and the source identity.}
In a sufficiently thin tube about each fixed segment, including its ends, \(\gamma_1\ge c_jd_j^{-m}\).
Indeed the segment potential grows at least as \(c_j\log(1/d_j)\) for \(m=2\) and \(c_j d_j^{2-m}\) otherwise, and the opposite group has bounded potential there.
Any finite-energy competitor \(v\) lies in \(H^1(B)\) by the positive lower bound and Poincar\'e's inequality applied to truncations.
In axial and transverse polar coordinates \((z,r,\omega)\) its energy controls
\[
 \int_0^{r_j}\big(\|v_r\|_2^2+\|v_z\|_2^2+
           r^{-2}\|\nabla_\omega v\|_2^2\big)\,\frac{dr}{r},
\]
where the norms are on \(I_j\times\mathbb S^{m-1}\).
Cauchy--Schwarz gives a strong \(L^2\) limit at zero with error \(O_{j,v}(r)\).
Along a sequence the tangential gradients tend to zero, so the limit is a constant \(c_j(v)\).
On a ball of radius \(2r\) about either end, Poincar\'e bounds the squared deviation from the mean, integrated over the ball, by \(C_{j,v}r^{m+2}\).
The adjacent cylinder has the same bound relative to \(c_j(v)\). Comparing on their overlap shows that the ball mean tends to \(c_j(v)\), so joined segments have the same trace.
We obtain constants \(c_\pm(v)\) and
\(\int_{\{d_j<2r\}}|v-c_j(v)|^2\le C_{j,v}r^{m+2}\).

Regularize the positive source of \(P_j\) and test its equation on \(\mathbb R^n\) with \(P_j/(1+P_j)\), passing to the limit by Fatou.
Since \(\gamma_1\ge c(1+P_j)^2\), this gives \(\int_B\gamma_1^{-1}|\nabla P_j|^2\le C a_j\).
Thus the gradient pairings below converge absolutely by~\eqref{eq:matchline}.
Integrate by parts off each segment, cutting \(v-c_j(v)\) off between distances \(r\) and \(2r\).
The error is \(O_{j,v}(r)\) by the tube estimate and \(|\nabla P_j|\le C_jr^{1-m}\) there.
The outer flux of \(P_j\) is \(-a_j\), and the outer boundary terms for \(U\) cancel. Hence
\begin{equation}\label{eq:linesource}
       \int_B\nabla U\cdot\nabla v=c_+(v)-c_-(v).
\end{equation}

\smallskip\noindent\emph{Equality of the minima.}
A collar lift and the common positive lower bound give finite minima by the direct method, using weak lower semicontinuity first for truncated weights.
Write \(R=R(U)\). The functions \(R-1\) and \(R^{-1}-1\) have finite energy by the preceding gradient estimate. Since
\(\gamma_1\nabla R=\varepsilon\nabla U=-\gamma_2\nabla(R^{-1})\),
testing the two minimizers \(u_j\) with these respective variations gives \(c_+(u_j)=c_-(u_j)=:c_j^*\).
For bounded boundary data, the minimizers are bounded by truncation. The traces above respect products of bounded finite-energy functions by strong \(L^2\) convergence.
For \(v=u_1-c_1^*\), expansion of the square now gives
\[
 \int_B\gamma_2|\nabla(c_1^*+v/R)|^2
 = E_{\gamma_1,B}(\varphi)-\varepsilon\int_B\nabla U\cdot\nabla(v^2/R)
 = E_{\gamma_1,B}(\varphi)
\]
by~\eqref{eq:linesource}. This proves one inequality, and the inverse substitution with \(R^{-1}\) proves the other.
The collar estimate of part~\textup{(ii)} extends equality to every voltage.
\end{proof}

\appendix
\setlength{\abovedisplayskip}{3.5pt plus 1.5pt minus 1pt}
\setlength{\belowdisplayskip}{3.5pt plus 1.5pt minus 1pt}
\setlength{\abovedisplayshortskip}{0pt plus 1pt}
\setlength{\belowdisplayshortskip}{2pt plus 1pt minus 1pt}
\setlength{\jot}{2pt}
\section{The quadratic part of the compressed response}\label{app:response-bounds}
In Section~\ref{sec:moving-compressed-response} take \(\varepsilon=\tau^{-1}\).
For bounded, compactly supported \(h_j\) satisfying~\eqref{eq:uef-outer-data},
the coefficients in~\eqref{eq:box4-moving-perturbation} are bounded at fixed
\(\tau\), as required in~\cite[Lemmas~3.1, 5.2 and~5.3]{chenW12uniqueness}.
With~\eqref{eq:box4-incident} put \(H_j=\eta_\varepsilon*h_j\) and
\(\mathcal K_j=\mathcal T_j-\mathcal T_0\).
Split each Hilbert--Schmidt source \(\mathcal C_j^\pm=\mathcal L_{h_j}^\pm+\mathcal M_j^\pm\) into its linear part and remainder.
Differentiating~\eqref{eq:box4-moving-perturbation} at zero and using \(a\cdot\nabla\mathcal E_a=0\) gives
\begin{equation}\label{eq:box4-linear-source}
 \mathcal{L}_{h_j}^\pm g=\mathcal{A}\big[(\Delta H_j)\mathcal{E}_a g
 -2\operatorname{div}\{(h_j-H_j)(\nabla \mathcal{E}_a g\pm\tau a \mathcal{E}_a g)\}
 -2\tau^2(h_j-H_j)\mathcal{E}_a g\big].
\end{equation}

\begin{lemma}\label{lem:moving-compressed-response}
For any finite-rank \(\mathcal F_j\) making \(\mathcal W_j=(\mathcal T_j-\mathcal F_j)^{-1}\) well defined, let \(\mathcal P\) project orthogonally onto the common kernel of the following maps for \(j=1,2\).
\begin{equation}\label{eq:box4-eight-rows}
 \mathcal{F}_j\mathcal{W}_j\mathcal{C}_j^+,\quad \mathcal{F}_j^*\mathcal{W}_j^*\mathcal{C}_j^-,
 \quad \mathcal{F}_j\mathcal{T}_0^*\mathcal{L}_{h_j}^+,\quad \mathcal{F}_j^*\mathcal{T}_0\mathcal{L}_{h_j}^- .
\end{equation}
The codimension satisfies
\begin{equation}\label{eq:box4-moving-codimension}
 \operatorname{rank}(I-\mathcal{P})\le4\sum_{j=1}^2\operatorname{rank}\mathcal{F}_j .
\end{equation}
On this subspace~\eqref{eq:box4-moving-compression} holds. Write
\(\mathcal N_j^{\rm lin}=(\mathcal L_{h_j}^-)^*\mathcal T_0^*\mathcal L_{h_j}^+\).
Suppressing \(j\), put \(\mathcal B^+=\mathcal M^+-\mathcal K\mathcal T_0^*\mathcal L_h^+\) and \(\mathcal B^-=\mathcal M^--\mathcal K^*\mathcal T_0\mathcal L_h^-\).
On \(\operatorname{ran}\mathcal P\) we have the following identity of forms.
\begin{equation}\label{eq:box4-moving-expansion}
 \begin{aligned}
 \mathcal N-\mathcal N^{\rm lin}
   &=(\mathcal M^-)^*\mathcal T_0^*\mathcal L_h^+
      +(\mathcal L_h^-)^*\mathcal T_0^*\mathcal M^+\\
   &\quad-(\mathcal L_h^-)^*\mathcal T_0^*\mathcal K\mathcal T_0^*\mathcal L_h^+
      +(\mathcal B^-)^*\mathcal W\mathcal B^+ .
 \end{aligned}
\end{equation}
\end{lemma}
\begin{proof}
The first two rows of~\eqref{eq:box4-eight-rows} give compatibility in Proposition~\ref{prop:moving-compressed-response}, and the sum of all row ranks gives~\eqref{eq:box4-moving-codimension}.
The other two rows give, on \(\operatorname{ran}\mathcal P\),
\[
 \mathcal W\mathcal C^+=\mathcal T_0^*\mathcal L_h^++\mathcal W\mathcal B^+,\qquad
 \mathcal W^*\mathcal C^-=\mathcal T_0\mathcal L_h^-+\mathcal W^*\mathcal B^- .
\]
Substitution first on the right and then on the left in \((\mathcal C^-)^*\mathcal W\mathcal C^+\) gives~\eqref{eq:box4-moving-expansion}.
\end{proof}

\clearpage
\section{Refined ranges and detailed arguments}\label{app:sketches}
Section~\ref{sk:log} is conditional. Section~\ref{sk:triangle} proves Theorem~\ref{thm:overview-counterexample}
and Sections~\ref{sk:ranges}--\ref{sk:response} prove Theorem~\ref{thm:overview-fractional}\textup{(iii)}
for finite \(p\). The comparisons for \(n\ge4\) require further estimates.

\subsection{Subcritical logarithmic regularity (Remark~\ref{rem:pstar})}\label{sk:log}
We detail the reduction of Theorem~\ref{thm:overview-hlf}\textup{(i)}
for \(\log\gamma_j\in\dot W^{1,p}(\Omega)\), \(p<n\), in the ranges
\begin{equation}\label{eq:logthresholds}
\begin{array}{c@{\qquad\qquad}c@{\qquad\qquad}c}
 n=3 & n=4 & n=5\\[3pt]
 p\ge \dfrac{41+5\sqrt{89}}{34} &
 p>\dfrac{1+\sqrt{97}}3 &
 p>\dfrac{61-\sqrt{1689}}4 .
\end{array}
\end{equation}
The first two ranges include \(0<n-p<(3-\sqrt5)/2\). We assume weak unique
continuation for locally bounded variational solutions, the exterior weighted
source estimate and the singular value bounds below.

\smallskip\noindent\emph{Attainment and the drift equation.}
Since \(p>n-1\), Proposition~\ref{prop:log-boundary-extension} reduces to the unit ball \(B\)
with \(h_j=\tfrac12\log\gamma_j\) supported in a concentric \(B_0\Subset B\).
Suppress \(j\). On a ball \(Q\) take bounded data \(g\) with a finite-energy competitor
and a bounded \(H^1\) lift \(F\), possibly of infinite energy. A collar lift suffices
for smooth data on \(\partial B\). Truncate a minimizing sequence \(u_l\) at
\(\pm\|g\|_\infty\). Midpoint admissibility and the parallelogram identity make
\(P_l=e^h\nabla u_l\) Cauchy in \(L^2(Q)\). Fixed zero-trace finite-energy
variations show that its limit \(P\) is orthogonal to all such weighted gradients.

Put \(h_M=\max(h,-M)\) and \(\rho=e^{-2h_M}\).
For fixed \(M\) the variation \(\rho(u_l-F)\) has zero trace and a
weighted gradient bounded in \(L^2\) uniformly in \(l\), since
\(e^h\rho\le e^M\) and \(e^h|\nabla\rho|\le2e^M|\nabla h|\).
We can thus replace \(P\) by \(P_l\) in the orthogonality relation
at cost \(o_l(1)\). Using \(e^h\sqrt\rho\le1\) gives
\[
 \|\sqrt\rho P_l\|_2^2
 \le \|\sqrt\rho P_l\|_2
 \big(\|\nabla F\|_2+2(\|g\|_\infty+\|F\|_\infty)\|\nabla h\|_2\big)
 +o_l(1).
\]
Let \(l\to\infty\) and then \(M\to\infty\). Monotone convergence yields
\(V=e^{-h}P\in L^2\). For a weak-star limit \(u\) of \(u_l\) in
\(L^\infty\), pass to the limit in the product rule with
\(\theta_M=\min(1,(h+M+1)_+)\). Since \(\theta_M e^{-h}\) is bounded,
\[
 \nabla(\theta_M u)=\theta_M V+u\nabla\theta_M,\qquad
 \theta_M(u-F)\in H^1_0(Q).
\]
Now \(\nabla\theta_M\to0\) in \(L^2\), so \(u-F\in H^1_0(Q)\)
and \(\nabla u=V\). This proves attainment. Strict convexity in the
gradient gives uniqueness. Testing with \(\rho\phi\) and letting
\(M\to\infty\) gives
\[
 \int_Q\nabla u\cdot\nabla\phi
     =2\int_Q\phi\,\nabla h\cdot\nabla u,\qquad
 \phi\in H^1_0(Q)\cap L^\infty(Q),
\]
by dominated convergence. All equations involving
\(L=-\operatorname{div}(\gamma\nabla)\) below are understood by pairing
weighted gradients, without assuming local integrability of \(\gamma\).

\smallskip\noindent\emph{Control on shells.}
In each annulus compactly contained in \(B\), Fubini and
\(W^{1,p}(\mathbb S^{n-1})\hookrightarrow L^\infty\) give a measurable
set \(G\) of radii of positive length with both \(h_j\) uniformly bounded on
the union \(S_G\) of their spheres. Radial Lipschitz cutoffs varying only on \(G\)
have bounded weighted gradients. For zero-trace finite-energy \(z\) on \(B\),
\(\|z\|_{L^2(S_G)}+\|\nabla z\|_{L^2(S_G)} \le C_G\|e^h\nabla z\|_{L^2(B)}\).
Indeed, extend \(z,h\) by zero. On a positive-measure set of directions
\(h\) is uniformly bounded along the radial segments from the inner radius
to a sphere enclosing \(B\), by one-dimensional absolute continuity.
Integrate \(z\) from the outer endpoint on these segments and apply the
spherical Poincar\'e inequality with the mean taken on that set of
directions. Truncation justifies this argument for unbounded \(z\).

For a bounded local variational solution \(w\) on a ball containing the
shell we also have \(\|w\|_{L^\infty(Q')}\le C_G\|w\|_{L^2(S_G)}\)
on the ball \(Q'\) inside the shell. To see this, set
\(v_l=(w-1+2^{-l})_+\), \(G_0=G\), \(N_l=\int_{S_{G_l}}v_l^2\)
and \(d_l=2^{-l-4}|G|\). Use the outermost portion of \(G_l\) of
length \(d_l\) for a cutoff with slope at most \(1/d_l\).
Testing with the squared cutoff times \(v_l\) bounds the integral of
the squared spherical \(H^1\) norm on the remaining radii by
\(C d_l^{-2}N_l\). Discard at most another \(d_l\) of radii by
Chebyshev's inequality. On the resulting \(G_{l+1}\), spherical
Sobolev embedding gives \(\|v_l\|_{L^s}^2\le C d_l^{-3}N_l\)
on each sphere for some fixed \(s>2\). Since \(v_{l+1}>0\) requires
\(v_l>2^{-l-1}\), we obtain \(N_{l+1}\le C^{l+1}N_l^{s/2}\).
Scaling \(w\) makes \(N_0\) small enough for convergence to zero.
A positive length of radii remains. Testing inside one such sphere
with \((w-1)_+\), and repeating for \(-w\), proves the estimate.

Thus \(L^2\) convergence on a shell gives local uniform convergence inside,
and weighted Caccioppoli gives convergence of weighted gradients.
For differences \(w\), testing the drift equation with \(\eta^2w\) gives
\(\|\eta\nabla w\|_2\le2\|w\nabla\eta\|_2+2\|w\|_\infty\|\eta\nabla h\|_2\).
Hence convergence is locally in \(H^1\) and the limit is a variational solution.

\smallskip\noindent\emph{Exterior sources and continuation.}
Fix a concentric annulus \(E\Subset B\setminus\overline B_0\).
For \(f\in L^2(E)\) write \(R_j f\) for the zero-trace solution of \(L_j R_j f=f\).
By the shell inequality, any \(L^2\) source on \(S_G\) acts continuously on the
completion of zero-trace variations in weighted gradient norm. To realize its Riesz
field \(P\) locally off the closed support, approximate by \(e^h\nabla z_l\)
with bounded \(z_l\) by truncation. On a source-free ball replace \(z_l\) by the
minimizer \(w_l\) with the same trace. Almost every slightly smaller radius
works for all \(l\), giving bounded \(H^1\) spherical traces with bounded \(H^1\) lifts.
Extending \(z_l-w_l\) by zero, orthogonality gives
\(\|e^h\nabla(z_l-w_l)\|_2\le\|e^h\nabla z_l-P\|_2\).
The shell bounds and interior convergence give local solutions that agree
on overlaps by convergence on good spheres, exhausting almost every radius
as the bound on \(h\) increases. For exterior sources use ordinary \(H^1\)
estimates with zero outer trace in the remaining collar.

Let \(u_j^g\) denote the minimizer with smooth outer data \(g\).
Polarization of the boundary energies gives equality of the outer
normal derivatives, so \(u_1^g=u_2^g\) throughout the common harmonic
collar. Testing the source equation with \(u_j^g\) minus a collar lift
of \(g\) identifies the same closed space for both media,
\[
 X=\{f\in L^2(E):\partial_\nu R_j f|_{\partial B}=0\}
  =\{f:\textstyle\int_E f u_j^g=0\ \text{for all smooth }g\}.
\]
For \(f\in X\), \(R_j f\) vanishes beyond the outer radius of \(E\).
For continuation into the interior we assume that a locally bounded
variational solution on a connected open set which vanishes on a
nonempty open subset vanishes throughout that set.

\smallskip\noindent\emph{Weighted estimate and choice of parameters.}
Write \(A=n-p\), and let \(b_*=1-A,\ 1-A/2,\ 4/(5+A)\) in
dimensions three, four and five, respectively. For some \(b<b_*\)
sufficiently close to \(b_*\) we require
\[
 \|e^{Mv\cdot x}R_j f\|_2\le e^{CM^b}\|e^{Mv\cdot x}f\|_2,
 \qquad f\in X,\quad |v|=1,\quad M\gg1.
\]
Here we describe the parameter calculation for this input. A phase
used to convexify \(Mv\cdot x\) adds a quadratic term \(M^b|x|^2\)
and terms \(M^\kappa c_i\langle M^\ell(x-x_i)\rangle^\delta\),
where \(\langle y\rangle=(1+|y|^2)^{1/2}\).
Mark dyadic cubes at scales between \(M^{-\ell}\) and \(M^{-b/2}\)
whose fixed dilates carry at least \(M^{-\nu}\) of the mass
\(|2\nabla h|^p\,dx\). Bounded overlap gives \(O(M^\nu\log M)\)
centers. With nonnegative weights of the same total order, the phase
differs from the linear one by \(O(M^b)\) if
\(\nu+\kappa+\ell\delta<b\). Thus a polynomial loss in a bound for
the convexified phase is harmless.

In dimension three the angular gain is needed in the conditions
\[
 \max\{A+(p-5/2)_+(1-b/2),\ A[1+(1-D)\nu/D]\}<\nu<b .
\]
To explain the role of \(D\), for each \(i\) minimize
\(\sum_j c_j\langle x_i+ta-x_j\rangle^\delta\)
over \(|a|=1\), in coordinates scaled by the finest mesh. Denote a
minimizer by \(a_i\) and set \(X_i=x_i/t+3a_i/5\). Use
\[
 \begin{split}
 H(\xi)&=F(|\xi|^2)I-F'(|\xi|^2)(\xi\otimes\xi-|\xi|^2I),\\
 F(Y)&=\tfrac4{25}(1+Y/81)^{-32}
           +\tfrac{21}{100}(1+2Y/13)^{-1/2}.
 \end{split}
\]
For \(F(Y)=e^{-qY}\), \(H=(-\Delta I+\nabla^2)e^{-q|\xi|^2}/(4q)\).
Its Fourier transform is positive semidefinite, as the matrix factor
is a positive multiple of \(|\zeta|^2I-\zeta\otimes\zeta\).
The Gamma integral expresses each power in \(F\) as a positive
mixture of such Gaussians. Hence
\(\sum_{i,j} c_i c_j a_i^\top H(X_j-X_i)a_j\ge0\).
One can subtract this form from the sum of angular differences
before estimating individual pairs.

Indeed, put \(ze=(x_j-x_i)/t\), \(|e|=1\), \(a=a_i\), \(d=a_j\).
After subtracting the radial minimum \(|1-z|^\delta\), symmetrizing
in the two points and dividing by \(\delta\), the homogeneous angular
difference tends as \(\delta\downarrow0\), for \(z\ne1\), to
\[
 \frac14\log\frac{(1+z^2-2ze\cdot a)(1+z^2+2ze\cdot d)}{(1-z)^4}.
\]
Let \(G_0(z)\) be the minimum over unit \(e,a,d\) of this expression
minus \(a^\top H(ze+3(d-a)/5)d\), capped above by \(1/z\) for \(z>1\).
Positivity gives \(|a^\top H(\xi)d|\le F(0)=37/100\).
Taking \(a=e,d=-e\) bounds the minimum from above, and the logarithm
is nonnegative. Thus \(|G_0|\le37/100\), with \(G_0=O(1/z)\)
at infinity by the formula for \(H\). The two scalar inequalities
needed in the scale integral are
\[
 I(D)+\int_0^\infty G_0(z)z^{D-1}\,dz>0,\qquad
 I(D)+\frac1{1-D}-\frac{37}{100D}>0 .
\]
Splitting at one, inverting \(y\) on the second interval and expanding
\(\log(1-y)\) gives the radial contribution
\[
 I(D)=\int_0^\infty\log|1-y|\,y^{-1-D}\,dy
 =\frac{1-2D}{D}\sum_{l=0}^\infty\frac1{(l+D)(l+1-D)} .
\]
The second inequality accounts for pairs
closer than the lower scale cutoff. The scalar tests at \(22/39\)
are part of the angular estimate. Strict positivity there suffices
by dominated convergence to take \(D>22/39\).
At \(b=\nu=1-A\) the first entry of the maximum is below \(1/2\)
in the stated range, and \((1-D)/D<17/22\). Thus it suffices that
\[
 A[1+17(1-A)/22]\le1-A
 \quad\Longleftrightarrow\quad 17A^2-61A+22\ge0 .
\]
The strict gain in \(D\) leaves room for \(\nu<b<1-A\) even at
\(A=(61-5\sqrt{89})/34\).

In dimensions four and five the concentration estimate is localized
to where the phase gradient is comparable to \(M\). Write
\(\beta=(p-2)/2\), choose \(\ell>1+\nu\) close to \(1+\nu\)
and \(p_0<n\) close to \(n\). The factor to absorb, in the \(p\)-th
power and up to logarithms, has the form
\[
 M^A\min(M^{-\nu},Q^{-1})
 \max\{M^{(\ell-1)/2+\epsilon},
     (M^{n(1-b)}\max(1,Q))^{2/(p_0+2)}\}^{\beta},
\]
where \(Q>0\) measures the volume in rescaled coordinates.
It is maximal at \(Q=M^\nu\), since \(2\beta<p_0+2\).
Taking \(\nu\uparrow b\), \(\ell\downarrow1+\nu\),
\(p_0\uparrow n\), and \(\epsilon\downarrow0\) gives the conditions
\[
 (1+b)A<b,\qquad
 A+\tfrac{p-2}{2}\max\{b/2,\,2[b+n(1-b)]/(n+2)\}<b .
\]
At \(b=b_*\) the second branch of the maximum yields
\(3A^2-22A+8>0\) and \(2A^2+41A-1<0\), respectively.
The other two inequalities hold for \(A<0.384\) in dimension four
and \(A<1/40\) in dimension five by direct substitution. Solving the
quadratics and using \(p=n-A\) gives~\eqref{eq:logthresholds}.
These calculations check the available strict inequalities. The
underlying Carleman and concentration estimates are not proved here.

\smallskip\noindent\emph{Construction of the mixed kernel.}
For collar poles cut off the Newton kernel \(N\) of \(-\Delta\) near the pole
and solve away the smooth annular error. The zero Dirichlet Green function
depends smoothly on the pole off the diagonal and reproduces collar tests
\(\psi\) against \(-\Delta\psi\) in the pole variable by uniqueness.
For smooth exterior sources the outer solution uniquely minimizes the collar
energy plus the energy infimum for the inner trace minus twice the source pairing.
These functionals agree by boundary reduction, hence so do the exterior Green
functions. Testing two source equations against each other gives symmetry there.
Thus \(G(x,y)=G_1(x,y)\) for exterior \(y\) and \(G(x,y)=G_2(y,x)\)
for exterior \(x\) are consistent.

Choose a smooth radial cutoff \(\zeta\) equal to one inside \(E\)'s
inner radius and zero beyond its outer radius, with
\(\operatorname{supp}\nabla\zeta\Subset E\). Set
\(\Theta=1-\zeta(x)\zeta(y)\), and for a smooth radial unit-mass
mollifier \(\rho_m\) of radius \(1/m\) put
\[
 K_m^0=\Theta\big[G+(N*\rho_m-N)(x-y)\big],\qquad
 L_1^xK_m^0=\Theta\rho_m+V_m^0,\qquad
 L_2^yK_m^0=\Theta\rho_m-U_m^0 .
\]
Extend the first expression by zero where \(\Theta=0\).
By the mean value property \(N*\rho_m-N\) vanishes for
\(|x-y|>1/m\). In the cutoff errors \(U_m^0,V_m^0\) the differentiated
cutoff restricts one variable to \(E\), and the undifferentiated
cutoff makes the other variable compactly supported. Applying the
other equation gives
\[
 \begin{split}
 F_m^0=L_1^xU_m^0&\in X\otimes L^2(E),\qquad
 H_m^0=L_2^yV_m^0\in L^2(E)\otimes X,\\
 S_m=F_m^0+H_m^0&=(L_1^x-L_2^y)(\Theta\rho_m).
 \end{split}
\]
Indeed, away from the transition annulus the opposite equation is
homogeneous, and the compact primitives have zero outer flux.
The last identity uses commutation in the two variables.
The second derivatives of \(\rho_m\) cancel, so \(S_m\) is supported
in \(E^2\cap\{|x-y|\le1/m\}\) and has row and column \(L^1\) norms
\(O(m)\).

Let \(P_1,P_2\) be the separate orthogonal projections onto \(X\)
with weights \(e^{2mv\cdot x}\), \(e^{-2mv\cdot y}\), respectively.
Since \((I-P_1)(I-P_2)S_m=0\), put
\[
 F_m=P_1 S_m,\quad H_m=(I-P_1)P_2 S_m,\quad
 A_m=F_m^0-F_m=H_m-H_m^0\in X\otimes X .
\]
The correction \(K_m=K_m^0+R_1^xR_2^y A_m\) now satisfies
\[
 L_1^x K_m=\Theta\rho_m+R_2^yH_m,\qquad
 L_2^y K_m=\Theta\rho_m-R_1^xF_m .
\]
For \(m<m'\le2m\) the kernel
\(e^{mv\cdot(x-y)}(A_{m'}-A_m)\) has operator norm
\(\le Cm e^{2(m'-m)}\) and Hilbert--Schmidt norm
\(\le Cm^C e^{2(m'-m)}\). To see this, conjugation makes both
projections orthogonal in ordinary \(L^2\), and changing the weight
costs at most \(e^{2(m'-m)}\). For the unprojected difference
\(F_{m'}^0-F_m^0\) the common \(G\) cancels. Only derivatives of
\(N*(\rho_{m'}-\rho_m)\) of order \(j\le3\) remain, bounded by
\(Cm^{n-2+j}\) on \(|x-y|\le1/m\) and zero elsewhere.
Schur's test gives the asserted operator bound.

For unit increments apply the weighted estimate in each variable.
On \(v\cdot(x-y)\ge a r>0\) the resulting \(L^2\) bound
\(C\exp(Cm^b-arm)\) is summable. The errors in both equations tend
to zero by the same argument. On separated product balls, local
closure on the interior and ordinary Poisson estimates in the collar
pass the equations to the limit, taking a subsequence on almost every
slice. The limit equals \(G\) whenever a variable lies in the outermost
collar. Limits for different directions agree on their overlap by
weak unique continuation. For fixed \(y\), the intersection of the
corresponding open half-balls in \(x\) is convex and reaches the outer
collar along \(y+t(x-y)\), \(t\ge1\). This defines a common kernel
\(K\) off the diagonal.

\smallskip\noindent\emph{Singular values and the choice of frequencies.}
Choose
\[
 \frac1{1-b}<\lambda<\frac1{1-b_*}
 =\begin{cases}
 1/A& (n=3),\\
 2/A& (n=4),\\
 (5+A)/(1+A)& (n=5).
 \end{cases}
\]
We specify the remaining analytic input. Take finitely many directions
with \(\max_v v\cdot z\ge c_*|z|\) and frequencies \(m\in\mathbb N+s_v\)
with fixed offsets \(0<s_v<1\). For each dyadic \(T\) discard a union
of balls of total radii \(O(T^{n-1-p})\), independent of the dyadic
distance \(r\). Let \(Z\) be the part of \(B_0\) where
\(\max_j|h_j|\le L\), outside all these balls for \(T\ge T_0\).
For \(T\le m<2T\), \(T\lesssim r^{-\lambda}\), require a decomposition
of each map
\(J_j=e^{\pm mv\cdot x}R_j e^{\mp mv\cdot x}: e^{\pm mv\cdot x}X\longrightarrow L^2(Z)\)
into a regular part \(J_j^0\) and a finite-rank remainder. Use opposite
signs for the two media. With \(H=\max(1,\sqrt{\zeta_0 rT})\) and
\(N_{m,r}\) the sum of the two ranks, the required bounds are
\[
 \begin{split}
 \sum_{T\le m<2T}N_{m,r}
 &\le C_\epsilon(T/r)^\epsilon T
 \begin{cases}
 T^A & (n=3,4),\\
 TH^{4-p}+HT^A & (n=5),
 \end{cases}\\
 \|J_j^0\|_{\rm op}&\le CT^{-1},\qquad
 \|J_j^0\|_{\mathfrak S_2}\le CT^{-1/2}\log^2 T
       \quad(n=3),\\
 \|J_j^0\|_{\mathfrak S_{t/2}}
 &\le C T^{2(n-2)/t-1}\exp(CH^2)
       \quad(n=4,5,\quad t=6,8).
 \end{split}
\]
Here \(\mathfrak S_s\) denotes the Schatten norm of order \(s\).
The constants in the exponential are uniform for small \(\zeta_0\).

Group \(\max(1,\lfloor\zeta rT\rfloor)\) consecutive frequencies, merging a short
last group into its predecessor. Retaining a least-rank frequency per group
divides the rank bound by the group size. Up to \(m\asymp r^{-\lambda}\),
blocks \(T\lesssim1/r\) cost at most \(C_\epsilon r^{-1-A-O(\epsilon)}\)
for \(n=3,4\) and \(C_\epsilon r^{-2-O(\epsilon)}\) for \(n=5\).
For larger \(T\) each block costs, up to \(C_\epsilon(T/r)^\epsilon\),
\[
 r^{-1}T^A\quad(n=3,4),\qquad
 r^{-1}\big[T(rT)^{-(1-A)/2}+(rT)^{1/2}T^A\big]\quad(n=5).
\]
Thus the total is \(O(r^{-k})\) for any \(k\) slightly above
\[
 1+\lambda A\quad(n=3,4),\qquad
 \max\{2,\ 1+(1-A)/2+\lambda(1+A)/2,\
                   1/2+\lambda(1/2+A)\}\quad(n=5).
\]
The upper bound on \(\lambda\) permits \(k<n-1\). In dimension five
the last entry is smaller than the second since \(A(1+\lambda)<2\).
The lower bound on \(\lambda\) makes the tail of the unit increments
smaller than any power of \(r\) on \(v\cdot(x-y)\ge ar\).

\smallskip\noindent\emph{From rank to a row estimate.}
Partition \(Z\) into slabs \(I_i\) of width \(ar\) perpendicular to \(v\),
with \(a<c_*/4\). The annulus \(r<|x-y|<2r\) is covered by finitely
many families of rectangles \(I_i\times I_{i-h}\), with fixed
\(2\le h\le 2/a+2\), as \(v\) varies. In each family the row sets
are disjoint, as are the column sets. On these rectangles write
\(K=P_i+D_i+H_i\), gathering the exceptional parts, regular parts,
and the initial term and tail, respectively. With \(q=1\) in dimension
three and \(q=3/2\) in dimensions four and five we claim
\[
 \operatorname{rank}P_i\le Cr^{-k},\quad
 \sum_i\|H_i\|_{\mathfrak S_2}^2\le C,\quad
 \sum_i\big(\|D_i\|_{\mathfrak S_2}^2+\|D_i\|_{\mathfrak S_q}^q\big)
    \le C_\epsilon r^{-(n-2)-\epsilon}.
\]
Indeed \(K_m^0=0\) on \(Z^2\). Telescope the corrections at retained
frequencies, using the first frequency above a fixed \(T_0\) as the
initial term. For adjacent retained \(m,m'\) we have
\(m'-m=O(1+\zeta rm)\). The regular increment is the product of
\(J_1^0\), the conjugated source difference and \((J_2^0)^*\).
Schatten H\"older with \(t=8,6\), respectively, for \(s=2,3/2\)
gives a bound \(Cm^{(n-2)/s-1}\exp(C(\zeta+\zeta_0)rm)\).
In dimension three use one operator norm and one Hilbert--Schmidt
norm for \(s=2\), and two Hilbert--Schmidt norms for \(s=1\),
at a loss of at most \(\log^4m\).
Compression to the paired rectangles is contractive in
\(\mathfrak S_s\), as is seen by averaging simultaneous sign changes
on paired slabs. Removing the weights gains \(e^{-arm}\) on each
rectangle. Choosing \(\zeta,\zeta_0\) small and summing
\(m^{(n-2)/s-1}\log^4m\,e^{-arm/2}\) proves the displayed bounds.

Subdivide each row slab transversely into cubes of side \(r\).
For each row cell let \(J\) be the part of its column slab within
distance \(2r\) of the cell. These sets overlap a bounded number
of times. For an orthonormal basis \(e_l\) of the range of \(P_i^*\),
discard the cell if \(\sum_l\int_J|e_l|^2>r^\sigma\).
The discarded volume is \(O(r^{n-1-k-\sigma})\), since there are
\(O(1/r)\) slabs. On the remaining rows Cauchy--Schwarz gives
\(\|P_i(x,\cdot)\|_{L^2(J)}^2 \le 2r^\sigma\|P_i(x,\cdot)\|_{L^2(I_{i-h}\setminus J)}^2\).
For \(d(x)=\|D_i(x,\cdot)\|_{L^2(J)}\), H\"older on each row cell
and \(\|\cdot\|_{\mathfrak S_2}\le\|\cdot\|_{\mathfrak S_q}\)
give
\(\int_Z d(x)^q\,dx\le C_\epsilon r^{n(1-q/2)-(n-2)-\epsilon}\).
Here the cell rectangles can be split into boundedly many disjoint
families for the same compression argument. Discarding rows with
\(d(x)^2>r^{2-n+\eta}\) costs
\(O(r^{2-q-\epsilon-q\eta/2})\) in volume. Choose
\(0<\eta<\sigma<\min(1,n-1-k)\) and then \(\epsilon>0\) small
so both discarded volumes are summable and \(\eta+\epsilon<\sigma\).

Let \(Z_*\) retain all rows surviving at every dyadic scale below
a fixed small threshold. Keep the whole of \(Z\) in the second
variable and put
\[
 F(r)=\int_{Z_*}\int_{Z\cap\{|x-y|\ge r\}} |K(x,y)|^2\,dy\,dx .
\]
On the complement of \(J\) the distance is at least \(2r\).
Substituting \(P_i=K-D_i-H_i\) there and using the global squared
bounds for \(D_i,H_i\) yields
\(F(r)\le(1+Cr^\sigma)F(2r)+Cr^{2-n+\eta}\).
Iteration gives \(F(r)=O(r^{2-n+\eta})\). Hence
\(\sum_r r^{n-2} F(r)<\infty\) over these dyadic scales.
By Tonelli and summability of the discarded volumes, letting the
threshold decrease to zero gives for almost every \(x\in Z\)
\[
 r^{n-2}\int_{Z\cap\{r<|x-y|<2r\}}|K(x,y)|^2\,dy\longrightarrow0 .
\]

\smallskip\noindent\emph{Flux recovery.}
Take \(x\) outside the doubled discarded balls with \(\max_j|h_j(x)|<L\).
Increasing \(T_0,L\) through integers exhausts almost every \(x\) since \(p>n-1\).
By differentiation of the finite atomic measure \(\sum_l r_l\delta_{x_l}\),
radii in \([r,2r]\) meeting discarded balls have length at most
\(2\sum_{x_l\in B(x,5r)}r_l=o(r)\) almost everywhere.
Also \(h_j(x+r\,\cdot)\to h_j(x)\) in \(W^{1,p}\) on the fixed annulus a.e.
Thus Fubini and spherical embedding give radii of total length comparable
to \(r\) in each of three separated subintervals of fixed relative length,
with spheres in \(Z\) up to null sets.

Write \(k=K(x,\cdot)\), \(u=u_2^g\). Choose a radial cutoff \(\eta_r\)
decreasing from one to zero on the middle set of good radii, and a
cutoff \(\chi\) which rises on the first set and falls on the third.
Both have slopes bounded by \(C/r\). We have
\[
 u_1^g(x)=\int_B\gamma_2(u\nabla k-k\nabla u)\cdot\nabla\eta_r,
 \qquad 1=\int_B\gamma_2\nabla k\cdot\nabla\eta_r .
\]
Indeed, first use a cutoff \(\eta_0\) changing only in the outermost
collar. There \(k=G_1(x,\cdot)\) and \(u=u_1^g\). Represent
\(\eta_0u_1^g\) by its exterior source
\(-2\nabla\eta_0\cdot\nabla u_1^g-u_1^g\Delta\eta_0\)
and integrate by parts. The two variational equations tested against
\(u(\eta_r-\eta_0)\) and \(k(\eta_r-\eta_0)\) transfer this identity
to the small shell. Taking \(g=1\) gives the second identity.

Subtract \(u(x)\) times the second identity. Testing with \(\chi^2 k\)
bounds \(\|\chi e^{h_2}\nabla k\|_2\) by \(C r^{-1}\|k\|_{L^2(Z_r)}\),
where \(Z_r=Z\cap\{r<|x-y|<2r\}\). At a Lebesgue point of \(u\)
and \(|\nabla u|^2\), Poincar\'e and telescoping the means on dyadic
balls give \(\|u-u(x)\|_{L^2(B(x,2r))}\le C_x r^{1+n/2}\).
Consequently
\[
 |u_1^g(x)-u_2^g(x)|\le C_x r^{n/2-1}\|k\|_{L^2(Z_r)}
              \longrightarrow0 .
\]

\smallskip\noindent\emph{Local solutions and recovery of the drift.}
Subtracting drift equations gives \(a\cdot\nabla u_1^g=0\) for \(a=\nabla(h_1-h_2)\).
For a local \(L_1\)-solution \(w\) on a ball choose a good shell enclosing
a smaller ball. An \(L^2\) source there annihilating every \(u_1^g\) has
a zero-trace representative with zero outer flux by the lift argument for \(X\).
Continuation makes it zero outside the enclosing sphere. Take a cutoff equal
to one up to that sphere and falling to zero on a farther good shell inside the ball.
Multiplying the approximating variations by this cutoff and using convergence
to zero on the farther shell approximates the field by weighted gradients
supported in the ball. Its pairing with the weighted gradient of the cutoff
times \(w\) thus vanishes by stationarity, so the source annihilates \(w\).
Duality gives approximation on the shell, hence in \(H^1\) on smaller balls
by the interior estimates. Thus \(a\cdot\nabla w=0\).

At a common Lebesgue point \(x\), \(h_r(z)=h_1(x+rz)-h_1(x)\to0\) in
\(W^{1,p}\) on a fixed cube containing \(B_2\). Use the good slices from
the proof of Proposition~\ref{prop:log-boundary-extension}. The lift
\(F_r=P_i\) on \(B_2\) has finite weighted energy, \(|F_r|\le2\) and
\(\nabla F_r\to e_i\) in \(L^2\). Its minimizer \(w_r\) satisfies \(|w_r|\le2\).
Testing the drift equation with \(w_r-F_r\), and using
\(\int e_i\cdot\nabla(w_r-F_r)=0\), gives, for
\(D_r=\|\nabla(w_r-F_r)\|_2\),
\(D_r^2\le D_r\|\nabla F_r-e_i\|_2+ 8\|\nabla h_r\|_2(D_r+\|\nabla F_r\|_2)\).
Thus \(\nabla w_r\to e_i\) in \(L^2\). Passing to the limit in
\(a(x+rz)\cdot\nabla w_r(z)=0\) gives \(a(x)\cdot e_i=0\)
for every coordinate. The common collar fixes the additive constant
in \(h_1-h_2\), completing the reduction.

\subsection{Fractional nonuniqueness for \texorpdfstring{\(sp<2\)}{sp < 2}}\label{sk:triangle}

\begin{proof}[Proof of Theorem~\ref{thm:overview-counterexample}]
For \(1\le q<2\) and a ball \(B'\Subset B_*\), take the distinct
\(W^{1,q}(\Omega)\) conductivities of~\cite[Theorem~1.1]{chenCompanionCells}
with equal maps and value one off \(B'\). Extend \(g=\gamma-1\) by zero.
Then \(g\in W^{1,q}(\mathbb R^n)\cap L^\infty\) and, for \(\Delta_y g=g(\cdot+y)-g\),
\(\|\Delta_y g\|_q\le\min(2\|g\|_q,|y|\|\nabla g\|_q)\) by integration along segments.
For \(p\le q\) use \(|\operatorname{supp}\Delta_y g|\le2|B'|\) and H\"older,
and for \(p>q\) use \(\|\Delta_y g\|_\infty\le2\|g\|_\infty\). Thus
\[
 [g]_{W^{s,p}(\mathbb R^n)}^p
 =\int_{\mathbb R^n}\frac{\|\Delta_y g\|_p^p}{|y|^{n+sp}}\,\mathrm dy
 \lesssim\int_0^\infty\frac{\min(1,t^{\min(p,q)})}{t^{1+sp}}\,\mathrm dt<\infty
\]
simultaneously for \(0<s<1\) and \(sp<q\). Given \(sp<2\), take \(\max(1,sp)<q<2\).
\end{proof}

\subsection{Refined fractional ranges}\label{sk:ranges}
Set \(x=1/p\), \(a=1-2x\), \(x_B=6/29\), \(x_C=294237/1200000=0.2451975\).
In dimension three Theorem~\ref{thm:overview-fractional}\textup{(iii)} contains
the triangle of \textup{(i)--(ii)} since \((1+x)/2,(6+10x)/13<1/2+3x\)
for \(0<x<1/6\). With \(V\) from Section~\ref{sk:response}, set
\begin{equation}\label{eq:front}
 S(x)=
 \begin{cases}
 (1+x)/2 & 0\le x\le 1/7,\\
 (6+10x)/13 & 1/7<x\le 3/17,\\
 (18-57x-79x^2)/(36-152x) & 3/17<x\le 1/5,\\
 (6+13x)/14 & 1/5<x\le x_B,\\
 3x & x_B<x\le x_C,\\
 V(1-2x) & x_C<x<1/2,\\
 1 & 1/2\le x\le1 .
 \end{cases}
\end{equation}
By~\eqref{eq:region-unique} equality at \(S(x)\) is included for \(x=0\)
and \(x_B<x<1/2\). For \(x\ge1/2\),~\eqref{eq:lowercurve} fills the strip
\(0<s<1\). In particular at \(s=1/2\) we have nonuniqueness for \(p<4\)
and uniqueness for \(p=\infty\), leaving \(4\le p<\infty\) undecided here.

\smallskip\noindent\emph{Junctions.}
The envelope in Remark~\ref{rem:three-d-refinement} switches at \(1/7\)
and \(6/29\). Section~\ref{sk:geometry} refines it between \(3/17\)
and \(6/29\). Direct substitution gives
\[
 \begin{array}{c|ccccc}
 x&1/7&3/17&1/5&6/29&x_C\\ \hline
 S(x)&4/7&132/221&43/70&18/29&294237/400000 .
 \end{array}
\]
For \(x_B<x<1/2\) we have \(S(x)=\min\{3x,V(1-2x)\}\).
Indeed \(V\) is constant for \(a\ge1/2\), giving the crossing at \(x_C\).
For \(a\le1/2\), \(V'\ge-3/2\) on each piece, so
\(3(1-a)/2-V(a)\ge .75-.7355925>0\).

\smallskip\noindent\emph{General dimensions.}
For \(2<p\le\infty\) put \(m=n-2\), \(L_n(x)=1/2+(3n-2)x/4\). For \(mx<1\), the first comparison concerns
\begin{equation}\label{eq:geom}
 s>Q_n(x):=L_n(x)-\min\left\{
        \frac{(n+10)x^2}{2(1+6x)},\frac{x}{3-mx}\right\}.
\end{equation}
A second region, independent of~\eqref{eq:geom}, is
\begin{equation}\label{eq:rootbranch}
 v=s-\tfrac12-x>0,\qquad
 (1-s)(v/m^2-x)+\frac{6v^2}{4m-3}>0 .
\end{equation}

With \(A=1/2-x\), the left side of the second inequality is
\(C_m v^2+B_m v-Ax\), where \(C_m=6/(4m-3)-1/m^2>0\) and
\(B_m=x+A/m^2>0\). Solving on \(v>0\) gives
\[
 s>\frac12+x+\frac{2Ax}{B_m+\sqrt{B_m^2+4C_mAx}},
 \qquad\text{or, for }m=1,\quad s>x+\frac{9+\sqrt{1+40x-80x^2}}{20}.
\]
At \(x=0\) equality follows from Theorem~\ref{thm:overview-fractional}\textup{(ii)}.

\subsection{The linear bounds and the two-variable estimate}\label{sk:geometry}

The first five branches of~\eqref{eq:front}, including part of \(sp=3\),
follow from a mixed kernel criterion. We also compare the parameters
in~\eqref{eq:geom} for \(n\ge4\).

\smallskip\noindent\pdfbookmark[3]{Exterior data and continuation}{guide01}%
\emph{Exterior data and the two equations.}
By Lemma~\ref{lem:common-extension} (\(s>1/p\)) extend \(a_i=\gamma_i\)
to \(D=B_5\) after rescaling, with \(\Omega\Subset B_1\) and \(a_i=1\)
on \(E=D\setminus\overline B_1\). For \(P_i=-\operatorname{div}(a_i\nabla)\)
write \(H_i g,G_i\) for the solution with trace \(g\) and the Dirichlet
Green kernel. Gluing across \(\partial\Omega\) gives \(H_1g=H_2g\)
on \(E\), also \(G_1=G_2\) off the diagonal on \(E^2\) by using exterior
sources. Thus \(\mathcal G=G_1\) for \(Y\in E\), \(\mathcal G=G_2\) for
\(X\in E\) consistently defines a kernel with
\(P_{1,X}\mathcal G=P_{2,Y}\mathcal G=0\) for \(X\ne Y\), since the
operators agree in the exterior variable.

\begin{proposition}[Identification from an off-diagonal kernel]\label{prop:geometry-transfer}
Assume open-set unique continuation for both operators, also across the outer boundary after extending the coefficients by one. Suppose the preceding exterior kernel extends to a common weak solution in \(H^1_{\mathrm{loc}}(D^2\setminus\{X=Y\})\) of the two equations, with
\begin{equation}\label{eq:geometry-finite}
 |X-Y|^N\mathcal G\in L^2(B_3\times B_3)
 \quad\text{for some finite }N\ge0 .
\end{equation}
If both coefficients have positive fractional regularity \(W^{s,p}\) with \(p>2\), including \(C^{0,s}\) for \(p=\infty\), then \(a_1=a_2\) almost everywhere.
\end{proposition}

At half-H\"older regularity, single-equation continuation
follows from~\cite[Theorem~1.2]{liu2026boundary}. Appendix~\ref{app:half} uses sphere
densities in place of~\eqref{eq:geometry-finite} to compare vanishing orders.

\smallskip\noindent\emph{Continuation from two intersecting product sets.}
On open \(D_i\) use \(L^2\) weights locally bounded above and away from
zero, with product weights on products. The spaces \(\mathcal H_i\) of \(P_i\)-solutions in \(L^2(D_i)\) are closed by interior energy estimates.
Suppose the two \(L^2\) solutions of both equations on \(S_1\times D_2,D_1\times S_2\) agree
on \(S_1\times S_2\) and restrictions \(A_i,C_i\) to \(S_i,O_i\) satisfy
\[
 \|C_i v\|_2\le M_i\|v\|_2^{1-\theta_i}\|A_i v\|_2^{\theta_i},
 \qquad 0<\theta_i<1,\qquad \theta_1+\theta_2>1 .
\]
H\"older on squared components extends this to Hilbert-valued solutions.
Assume \(A_1=V|A_1|\) injective. For \(j\ge0\) put
\[
 E_j=\mathbf1_{(2^{-j-1},2^{-j}]}(|A_1|),\qquad
 U_j=(E_j|A_1|^{-1}V^*\otimes I)\mathcal G|_{S_1\times D_2}.
\]
With \(M\) the sum of the data norms, \(\|U_j\|\le2^{j+1}M\) and
\((I\otimes A_2)U_j=(E_j\otimes I)\mathcal G|_{D_1\times S_2}\) has
norm at most \(M\). Applying the inequalities for \(i=2,1\) in turn
with \(\|A_1 E_j\|\le2^{-j}\) gives
\begin{equation}\label{eq:arm-sum}
 \|(C_1\otimes C_2)U_j\|
 \le 2 M_1 M_2 M\,2^{-j(\theta_1+\theta_2-1)} .
\end{equation}
The sum solves both equations on \(O_1\times O_2\) by interior estimates
and agrees with the data on \(O_1\times(O_2\cap S_2)\) since \(\sum_j E_j=I\).
Iteration requires uniqueness on overlaps and control of \(M_i\)
and \(\theta_1+\theta_2-1\).

\smallskip\noindent\emph{The general-dimensional exponents.}
Take \(n+2<p<\infty\) and put
\[
 g=(n+2)/4,\qquad D_0=p/2-g,\qquad
 \sigma=L_n(1/p)-z/p<s,\qquad 0<e<\min(2,p/4-g).
\]
For \(m=(X+Y)/2,\ v=X-Y\), the frozen Laplacians have sum
\(\tfrac12\Delta_m+2\Delta_v\) and difference \(2\nabla_m\cdot\nabla_v\).
For a transverse annulus in \(\mathbb R^{n-1}\) of radius \(T\) and
thickness \(w\le T\), spherical extension from surface \(L^2\)
to \(L^{2n/(n-2)}\) costs \(T^{(n-2)/(2n)}\), radial Cauchy--Schwarz
\(w^{1/2}\). Interpolation with Plancherel and Bernstein in a normal
band of width \(w\) give the \(L^{2p/(p-2)}\) factor
\((T^{(n-2)/(2n)}w^{1/2})^{n/p}w^{1/p} =T^{(n-2)/(2p)}w^{(n+2)/(2p)}\)
for pairing with \(L^p\) coefficients in \(L^2\).
At separation \(r\), strip interpolation must first give kernel growth
\(C\exp(Cr^{-\mu})\). To reach~\eqref{eq:geometry-finite} the variable
coefficient estimates after modulation summation require an inner cutoff
error \(\exp(Cr^{-\mu}-c r^{-t})\) and a gain controlled by
\(g+e-(1+t)z\). The conditions are
\[
 \max\{12/5,(D_0+z)/(1-z)\}<\mu<t<p/2+e,
 \qquad (1+t)z<g+e.
\]
For \(0<z<1\), \(A=g+e\), \(B=D_0+A=p/2+e>12/5\),
the lower bound for \(\mu\) is below \(B\) precisely when \(z<A/(1+B)\),
which then gives the last inequality for all \(t<B\).
Maximizing this increasing fraction as \(e\uparrow\min(2,p/4-g)\)
gives \(0<z<\min\{(n+10)/(2(p+6)),p/(3p+2-n)\}\).
Compatibility with \(z>p(L_n(1/p)-s)\) is~\eqref{eq:geom}.
For \(p=\infty,\ s>1/2\) reduce the order slightly and take large
finite \(p\). For \(n\ge4\) this is a parameter comparison assuming
both weighted estimates.

\smallskip\noindent\emph{Reduction in dimension three.}
By the differences computed below, the first four branches of~\eqref{eq:front}
are bounded by \(\max((1+x)/2,(6+10x)/13)\le1/2+3x/4\) for \(0\le x\le6/29\).
Thereafter \(S(x)\le3x\), yielding~\eqref{eq:twosite}.
For localization use cutoffs \(\zeta,\chi_P\) on cubes of side comparable
to \(L\), the latter with bounded overlap and centers \(X_P\).
The correction
\[
 M\zeta(Y)\sum_{P}\chi_P(X)\bigl(CL+v\cdot(X-X_P)\bigr),\qquad |v|\le1 .
\]
has derivatives of orders \(j\le2\), including mixed derivatives,
bounded by \(O(ML^{1-j})\) by the product rule for scale-\(L\) cutoffs.
For thickness \(t\le L\) put \(\xi=\nu\cdot(X-X_0)\), \(|\nu|=1\).
Take \(\psi(0)=\psi'(0)=0\), \(0\le\psi''\in C_c^\infty\) equal to
one on \([-1,1]\). For a nonnegative scale-\(L\) cutoff \(\chi\),
\[
 \nabla^2\!\left(\chi t^2\psi(\xi/t)\right)
 =\chi\psi''(\xi/t)\nu\otimes\nu+O(t/L).
\]
Indeed \(\psi'\) is bounded and \(|\psi(\xi/t)|\lesssim L/t\), so the
size cost is \(O(tL)\). In a finite dyadic tree, working upwards, replace
descendants costing more than \(l^2\) by their side-\(l\) ancestor.
This never increases total cost and bounds each subtree by \(l^2\).
A bounded covering gives \(O(l^2)\) for smaller retained supports
centered in any radius-\(l\) ball.

\smallskip\noindent\pdfbookmark[3]{Reduction in dimension three}{guide02}%
\emph{The three-dimensional argument above the critical line.}\label{sec:greenproof}
We first prove a strip growth estimate, then use a common weight to
reduce it to polynomial growth. If \(p\le29/6\) and \(sp>3\), choose
\(q>29/6\) near \(29/6\) and \(S(1/q)<s'<sp/q\), possible since
\((29/6)S(6/29)=3\). Bounding \(q-p\) powers of each difference by
the supremum and using \(s'q<sp\) gives \(W^{s,p}\cap L^\infty\subset W^{s',q}\)
on bounded domains. Thus take \(29/6<p<\infty\), \(S(1/p)<s_0<s\),
\(\alpha=s_0-3/p>0\), \(L=p(s_0-1/2)>1/2\).

\smallskip\noindent\emph{Choosing a linear perturbation.}
On a bounded set take cubes of side \(R^{-1}\), \(R\ge2\), centers \(X_i\)
and masses \(m_i>0\) for a finite measure. For \(k\) uniform in a ball
of radius \(R\), set \(Q(k)=\log\sum m_i e^{k\cdot X_i}\). Retain cubes with
\[
 d_i(k)=Q(k)-k\cdot X_i-\min_{t\text{ in the ball}}(Q(t)-t\cdot X_i)
 \le A .
\]
Each discarded cube has tilted relative mass \(O(e^{-A})\).
For any second finite measure \(\nu\), the union \(E\) of fixed
enlargements of retained cubes satisfies, off an exceptional proportion
\(\epsilon\),
\begin{equation}\label{eq:geo-tilt}
 |E|\,\nu(E)\lesssim\epsilon^{-4} A^3 R^{-3}\|\nu\|,
 \qquad A\ge1.
\end{equation}
Indeed, take inscribed John ellipsoids \(c_i+B_i\) of the convex sets
\(\{d_i\le A\}\). If their quarter dilates meet at \(k_0\), the affine
difference \(d_j-d_i\) gives
\(d_j(k_0+u)+d_j(k_0-u)\le4A\) on \(B_i/2\). Nonnegativity
and contraction towards a minimizer imply \(B_i\subset C B_j\) and
conversely. Group the sets by a maximal disjoint family of quarter
ellipsoids. Each group's convex hull lies in a fixed enlargement of
the representative ellipsoid, hence their volumes sum to \(O(R^3)\).
Remove boundary layers of relative width \(c\epsilon\) by homothety,
losing at most half the exceptional allowance. If \(i\) is retained
in group \(j\), the hull contains \(k+c\epsilon B_j\).
On this hull \(d_j\lesssim A\), by the affine difference on the
intersecting ellipsoids and convexity. Every other retained center \(X_l\)
satisfies \(|(X_l-X_j)\cdot u|\lesssim A\) on \(c\epsilon B_j\),
by nonnegativity of \(d_l\) at \(k\pm u\). Dual ellipsoids give
\(|E|\lesssim(A/\epsilon)^3/|B_j|\), including the cube enlargements.
Integrating against each enlarged cube's mass over \(\{d_i\le A\}\)
cancels the volume denominator. Bounded overlap and Chebyshev give
\eqref{eq:geo-tilt}.
We will also use a tail bound independent of the number of cubes.
For the relative masses \(z_i=m_i e^{k\cdot X_i-Q(k)}\), let \(k_i\)
maximize \(z_i\). Log concavity gives
\(\sqrt{z_i(k)z_i(k_i)}\le z_i((k+k_i)/2)\). Integrating in the ball
and summing in \(i\) yields
\(\mathbb E\sum_{d_i>A}z_i\le 8e^{-A/2}\).
In particular, grouping translates of coincident centers by adding
both their masses and their costs leaves both estimates valid.

\smallskip\noindent\pdfbookmark[3]{Propagation in a strip}{guide03}%
\emph{Propagation in a strip.}
For a unit normal coordinate \(t\) use a strip of fixed width,
\(J=\varepsilon^{-m_1}\), \(h\le J^{-1}\),
\(\lambda=\varepsilon+Jh\), \(M=\sqrt{h\lambda}\), and
\[
 \varphi=c_0 t+c_1\lambda t^2+hk\cdot\beta(X),\qquad
 1/2<c_0<2,\quad |k|\le c_2\lambda/h ,
\]
where \(\beta\) is compactly supported and equals \(X\) near the
inhomogeneity. For \(c_2\ll c_1\ll1\) the conjugated flat operator
\(P=e^{\varphi/h}(-h^2\Delta)e^{-\varphi/h}\) satisfies
\(M\|v\|_{H_h^1}\lesssim\|Pv\|_2\), with
\(\|v\|_{H_h^1}=\|(v,h\nabla v)\|_2\).
Indeed, writing \(g=\nabla\varphi\), the commutator of the symmetric
and skew parts contributes
\(4h\int(\varphi''[h\nabla v]+\varphi''[g]|v|^2)
-h^3\int\Delta^2\varphi\,|v|^2\).
The normal term controls \(M^2\|v\|_2^2\), and the real part of the
energy identity controls the gradient.

For the weak estimate use the isometric window transform \(V\)
with a smooth compactly supported unit window of width \(h/M\)
and semiclassical frequency \(\xi\). Put
\[
 R=(1+|\xi|)^2+|p_0|,\qquad
 p_0=M^{-1}(|\xi|^2-|g|^2+2\mathrm i g\cdot\xi+h\operatorname{div}g),
 \qquad \|v\|_\pm=\|R^{\pm1/2}Vv\|_2.
\]
Then \(\|v\|_+\lesssim\|Pv/M\|_-\). To see the reduction, normalize
space and frequency by \(h/M,M\). The positive order derivatives of
\(p_0\) are \(O(1+|\xi|)\) in these units. Integration by parts in the
window overlap gives arbitrary decay in the normalized distance, also
after subtracting the frozen symbol and dividing by \(1+|\xi|\).
Schur's inequality thus gives duality of the two norms and controls
the part \(R>B\) by the negative norm of the output and the energy
norm. Apply the strong estimate to \(V^*\psi(R/B)Vv\), with a smooth
cutoff at one (smooth the modulus at unit scale). In the commutator
subtract the value of the cutoff at the input window. Its variation is
\(O(B^{-1/2})\) times a polynomial in window distance on the transition.
The frozen scalar term cancels, and the remaining symbol error costs
\(O(1+|\xi|)\). Absorb by fixing \(B\) large. This argument also applies
to a pair of normalized operators with the sum of the two symbol moduli.

At bounded frequencies \(|p_0|\lesssim b\) confines \(\xi\) within
\(O(Mb)\) of a circle. For its \(L^6\) extension bound apply Cauchy--Schwarz
to triple convolution on convex arcs. Fixing the sum of horizontal
coordinates leaves a uniformly convex height in two variables, whose
radial derivative from the minimum controls the polar Jacobian.
Normal Bernstein and radial Cauchy--Schwarz cost \((Mb)^{1/3+1/2}\).
Interpolation with \(L^2\) gives \((Mb)^{5/(2p)}b^{-1/2}\) per layer.
Summation and rescaling bound the low-frequency part of \((v,h\nabla v)\) in \(L^{2p/(p-2)}\)
by \(h^{-3/p}M^\nu\|v\|_+\), \(\nu=\min(5/(2p),1/2)\), up to logarithms.
For \(p<5\) geometric summation from the top removes this loss.
At high frequencies ellipticity gives \(M^{1/2}\) in \(L^2\).
Integrating the windows in their centers convolves a frequency ball
indicator with the squared Fourier transform of the normalized window,
with arbitrary power decay in \(M\) beyond twice the ball. Thus smooth
frequency cutoffs are admissible. The same bound holds for root mean
squares on \(h\)-cells by \(\ell^2\subset\ell^{2p/(p-2)}\) on the high
part, and for low-pass cell suprema by Schwartz reproduction.

Write \(a_h\) for mollification at scale \(h\),
\(B_h=|a-a_h|+h|\nabla a_h|\).
In the weak form, dividing by \(a_h\) gives errors controlled by
\(B_h\) times the two energy vectors. Use~\eqref{eq:geo-tilt} with the
pushforwards by \(\beta\) of the actual weighted energy before the tilt
and \(B_h^p\,dX\), with \(R\asymp\lambda/h\), \(A=C|\log h|\).
Discard the negligible energy before splitting frequencies.
On the retained set, H\"older and~\eqref{eq:geo-tilt} give
\(\|B_h\|_{p/2}\lesssim h^{s_0}(h/\lambda)^{3/p}\) up to logarithms.
The costs after division by \(M\) for two low, one high and two high
inputs are respectively
\[
 h^{s_0-3/p}\lambda^{-3/p}M^{2\nu-1},\qquad
 h^{s_0-3/p}M^{\nu-1/2},\qquad h^\alpha .
\]
The pure \(h\) exponents are at least
\(\min(\alpha,s_0-1/2-1/(2p))>0\).
Since \(\lambda\ge h^{1/(1+m_1)}\), we can fix \(m_1\) large and absorb.
This proves
\[
 M\|e^{\varphi/h}u\|_{H_h^1}\lesssim
 \|e^{\varphi/h}(-h^2\operatorname{div}(a\nabla u))\|_{H_h^{-1}}
\]
for a choice of tilt depending on \(u\). For continuation across a
sphere use a defining function positive on the known side and compose
with \((e^{C t}-1)/C\). The positive normal Hessian then dominates
the bounded negative tangential part by the real energy identity.
Use \(\lambda=1\) and tilt radius \(c_2 h^{-1+\epsilon}\), losing
only \(h^{-3\epsilon/p}\). The tilt tends to zero in the phase.
Subtracting a small squared distance from the contact point puts the
cutoff errors strictly below its level. Sending \(h\) to zero proves
open-set continuation.

For this step one may work on the whole space with the coefficients
extended by one outside \(B_1\). Indeed, for a pole outside \(B_1\)
add to the Newton kernel the finite-energy correction with source
\(\operatorname{div}((a-1)\nabla G_{\rm Newton})\).
The same replacement argument as above identifies the two exterior
kernels. In applying Proposition~\ref{prop:geometry-transfer} to the
resulting kernel, the transmission formula only uses Green's identity
on a ball strictly inside the domain, so the outer Dirichlet
normalization of the kernel plays no role.

For a direction \(\omega\) put \(\rho(u)=1-c_bu^2\) on \([-4,4]\),
extended smoothly with \(1/2\le\rho\le1\), \(|\rho'|\le1/20\).
Suppose the kernel is known for
\(\omega\cdot(X-Y)>\varepsilon\rho(\omega\cdot Y)\), starting at
\(\varepsilon=6\). For \(|u_0|\le2\) set
\[
 q_1=\omega\cdot X-u_0-\varepsilon\rho(u_0),\quad
 t_2=u_0-\omega\cdot Y,\quad q_2=(1+\varepsilon\rho'(u_0))t_2 .
\]
The small constants in the phase are chosen after the strip width.
Fix \(a_0>0\) small, \(e=c_b\varepsilon a_0^2/100\), \(b=a_0-e\).
Use the intervals \((-a_0,3a_0),(b,2a_0),(-e/32,3a_0/2)\)
in \(q_i\) for \(D_i,S_i,O_i\), respectively. In the product
the known condition reads \(q_1+q_2+c_b\varepsilon t_2^2>0\).
Both arms satisfy it since \(q_1+q_2\le0\) there forces
\(|t_2|\ge a_0/2\). Use the preceding estimate with cutoffs increasing
between \(-a_0+e/16\) and \(-a_0+e/8\) and decreasing between
\(b+e/16\) and \(b+e/8\). The weight \(\langle X\rangle^{-5}\)
in each variable costs \(O(h/M)\) in commutators, which is absorbable.
The phase differs from \(q_i\) by at most \(e/64+CJh\).
Caccioppoli on the transitions gives, in these weighted norms,
\[
 \|u\|_{O_i}\le e^{CJ}\left(
 e^{-(a_0-e/4)/h}\|u\|_{D_i}+e^{(b+e/4)/h}\|u\|_{S_i}\right).
\]
Balancing, or using the full norm if \(1/h<J\) at balance,
gives \(\theta_i=(a_0-e/4)/(a_0+b)\). Thus \(2\theta_i-1\gtrsim
\varepsilon\). The spectral sum above costs at most \(Ce^{CJ}/\varepsilon\).
On overlaps the two continuations agree by continuation along a strip
back to the known arm, or along the transverse directions to the exterior.
A mesh of spacing \(e/1024\) in \(u_0\) reduces \(\varepsilon\)
by a fixed ratio. Iteration in the six signed coordinate directions
gives a single off-diagonal kernel since nonempty intersections of the
corresponding half spaces in one variable are connected and reach the
exterior. Summing the logarithmic costs gives, on fixed compact sets,
\begin{equation}\label{eq:geo-initial}
 \log(2+\|\mathbf1_{|X-Y|>\delta}\mathcal G\|_2)
                \lesssim \delta^{-m_1}.
\end{equation}

\smallskip\noindent\pdfbookmark[3]{A common weight and angular estimates}{guide04}%
\emph{One weight for the mixed system.}
Write \(m=(X+Y)/2,\ z=X-Y,\ r=|z|\), \(k_1(r)=\delta^{\ell-t}r^{-\ell}\),
\(k=N+k_1\), where \(t>m_1\), \(\ell\gg t\).
On \(r\asymp d\gtrsim\delta\) let \(K=k(d)=d^{-2D}\), \(T=K/d\).
Take a small translation \(q\) in a ball of radius \(c\delta\),
\(r'=|z+q|\). With annular cutoffs \(\zeta_j\) equal to one on
the respective enlarged working annuli, use
\[
 \begin{aligned}
 \Phi={}&N\log r'-k_1(r')/\ell+
 k(r')\left(c_0|m|^2/2+\sum_l\psi_l(r')(F_l(X)+F_l(Y)+b_l)\right)\\
 &+\sum_j\zeta_j(r')(\xi_j\cdot X+\eta_j\cdot Y).
 \end{aligned}
\]
The independent tilts have radii \(c_3K_j\), and \(b_l\) range in a
small fixed interval. Here are the covering details supplying \(F_l\).
Use the measure \(M_0^p\,dX\), where
\(M_0(X)^p=\sum_i\int |a_i(X)-a_i(Y)|^p|X-Y|^{-3-ps_0}\,dY\).
For a fine positive mesh of \(\kappa\) up to \(t+1\) set
\(e=(1-\epsilon_1)\kappa,\ u(h)=e-B'(h-2)_+\),
\(0\le h\le2+e/B'\), \(1<B'<p/2-5/4\), close to one.
For \(a_*=2-\eta\) close to two and \(\sigma>0\) small,
\(u<\kappa,\ h+u<2+\kappa\) allow a fine partition \(h_i\) and
\[
 \max\{(h_i+u_i)/a_*,h_i+u_i/a_*-1+\sigma\}
 <\nu_i<\kappa(1/2-2\sigma)+h_{i-1}/2,\qquad u_i=u(h_{i-1}).
\]
Mark cubes of side \(\delta^{\nu_i}\) with enlarged mass exceeding
\(\delta^{u_i}\). Cover by ancestors minimizing \(\sum L_Q^{a_*}\).
The local sum for cubes of side at most \(l\) meeting a ball of radius
\(l\) is \(O(\min(l^{a_*},\delta^{a_*\nu_i-u_i}))\) by replacement.
With \(s_Q^2=L_Q^2+|X-X_Q|^2+\lambda_l^2\), take
\[
 F_l=\sum_{i,Q}\delta^{-h_i} L_Q^{a_*}s_Q^\eta/\eta,\qquad
 G_l=\sum_{i,Q}\delta^{-h_i}(L_Q/s_Q)^{a_*}.
\]
Activate each batch smoothly as \(k_1(r')(r')^\kappa\) increases from
one to two. Split its activation by a smooth dyadic partition \(\psi_l\)
at \(\lambda_l\asymp(1+k_1(r')(r')^\kappa)^{-m_0}\), stopping below
all cube scales. First choose \(m_0\) times the mesh larger than
\(2+2\max\nu_i\), then \(\ell\gg(t+1)/\sigma\).
Summing over distances gives \(F_l=o(1)\),
\(\delta|\nabla F_l|=o(1)\), \(|\nabla F_l|^2\lesssim F_lG_l\).
Each Hessian summand is its \(G_l\) summand times
\(I-a_*v_Q\otimes v_Q\), \(v_Q=(X-X_Q)/s_Q\).

Let \(G=1+\sum\psi_l(G_l(X)+G_l(Y))\), \(W=\sqrt{KG}, U=K\sqrt G\).
Take boxes with inverse widths \(b=K^{-\sigma}W,\ b_z=b+d^{-1}\)
in \(m,z\). The bounds on \(\nu_i\) give \(s_Q^{-1}\lesssim b\)
on active terms and \(K^\sigma W/T=o(1)\). Thus \(G\) is comparable
on a fixed enlargement, and a bounded overlap square partition is
available. Take the largest batch below \(2D\) by at least one mesh.
Its smoothing radii are smaller than the cube scales. At level
\(\delta^{-h_{i-1}}\lesssim G\ll\delta^{-h_i}\) both projections
meet only unmarked cubes of this level and have diameter
\(o(\delta^{\nu_i})\). Using total mass beyond the last level or when
there is no such batch, the sum \(\mathfrak m^p\) of projection masses
satisfies \(\mathfrak m^p(1+d^2G)^{-B'}\lesssim d^{2D-\gamma}\)
for arbitrarily small fixed \(\gamma>0\), by decreasing the mesh and
\(\epsilon_1\).

On low boxes \(d^2G\le c_*\), use the difference and sum
\(P_-=-2\partial_m\cdot\partial_z,\ P_+=-\Delta_m/2-2\Delta_z\).
The commutator for the difference controls
\(W^2(\|\partial_z v\|_2^2+T^2\|v\|_2^2) +(K/d^2)\|\partial_m v\|_2^2\)
by the squared conjugated difference and \(d^2G\) times the squared
conjugated sum, up to fixed constants. Indeed the negative radial
Hessian is paired with the radial component of \(\partial_m\), controlled
by the skew part \(2\Phi_z\cdot\partial_m+2\Phi_m\cdot\partial_z+
2\operatorname{tr}\Phi_{mz}\) at relative cost \(O(1/K)\) on its square.
For \(E=\Phi_z/|\Phi_z|\), a Hessian summand \(H=I-a_*v_Q\otimes v_Q\)
satisfies \(H[V]\ge\Lambda|V|^2-C|E\cdot V|^2\) with
\(\Lambda=1-a_*(1+\epsilon)(1-|v_Q\cdot E|^2)\),
\(H[E]+\Lambda\ge2-a_*(1+\epsilon)>0\).
Control the radial \(\partial_z\) component by the skew sum and test
the symmetric sum against the weighted sum of the \(\Lambda v\).
This replaces \(\partial_z\) energy by \(|\Phi_z v|^2\), with relative
center cost \(O(d^2G)\). Derivatives of the multipliers cost \(b,b_z\),
and the mixed Hessian costs
\(O((c_0+c_3+o(\sqrt G))K/d)\). Choose successively \(c_*,c_0\)
and then \(c_3,|b_l|\) small. On high boxes take the commutator
of the difference, whose quadratic form is the full Hessian evaluated
on \((\nabla_X,-\nabla_Y)\) and on \((\Phi_X,-\Phi_Y)\).
The negative radial term acts on the component of \(\nabla_m\) along
\(z+q\), hence is paid for by the skew difference as above.
For each positive correction in slot \(i\) use
\(E=\Phi_i/|\Phi_i|\) and test the individual symmetric equation against
the corresponding \(\Lambda v\) times its curvature. The loss from
the normal derivative is bounded by \(C(W/T)^2\) times the squared
norms of the two conjugated operators. Indeed
\(2\Phi_i\cdot\nabla_i+\Delta_i\Phi\) is the skew part, and the
zeroth-order error is \(O(W^2)\). Summation of the inequalities for
\(H[E]+\Lambda\) controls \(W^2 T^2\|v\|_2^2\), even if one slot has
no correction. Testing the symmetric sum against \(W^2v\) then controls
\(W^2\|\nabla v\|_2^2\). In these tests an extra Hessian of norm at most
\(\epsilon W^2\) costs at most \(C\epsilon W^2\|(\nabla v,Tv)\|_2^2\),
also in the low boxes. This observation allows the cutoff perturbations
in both slots below.

Use center frequencies \(U\le Z\lesssim T\), including lower
frequencies in the first band. Set \(\mathcal K=K\) on low boxes,
and \(\mathcal K=T^2/W^2,\ Z=T\) on high boxes.
Use windows of widths \(\sqrt{\mathcal K}/Z,\sqrt{\mathcal K}/T\)
and \(c_Z=TZ/\sqrt{\mathcal K}\). Normalize the conjugated operators
by \(c_Z^{-1},(Z/T)c_Z^{-1}\), respectively. With frozen symbols
\(p_\pm\), use the previous window norms with
\(R_Z=(1+|\xi|/Z+|\zeta|/T)^2+|p_-|+|p_+|\).
As in the strip, for center projections \(\pi_Z\) one obtains
\begin{equation}\label{eq:geo-window}
 \sum_Z c_Z\|\pi_Z v\|_{+,Z}^2\lesssim
 \sum_Z c_Z^{-1}\big(\|\pi_Z(P_-)_\Phi v\|_{-,Z}^2+
 (Z/T)^2\|\pi_Z(P_+)_\Phi v\|_{-,Z}^2\big).
\end{equation}
Here \((P)_\Phi=e^\Phi P e^{-\Phi}\). Indeed the normalized Hessian
bounds in the two coordinates are \(O(U^2/K),\allowbreak O(UT/K),\allowbreak O(T^2/K)\)
on low boxes, and \(O(W^2)\) throughout on high ones. The first moment
of the center projection kernel costs \(O(K^{-1/2}(U^2/Z^2+U/Z))\)
on neighboring bands. Separated bands gain arbitrary powers of
\(b/\max(Z,Z')\) by integration by parts. Spatial commutators cost
\((bT+b_z Z+bb_z)/c_Z\lesssim K^{-\sigma}+K^{-1/2}\) on low boxes
and \(O(b/W)\) on high ones. Thus the errors sum in squares and are
absorbed for \(N\) large.

\smallskip\noindent\emph{The perturbation and the angular estimates.}
With \(\tau=k(r)/r\) use the square root \(h_*\) of the product
of the two coefficients mollified at physical scale \(1/\tau\).
Apply~\eqref{eq:geo-window} to \(e^\Phi h_*\chi\mathcal G\), with
cutoffs in \(m,r\). Write \(D_i=\nabla_i-\nabla_i\Phi\),
\(V_i=\nabla_i\log h_*\), \(E_0=a_1a_2/h_*^2-1\).
Multiplying each equation by the other coefficient gives the operators
\[
 -(D_i+V_i)\cdot(1+E_0)(D_i-V_i)
 =(-\Delta_i)_\Phi+\Delta_i h_*/h_*
   -(D_i+V_i)\cdot E_0(D_i-V_i).
\]
After extracting \(T^2\) the two vectors are of the form
\((v,T^{-1}\nabla v)\). Put
\(\mathcal B(X)=\min(T^{-\alpha},T^{-s_0}M_0(X))\).
The linear errors in a given variable are
\(T^{-1}\operatorname{div}_m V+O(T^{-1}\mathcal B+\mathcal B^2)\)
with \(|V|\lesssim\mathcal B\). Indeed, for a difference kernel
with zero mass and first moments, write the difference along segments,
taking the primitive
\(-\int_0^1\int u\,\sigma(u)[a(X-tu/\tau)-a(X)]\,du\,dt\)
before applying \(\tau^{-1}\operatorname{div}_m\).
Differentiating a smooth denominator gives a second rough factor.
The parameter \(\tau/T\) has zero center derivative. Its derivatives
in the primitive act on the rescaled kernel and obey the same bounds,
so expansion in this compact parameter costs an absolutely summable
series. The mollifier is even. Scale derivatives in \(\Delta_i h_*\)
produce mixed derivatives of the same type.

For centered bands \(S\le J\), split into layers \(R_Z\asymp\lambda_Z\),
\(1\le\lambda_Z\le\sqrt{\mathcal K}\), and put \(h_Z=Z\lambda_Z/\sqrt{\mathcal K}\).
At fixed opposite frequency the difference symbol fixes the active
squared length and normal projection to \(O(T h_Z),O(h_Z)\) respectively.
Below a small fixed fraction of top modulation the sum symbol gives
a circle of radius \(\asymp T\) in a possibly translated normal plane,
with arc length \(O(Z)\) by the center cutoff. Bernstein and circle
extension give the \(L^{2q/(q-2)}\) factor in the active variable
(\(L^2\) in the other), \(q\ge3\),
\[
 (c_Z\lambda_Z)^{-1/2}\mathcal V_Z^{1/q},
 \qquad \mathcal V_Z=\min(Zh_Z^2,\sqrt T h_Z^{5/2}).
\]
At top modulation use \(Z^3\). The center projection precedes the
window transform, with frequency tails beyond twice its support
bounded by arbitrary powers of \(1/\sqrt{\mathcal K}\).
For synthesis use pointwise Cauchy--Schwarz in window centers and
the unit square integral of the window. Putting one rough factor
on each input or taking one input in the elliptic region above \(CT\)
gives, after taking \(p\)-th powers, respectively
\[
 T^{1-2L}B^{5-p},\qquad T^{1/2-L}B^{(5-p)/2}
\]
for \(p\ge5\), with \(B=\sqrt K,W\) in low and high boxes.
Indeed the band exponent \(5/(2p)-1/2\le0\) favors the lowest
band, and ellipticity gains \(\mathcal K^{-1/4}\).
For \(p<5\) use the opposite end to obtain
\(T^{-2p\alpha},T^{-p\alpha}\). All these bounds have power savings.

We now estimate the remaining single factor for \(p\ge7\). For \(D<\epsilon_0\) use only the raw local estimate below, with a loss \(O(\epsilon_0)\) in the exponent since \(L>1/2\).
Put \(P=p/2\), \(V_*=\min(\mathcal V_S,\mathcal V_J)\).
In low boxes the common factor in the \(p\)-th power is \(\mathcal C=T^{-L}(KJ/(ST\lambda_S\lambda_J))^P .\)
This uses \(T^2(J/T)/\sqrt{c_Sc_J}=\sqrt{KJ/S}\) after transferring
the center derivative. Thus \(\mathcal C\mathfrak m^p V_*\)
is always available. For the sharper bound use cells of side \(1/K\)
and relative cells of side \(\sqrt{\mathcal K}/T\).
Remove the current tilt in \(X\) from the actual weighted energy,
retain relative cells with at least \(T^{-A}\) of their spatial cell's
mass and apply~\eqref{eq:geo-tilt} to the spatial cells with logarithmic
threshold. Multiply the single factor by this smooth partition
\emph{before} splitting the solution. The discarded energy is arbitrarily
small in powers of \(T\), since there are only polynomially many cells.

For a fixed frequency direction, an active normal falls in a strip of
width \(\omega\gtrsim\max(d,K^{-1/2})\) with probability
\(O(T^\epsilon\omega)\), and in a cap of this radius with probability
\(O(T^\epsilon\omega^2)\). Here the event allows any retained relative
cell in a fixed spatial cell. Indeed vary \(q\) transversely to the cap
axis, holding \(b_l-q\cdot\nabla F_l(X_i)\) fixed at the spatial center
\(X_i\). On an event chord of length \(l\) the phase slopes at the two
active ends cost \(O(T\omega)\), by freezing the gradients on the cells,
and the second derivative on either cell is at least \(cK/d^2\)
by the transverse radial Hessian. Compare each active mass at the two
ends and add the logarithmic inequalities, cancelling the total mass.
Thus \(Kl^2/d^2\lesssim\log T+T\omega l\).
Take area in the transverse plane, or length for a strip. The shear
of the scalar parameters costs a bounded factor since
\(\delta\sup|\nabla F_l|\) is power small. For \(D\) bounded away
from zero, \(d/\delta\le T^\epsilon\) by taking \(\ell\) large.
For \(D<1\) the strip estimate is needed only at \(h_S<K\),
when \(W\le S/\sqrt K\lesssim K\).

At frequency \(H\lesssim J\) the allowed normal component has size
\(O(K+h_S+T\lambda_J/\sqrt K)\) up to arbitrarily small powers.
This follows by subtracting the imaginary symbol constraints in the
same physical cell. Smoothly truncate the restoring windows in
frequency at their inverse widths times \(T^\epsilon\), with rapidly
decaying errors. At \(D<1\) the additional width \(T/\sqrt K\)
is already included. The strip probability, multiplied by \((H/J)^p\)
and summed, costs
\(\Omega=\min(1,(K+h_S+T\lambda_J/\sqrt K)/J)\).
For any measurable choice of the projected coefficient per cell,
Plancherel gives this probability in the squared norm and interpolation
with the uniform convolution bound gives it in the \(p\)-th power.
Choose the largest norm afterwards. The resulting cell masses
are independent of the deleted tilt. Applying~\eqref{eq:geo-tilt}
to these masses gives \(L^p\) and \(L^{p/2}\) costs to power \(p\)
of \(\Omega\min(1,K^{-3}/|E|)\) and \(\Omega K^{-3}\).
One selection works throughout by allocating summable exceptional
proportions to the dyadic scales. These estimates allow logarithmic
losses. On the \(S\) side with \(h_S<K\), projection to the retained
cells costs at most \(\min(1,Kh_S^2|E|)\) in squared norm by
Bernstein in the two thin coordinates and localization to intervals
of length \(1/K\) in the remaining coordinate. This gain persists in
the \(p\)-th power after interpolation with the circle bound, since
\((p-3)/2\ge1\).

Record costs as \(T^{-L+O(\epsilon)}d^{-E-\gamma}\).
Write \(S/T=d^w,\ J/T=d^v,\ \lambda_S=d^{y-D},\
\lambda_J=d^{z_0-D}\), and set
\[
 \begin{gathered}
 0\le v\le w\le1,\quad 0\le y,z_0\le D,\quad
 u=w+y,\quad l=v+z_0,\qquad A_1=\max(u,l),\quad A_2=\min(u,l),\\
 M=\max(5u/2,3w+2y,5l/2,3v+2z_0),\\
 F=(6-p)D+3-P+P(u+z_0-v),\qquad F_0(D)=3D/2+3-P .
 \end{gathered}
\]
The unprojected, spatially projected and \(L^{p/2}\) estimates give
\[
 \begin{aligned}
 E_0&=F-M-2D,\\
 E_1&=F-M-2(u-1)-(\min(1,z_0)-v)_+
                   &&(u>\max(1,D),\ D\le2),\\
 E_2&=F+3-2M-(\min(1,u,z_0)-v)_+ &&(D\ge1).
 \end{aligned}
\]
For \(D\ge1\) there is also the bound
\((E_0+E_j-\nu+2v)/2\), where \(j=1,2\) in the indicated ranges
and \(\nu=\min(1,(A_2-1)_+)\).
Here is the angular refinement giving this last expression.
For arcs with tangents separated by \(\sigma\), the squared product
norm of unit inputs of thickness \(h\le h'\) is at most
\(Ch^2 h'/\sigma\). The intersection of their frequency tubes after
any translation has this volume, since either the plane or the radial
defining function has derivative \(\gtrsim\sigma\) along the thinner
arc. Use Cauchy--Schwarz on convolution. Test the thinner circle with
the local envelope at threshold \(\lambda\mathfrak m^p V_*\).
Below threshold one gains \(\lambda\) on \(E_0\).
If \(\nu\le2v\) simply take the better of the two bounds.
Otherwise split by normalized chord length \(q\lesssim d^v\).
For \(q^2\lesssim d^\nu\) the strip of width \(d/q\)
and the divergence together cost at most
\(d^{1-v}(q/d^v)^{p-1}\lesssim d^{1-v}d^{\nu-2v}\).
For longer chords, let \(\theta\) denote the chord direction.
Both tangents have cross product with \(\theta\) of size at least
\(cq\), since the scalar product of a normalized chord with its
endpoint radius has modulus \(q/2\). Projecting to the common plane
costs \(O(d^\nu/q)\) in direction, absorbed by taking the dividing
constant large. The normal lies in a strip of width \(\omega\asymp d/q\).
For the tested circle of thickness \(h=h_Z\) put
\(\rho=h/\min(Z,\sqrt{Th})\le C d^\nu\).
Arrange the projections of the tested normals on the great circle
perpendicular to \(\theta\), modulo sign. Select a maximal subfamily
separated by \(\eta=C(\omega+\rho)/q\). At angular distance \(j\eta\)
the witness tangents are separated by \(\gtrsim q j\eta\), by projection
onto the other normal. Thus the transverse product bound gives
\(\int(\sum_{i=1}^k |f_i|^2)^2\lesssim kV_*\log(2+k)\)
for the unit witnesses, including the diagonal by \(L^4\) interpolation.
By H\"older,
\(k(\lambda\mathfrak m^pV_*)^{2/p}\lesssim \mathfrak m^2 k^{1-4/p}(kV_*\log(2+k))^{2/p}\).
Hence \(k\lesssim\lambda^{-1}\) up to logarithms.
Cover the strip in each such cap by \(O(\eta/\omega)\) caps
of radius \(C\omega\). The joint probability costs
\(O(\omega\eta/\lambda)\), at most \(O(d^{1+\nu}/(\lambda q^3))\).
Multiplying by \((q/d^v)^p\) gains \(d^{\nu-2v}/\lambda\)
on the projected cost. Balance the two costs in \(\lambda\).
For the witness count one may take the thickened arcs in a compact
parameter set and use a countable dense family, enlarging the arc
widths by a fixed factor. Indeed the squared \(L^2\) norm with the
coefficient inserted is continuous on each such band by Bernstein.
The estimates then pass to the supremum by monotone convergence.

For \(A_2\ge2\) a finer assignment is useful. Let
\[
 h=Td^{A_1},\quad h'=Td^{A_2},\quad \rho=\sqrt{h/T},\quad
 \Delta=(A_1-D)_+/2,\quad \tau_0=d^{1-\Delta},\quad
 \lambda=\rho/\tau_0 .
\]
Whenever an arc of length \(T\tau_0\) exceeds the preceding threshold
on the remaining cells, remove cells meeting a level \(|f|^2\asymp tV_*\)
of its unit witness and assign its central tangent. H\"older gives
mass at least \(c\lambda\mathfrak m^p/t\) up to logarithms on one such
level, hence \(\sum t^{-1}\lesssim1/\lambda\) up to logarithms.
To pass from the remaining bound to full circles, decompose the square
of a circle extension into pairs of arcs at dyadic tangent separation
\(\sigma\gtrsim\tau_0\) and a final group with almost parallel
tangents, including opposite arcs. On the latter use the stopping
inequality and Cauchy--Schwarz. On a separated pair interpolate the
squared product bound \(Ch^3/\sigma\) with the product \(L^1\) bound one.
At exponent \(p/(p-2)\) the cost raised to \(p/2\) is
\(Ch^3/\sigma\le C\lambda V_*\) since \(p\ge4\) and
\(h^3=\rho V_*\) in the circle estimate. At each scale partition the
tangent line modulo sign into intervals of length a small multiple
of \(\sigma\). Each interval has boundedly many partners, so the
squared input norms sum before the logarithmic scale loss.
On assigned cells separated by \(\sigma\) from the input tangents,
the squared mass factor for thickness \(h'\) is at most
\[
 \min\left(1,\frac{\tau_0}d\frac{h'}h\frac{\rho}{\sigma\lambda}\right).
\]
Indeed the witness lies in a frequency box \(T\tau_0,K,K\).
Extending its lower bound to the cell by convolution costs
\(\tau_0/d\), then the transverse product estimate and the sum of
\(t^{-1}\) give the formula. If the assigned tangent is within
\(cq\) of the chord, both separations are \(\gtrsim q\). Otherwise
take \(\sigma\) to be the absolute normal component of that tangent,
floored at \(d\). The two strips now cost \(O(d\sigma/q^2)\).
Writing \(\sigma=d^\xi\), the additional gain on \(E_2\) is at least
\[
 \xi-2v+\tfrac12(1-2\Delta-\xi)_+
 +(1-2\Delta-A_1+A_2-\xi)_+
 \ge 1-2\Delta-(A_1-A_2)/2-2v .
\]
The two mass exponents used here are available by interpolation
between \(L^2\) and the circle estimate. Dyadic chord pairs have
bounded degree at fixed scale. Sum in squares before summing scales.

It suffices to check \(p=7\) as the common slope in \(p\) is
\((u+z_0-v-2D-1)/2\le0\).
For \(D\le2\), \(E_0\le F_0(D)+u-D+P(z_0-D-v)\).
If \(u\le\max(1,D)\) this suffices. Otherwise take the minimum with
\(E_1\) for \(D<1\), or with the averaged bound for \(j=1\)
for \(1\le D\le2\), using \(\min(1,z_0)+\nu\ge z_0\).
Both give \(E\le F_0(D)+1-D/2=D+1/2\).
For \(D\ge2\), \(a=A_1-D,\ b=A_2-D\) satisfy \(b\le\min(a,v)\).
If \(A_2<2\) the averaged estimate with \(j=2\), minus \(D+1/2\),
is at most \((D-2)/4-a/4+3b-5v\le0\).
Otherwise the unassigned and assigned estimates minus \(D+1/2\)
are bounded by \(a/2-\Delta+Pb-pv\) and
\(3b-4v+2\Delta-a\), respectively, both nonpositive.
For high boxes set \(D'=\log(T/(W\max\lambda_Z))/\log(1/d)\).
Substitution of the local mass and projected bounds gives
\(F_0(D')+D-D'\) and, for \(D'\ge2\), \(D'+5-P+D-D'\).
The first suffices up to two. Above two the assignment with
\(\Delta=v=0\) saves at least \(D'/2-1\) on the first and one
on the second, as both mass exponents are at least one.
Thus the strict inequality \(L>1/2\) absorbs all losses.

Finally the outer cutoff terms are bounded by separation or the common
exterior Green bound. The inner cutoff costs a polynomial times
\(\exp(-c\delta^{-t}+C\delta^{-m_1})\) by~\eqref{eq:geo-initial}.
The left side of~\eqref{eq:geo-window} dominates the weighted square
integral. For fixed \(r>0\) activation ceases and
\(\liminf_{\delta\to0}\Phi\ge N\log r-C_N\).
Fatou gives~\eqref{eq:geometry-finite}, so
Proposition~\ref{prop:geometry-transfer} yields uniqueness for \(p\ge7\).

\smallskip\noindent\pdfbookmark[3]{Two tests on a common level surface}{guide05}%
\emph{Two tests on a common level surface.}

For a finite family \(Z_i\) in a fixed ball, \(N_i\in\mathbb S^2\),
\(\rho_i\asymp1\), \(w_i\ge0\), \(\sum w_i\le1\), put
\[
 D_c(Z)=1-2c\cdot Z+|c|^2|Z|^2,\qquad
 F_c(Z)=(Z-|Z|^2c)/D_c(Z).
\]
Choose \(c\) uniformly in a sufficiently small ball about zero and \(n\)
independently on the unit sphere. For \(t\le\zeta\le1\), retain
\(\big|DF_c(Z_i)^t n-\ell\rho_i N_i\big|\le t\).
Except on a set of probability at most \(\epsilon\), simultaneously
for all \(1\le\ell\le2\), we can cover some retained images by boxes of
normal thickness \(t\) and transverse side \(d\ge t\), with
\(\sum td\le\zeta\), leaving weight at most
\begin{equation}\label{eq:two-normal-test}
 M=C_\kappa\epsilon^{-5}t^{2-\kappa}
       (t^{2/3}\zeta^{-1/3}+t/\zeta),\qquad 0<\kappa<1/4 .
\end{equation}
Both the boxes and the discarded indices can depend on \(\ell\).

To prove this, cap the masses of the transverse dyadic squares in
each \(t\)-layer at \(Mtd/\zeta\), starting at side \(t\) and moving
upwards, scaling down descendants proportionately. If the final total
is at most \(M\), take the outermost saturated squares. Their caps
plus the unaltered mass outside equal that total. Otherwise rescale
the remaining weights to have sum \(M\). If the assertion fails on a set
of probability \(>\epsilon\), choose there a failing multiplier and
these weights, taking zero elsewhere. This is measurable by testing the
endpoints and intervening midpoints of the finitely many admissible
intervals of multipliers.

Introduce a level variable \(u\) by requiring \(|n\cdot F_c(Z_i)-u|\le t\).
Write \(l=n+2uc,\ k=n\cdot c+u|c|^2\), so \(|l|^2=1+4uk\).
Use coordinates \(\Sigma_0=(u,l/|l|,k)\), \(b=\pi_{l^\perp}c\).
The Jacobian is bounded above and below, since \(l\cdot c-u|c|^2=k\)
determines the remaining small component of \(c\) with derivative
bounded away from zero. Retained indices satisfy \(|l\cdot Z_i-u-k|Z_i|^2|+|l-2kZ_i-N_i|\lesssim t.\)
Let \(a_i\) be \(w_i/t\) times the indicator of this enlarged condition.
At fixed \(k\) it restricts the direction to area \(O(t^2)\) and
the level to length \(O(t)\), so \(\int\sum a_i\,d\Sigma_0\lesssim t^2\).
Write \(v_i(b)\le1\) for the remaining fraction of weight, including
the level test. With \(m_b=\sum a_i v_i(b)\) we have \(\epsilon M\lesssim I:=\iint m_b\,db\,d\Sigma_0\lesssim M .\)
At each fixed \(\Sigma_0\), move \(Z_i\) by \(O(t)\) along the gradient
onto \(l\cdot z_i-u-k|z_i|^2=0\). The gradient \(\omega_i=l-2kz_i\)
has length one there. Put \(F_c(z_i)=un+y_i\). The cap construction gives
\(\mu_b=\sum a_i v_i(b)\delta_{y_i}\) mass at most \(Lr\) up to a constant
in each disk of radius \(r\ge t\), where \(L=M/\zeta\).

For another parameter \(b'\) on this surface write \(e=c'-c\),
\(\xi=\pi_{n^\perp}e/(1-u^2|e|^2)\). Since \(n\cdot e=u|e|^2\),
the ratio \(D_{c'}(z_i)/D_c(z_i)\) equals
\((1-u^2|e|^2)q_\xi(y_i)\), with \(q_\xi(y)=1-2\xi\cdot y+|\xi|^2|y|^2\).
Thus the \(q_\xi\) of common indices differ by \(O(t)\), even when the
multipliers differ. The coordinates \(b'\mapsto\xi\) and
\(b\mapsto p_i(b)=\pi_{\omega_i^\perp}F_{z_i}(c)\) are uniformly
bi-Lipschitz, being small perturbations of isometries. Taking the
gradient of the logarithm of the ratio yields
\[
 p_i(b')-p_i(b)=DF_c(z_i)^t
                    \frac{\xi-|\xi|^2y_i}{q_\xi(y_i)} .
\]

Set \(\mathcal L=1+|\log t|\), \(A=e^{\sqrt{\mathcal L}}\),
\(U=t/\zeta,\ G_0=t^{2/3}\zeta^{-1/3}\) and fix \(0<\nu<\kappa/4\).
We reduce the functions \(v_i\) in \(N=\lceil4\log_2(2/t)\rceil\)
rounds, losing at most \(I/(2N)\) per round. Write \(f_i\) for the
current fractions and use the disk bound
\[
 \int_{B(b_0,r)}f_i\le H B(r),\qquad
 B(r)=G_0r^{4/3}+U^{1-\nu}r^{1+\nu}.
\]
Initially \(H=C/t\) suffices. For
\(J(b,b')=\sum a_i f_i(b)f_i(b')\), integrate over
\(|b-b'|\asymp h\) and all surfaces. Below \(h=U\) the trivial bound
\(CI h^2\) suffices.

At either endpoint we may exclude for each \(i\) a set of directions
of \(p_i(b')-p_i(b)\) of length \(O(\delta)\), chosen at that endpoint,
at a cost \(C_\nu\mathcal L^2\delta^\nu HIB(h)\) per test.
Indeed, on enlarged squares of side \(h\) push forward by \(p_i\),
rescale to unit size and divide the mass by \(h^2\). The resulting bounded
density \(f\) has disk bound \(Kr^{2-\alpha}\), where
\(\alpha=1-\nu\), \(K=CHB(h)/h^2\gtrsim t^\alpha\). For \(q=1/\alpha\)
the radial projection \(\mathcal Pf(x,\theta)=\int_0^\infty f(x+r\theta)r\,dr\)
satisfies
\[
 \int f(x)\int|\mathcal Pf(x,\theta)|^q\,d\theta\,dx
 \lesssim\|\mathcal R f\|_{q+1}^{q+1}
 \lesssim_\nu\mathcal L^{q+1}K^q\int f ,
\]
where \(\mathcal R\) integrates over lines. For the first inequality
integrate along each line first. At offset frequency \(J_0\le1/t\),
the supremum norm is \(O(KJ_0^\alpha)\) by covering a strip by
\(O(J_0)\) disks. The squared norm in \(L^2\) is
\(O(KJ_0^{\alpha-1}\int f)\) by the Fourier slice formula, polar
coordinates and convolution with the smooth disk kernel at radius
\(1/J_0\). The powers cancel by \(\alpha q=1\). Above \(1/t\) use
\(O(1)\) and \(O(J_0^{-1}\int f)\), respectively. H\"older on the
excluded directions and bounded overlap give the claimed cost.

Let \(d_h=C\sqrt t/h\). At the first endpoint the unit direction
corresponding under the similarity to \(\xi-|\xi|^2y_i\), denoted by
\(\theta\), satisfies \(|\theta\cdot v|\lesssim t/h+h|v|^2,\quad v=y_k-y_i .\)
Outside exceptional directions the mass satisfying this test in
\(|v|\lesssim A d_h\) is at most \(C\mathcal L A^2 Lt/(h\delta)\).
On \(|v|\asymp D\ge d_h\) it is at most
\(ChD\min(LD,m_b)/\delta\). These follow by averaging the angular
fractions \(\min(1,CA^2t/(h|v|))\) and \(ChD\), respectively, and
applying Markov's inequality.

For three common points with ordered side lengths \(a\le b_1\le c_1\)
and \(a\ge d_h\), use the longest side as horizontal axis. Write the
third point as \((x,y)\), at distance \(a\) from the origin.
Their squared distances from \(\xi/|\xi|^2=(u_1,u_2)\) in these coordinates
agree to \(O(t/h^2)\). Hence
\[
 |2u_1-c_1|\lesssim t/(h^2c_1),\qquad
 |a^2-c_1x-2u_2y|\lesssim t/h^2 .
\]
Since \((a^2-c_1x)^2+c_1^2y^2=a^2b_1^2\) and \(|u_2|\lesssim1/h\),
we get \(|y|\gtrsim h a b_1\). If all sides lie in \([D/(4A),D]\),
the two linear constraints therefore bound the diameter of possible
centers by \(CA^3t/(h^3D^2)\). Their component along the longest side
varies by \(O(t/(h^2D))\). The vector from its first endpoint to a
center makes angle \(O(hD)\) with the perpendicular. Inversion in the
formula for \(p_i(b')-p_i(b)\) now confines all witnesses to a rectangle
along that chord of length \(CA^3l_1\) and width \(CA^3w_1\), where
\(l_1=t/(hD^2)\), \(w_1=t/D\). At the second endpoint exclude directions
for which this rectangle carries more than
\(C_\nu A^6\delta^{-1}H(w_1/l_1) B(l_1)\) of the pushed-forward \(f_i\).
The exceptional length is \(O(\delta)\) by summing
\(H B(r)\min(1,CA^3w_1/r)\) up to \(CA^3 l_1\).

To handle nearly coincident triples start with a disk containing all
common points surviving the direction tests. If two subdisks of radius
\(1/A\) times the current radius carry three quarters of the mass, keep
the heavier one and repeat. This takes \(O(\sqrt{\mathcal L})\) steps
before the radius falls below \(A d_h\). Thus either a small disk carries
at least \(A^{-C}\) of the mass or triples as above carry at least
\(A^{-C}\) of its cube, by avoiding the preceding two subdisks.
The first case contributes \(O(A^C\delta^{-1}Lth)\) upon integrating
in \(b'\) and the other parameters.

For the second case fix the first endpoint, the first index and the
index opposite the longest edge. Their separation is at least \(d_h\),
so all admissible directions agree up to sign to \(O(hD)\). The first
test therefore counts these last two choices at combined cost
\(ChD\min(LD,m_b)^2/\delta\), using one passing direction with enlarged
constants. Given all three indices, one passing witness confines all
others to its second rectangle. Its weight is at most
\[
 C_\nu A^C H\delta^{-1}\frac{t^2}{hD^3}Z(h,D),\qquad
 Z(h,D)=\zeta^{-1/3}(hD^2)^{2/3}+(hD^2/\zeta)^{1-\nu}.
\]
This follows by substituting \(l_1,w_1\) in the second test.
Multiplication and summation over the first index bound the integral
of the cube in \(b'\) by
\(C_\nu A^C H\delta^{-2}m_bL^2t^2 Z(h,D)\min(1,m_b/(LD))^2\).
Group \(m_b/L\) below \(\zeta\) and then in dyadic ranges \(\asymp a\).
The latter sets have volume \(O(\min(1,\zeta/a))\) since \(I\lesssim M\).
H\"older's inequality thus replaces the squared minimum by
\(C\min(1,\zeta/D)^2\) inside the cube root, and costs \(h^{4/3}\)
outside. The product with \(Z\) is maximal at \(D=\zeta\) and is
\(O(t^{-\nu}\zeta h^{2/3})\). Since \(Lt/I\lesssim U/\epsilon\),
summing up to \(h\lesssim r\), including the cost of exclusions, gives
\[
 \iiint_{|b-b'|\le r}J(b,b')\,db\,db'\,d\Sigma_0\le I B(r) W,\qquad
 W=C_\nu\big[\mathcal L^3\delta^\nu H+
 A^C\epsilon^{-1}\delta^{-1}(1+t^{-\nu/3}H^{1/3})\big].
\]
For each index delete centers where some dyadic disk about that center,
of radius \(r\ge U/2\), carries more than \(C N\mathcal L W B(r)\)
of \(f_i\). Markov's inequality gives the stipulated loss. Recentring
at a surviving point gives the next disk constant \(C'N\mathcal L W\).
Choose \(\delta^\nu\) a sufficiently small constant times
\((N\mathcal L^4)^{-1}\). Young's inequality bounds the new constant by
\(H/2+C_\nu\epsilon^{-2}t^{-\nu}\), since any fixed power of \(A\)
is subpolynomial. After \(N\) rounds use the disk containing the support
and integrate \(\sum a_i\). This gives
\(I/2\lesssim_\nu\epsilon^{-2}t^{2-2\nu}(G_0+U)\), contradicting the
choice of \(M\). This proves~\eqref{eq:two-normal-test}.

\smallskip\noindent\emph{The initial power on the middle two branches.}
For \(29/6<p<17/3\) write \(\rho=p-5\), \(P=p/2\), \(\beta=\rho/2\).
Take
\[
 6+9\rho_+<m<12,\quad B=m/2,\quad S_*=m/12,\quad
 \sigma=\frac{(p-29/6)m}{2(1+m)},\quad \Sigma=(1+m)\sigma=S_*+\rho B ,
\]
so \((3+\sigma)/p<s\). In the one-variable estimate use \(T=R^{1+m}\),
\(1\le hT\le2,\ \lambda=R^{-1}\). In units \(T^{-1}\) take radii \(R^X\),
position widths \(R^v\) and coefficient widths \(R^r\), with \(X\le B+1\),
\(0<r\le v\le1\), increasing \(v\) on a finite mesh.
Each projection atom records cell center, central direction, radial
label and normalized \(p\)-mass. Tabulate before changing coordinates,
testing \(DF_c^tn\) at precision \(R^{-r}\) with multiplier \(hT\).
Rounding and logarithmically many tables cost \(R^{O(\varepsilon)}\).

\smallskip\noindent\pdfbookmark[3]{Localization and the choice of directions}{guide06}%
\emph{Localizing the strip estimate.}
We describe the construction also for \(\Sigma=0,\ p<5\), to be
used on the critical segment. Put \(A=p-5/2\), choose \(m_-<m\)
very close to \(m\), and work in the original variable \(Z\), with
strip variable \(X'=F_c(Z)\) near the coefficients. Write
\[
 B_T^p(Z)=\int_0^1(T/u)^3\int_{|w|\le C u/T}
                  |a(Z+w)-a(Z)|^p\,dw\,du,\qquad
 d\mu=T^3R^\Sigma B_T^p\,dZ .
\]
This measure has mass \(o(1)\). In fact summing at dyadic \(T\) costs
\(\sum_{T\le Cu/|w|}T^{6+\sigma}u^{-3}
\lesssim u^{3+\sigma}|w|^{-6-\sigma}\), integrable against the differences.
Use dyadic \(y\le C R^{1+B}\) and cells of side \(y/T\).
For \(1.9<b_1<2-\eta\) mark cells of mass greater than
\(1/\min(y^{b_1},R^{m_-})\). As above minimize the sum of the
\((2-\eta)\)-powers of the covering sides. Write
\(s_I^2=L_I^2+|Z-Z_I|^2\). On a resulting cube \(I\) add the potential
\(H_I^0 L_I^{2-\eta}s_I^\eta/\eta\) with
\(H_I^0=\Gamma^2T/y^2\), \(\Gamma\) fixed large, and write
\(H_I=H_I^0(L_I/s_I)^{2-\eta}\). Cut the potentials off outside a
fixed larger ball. On \(s_I\asymp l\) the sum of \(L_I^{2-\eta}\) is
bounded by \(C\min(l^{2-\eta}, y^{b_1}(y/T)^{2-\eta})\).
Splitting at equality gives
\(\sum s_I H_I\lesssim_\Gamma y^{-1+b_1/(2-\eta)}\) and
\(\sum H_I/T\lesssim_\Gamma y^{-2}(1+\log y)\).

Put \(Z_y=\min(y^{A+\epsilon},R^{m_-})\). For sides \(L\ge y/T\)
cover the maximal cubes of mass \(>TL y^{-\epsilon}/Z_y\) by ancestors
minimizing total length. Then \(T\sum L\le Z_y y^\epsilon\), and
the local sum in a ball of radius \(l\) for sides \(\le l\) is \(O(l)\).
Outside this cover repeat the first marking with threshold \(1/Z_y\).
The number of marks in such a ball is at most
\(C\min(Z_y,Tl y^{-\epsilon})\), by covering with comparable cubes.
Thus their contribution to \(\sum s_I H_I\) at distance \(l\) is at
most \(C_\Gamma y^{-\epsilon}(Tl/y)^\eta\) until \(Tl=y^{A+3}\),
then use \(Z_y\) and sum geometrically. On the length cover allow
local affine slopes \(\le c y^{-\epsilon_0}\), with their cutoff errors
paid by \(H_I^0=\Gamma^2 y^{-\epsilon_0}/L_I\). The analogous gradient
sum is \(O_\Gamma(y^{-\epsilon_0+(A+2\epsilon)\eta}(1+\log y))\).
Take \(\epsilon,\epsilon_0\) small, then \(\eta\) smaller.
The first nonempty \(y\) tends to infinity, and the total amplitude
is \(O_\Gamma(T^{-1+\eta}R^{m_-+(1+B)\epsilon}\log R)=o(R^{-1})\).

Add these corrections to the linear and quadratic terms of the strip
phase and use the scale \(M^2=T^{-1}(\lambda+\sum H_I)\).
Take a square partition on balls of radii comparable to \(1/(TM)\).
For \(y\asymp1/M\) their fixed enlargements miss all marks at that
scale, since a mark forces \(M\gtrsim\Gamma/y\). The derivative bounds
\[
 |(T^{-1}\nabla)^jM|\lesssim_j \Gamma^{-j}M^{1+j},\qquad
 |(T^{-1}\nabla)^j\nabla\varphi|\lesssim_j M^{1+j}\quad(j\ge1)
\]
follow by \(1/(Ts_I)\le\sqrt{H_I/T}/\Gamma\). The conformal change
preserves the two-direction Hessian estimate up to a bounded positive
factor. The extra first derivative times \(D^2F_c^{-1}\) is harmless
since \((\sum s_IH_I)^2\le(\sum H_I)\sum s_I^2H_I=o(\lambda\sum H_I)\).
The same symmetric and skew tests as above give
\(\|M(v,h\nabla v)\|_2\lesssim\|Pv\|_2\).
In the weak estimate use the square sum of the frozen Fourier norms
with weights \(M_i(1+|\xi|^2)+|\,|\xi|^2-|g_i|^2+2\mathrm i g_i\cdot\xi|\)
on the partition pieces, calling the resulting norm \(\mathcal X\).
Indeed, applying the strong inequality to \(M^{-1/2}v\) costs
\(O(\Gamma^{-1})\|\sqrt M(v,h\nabla v)\|_2\) in the commutator.
On overlapping balls the weights are comparable since \(g\) varies
by \(O(M_i)\). Apply the window argument above to the low symbol
cutoff divided by the local \(M_i\), summing with the square partition.
The constant part of the cutoff commutes after summation because
\(\sum\chi_i\nabla\chi_i=0\). The transition costs \(O(B_0^{-1/2})\)
at cutoff \(B_0M_i\), by the first moment in window units.
Taking \(B_0,\Gamma\) large gives
\(\mathcal X(v)\lesssim\|Pv\|_{\mathcal X^*}\).

Let \(H_*=\sqrt{a*\varrho_{1/T}}\) for an even mollifier, and conjugate
as in the mixed equation, now in one slot. Smooth factors from the
change of variables go on the test side. The linear terms in \(TZ\)
units are \(R^{-\Sigma/p}\) times \(R^{\Sigma/p}(a/H_*^2-1),\quad R^{\Sigma/p}T^{-2}\Delta H_*/H_* .\)
Both are bounded by \(C R^{\Sigma/p} B_T\) and have the preceding
divergence representation modulo the quadratic and \(T^{-1}B_T\)
errors, by the same primitive. Write \(Y=(1,h\nabla)\) and let
\(L\) be a fixed smooth low pass in \(h\)-frequency. On the unit
cells in scaled coordinates the circle estimate gives
\(\ell^{2q/(q-2)}\) control of the root mean squares of \(Yv\)
and suprema of \(YLv\), relative to the local \(\mathcal X\) norm,
with factor \(\sum_{M_i\le l\le1}^{\rm dyadic}l^{5/(2q)-1/2}\)
for \(q\ge3\). Consequently
\(\|B_T YLv\|_2=o(1)\mathcal X(v)\), since
\(\Sigma>\rho_+(1+B)/2\) for the strict branches, and for
\(\Sigma=0\) the sum at \(q=p<5\) is bounded.
For the actual conjugated operator \(P+\mathcal E\), write \(U=1-L\).
Its real part on \(Uv\) dominates \(\|YUv\|_2^2\) by ellipticity
above a large fixed frequency. In
\((P+\mathcal E)Uv=U(P+\mathcal E)v+[P,U]v+ L\mathcal E Uv-U\mathcal E Lv\)
the last three terms cost \(O(\|M^2Yv\|_2)\),
\(o(1)\|YUv\|_2\) and \(o(1)\mathcal X(v)\) in \(H_h^{-1}\),
respectively, by the kernel moment bound and the low-pass estimate
on either factor. This controls the high part and all products with
two rough factors.

On the length cover group slopes by side and color, translating the
centers to a common lattice. In~\eqref{eq:geo-tilt} use the actual
unprojected energy with this group's slope removed, and the coefficients'
\(p\)-masses as costs. Threshold \(400\log y\) and exceptional fraction
\(y^{-\epsilon_0/8}\) give discarded mass \(O(y^{-100})\) and
volume times retained mass \(O(y^{4\epsilon_0})\) in scaled units.
These bounds hold simultaneously by summing over dyadic \(y\) and
\(O(1+\log y)\) groups per scale. For \(p<5\) choose \(p/2<q<5/2\).
The sum of \(q\)-powers of the retained cell root mean squares of
\(B_T\) is bounded by
\[
 C R^{-\Sigma q/p}
 \sup_{V>0} V^{1-q/p}\min(y^{-b_1},y^{4\epsilon_0}/V)^{q/p}=o(1)
\]
by \(4\epsilon_0(p-q)<b_1(2q-p)\). Use the cell inequality with \(2q\)
on each input. For \(p\ge5\) take \(q=p/2\) and use
\((4\epsilon_0+\rho)(1+B)<\Sigma\), which absorbs both modulation sums.
Off the cover, mass \(O(y^{-A-\epsilon})\) suffices directly by the
two cell bounds with \(2p\), whose joint loss to power \(p\) is \(y^A\).
It remains to treat balls with mass \(O(R^{-m_-})\) and \(Z_y=R^{m_-}\),
including those already below this bound by the first marking.

We detail also the two-point estimate for these tables. With tolerance
\(\tau=R^{-r}\), a ball of radius \(L_0\) may be removed leaving mass
\(O(R^{O(\varepsilon)}(\tau^5/L_0)^{1/2})\) when \(L_0\gg\tau\).
Indeed, for \(Z_j-Z_i=l e,\ |e|=1\), put \(b_i=F_{Z_i}(c)\),
\(a=e-l b_i\), \(H_z=I-2\widehat z\otimes\widehat z\).
The gradients transform by \(|a|^{-2}H_eH_a\), by differentiating
\(F_c(Z_i+z)=F_c(Z_i)+DF_c(Z_i)F_{b_i}(z)\).
On a dyadic range \(h_0\asymp\max(|\widehat a\cdot N_i|,\tau/l)\),
the pair probability is \(O(\tau^5/(l^3h_0))\).
The first direction costs \(\tau^2\), radius \(\tau\), and the
reflection map has surface Jacobian \(4|\widehat a\cdot N_i|\).
At the bottom use angular length \(O(l)\) and thickness \(O(\tau)\).
For each \(i\) the possible partners have weight
\(O(R^{O(\varepsilon)}l^2h_0)\). Indeed the one-direction mass at
each dyadic accuracy \(s'\) is \(O(R^\varepsilon(s')^2)\) by averaging
and Markov. Partition \(b_i\cdot N_i\) into intervals of length \(h_0\).
A witness in each interval tests all its partners to \(O(lh_0)\)
by the reflection formula. Summing the pair estimate for \(l\ge L_0\)
and averaging over the first point gives the asserted ball.
Take \(L_0\) slightly smaller than \(R^{v_{\rm prev}-1}\). Its
correction at the preceding position has size \(o(R^{-1})\).
Including the single-direction estimate, the mass exponent is thus
\(2r+\alpha_0\), \(\alpha_0=(r+v-1)_+/2\), up to mesh errors.

At \(r=v,\ 3/4\le y=X-B\le v\), use~\eqref{eq:two-normal-test}
with \(t=R^{-v+\varepsilon_1}\),
\(\zeta=R^{-2(1-y)-\varepsilon_2}\), \(\epsilon=R^{-\varepsilon_3}\).
The additional exponent beyond \(2v\) is the larger of \(\alpha_0\) and
\(\min\{2(v+y-1)/3,v-2(1-y)\}\), up to arbitrarily small losses.
Multiply the thin corrections above by \(\Gamma^2 T R^{-2X}\).
The sum of their amplitudes is \(O_\Gamma(R^{-1-\varepsilon_2})\).
The cutoff errors at transverse side \(d\) are dominated by radial
Hessians of scale
\(\Gamma^2 T R^{-2X}(t/d)d^{2-\eta}(d^2+|\cdot-Z_Q|^2)^{-1+\eta/2}\)
times a large constant. Their coefficients sum to
\(O_\Gamma(R^{-1-\varepsilon_2}t^{-\eta})=o(R^{-1})\).
The preceding tree replacement gives the same local bound with
\(\zeta\) replaced by \(\min(l^2,\zeta)\) on balls of radius \(l\).
Thus the corrections can be made before the position selection.
Let \(\alpha\) denote the resulting extra exponent at \(r=v\).
For \(y\le3/4\) use just \(\alpha_0\). We have
\[
 v-\alpha\le
 \begin{cases}1/2&y\le3/4,\\1-2y/3&y\ge3/4,\end{cases}
 \qquad v-\alpha+\rho y\le 1/2+3\rho/4<S_*
 \quad(0\le\rho<2/3).
\]

\smallskip\noindent\emph{Choice of the ball and the direction table.}
Here \(y=X-B\) in the exponent inequalities, while the physical
radius is \(R^X/T\). For a family of at most \(R^{N_0}\) marked
blocks of this radius, use the preceding ancestor construction with
\(H_I^0=\Gamma^2 T R^{-2X}\), even when the covering cube is larger.
The coefficient sum \(\sum H_I^0 L_I^{2-\eta}\) and the gradient
are bounded by \(C R^{N_0}T^{-1+\eta}\) and
\(C R^{-X+N_0/(2-\eta)}\), respectively. Thus \(N_0<\min(m,2X)\)
suffices to keep the phase error \(o(R^{-1})\) and the gradient
\(o(1)\). A ball at this scale cannot meet a mark.
The thin corrections have the same property. Keep their nonnegative
normal Hessians in \(TM^2\). At each transverse scale they overlap
boundedly in each layer, and the normalized \(j\)-th derivative
of their contribution to \(M^2\), divided by \(R^{-(1+B)(2+j)}\),
is \(O_\Gamma(R^{2(1-y)-j(B-v)})=o(1)\) for \(j\ge1\).
The main term is positive in the gradient direction and nonnegative
in the orthogonal directions, as required in the strip commutator.

The extra gradients must be small on the scale of the direction test.
Write \(A_I=H_I^0 L_I^{2-\eta}\), including the compensation for the
thin corrections. At successive mesh points \(u<1\) mark cubes of
side \(l\ge R^2/T\) for which the sum of the current \(A_I\), with
centers in a fixed enlargement and \(L_I\le C l\), exceeds
\(lR^{-u+\epsilon/2}\). The sum of the covering lengths is at most
\(C(\log R)R^{u-\epsilon/2}\sum A_I\). Add local affine slopes
\(\le cR^{-u}\) with \(H_I^0=\Gamma^2 R^{-u}/L_I\), including the
exceptional balls of the two-point test at the preceding mesh point.
For the gradient marks the newly added coefficient sum is at most
\(C(\log R)R^{-\epsilon/2+(m+1)\eta}\sum A_I\). The gradient of
this addition is \(O(R^{-u+(m+1)\eta}\log R)\) by the local length
bound. Use the first available affine region, with the global tilt
as \(v=1\). At contact \(R^{2X}\lesssim R^v T L_I\), so
\(X\le B+v+o(1)\) by the amplitude budget. For \(X\ge12/5\)
the terms with \(Ts_I<R^2\) have total gradient \(O(R^{2-2X})\).
Absence of earlier marks bounds the rest by \(R^{-v}\) up to mesh
losses, summing the defining inequality over \(s_I\asymp l\).
The slope on the entire enlarged block therefore agrees with the
one used in the table to that precision. This explains why all
possible labels are listed before deciding which block meets the input.

In \(TZ\) units, multiply each normalized linear factor by a smooth
partition on cubes of side \(R^r\), project to frequency balls of
radius \(R^{-r+\epsilon'}\) about a lattice of centers \(\zeta\) in
a fixed annulus, and restrict back to the sixfold cubes. Here
\(\epsilon'\) exceeds the mesh losses. The sum of the \(p\)-masses is
bounded by interpolation of Plancherel with the uniform kernel
\(L^1\) bound. For opposite arcs within \(O(R^{-r})\) of diametral,
the transformed normal \(g_i=DF_c(Z_i)^t n\) satisfies
\(|g_i\cdot\widehat\zeta|+ \big|\,|g_i|-hT|\zeta|/2\,\big|\lesssim R^{-r+\epsilon'}\).
A tangent known to \(R^{-l}\) restricts
\(\widehat g_i\times\widehat\zeta\) to that accuracy modulo sign.
Cover the resulting arc by \(O(R^{r-l})\) normal caps, assigning each
the fraction \(R^{l-r}\) of that cube's projected mass with label
\(\rho_i=|\zeta|/2\). This produces exactly the preceding finite test.
Restoring the original mass costs \(R^{r-l}\). To justify insertion
of the projections, remove the linear carrier at the block center.
On the block the variation of \(DF_c\) is \(O(R^X/T)\ll R^{-1}\).
Each derivative of the remaining product costs \(O(R^{-r})\) in
scaled units. Low pass this product at \(R^{-r+\epsilon'}\) with
an inner plateau, incurring \(O_N(R^{-N\epsilon'})\) by Taylor's
formula. Now project the coefficient, restore the product and use
Schwartz decay to discard the output beyond the enlarged cube.
For \(r<v\) keep the position cutoff on the smooth side, and for
\(r=v\) keep it in the partition of the coefficient.

The transverse product estimate above is uniform even when a
witness and an actual arc use different changes of variables.
In a block of scaled width \(Y=R^X\), write
\(W_j(z)=T F_{c_j}(Z_*+z/T)+d_j,\ L_j=DW_j(0)\).
Freeze the two transverse frequencies of the thinner arc and one
of the thicker. Use the two arclengths and the remaining transverse
coordinate, chosen orthogonal after transformation to both tangents.
The map to \(L_1^t\xi_1+L_2^t\xi_2\) has determinant and least
stretch \(\gtrsim\theta\) for tangent separation
\(\theta\gg R^{-r}\), since its derivative varies by \(O(R^{-r})\).
For two such triples with image distance \(D'\), the phase difference
in \(z/Y\) has gradient of length \(\gtrsim YD'\) and higher derivatives
\(O_j(YD'Y/(T\theta))\). Since \(Y/(T\theta)=o(1)\), integration by
parts bounds the squared-operator kernel by
\(C_N Y^3(1+YD')^{-N}\). Schur's test after the change of variables,
and Cauchy--Schwarz in the three frozen coordinates, give the squared
product bound \(CR^{-2a-b}/\theta\) for thicknesses \(R^{-a}\le R^{-b}\).
This proof is uniform in both translations.

Here is how the mass bound enters the single coefficient term.
Use normalized modulation thicknesses \(R^{-a},R^{-b}\),
\(0\le b\le a\le X\), \(z=a-b\), \(q(b)=\Sigma-\rho b\).
The location selected at exponent \(v\) admits \(X\le B+v\)
up to one mesh step. The raw bound for these large balls has exponent
\((p-5/2)b+\beta z-\Sigma-m_-\), by using the thin input in
\(L^{2p/(p-2)}\). It is strictly negative for \(b\le12/5\), since
for \(\rho\ge0\) the first two terms are at most \(12P/5+\beta(1+B)\)
and \(m+\Sigma-12P/5-\beta(1+B)=m-6+S_*+\rho((1+B)/2-11/5)>0\).
Thus only the stated large blocks and nontop modulations matter.

For nearly diametral chords take \(r=v\), with a mesh of precisions
\(q\) from \(0\) to \(v\). On a subfamily of projected mass \(m'\),
assign a tangent whenever a unit thin-arc witness \(f\) gives
\(\|(\sum|G_i|)f\|_2^p>m' R^{-3a+q}\) on the unassigned cells,
where \(G_i\) are the projected factors. Allow all the changes of
variables above. At a dyadic level \(|f|^2\asymp tR^{-5a/2}\)
the mass removed is \(\gtrsim m'R^{-a/2+q}/t\) up to logarithms,
as in the earlier arc assignment. Hence
\(\sum t^{-1}\lesssim R^{a/2-q}\) up to logarithms. Convolution on
the cube scale and the transverse bound with \(\theta=R^{-l}\)
give squared masses at most \(R^{-q+l}\) and \(R^{-(q-l-z)_+}\)
on the union of assigned cells, with \(l\le q\).
Group the next round by the nearest tangent at precision \(R^{-l}\).
Each label has bounded multiplicity at a given precision since the
actual tangent must be within \(O(R^{-l})\) of the assigned one.
For successive \(q',q\), the remaining cells therefore cost
\(R^{P(a+b)-3a+q-P(q'-l-z)_+-\Sigma}\) times their subfamily mass.
The total passing mass is bounded by \(R^{-2v-\alpha}\). A block
whose contribution can exceed a fixed negative power is marked,
using its passing mass times the factor just obtained and \(R^{v-l}\).
For the final assigned cells use~\eqref{eq:geo-tilt} instead, so
retained volume times passing mass is at most \(R^{v-\alpha}\).
All powers here allow arbitrarily small losses. Thus the exponents
for the number of blocks to correct and
for the \(p\)-th power of the localized pairing, respectively, are
bounded by
\[
 N_0\le(p-3)b+(P-2)z-\Sigma-v-\alpha,\qquad
 E\le v-\alpha-q(b)+\beta_+z .
\]
Indeed an angular label with precision \(R^{-v+d_1}\) costs \(R^{d_1}\).
In the residual count the preceding transversal restriction gains
\(P(d_1-z)_+\) in the exponent and \(d_1-P(d_1-z)_+\le z\).
On the selected cells the two \(L^{2p/(p-2)}\) norms to power \(p\)
gain \(5a/2+(1+\beta)d_1\) and \(5b/2+(1+\beta)(d_1-z)_+\),
by interpolation of the squared mass on the union of cells with
the circle \(L^6\) bound. The cost in addition to \(v-\alpha-q(b)\)
is therefore
\(\beta z+d_1-(1+\beta)(d_1+(d_1-z)_+)\le\beta_+z\).
For \(\rho\ge0\) we have \(N_0<\min(m,2X)\) and \(E<0\) by the
preceding bound on \(v-\alpha+\rho y\).
For \(\rho<0\) and \(b\ge B\), \(q(b)\ge S_*>1/2\).
For \(b<B\), if \(v-\alpha\ge q(b)\), use the material in \(L^p\)
and the thicker input in \(L^2\). The correction count now has exponent
\(N_1=(p-5/2)b-\Sigma-2v-\alpha\), so \(N_1-2X\le -(3p-29/2)(B-b)-3\alpha<0,\quad N_1<m .\)
Otherwise the location estimate applies. The first count for \(b<B\)
is bounded by \(m-S_*+P-2<m\) and by \(2X-q(b)\).
For transverse chords use the two-point estimate. For \(b\le B\)
the count before subtracting the angular gain is at most \(m-S_*+P-2\),
and for \(b\ge B\) the position exponent is at most
\(7/2-b-q(b)<0\), using \(3v+r-\alpha_0\le7/2\).
For chords with the same orientation, the derivative of the divergence
contributes the chord length, gaining \(pr\) at precision \(R^{-r}\).
In detail, interpolation of the transverse product with its \(L^1\)
bound costs \(R^{j(-2a-b+r)}\) to power \(p\) in \(L^{p/(p-j)}\),
\(j=1,2\). Restoring \(R^{P(a+b)-\Sigma}\), the first choice
gives the count \((p-3)b+(P-2)z-\Sigma-\alpha_0\) after the normal test.
The second gives \(3v+r-\alpha_0-b-q(b)+(P-4)z\).
For equal orientations omit the normal test and subtract \(pr\)
from the corresponding raw costs since removal of the common carrier
leaves bandwidth \(O(R^{-r})\). The last such group costs
\((3-p)v+\rho(a+b)/2-\Sigma<0\). Sum first over arc pairs by bounded
degree, then over the logarithmically many modulation scales.

With the losses chosen smaller than these strict margins the strip
estimate has left factor \(R^{-1-B}=\sqrt{\lambda/T}\).
The inverse conformal change multiplies the solution by
\((1+2c\cdot X'+|c|^2|X'|^2)^{-1/2}\). Its additional first-order
weak terms, supported where the coefficient differs from one, cost
\(O(h)\) in the scaled dual norm and are absorbed.
Indeed writing the multiplier as \(b_c\), the transformed form differs
by \((a'-1)[-\nabla\log b_c\cdot\nabla(u'f)+|\nabla\log b_c|^2u'f]\)
under the integral, since \(b_c\) is harmonic off its pole.
The kernel is multiplied by \(b_c(X')b_c(Y')\), which restores the
Newton singularity exactly by the distance formula for inversion.
The exterior correction is harmonic and \(O(|Z|^{-1})\) at infinity
in either variable by the Newton representation with compact source.
The transformed correction is therefore bounded at the pole and extends
harmonically. Finally \(h^{1/(1+m)}\le c\varepsilon+C_c h\varepsilon^{-m}\)
gives the phase error required in the two strips.
Exceptional
probabilities sum over dyadic \(T\) since \(\epsilon=R^{-\varepsilon_3}\).
Thus a common parameter and three independent directions with their
negatives work at every sufficiently fine scale. The two-arm argument
gives~\eqref{eq:geo-initial} with exponent \(m\) for the original kernel.

\smallskip\noindent\pdfbookmark[3]{Two-variable exponents}{guide07}%
\emph{Two-variable exponents.}
For \(29/6<p<17/3\) the choice \(m>m_0=6+9(p-5)_+\) requires
\(ps-3>m_0(p-29/6)/(2(1+m_0))\).
Substituting \(m_0=9p-39,6\) gives the third and fourth branches
of~\eqref{eq:front}, below \((6+10x)/13\) by
\[
 \frac{(17x-3)(6-29x)}{13(36-152x)},\qquad \frac{6-29x}{182},
\]
respectively, both nonnegative. For \(17/3\le p<7\),
\(p(s-1/2)>(10-p/2)/13\) gives the second branch, and
\(p(s-1/2)>1/2\) gives the first for \(p\ge7\).

Put \(R=1/d,\ K=R^{2D},\ T=KR,\ \sigma_1=ps_1-3\), with \(s_1<s\).
In the pairing to power \(p\), \(T^{-p(s_1-1/2)}R^{3D/2+3-P}\)
has exponent \(C=(p-9/2)D-(1+2D)\sigma_1\).
On the two middle branches choose \(m<m'<12\) and \(s_1\) with
\(\sigma_1>(p-29/6)m'/(2(1+m'))\). Then \(C<D/3\) uniformly on
\(0\le D\le m'/2\).

\smallskip\noindent\emph{A common choice for the two equations.}
On a short closed interval of positive growth exponents, choose
\(\ell\) large. All \(T,K,d\) in the interval then differ from their
representative values by arbitrarily small powers of \(R\), by narrowing
the interval. All strict inequalities below are used with this convention.
For these intervals the curvature corrections have fixed coefficients
throughout the interval. In a high box put \(T/W=R^X\) and \(g=D-X\);
in a low box use \(X=D,\ g=0\). In units \(1/T\) the size of an
individual frequency window in the relative coordinate is \(R^X\).
At position exponent \(u\) use slope \(M_u=TR^{-u}\) and cubes of
side \(1/M_u\). We describe how to obtain a gain for the projected
mass while reserving the possibility of a position estimate.

The directional gain at spatial exponent \(u\) is \(2u\).
Indeed put \(\tau=R^{-u}\). For a chord of relative length
\(Q\gtrsim\sqrt\tau\) and unit direction \(\theta\), intersect
the strip \(|n\cdot\theta|\lesssim\tau/Q\) with
\(|n\cdot t_i|\lesssim\sigma'\), where the tangent \(t_i\) was
assigned before the choice of normal and
\(|\theta\times t_i|\gtrsim Q\). The probability is
\(O(\tau\sigma'/Q^2)\) by planar projection, using the wider bound
from one strip if either thickness exceeds the separation.
The weight \(Q^2\tau/\sigma'\) gives \(\tau^2\).
For \(Q\lesssim\sqrt\tau\) use just the test on the assigned tangent,
with probability \(O(\sigma')\) and weight \(\tau^2/\sigma'\).
Here and below \(\sigma'\) is floored at \(\tau\). When the assigned
tangent is close to a long chord use only the first strip, putting
\(\sigma'=Q\) since the actual tangents are separated from that
assignment by at least \(cQ\).
The cap probability used here follows by comparing two translations
of the same weighted mass. If \(P_1,P_2\) are the averaged normalized
radial gradients and \(q_1,q_2\) the translations divided by \(d\),
the two log-mass inequalities, added in opposite directions, give
\(|q_1-q_2|\lesssim\tau+ |n_0\cdot(C_0(q_1-q_2)+P_1-P_2)|\)
for a cap about \(n_0\), by transverse convexity and absorption with
\(C_0\) large. Partition the scalar coordinate on the right into
\(O(\tau^{-1})\) intervals. In each the admissible volume is
\(O(\tau^3)\). For successive translations perform this diameter
test conditionally, at each intermediate width, partitioning the
scalar coordinate only once. The successive volume ratios telescope.
For detail, order the finite mesh by increasing \(u\), and choose
successive translations independently in balls of radii \(c d_*\tau_{\rm prev}\),
where \(d_*\) is the smallest separation and the initial width is one.
Allow a final displacement \(O(d_*\tau)\). On a fixed spatial cell
compare the masses \(J(A)\) of the unprojected weighted energy on
relative cells \(A\), of side \(R^X/T\), with centers \(z_A\).
A preliminary test at width \(\tau\) uses the radial phase and the
positive curvature corrections already chosen. Require \(J(A)>0\) and
\[
 J(A')\le J(A)\exp\{CK(\tau^2+\tau |z_A-z_{A'}|/d)\}
                  \quad\text{for all }A' .
\]
For histories first differing at this step put
\(a=\max(\tau,\text{cap radius})\), \(s=|z_A-z_{A'}|/d\), and write
\(q_2-q_1=v_0+h_0\) transversely and parallel to the cap axis.
For \(P_i\) take the mean of the translation gradient of twice the
radial phase divided by \(K\). The derivative of
\(z\mapsto k(|z|)z/|z|^2\) has opposite radial and tangential signs
and both absolute eigenvalues are at least \(k(|z|)/|z|^2\).
The inverse radial map and the angular test therefore give
\[
 s\lesssim |q_2-q_1|+|P_2-P_1|+a,\qquad
 |\pi_{n_0^\perp}(P_2-P_1)|\lesssim a+\epsilon s .
\]
For the second bound the common single-variable gradients vary by
at most \(C|Z-Z'|(H(Z)+H(Z'))\), for curvature majorant \(H\),
by separating distances smaller and larger than the kernel radius.
This costs \(O(R^{u_{\rm pub}-2X})\) after division by \(T\)
on cells of width \(R^{u_{\rm pub}}/T\). The later perturbations have
gradient \(O(Ta)\), as checked below. The common center quadratic
costs \(O(c_0s)\). Comparing each witness with the other and using
Jensen's inequality for the logarithm of each mass ratio gives
\[
 c|v_0|^2\le C|h_0|^2+h_0\cdot(P_2-P_1)
   +C|v_0|(a+\epsilon s)+C(a^2+as).
\]
Indeed Taylor expansion in the translation variable has transverse
second derivative bounded below, and all varying nonradial terms
oscillate by \(O(K(a^2+as))\) on the two cells. Substituting the
previous inequalities, choosing \(\epsilon\) small, then \(C_0\)
large, proves the diameter estimate above. At successive widths
\(a_i\) down to the cap radius the conditional volume ratios are
\(O((da_i/(d_*a_{i-1}))^3)\). The mesh is fixed before narrowing the
growth interval. Summing over the scalar intervals thus gives the cap
area bound up to an arbitrarily small power, including the union
over the relative cells.

For a fixed material cube take the supremum of the projected
\(p\)-masses, multiplied by the indicated weights, over all its
admissible relative cells and directions. The projections act on
the primitive times the cube partition or its normalized derivative.
A smooth chord projection has uniformly bounded kernel integral
by rescaling its frequency rectangle of sides \(TQ,TQ^2,TQ^2\)
and convolving with the normal cutoff of width \(T\tau\).
Plancherel, interpolation and the preceding cap bound give a measure
\(\nu_u\) of total mass \(\lesssim R^{-2u}\), up to small powers,
by Markov's inequality. The supremum is taken after interpolation
as above. Failure of a preliminary test may be treated as an empty
correction when drawing later translations. Summable exceptional
fractions select one successful history.

Here are the local bounds for this measure. Take \(U_u=2u-\epsilon\)
and test cubes \(I\) of side \(L\) with \(TL\ge R^{D/3}\)
(\(R^{D/2}\) for \(p<5\)). Mark them if
\[
 \nu_u(100I)>TL R^{-2D-U_u-u-3\eta},\qquad 0<\eta\ll\epsilon .
\]
The length-minimizing cover of the maximal marks satisfies
\(T\sum L\lesssim R^{2D+u-\epsilon/2}\).
Off their enlargements every ball of admissible radius satisfies
the reverse inequality up to a constant. At each required scale
\(L_0\asymp R^{X+\eta'}/T\), with \(0<\eta'\ll\eta\), mark the
remaining enlarged cubes of mass \(>R^{-2D-U_u}\).
Use the \((2-\eta'')\)-power ancestor cover with curvature
\(\Gamma^2 R^{\eta'}/L_0^2\) and \(\eta''\) sufficiently small.
The total potential coefficient is at most
\(C R^{2D+U_u-2u+O(\eta')}\) and its sum at distance \(\le l\)
is at most \(CTl R^{-u-2\eta}\), by multiplying the count by
the cost per mark. Thus the amplitude is \(o(K)\), the gradient is
\(o(M_u)\), and missing the length cover forces local projected mass
\(\lesssim R^{-2D-U_u}\), since a remaining mark contradicts the
box curvature. The same calculation with unprojected mass and
target \(R^{-2X-B'}\) uses
\(B'-2(D-X)\) instead of \(U_u\). If this number is \(<u-b\),
mark first at threshold \(TL R^{-2D-B'+2(D-X)-\eta}\) with
\(TL\gtrsim R^X\). This gives
\(T\sum L\lesssim R^{2D+B'-2(D-X)+\eta}\) and normalized gradient
\(o(1)\) for the remaining corrections. This last marking precedes
the translations. For \(X<D/2\), enlarging the supports for use at
the first ordinary position costs at most \(R^{D/2-X}\), absorbed by
\(B'-2(D-X)+D/2-X\le-3D/4\) when \(B'\le X/2\).

On the length cover provide slopes \(cM_u\) for both variables by the
cutoffs at the beginning of this argument. Use only the originating
slot for compensation, of curvature \(\Gamma^2 M_u/L\).
Its coefficient sum is bounded by
\(C\sum M_u L^{1-\eta''}=o(K)\).
The local length bound gives gradient \(O(M_u R^{O(\eta'')})\).
The signed Hessian is bounded by \(CcM_u/L\) and every further
derivative costs \(C/L\). Since \(WL\gtrsim\sqrt{M_uL}\gg1\),
both projections fit in the enlarged affine regions at contact.
Provide all later mesh slopes on successively eightfold enlargements.
Take the earliest available position, or use the last width for
relative selection alone if none is available. Thus terms two or more
steps earlier vanish at contact. Loss of one mesh interval can be
included in the angular tolerance. In the preceding comparisons this
gives \(u_{\rm pub}\le D/3<X\) for the middle branches when \(p\ge5\),
and \(u_{\rm pub}\le D/6,\ X\ge D/2\) in the projected cases below five.

To see why this selection is valid, retain relative cells containing
at least \(R^{-C}\) of the final mass at a spatial cell.
In a preliminary test used before the earliest position, the omitted
earlier affine terms, including their offsets \(CL\), vanish on the
witness and are nonnegative on each competitor. The later terms vary
by at most \(CK(\tau^2+\tau s)\), and \(K\tau^2\gg\log R\).
This proves the required preliminary comparison for the final cells.
For a position test, replace the relevant bracket \(CL+v\cdot(Z-Z_I)\)
by \(2CL\). The added nonnegative term has supremum on the entire
denominator at most its infimum on the witness plus a constant,
because the cutoff in the other slot equals one there and is at most
one elsewhere. Thus the relative event with this replacement is
independent of the slope and still necessary. In~\eqref{eq:geo-tilt}
use masses with this slope removed, restricted to where its cutoff
equals one, merging translated centers on one lattice. A material cell
is counted once across all source cubes of the given color. In \(T\)
units the retained volume times projected mass is therefore
\(O(R^{3u-2u})\), or \(O(R^{3u})\) for unprojected mass.
This choice is made by conditioning on the other slopes and summing
the exceptional fractions. The cutoff of the retained pairs, say
\(\mathcal M\), is inserted as \(\operatorname{div}_m(\mathcal M V)\).
Its difference from the uncut expression, divided by \(T\), is bounded
by the original coefficient envelope on the discarded enlarged cells
since the relative partition has zero center derivative.
The tail bound following~\eqref{eq:geo-tilt} makes this negligible
before the frequency decomposition.

\smallskip\noindent\pdfbookmark[3]{Restoring the two frequency windows}{guide08}%
\emph{Restoring the two frequency windows.}
For thickness exponents \(A_1\ge A_2\ge2u\) and \(v\le u\) the two
inputs use the same circle up to \(O(M_u)\). Indeed, low pass the smooth
factors at \(M_u\) times a small power. The coefficient depends on one
slot only, so the opposite frequencies differ by \(O(M_u)\) up to
that power. The larger center band has both individual symbols bounded
by \(CT M_u\), since \(v+y_2\ge2u\). Transferring the opposite
symbol, then using the difference symbol on the smaller band, gives
the same bound there. The gradient variation on the common spatial
and relative windows costs at most
\(C((UT/K)\sqrt K/S+T/\sqrt K)\lesssim T/\sqrt K\)
in low boxes and \(CW\) in high ones. Restrict to this common circle
in the pairing, then fix the opposite frequency to recover the
original thinner slice. Insert the smooth coefficient projection and
restore the compact windows before restricting to enlarged cells.
Schwartz decay makes both truncation errors arbitrarily small by
leaving a small power between the low pass and the cutoff widths.

Use the earlier arc assignment with \(d\) there replaced in the cell
width by \(\tau\), arc length \(T\tau R^\Delta\),
\(0\le2\Delta\le u\). The threshold relative to the circle volume
is \(R^{-A_1/2+u-\Delta}\), and the squared mass bounds on assigned
cells are
\[
 \min(1,R^{-u+2\Delta}/\sigma'),\qquad
 \min(1,R^{-u+2\Delta+A_1-A_2}/\sigma').
\]
Giving volume power \(c\) to one input means using
\(L^{2p/(p-2c)}\) there. Interpolation leaves \((p-3c)/2\) powers
of squared mass in the \(p\)-th power of the pairing. Take a total
of one for the squared masses, with fraction \(e\) on the thinner
input. Dividing by the projection weight, and paying the derivative
of the chord, costs at most
\(R^{2v+2\Delta+(1-e)(A_1-A_2)}\).
For long chords use \(Q^{p-2}R^{pv}\lesssim R^{2v}\);
for short chords use \(u-p(u/2-v)_+\le2v\).
Thus no product of gains from distinct selections is taken.

For clarity we record the maximizations. On low boxes take center
frequencies \(TR^{-w},TR^{-v}\), \(0\le v\le w\le1\), and modulations
\(R^{D-y_1},R^{D-y_2}\) with \(0\le y_i\le D\). Order \(w+y_1,v+y_2\)
as \(D+a\ge D+f\), so \(f\le v\). Use \(b_0=D/6\),
\(L_a=\min(a_+,D)\). For \(5\le p<17/3\) choose a mesh from \(b_0\)
up to \(u_*=\min(1,b_0+\beta L_a/2)\). The raw exponent relative
to the preceding factor is at most
\(\beta a+P f-pv-(a-D)_+/2\), by substitution into
\(\mathcal C\mathfrak m^p V_*\). In this and the following comparisons
use mass \(R^{-2X}\) up to small powers for the original measure
(the covering above with \(B'\) there tending to one).
If \(D+f<2u_*\), then \(f<-D/3\), giving at most
\((\beta-P/3)D\). If \(v>u_*\), then \(u_*<1\) and
\(\beta L_a-Pv\le-PD/6\). A top layer on the larger center band
is included in these two cases. At the other top layer \(y_1=0\),
use \(S^3\), giving \((P-3)w-\beta D-Pv\le-2D/5\) for \(w\ge4D/5\);
otherwise \(f<-D/5\) and \(a\le\max(v,0)\).
For all other pairs take \(\Delta=0\), using the last mesh point
below \(u_*\) if no earlier position is available. The stopping
threshold gives the first line below. On the assigned cells, use
one volume power and \(e=1\) for projected mass, or two volume
powers and \(e=0\) with the position estimate. Substitution gives
the following bounds for residual
cells, cells with diffuse projected mass and cells with a selected
position, respectively, are bounded by
\[
 \begin{aligned}
 &-D/2+u+(P-3)a+P f-pv,\\
 &\beta L_a+P f-(p-2)v-2u,\qquad u=u_*,\\
 &-D/2+r+\rho f-(p-2)v-(p/3-1)(a-f),\qquad v\le r\le u_* .
 \end{aligned}
\]
Here \(r\) is the first available position. The last line allocates
\(p/3\) and \(2-p/3\) powers of volume to the thinner and thicker
inputs. For \(v>r\) integrate the entire divergence before subdivision,
giving \(-D/2-(2+\beta)r+\beta D\). At \(u_*=1\) the global position
is always available. All these bounds are at most \(-D/3\), up to
rounding, using \(L_a\le(a-f)+v\) when \(a>0\), and
\(-1/2+3\beta/2<0\). On high boxes write \(T/W=R^X,\ g=D-X\).
The saving needed is \(C-(p-9/2)g<X/2-b_0-\rho g\).
If positive, \(X>2b_0\), and at \(u=b_0\) the three bounds are
\(-X/2+b_0,-D/3,-X/2+b_0\), respectively. Insufficient thickness
\(X-l<2b_0\) costs at most \(-Pl\) for maximal modulation \(R^l\).
Indeed with other modulation \(R^{l'}\), \(l'\le l\), replace the two
thickness exponents by \(X-l',X-l\), respectively. After subtracting
the high-box baseline the raw cost is \(-Pl-\beta l'\). The residual
subtracts \((X-l')/2-b_0\) from this, the position estimate gives
\(-X/2+b_0-\beta(l+l')\), and the projected one subtracts
\(2g+2b_0\) from the raw cost.

For \(24/5\le p<5\) put \(\omega=5-p,\ A_0=p-5/2\),
\(b=\min(D/6,1)\), \(\lambda=p-9/2\). On the strict side the required
saving \(C\) is strictly less than \(U_*=\frac{A_0D-2(A_0-2\omega)b}{5}.\)
For \(D\le6\) this is \(D/3\), and for \(D\ge6\) its slope is
\(A_0/5\ge\lambda\). In a box of index \(X\) (take \(X=D\) on low
boxes), put \(e=C-\lambda(D-X)\), \(l=(-f)_+\) on low boxes, and
\(l\) the larger modulation exponent otherwise. The raw estimate
saves \(A_0l\). For \(B'=e-A_0l>0\) the allowed position precision
is \(q=X/2-e-\omega l\). In fact \(X-l-2q=2B'+4l\) and \(2\omega[B'-2(D-X)]=2A_0q-A_0D+5C .\)
Thus for \(q\le b\), the projected saving needed beyond the base
mass \(R^{-2D}\) is strictly below
\(2b-(A_0/\omega)(b-q)\le2q\). At \(q<4b/5\) it is below \(q-b\),
so marking excess unprojected mass suffices. Otherwise take the last
mesh point \(u\le\min(q,b)\). When \(q\ge b\), use \(C<2b\) for
\(D\le6\), and the global position for \(D\ge6\).
In both boxes the raw, residual, position and projected exponents
relative to their own baselines are bounded, respectively, by
\[
 -A_0l,\qquad -X/2+u,\qquad -X/2+u+\omega l,\qquad -A_0l-B'.
\]
For the residual use the same threshold and \(a\ge f\) in low boxes,
or \(l'\le l\) in high ones. For the assigned part take \(e=1+\beta\).
The loss \(-\beta(A_1-A_2)\) then cancels the thickness difference
in the circle bound. The position estimate uses one volume power
per input, and the projected estimate uses only the thin input.
If \(v>u\), the unprojected position estimate on the entire divergence
gives \(-D/2+3u-\omega f+\beta(a-f)-pv\le-D/2+u+\omega l\).
Without a position the raw estimate already saves \(5v/2\) in addition
to \(A_0l\), as \(f\le v\). Thus no projection is necessary there.
When \(D\ge6\), \(q<1\) implies \(X-l<6\) by
\(q=\omega(X-l)+\lambda D-C\) and \(6\omega+\lambda D-C>1\).
The latter follows at \(D=6\) from \(C<2\), and the left side increases.
Thus the projected saving is still less than two. If \(X<D/2\)
use the unprojected marking described above with \(u=\min(q,4b/5)\).
The bounds give the required saving for all \(u\le q\).

For \(17/3\le p<7\) take \(L_*=(10-P)/13\), \(q=(9D-2)/13\)
and \(u=2(6-D)(1-\beta)/13\). Relative to the same base before the
factor \(T^{-p(s_1-1/2)}\), the target saving is
\(C_*=(D-2)/2+u\). We give the covering parameters here since the
position scale can exceed \(D/3\). In the three ranges considered
next, use respectively
\[
 \begin{array}{c|ccc}
 & b & c & l_0\\ \hline
 D\le2,\ p\le6 &2(q+\beta(D-q))/7 &\min(1,8/25+D/2)&\max(2q,2b)\\
 D\le2,\ p>6 &q/2+(2-D)/16 &4/5\ (D\le5/8),\ 1\ (D>5/8)&q/2\\
 2\le D\le6 &1-u &1&2q .
 \end{array}
\]
Here \(M_b\) sets the fine position scale, the common spatial cutoff
has inverse width \(\max(W,K,M_c)\), and the shortest length for
a local affine region is \(R^{-1-l_0}\). In the first and third rows
use angular exponent \(\alpha=b-\epsilon\) and total mass saving
\(H=2\alpha\). In the second use just the normal strip with
\(\alpha=q/2-\epsilon,\ H=\alpha\), weighting a chord by its length.
These choices have \(b\le c,\ 2D-c>\max(b,l_0)\) in the effective
ranges (for the first row use the raw estimate up to \(D=3/10\)).
Thus cell widths divided by \(d\) fit the angular comparison.
For high curvature \(g\) stop once \((p-9/2)g\ge C_*\).
To improve the original local mass by \(R^{-e}\) take
\(e=H-3\epsilon\) in low boxes and
\(e=(C_*-(p-9/2)g-3\epsilon)_+\) in high boxes where needed.
Mark concentrations above \(R^{1-\gamma}L\), where \(\max(\alpha+e,2\alpha+e+2g-l_0)<\gamma<b+H .\)
For the low boxes this uses \(l_0\ge b\) in the two-strip rows,
and \(l_0=q/2\) in the single-strip row. For high boxes use
\(e+2g\le2q\) in the two-strip rows, or \(e+2g\le q/3\) in the
single-strip row. Indeed the maximum is at one of the two endpoints
of the allowed \(g\) interval. The affine cost after division by
\(K\) is \(O(R^{\gamma-b-H})\). For the remaining mass use the
same curvature construction with threshold \(R^{-2X-e}\).
For distances \(\ge R^{-1-l_0}\) its gradient divided by \(T\)
costs \(O(R^{e-\gamma})\) per distance scale. Below this length
Cauchy--Schwarz with the curvature bound \(W^2\) gives
\(O(R^{(e-\gamma+2g-l_0)/2})\), proving the required angular accuracy.
Only one preliminary translation and one final translation are needed.

For a position at \(b\), put \(c_p=\min(2,p/3)\),
\(\mu_p=5c_p/2-P\), \(e_1=(P-3)_+\). The two volume powers
\(c_p,2-c_p\) give, before the second strip, \(-D/2+2b+(p-5)f-\mu_p(a-f)-(p-1)v .\)
Use \(\Delta=e_1a_+\) and \(e_1\) of the available thin squared mass.
The additional saving is at least
\(b-2\Delta-(1-e_1)(a-f)-2v\) by the angular calculation above.
If \(2\Delta>b\), the first bound alone gives \(-D/2+b\)
since \(\mu_p\ge1+e_1\) and \(a>b\). Otherwise the same result
follows by \(a_+\le(a-f)+v\), \(f\le v\). The residual is bounded by
\(-D/2+b+(P-3)a-\Delta+Pf-pv\le-D/2+b\).
For \(v>b\) use the whole divergence with the original position
mass. The two short-arc factors give
\((3-p)b-D/2+(p-5)f-\mu_p(a-f)-(f-D)_+\);
maximizing over \(f\le1\) gives at most \(-C_*\) in all three rows.
For \(A_2<2b\) in the first two rows the raw upper bound is
\(\beta+P(2b-D)\). For high boxes the raw gain
\((p-9/2)g+Pl+\beta l'\) suffices if \(X-l<2b\), and otherwise
the preceding residual and position bounds with \(v=0\) gain
at least \((D-2b)/2\) including the high-box baseline.
It remains to bound the diffuse part.
The two-strip calculation on \(2/9\le D\le2\),
\(p\le6\), uses \(b=2(q+\beta(D-q))/7\).
Indeed the short-chord loss is at most
\(\max_{v\ge0}\min((1/2-\beta)v,b-(3/2+\beta)v)\le b/4\),
giving \(\beta-7b/4=-C_*\).
For \(6<p<7\) on \(1/2\le D\le2\) use one strip with \(H=q/2\).
Its bound \(\beta a_+-(a_+-D)_+/2-H\) suffices up to \(D=5/8\).
Above this point combine it with
\((\beta-2)a_++2-D\) for \(D<1,\ D+a>1\),
or \((\beta-1)a_++(2-D)/2\) for \(D\ge1\),
with position weights \(\beta/2,\beta\), respectively.
Use \(C_*+\beta(2-D)/2=(1-\beta)H\).
The smaller \(D\) require only the raw bound.

To obtain these single-strip bounds directly, the weight on a
chord pays one power of its length, leaving \(R^v\) after
differentiation. The unused \(P(y_2-D)-(P-1)v\le0\) gives the bound
with \(a_+=(w+y_1-D)_+\) here. The position estimates are \(E_1\)
and \((E_0+E_1-\nu+2v)/2\) above with the current \(P\).
If \(w+y_1\le q/2\) or \(y_2\le q/2\), the raw bound gives
\(\max(-2(D-q/2),\beta-P(D-q/2))\).
For the two-strip rows the assigned estimate with one volume power
is bounded by
\(-2b+2\Delta+\beta a_++P f-(p-2)v\);
one can also use the weaker short-chord bound above. In the first
row take \(\Delta=0\), and in the last take \(\Delta=e_1a_+\).

For \(2\le D\le6\) put \(b=1-u\),
\(k_0=(1-\beta)(3+\beta)/6,\ \theta_0=k_0+\beta-1/2\),
\(A_1=(a_+-v)_+\). The global position and strip estimates on the same pairing are
\[
 -(D-2)/2-k_0A_1-(2-2\theta_0)v,\qquad
 \max\{-C_*,-2b+(\beta+2e_1)A_1+(1/2+2e_1)v\}.
\]
For the first bound on \(D+f\ge2\), repeat the position estimate
at width index one with \(\Delta=\theta_0a_+\). Compared to
\(-(D-2)/2\) the residual is bounded by
\((P-3)a-\theta_0a_++Pf-pv\). The assigned terms are bounded by
\((p-5)f-(p-3)v+(1-e_1-\mu_p)(a-f)+2\theta_0a_+\).
Use \(P-3-\theta_0=-k_0,\ k_0+2\theta_0\le\mu_p-1+e_1\).
For \(D+f<2\) average the raw and position estimates using the
transverse witness bound. This gives
\(-3(D-2)/4+(\beta-\mu_p)a/2+(P+p-6+\mu_p)f/2-(p-2)v\).
Here \(f<0,\ a\ge f,\ 2k_0\le\mu_p-\beta\).
The second bound follows by \(a_+\le A_1+v,\ f\le v\).
If the first exceeds \(-C_*\), then
\(k_0A_1+(2-2\theta_0)v<u\), and the second suffices by
\[
 \frac{2b-C_*}{u}=\frac{1+12\beta}{4(1-\beta)}
 \ge\max\left\{\frac{\beta+2e_1}{k_0},
                 \frac{1/2+2e_1}{2-2\theta_0}\right\}.
\]
At \(D=6\) use the first bound directly, as for \(D>6\), where
\(C_*\le(D-2)/2\). The two lines meet at \(p=7\).
On the strict branches this calculation supplies a uniform gain in the
power of \(T\) on each fixed growth interval. To reduce the initial
exponent \(m_1\) to \(j<m_1\), take \(t>m_1\), \(\ell>t\) and
\(\delta=\varrho^{(\ell-j)/(\ell-t)}\).
On \(\delta\lesssim d\lesssim8\varrho\) the range of \(2D\)
is contained in \([j-o(1),t+o(1)]\).
The inner cutoff decays as \(\exp(-c\delta^{-t}+C\delta^{-m_1})\).
Removing the weight at \(d\asymp\varrho\) costs
\(\exp(C\varrho^{-j})\) relative to the norm outside \(2\varrho\).
Doubling and summing the logarithms gives exponent \(j\). Finitely
many overlapping intervals suffice down to the range of the raw estimate,
where the outer radius can be fixed. Fatou's lemma yields~\eqref{eq:geometry-finite}.

\smallskip\noindent\pdfbookmark[3]{The critical segment}{guide09}%
\emph{The critical segment.}
Take \(s=3/p,\ 24/5\le p<29/6\). Scale summability now replaces
a power gain. With \(B_h=|a-a_h|+h|\nabla a_h|\) as above, \(h^{-3/p}\|B_h\|_p=o(1)\) by absolute
continuity of the critical seminorm. Give each \(h\)-cube measure \(h^3\)
and denote its root mean square by brackets. With \(q=2p/(p-2)\)
apply~\eqref{eq:geo-tilt} to the \(q\)-th powers of the cell norms of
the weighted solution and scaled gradient \(f\), normalized by
\(\|[f]\|_{\ell^q}=1\). Take tilt radius \(c/h\) with \(c\) below the
gap at the sphere cutoff. For integer tilt deficit \(j\), exceptional
fractions \(c(1+j)^{-2}\) cost a factor \(C(1+j)^{11}\) in volume times
coefficient mass. Simultaneously the corresponding solution norm costs
\(O(e^{-j/(4q)})\) by Chebyshev and the midpoint estimate. On this set
\(\|[B_h]\|_{\ell^{p/2}}\le(|E|\int_E B_h^p)^{1/p}\).
Thus testing on a low input costs at most
\[
 C h^{-3/p}M^{1/2}\sum_{j\ge0}
       (1+j)^{11/p}e^{-j/(4q)}h^{3/p}\|B_h\|_p
\]
per unit positive test norm. A low input has cell norm
\(O(h^{-3/p}M^{1/2})\) per unit positive norm by the geometric
modulation sum, since \(5/(2p)>1/2\). For the
high-frequency component \(v_H\), test the actual conjugated operator
against \(v_H\). Above a sufficiently large fixed semiclassical
frequency, uniform ellipticity controls \(\|(v_H,h\nabla v_H)\|_2^2\).
The coefficient commutator with the smooth low cutoff has kernel
\((a(X)-a(Y))h^{-3}\psi((X-Y)/h)\) with \(\psi\) rapidly decreasing,
so its \(L^2\) norm on \(f\) is at most
\(C\|B_h\|_p\|[f]\|_{\ell^q}\). Indeed subtract \(a_h\)
at both ends, telescope means over neighboring cubes, then sum
the polynomial losses against the kernel decay. The high estimate
therefore controls the high energy by this quantity plus the source.
Its cell norm costs at most \(h^{-3/p}\) times its energy. Absorb
this term first and then use the low bound above after division by
\(M\). This proves continuation for fixed convexity.

For the initial strip growth one can take \(m_1=24\). Indeed
\(m_1\omega>2(p-3)\), where \(\omega=5-p\). Put
\(H=1+m_1/2\), take \(m_-<m_1\) sufficiently close and write
\(b_*=m_-/(p-5/2)\). Then
\[
 b_*>4,\qquad (6-p)b_*>5,\qquad
 \omega b_*>1,\qquad (p-3)H<m_- .
\]
At thickness exponent \(b\le b_*\) use the unprojected cost
\((p-5/2)b-m_-\), switching slightly before equality.
For \(b_*\le b\le a\le H\) the transverse and short-chord exponents
are bounded by \(5-(6-p)b+(p/2-4)(a-b)\) and \(3-p-\omega b\).
For nearly diametral chords place the angular threshold at \(R^{-a/2+q}\).
The residual and selected exponents are at most
\((p-3)b+(p/2-3)(a-b)+q-m_-\) and \(2-q-\omega b\).
For the latter, the two restricted square masses with relative
thickness \(D'=R^{a-b}\) contribute
\(\min(1,B')^\theta\min(1,B'D')^\theta\le B'(D')^{1-\theta}\),
where \(\theta=(p-3)/2\) and \(B'\) is the first mass bound.
This cancels its inverse in the projected position estimate.
Choose \(\max(0,2-\omega b)<q<\min(1,m_--(p-3)b)\).
The interval is nonempty by the four inequalities above, checking
the difference of the affine bounds at \(H\).
Here are details of the selected estimate. Use the preceding
strip construction with no conformal change, \(\tau=R^{-1}\),
and assign the tangent \(t_i\) before varying the strip normal.
For \(\sigma=\max(\tau,|t_i\times t|)\) the two squared masses
are bounded by \(B'=R^{-q}/\sigma\) and \(B'D'\), by counting
the thin arcs within the assigned strip.
At fixed direction \(\theta\) of a nearly diametral frequency
the projection tests require \(|n\cdot\theta|\lesssim R^{-1+\epsilon}\),
\(|n\cdot t_i|\lesssim\sigma\). For small \(\sigma\) the two
directions are separated since the chord is nearly normal to
the tangent. The area is \(O(\sigma R^{-1+\epsilon})\), also
for large \(\sigma\) by the first strip alone. One may fix the
other slopes first, since the perturbation of \(n\) on each
fixed affine region has small first derivative in \(n\).
Integrating the multiplier squares against \(B'\) and using
Plancherel gives \(O(R^{-q-1+\epsilon})\) times the squared norm.
Interpolation with the bounded enlarged projections and the
position cost \(R^3\) give the claimed \(2-q\), up to arbitrarily
small losses. Summing the exceptional fractions before choosing
the common normal gives the same strip interpolation and spectral
sum as in~\eqref{eq:geo-initial}.

For the localized extensions set
\[
 b_T=T^3\sum_i\int_0^1 (T/u)^3
       \int_{|h|\le C_0 u/T}\|a_i(\cdot+h)-a_i\|_p^p\,dh\,du .
\]
Summing the geometric series at each \(h,u\) gives
\(\sum_j\sup_{T\asymp2^j}b_T<\infty\), precisely because the
difference kernel has power six. Write
\(a(d)=\delta^{\ell-t}d^{-\ell}\), \(K=N+a(d),\ k=\sqrt K\),
\(U_0=N\log d-a(d)/\ell\). Along a single sequence \(\delta=2^{-n}\)
we have \((1+\log T)b_T\lesssim k^\alpha\) whenever \(a(d)\ge1\),
for any fixed small \(\alpha>0\).
Indeed for \(d=2^{-j}\), the integer parts of
\(\log_2 a(d)\) and \(\log_2 T\) determine \(j,n\) up to bounded
multiplicity. Hence summing \(a(d)^{-\alpha/2}b_T\) over these pairs
is finite, so the inner sum times \(n\) tends to zero on a subsequence.

We detail the localization at this order, since a loss of a power
of \(T\), or even of \(\log T\), would invalidate the conclusion.
Put \(M=K+1+\log(1/d)\), \(Y=\sqrt{\mathcal K}\).
Use the density in the formula for \(b_T\) before integration
in the physical variable as the material measure. Jensen's inequality
bounds the \(p\)-th powers of all the preceding envelopes and
primitives by this density times \(CT^{-3}\), including the
integration over the segment parameter. Fix
\(0<\alpha\ll\kappa\ll29/6-p\), \(0<\gamma\ll\kappa\),
\(B=10^5/\gamma,\ M_0=100B\), and a large fixed \(\Gamma\).
Take \(t>24,\ \ell>4(t+1)\). Write \(R_f=\min(1,dK^{M_0})\).
Check dyadic lengths \(l\) from \(1/T\) to
\(\min(k^{-1},dK^{M_0-5})\). Mark enlarged cubes of mass
\(>\max(K^{-1+\kappa},(Tl)^{-2+2\kappa})\).
At each length use the preceding ancestor cover with exponent
\(2-\sigma,\ 0<\sigma\ll\kappa/M_0\). For each ancestor use the
potential
\[
 -\int_s^{C}\Lambda(v)\,\frac{dv}{v},\qquad
 s^2=L_Q^2+|X-X_Q|^2,\qquad
 \Lambda(l)=\Gamma^2(L_Q/l)^{2-\sigma}.
\]
The logarithmic derivative of \(\Lambda\) in logarithmic radius is
\(\sigma\) up to \(R_f\), decreasing smoothly to
\(\sigma/(1+\log(1/d))\) above \(2R_f\). The Hessian has the previous
form with scalar factor \(\Lambda(s)/s^2\) and exponent two minus
this derivative. With \(n_l\) marks, the sums of these factors and
of their products with \(s\) are bounded by
\(C l^{-2}\log(2n_l)\) and \(C l^{-1}n_l^{1/(2-\sigma)}\),
respectively, by splitting at distance \(l n_l^{1/(2-\sigma)}\).
Both sums over \(l\) are \(o(T^2),o(T)\), since
\(n_l\lesssim b_T\min(K,T^2 l^2)^{1-\kappa}\) and the first
nonempty \(Tl\) tends to infinity. Also
\[
 (1+\log T)\sum_Q\Lambda(C)
 \lesssim (1+\log T)b_T K^{1-\kappa+O(M_0\sigma)}
 \lesssim K^{1-\kappa/2}
\]
on active annuli. Where \(a(d)<1\), take no such terms, since \(N\)
is fixed and \(b_T\) is small on reducing the outer radius.
Testing at \(l\asymp c\Gamma/W\), capped at the largest length,
now bounds the mass on each such cube by \(C Y^{-2+2\kappa}\).
Indeed a covering ancestor would give curvature
\(\gtrsim\Gamma^2/l^2\) there. If the cap binds, apply the bound on
subcubes separately, using windows of width \(Y/S\) for
\(S/T\ge K^{-20}\). These fit the maximum length in the low
curvature region since \(S\ge U\ge K\). In the other region use
\(S=T,\ Y\lesssim k\).
Set \(K_\circ=(1+\log(1/\delta))^{1+\rho_0}\) with small \(\rho_0>0\).
For \(K\lesssim K_\circ\) we get \(b_T\lesssim k^{-2+\epsilon}\)
by choosing \(2\rho_0+\alpha<\epsilon\), using \(b_T\to0\) for bounded
\(K\). Now measure powers in \(k\), with \(D=1,\ b=1/6\), and
\(c=\lambda+(1/3-\lambda)/10\), \(\lambda=p-9/2\).
The two margins are \(5-p-b=29/6-p>0\) and
\(2b-c=9(29/6-p)/10>0\).
The projected mass is at most \(k^{-2-2b+O(\epsilon)}\),
below the concentration threshold \(k^{-3/2-c-b-O(\epsilon)}\).
Only the diffuse correction is needed. The low-box remainder has
exponent \(\lambda-1/2+b<0\). On high boxes \(X\ge1/2\) the bound
is \(\lambda X-X/2+b+2X-2+O(\epsilon)<0\), using the raw mass
for \(X<1/2\).

Here the powers refer to \(Y=k^X\) on high boxes and \(X=1\)
on low boxes. To make the counts independent of the ambient scale,
first locate cubes of side \(k^{42}/T\) and mass \(>k^{-3}\).
There are \(O(k^3 b_T)\) such cubes. Elsewhere the raw bound costs
at most \(k^{2+\lambda-3}\). The windows above have width at most
\(Ck^{41}/T\), so position and relative tests use only polynomially
many cells per located cube. Moreover a nonempty list implies
\(M\lesssim K^2\) by the subsequence bound, with the usual omission
for \(a<1\). Thus the volume and angular estimates use only small
powers of \(k\). For the slow region the mass stated above follows
by the two-strip gain \(k^{-2b}\). For the faster region and
\(X\ge1/8\) apply the \(p<5\) calculation with target \(e=cX\),
equivalently \(C=cX+\lambda(1-X)<1/3\). The two curvature
budgets beyond the original marks are bounded by the sums of
\(T k^{-u} L\) on the length cover and of the number of remaining
marks at each scale, up to \(k^{O(M_0\sigma)}\).
The first is \(o(K)\) by the length estimate, the second is bounded
by \(C b_T k^{2+c-2b+O(\epsilon)}\) in the diffuse case at \(b\).
At earlier widths use \(U_u<2u\) as above. These budgets still have
a power saving after multiplication by \(1+\log T\), by taking
\(\alpha,\sigma\) last. The affine cutoffs themselves cost no long
logarithm. In the slow region the diffuse budget is less than
\(K\) by the same argument.

For \(Y<k^{1/8}\) in the fast region use \(Y\) itself as base.
Mark enlarged \(Y/T\)-cubes of mass \(>Y^{-2-c}\), cover with
minimum total length, and use slopes \(TY^{-1/64}\).
Here \(T\sum L\lesssim b_T Y^{3+c}\), within the preceding
budget even after the logarithm. No relative selection is needed.
With largest modulation \(Y^l\), the raw and position bounds on
the cover give the minimum of \(\lambda-A_0 l+2\kappa,\quad -\omega+3/64+\omega l\)
up to arbitrarily small powers of \(Y\). The second uses both
volume powers and the tilt estimate directly. At their intersection
the exponent is at most
\(\lambda-A_0(1-6/64)/5+O(\kappa)<0\).
Off the cover one gains \(c-\lambda\). Take exceptional fractions
summable in \(\log Y\). Since \(W/T=o(1)\), the resulting geometric
tails tend to zero.
For \(K\gtrsim K_\circ\) the position calculation with \(e=cX\)
leaves the gain \((c-\lambda)X\). Localize about \(d\) using
\(U_d=U_0(d)+Nu+a(d)(1-e^{-(\ell+1)u})/(\ell+1)\),
\(u=\log(r/d)\). Near zero \(U_d-U_0(r)\le-a(d)u^2/4\),
so the loss on the cutoff is exponentially small in \(K_\circ\)
even after polynomial losses in \(T\). Take a single weight on
the slower region. Here are details ensuring compatibility there.
In the radial term add \(U_0(|z+d\xi_d|)-U_0(r)\) with a cutoff
equal to one on \([4d/5,5d/2]\) and supported on \([d/2,4d]\),
for active dyadic \(d\) with \(K_d\ge2N\), using independent small
translations. Choose the projected corrections in order of increasing
\(d\), including corrections from \(e\le2^{-8}d\) in the preliminary
comparison. Keep each correction fully on through \(2^{10}e\),
smooth its radius up to \(R_f(e)\) by adding the square of a
radius in \(s^2\), then turn it off by \(2^{13}e\).
Use a smooth interpolation in log radius, whose derivatives in
\(\log r\) cost powers of \(\log K_e\). On the inward side reverse
this procedure as \(\log K(r)/\log K_e\) increases from \(7/5\)
to \(8/5\). There \(K_e\le K^{3/4}\), and its value is
\(o(K k^{-2b})\). At full strength the omitted gradients sum
geometrically from \(O(Tk^{-b})\). Thus on the selected relative
cells the omitted variations satisfy the preliminary comparison,
and the earlier corrections are independent of the current
translation. All radial derivatives through order four have the
same value budget up to logarithms of \(K_e\). For the gradient
use \(|\nabla F_Q|^2\le\Lambda(s)^2/s^2\), then Cauchy--Schwarz,
charging the reciprocal logarithmic derivative to the long logarithm
already included. This gives
\(|\Phi_m|^2\le(Cc_0+o(1))K\mu\), where \(\mu\) is the sum of
\(c_0 K\) and the scalar curvatures times their logarithmic
derivatives. The same argument bounds the mixed derivatives
arising from the radial cutoffs, taken with
\(|\chi'|\lesssim\sqrt\chi\) in log radius.

\smallskip\noindent\pdfbookmark[3]{Very small center frequencies}{guide10}%
\emph{Very small center frequencies.}
Write \(H\) for the analogous upper bound without
the logarithmic derivatives, including the curvature compensating
the signed cutoffs. Use \(W\ge\sqrt H,\ U=kW\) in low boxes.
To keep the boxes away from distant transitions, include in \(W\)
also \(\Gamma\) times the largest reciprocal distance to the
ancestor and locator centers regularized at \(R_f(e)\) and
\(\min(1,eK_e^{16B})\), respectively. In these denominators
also take the maximum with
\(\min(1,rM^{4B})\) and \(r^2\delta^{-(\ell-t)/(2\ell)}\).
For \(K_e>L_*^{50}\), \(L_*=1+\log(1/\delta)\), include
\(\exp(-2L_*\vartheta(\log K/\log K_e))\) with a smooth step
from zero to one between \(1/3\) and \(2/3\).
Only \(O(M^{101})\) centers can affect this maximum above one.
Indeed then \(L_*\lesssim M\) and
\(K_e\lesssim\max(L_*^{50},K^3)\). Use a square partition
\(\chi_i\) with inverse widths \(b_m=W/\Gamma,\ b_z=b_m+K^{1/10}/d\).
The distance cutoffs and the scalar curvature sums are comparable
on these boxes by the derivative bounds above.

Call a box wide if \(U/T\le M^{-B}\). Outside a fixed enlargement
of this range \(H\asymp\mu\asymp W^2\), since the distant part
is bounded by the total charge divided by the squared cutoff radius.
Here~\eqref{eq:geo-window} applies. In the wide range add to
\(H,\mu\) the quantity \(K^{-10}\sum_Q(|X-X_Q|^2+R_f^2)^{-1}\)
in both slots for the \(O(K)\) neighboring transition centers.
Its integral against \(|v|^2\) is \(O(K^{-9})\|\partial_m v\|^2\)
by the three-dimensional Hardy inequality in \(m\).
Then \(d^2 H\lesssim K^{-8}\) and \(H\lesssim K^\theta\mu\)
for some \(\theta<1\), by the long logarithm budget on each
nonempty layer. Write \(D=(1,\nabla/T)\), use the dual of
\(\|Dv\|_2\) as negative norm and put \(P=(P_-)_\Phi,\ L=(P_+)_\Phi\).
On the wide part of a whole annulus one has
\[
 \begin{aligned}
 \mathcal F(v)&=T\|\sqrt\mu Dv\|_2+(T/k)\|D\partial_m v\|_2\\
 &\lesssim\|Pv\|_{-1,T}
 +\|K^{\theta/2}\sqrt H\,Lv/T\|_{-1,T}
 +(Tk)^{-1}\|\partial_m Lv\|_{-1,T}.
 \end{aligned}
\]
Indeed, for \(C=\Phi_{mm},\ E=\Phi_z/|\Phi_z|\), use the lower
bound \(\mu_0\) before the Hardy addition. The trace on any
two-plane gives, by resolving along \(E\),
\(C[\xi]\ge(\mu_0-C[E])|\xi|^2+ (E\cdot\xi)((2CE-\mu_0 E)\cdot\xi)\).
In the difference commutator test \(Lv\) against
\((\mu_0-C[E])v\) and \((2CE-\mu_0 E)\cdot\partial_zv/(4|\Phi_z|)\).
Taking real parts transfers the first square to \(|\Phi_zv|^2\)
and pays the second product by the skew sum. Differentiated
multipliers cost \(O(K^\epsilon H/d)\) before division by
\(|\Phi_z|\), hence \(O(K^{\theta+\epsilon-1})\mathcal F^2\).
The remaining center terms cost \(O(d^2H/K)\), the radial and
mixed terms are absorbed as in the difference estimate above.
Testing also against \(\mu v\) restores the gradient after the
Hardy bound. This proves the strong estimate with \(L^2\) on
the right and just \(\partial_m v\) in the second term on the left.
Apply it below \(CT\) and use ellipticity of the sum above \(CT\)
on \(\sqrt\mu v,\partial_m v\). The cutoff commutators are small
by the kernel first moment \(O(1/T)\), since the logarithmic
derivatives cost \(O(K^{\theta+\epsilon}/d)\). Kernels can be
truncated at \(K^\epsilon/T\) with arbitrary power accuracy in
\(K\), choosing \(\epsilon<1-\theta\). This proves the display.

Set \(R_i=U\min(M^{200},(T/U)^\gamma)\) on low boxes and
\(R_i=T\) otherwise. Let \(\Theta_i\) be a smooth center low pass
at \(R_i\) on wide boxes and zero elsewhere. Apply the display
to \(w=\sum_i\chi_i\Theta_i\chi_i v\), and the window estimates
to \(\pi_S(\chi_i v)\), keeping \(S\gtrsim R_i\) on wide boxes
and all bands elsewhere. Indeed on a wide box the difference
commutator alone gives
\((T/k)\|\partial_m v\|\lesssim\|Pv\|+TW\|Dv\|\).
For \(S\gtrsim R_i\) the last term is absorbed by using the
real sum identity and \(U/S\ll1\).
Take the square sum of \(\mathcal F(w)\) and
\[
 q_S c_S\|\pi_S(\chi_i v)\|_{+,S},\quad
 q_T T^2Y^{-1/2}\|D\pi_H(\chi_i v)\|,\qquad
 q_S=\min(1,\sqrt{R_i/S}).
\]
The output factors in the window estimate are now \(q_S,q_SS/T\).
Here \(\pi_H\) collects frequencies above a large multiple of
\(T\). The artificial distances cost at most \(M^{53}\) in
\(TW\|Dw\|\) by Hardy in \(m\) and the count above.
Thus omitted bands cost at most \(M^{253}\) in \(c_S\|D\cdot\|\).
For either operator expand the commutator with
\(\chi_i\Theta_i\chi_i\) by the product rule. In the two spatial
terms on \(w\), write \(\Theta_i=1-(1-\Theta_i)\).
The identities sum to a derivative of \(\sum_{\rm wide}\chi_i^2\),
supported where \(\mu\asymp W^2\). On the remaining terms use
\(\|(1-\Theta_i)(a f)\|\lesssim R_i^{-1}\|a\|_\infty(\|\partial_m f\|+b_m\|f\|)\)
for smooth cutoff coefficients. If a further derivative is
needed apply this only when it lands on \(a\).
The costs are \(O(K^{-2/5}+(1+M^{53})U/R_i)\) by
\(b_z k/T\lesssim K^{-2/5}\) on wide boxes. The middle commutator
has the same bound by its kernel first moment.
On \(v-w\) the high center cutoff gives the same \(R_i^{-1}\)
directly. Leakage from separated bands costs
\(O_L((b_m/\max(S,J))^L)\) by integration by parts, and is
summable even with \(M^{253}\) when a retained and an omitted
band are separated. At the interface keep a fixed overlap and
use \(\partial_m w\) to control the transition band, projecting
once more when the derivative hits the cutoff.

Finally put \(e_l=\min(S,J)/T,\ e_j=\max(S,J)/T\),
\(\eta_*=\gamma/(2(1-\gamma))\).
The ratio of output and input weights after center integration
by parts costs at most \(Y(e_j/e_l)^{1/2}e_l^{-\eta_*}\), by
the definition of \(q_S\) and \(S,J\ge U\).
For \(e_l<K^{-20}\), center Bernstein gives the summable bound
\(C k b_T^{1/p} e_l^{3/p-1/2-\eta_*}\), allowing also
\(M^{253}\) on omitted bands since \(e_l\lesssim M^{200-B}\)
there. Otherwise the single-factor calculation above applies
with the small extra loss \(e_l^{-\eta_*}\le k^{40\eta_*}\)
in low boxes, absent on high boxes. With two factors or one
elliptic input the circle estimate gives respectively, for
\(\nu=5/(2p)\),
\[
 Y^{(-4+4\kappa)/p}e_l^{\nu-1/2-\eta_*}e_j^{\nu-1/2},
 \qquad Y^{(-2+2\kappa)/p}e_l^{\nu-1/2-\eta_*}.
\]
Both sum geometrically. For the high output use the actual
elliptic equation as in the one-variable proof. A derivative on a
spatial cutoff gains \(b_z/T\), enough to use Bernstein throughout
since \(Yb_z/T\lesssim1\). Projection of the rough output onto
\(\Theta_i\) has the same very low frequency bound, with the
center derivative costing at most \(R_i\).
This closes the absorption.

Choose the slow cutoff on \(d_\circ\le r\le2d_\circ\) where
\(a(d_\circ)=K_\circ\). The small constants in the corrections
give \(|\Phi-U_0|\le2\eta K_\circ\) there and on the slower side.
On the fast annuli compare \(|u|\le h/16\) to the cutoff
\(h\le|u|\le2h\) for small fixed \(h\). The quadratic gap gives
a factor \(e^{-4\chi K}\) for some \(\chi>0\), taking the
corrections small after \(h\). Caccioppoli with the weight gives
the gradient bound by \(CT\) times the enlarged weighted norm.
The innermost cutoff costs
\(\exp(-c\delta^{-t}+C\delta^{-24})\), and
\(K_\circ\gg\log T\) absorbs the polynomial losses and annular count.
For the full norm \(M_\delta=1+\|e^{U_0}\mathcal G\|_2\)
on the truncated domain and the slow-region weighted norm \(Z_\delta\),
the cutoff estimates give, for \(\eta<\chi/20\),
\[
 Z_\delta\le C_N+C_N e^{-\chi K_\circ/2}M_\delta,\qquad
 M_\delta\le C_N+C_N e^{-\chi K_\circ}M_\delta+
                 C e^{2\eta K_\circ}Z_\delta .
\]
Substitution bounds \(Z_\delta\) uniformly. Every fixed positive
separation eventually belongs to the slow region, so Fatou again gives
\eqref{eq:geometry-finite}. For \(3<p<q=24/5\), apply
\(|\Delta_h a|^q\le(2\|a\|_\infty)^{q-p}|\Delta_h a|^p\)
with the same denominator \(|h|^6\). This gives the full critical
segment \(3<p<29/6\) and leaves the point \(B\) open.

\smallskip\noindent\pdfbookmark[3]{Leading terms and recovery of the coefficient}{guide11}%
\emph{From the kernel bound to comparison of vanishing orders.}
\begin{proof}[Proof of Proposition~\ref{prop:geometry-transfer}]

Let \(u=H_1g\). For \(z\in B_{r/4}(y)\), \(y\in B_2\), \(0<r<1/4\), choose \(\chi\) equal to one on \(B_{5r/4}(y)\), supported in \(B_{7r/4}(y)\), with \(|\nabla\chi|\lesssim r^{-1}\). Define
\[
 V(z)=\int a_1(X)\nabla\chi(X)\cdot
 \big[u(X)\nabla_X\mathcal G(X,z)-\mathcal G(X,z)\nabla u(X)\big]\,dX .
\]
Testing each first-variable equation against the cutoff difference
times the other solution shows independence of \(\chi\).
Difference quotients and interior energy estimates in \(z\) show
\(P_{2,z}\nabla_X\mathcal G=0\) on separated sets. Varying the interior
balls thus gives \(P_2V=0\) on \(D\). Green's identity gives \(V=H_1g=H_2g\)
on \(E\), hence \(V=H_2g\) throughout by continuation.
On \(A_r=B_{2r}(y)\setminus\overline B_r(y)\), \(Q_r=B_{r/4}(y)\), put
\(J=\|\mathcal G\|_{L^2(A_r\times Q_r)}\).
Caccioppoli for both first-variable factors on \(\operatorname{supp}\nabla\chi\)
and Cauchy--Schwarz give
\[
 \|V\|_{L^2(Q_r)}\lesssim r^{n/2-2}J\sup_{B_{2r}(y)}|u|,
 \qquad |H_2g(y)|\lesssim r^{-2-N}\sup_{B_{2r}(y)}|H_1g|,
\]
using local boundedness and \(J\lesssim r^{-N}\). By transposition,
vanishing to integer order \(k>N+2\) in either medium forces zero
value in the other. Only this implication on a ball \(B_1\Subset U\subset B_2\),
single-equation continuation and fractional regularity are needed below,
as used also in Section~\ref{sec:halfI}.

\smallskip\noindent\emph{Harmonic leading terms at almost every center.}
Write \(\langle\cdot\rangle_{r,y}\) for means on \(B_r(y)\).
Almost every \(y\) belongs to one of countably many sets where
\(\langle|a_i-a_i(y)|^2\rangle_{r,y}^{1/2}\le Mr^s\) for both \(i\)
and \(0<r<1\), by bounding the inner fractional integral by \(M^p\)
and using \(p>2\) (direct for \(p=\infty\)).
Fix such a set, irrational \(0<\alpha<s\), and translate a center to zero.
If a solution satisfies \(\sup_{B_r}|v|\le Kr^u,\ u\ge0,\ u+\alpha\notin\mathbb N\),
then for \(m=\lfloor u+\alpha\rfloor\) there are homogeneous harmonic
polynomials \(P_j\) of degree \(j\) with
\[
 \left\langle\left|v-\sum_{j=0}^mP_j\right|\right\rangle_{r,0}
 \lesssim K r^{u+\alpha}.
\]
Indeed \(-\Delta v=\operatorname{div}F\), \(F=(a-a(0))\nabla v/a(0)\),
and Caccioppoli gives \(\langle|F|\rangle_{R,0}\lesssim KR^{u+\alpha-1}\).
Modulo a harmonic function, convolve \(F\) on a fixed inner ball with
the gradient of the Newton kernel. A dyadic shell of radius \(R\)
gives harmonic Taylor terms with degree-\(j\) coefficients
\(O(KR^{u+\alpha-j})\). Inside \(3r\) these terms sum to \(O(Kr^{u+\alpha})\)
on \(B_r\), and the convolution has mean absolute value at most
\(Cr^{1-n}\int_{B_{3r}}|F|\lesssim Kr^{u+\alpha}\).
Outside, the remainder costs
\(CKr^{m+1}\sum_{R\ge3r}^{\rm dyadic}R^{u+\alpha-m-1}\lesssim Kr^{u+\alpha}\).
The lowest differing degree proves uniqueness.

On \(\mathcal V_j(y)=\{v:v(y+w)=O(|w|^j)\}\) put \(D_{j,y}v=P_j\)
using \(u=j\). If \(P_j=0\), local boundedness improves the order to
\(j+\alpha\). Iterate with \(u=j+\alpha,j+2\alpha,\ldots\) until
degree \(j+1\) appears, all lower degrees vanishing. Thus
\(\ker D_{j,y}=\mathcal V_{j+1}(y)\), with bounds at each fixed order
controlled by the original supremum on a larger ball. Interior H\"older
compactness upgrades mean convergence of \(r^{-j}v(y+r\,\cdot)\) to
\(D_{j,y}v\) to locally uniform convergence. Comparing at fixed \(r\)
then sending the uniform \(O(r^\alpha)\) mean error to zero gives continuity
under locally uniform convergence of translated solutions with uniform
\(\mathcal V_j\) bounds on this set of centers.

\smallskip\noindent\emph{Realizing and translating the leading terms.}
On a small ball about \(y\), scale to the unit ball and solve with boundary values from bases of homogeneous harmonic polynomials through degree \(2k\). For a basis element \(P\), the scaled solution \(v_\rho\) satisfies
\(\|\nabla(v_\rho-P)\|_2 \lesssim \|(a(y+\rho\,\cdot)-a(y))\nabla P\|_2\longrightarrow0\).
Thus convergence is locally uniform. Keep the constant, successively
subtract lower terms and normalize each degree matrix. The kernel
identity raises the order at each subtraction, and continuity makes
the matrices tend to the identity. Scale back.

For Runge approximation take \(f\in L^2(B)\), \(B\Subset D\) a ball,
annihilating all \(H_i g\) with smooth data. The zero-boundary solution of
\(P_i w=\mathbf1_B f\) has zero conormal derivative by duality.
Extending by zero and continuing outside \(\overline B\) gives
\(w|_B\in H^1_0(B)\), so the weak equation makes \(f\) annihilate every
solution near \(\overline B\). This gives \(L^2\) approximation, uniform
on smaller balls by interior estimates. Repeat the normalization on global
approximants to realize exact representatives. With the same finite list
of data the elimination varies continuously on a relative neighborhood
of the center.

Let \(c^i_{j,y}(v)\) extract the degree \(j\) term after successively
subtracting lower representatives. If \(v\in\mathcal V_b(y_0)\) leads
with \(P\) and \(y_t=y_0+tz_t\) stays in that neighborhood, \(z_t\to z\),
then
\begin{equation}\label{eq:leading-translate}
 t^{j-b}c^i_{j,y_t}(v)(w)\longrightarrow [P(z+w)]_{\deg_w=j},
 \qquad 0\le j\le b\le 2k.
\end{equation}
Indeed \(t^{-b}v(y_t+tw)\to P(z+w)\) and each degree-\(j\) representative
scaled by \(t^{-j}\) tends to its basis polynomial. Uniform leading-term
bounds on the rescaled ball give convergence at each elimination.

\smallskip\noindent\emph{Eliminating positive orders.}
Apply the vanishing implication after subtracting degrees below \(k\).
For linear functionals continuous in the center we obtain
\[
 H_2g(y)=\sum_{j<k} A_j(y)c^1_{j,y}(H_1g),\qquad
 H_1g(y)=\sum_{j<k} B_j(y)c^2_{j,y}(H_2g).
\]
Each coefficient evaluates the representative in the other medium,
so \(A_0=B_0=1\). If a pair differs on a ball, countable covering and
the two identities give a positive-measure subset with fixed positive
highest orders \(l,h\). At a density point \(y_0\) in it, approach along
\(y_t=y_0+t z_t\) in the subset with \(z_t\to z\) for arbitrary \(z\),
since the complement contains no ball of radius comparable to \(t\)
within \(O(t)\) of \(y_0\).

Represent \(A_l(y_0),B_h(y_0)\) by nonzero harmonic polynomials \(A,B\)
under the Fischer pairing \(Q(\partial)P(0)\). Realize any homogeneous
harmonic \(P\) of degree \(l+h\) by \(H_1g\) at \(y_0\).
By~\eqref{eq:leading-translate}, \(t^{-h}H_2g(y_t)\to A(\partial)P(z)\),
since orders \(j<l\) carry \(t^{l-j}\). A lower term would contradict
this limit in some direction, so \(H_2g\in\mathcal V_h(y_0)\) with
degree-\(h\) term \(A(\partial)P\). The reverse identity gives
\(B(\partial)A(\partial)P(0)=0\) for all such \(P\).
Adjointness to \(\Delta\) implies \(\sum_i\xi_i^2\) divides \(AB\).
It is irreducible by rank for \(n\ge3\), hence divides one factor,
contradicting orthogonality of harmonic polynomials to its multiples.
Thus \(H_1g=H_2g\) for all smooth data.

\smallskip\noindent\emph{Identifying the scalar coefficient.}
By Runge and interior energy estimates, every local \(P_1\)-solution solves
\(P_2\) as well. For the variational operators \(L_i:H^1_0(U)\to H^{-1}(U)\),
\(T=L_2L_1^{-1}\) therefore preserves supports, as does \(S=T^*\) by duality.
Set \(\beta=S\chi\) locally where a cutoff \(\chi=1\), well defined in
\(H^1_{\rm loc}\) by locality. For \(\phi\in C_c^\infty(U)\) and a standard
cutoff \(\eta_r\) from \(B_r(y)\) to \(B_{2r}(y)\),
\(S\phi-\phi(y)\beta=S(\eta_r(\phi-\phi(y)))\) on \(B_r(y)\).
The right side has gradient norm \(O_\phi(r^{n/2})\) by boundedness,
hence mean absolute value \(O_\phi(r)\) by Sobolev.
Thus \(S\phi=\beta\phi\) by differentiation and
\[
 \int_U(a_2-a_1\beta)\nabla v\cdot\nabla\phi
       =\int_U a_1\phi\nabla v\cdot\nabla\beta .
\]
Add the tests \(v=\phi=\psi\sin X_1,\psi\cos X_1\) and subtract \(v=\phi=\psi\).
Then \(\int_U(a_2-a_1\beta)\psi^2=0\), giving \(a_2=a_1\beta\) by polarization.
Taking \(v=X_j\) near \(\operatorname{supp}\phi\) gives \(a_1\partial_j\beta=0\).
The common exterior fixes \(\beta=1\).
\end{proof}

\subsection{The frequency estimates and the curved boundary}\label{sk:response}

For \(2<p<\infty\) take the common exterior extensions
\(h_j=\tfrac12\log\gamma_j\) of Lemma~\ref{lem:common-extension}. Write
\(a=1-2/p\), \(\sigma=1-d\le s\), \(f=h_1-h_2\), \(H=h_1+h_2\),
\(1/p'=1-1/p\). The three-dimensional proof, independent of the comparisons
for~\eqref{eq:linear} and~\eqref{eq:rootbranch}, iterates a gain on
amplitude levels of each band before passing to a fixed test.

\smallskip\noindent\pdfbookmark[3]{Compression and comparison in general dimensions}{guide12}%
\emph{Testing after compression.}
For the common projection \(\Pi\) of~\eqref{eq:box4-eight-rows}, write
\(D_\Pi Z=Z-\Pi Z\Pi\), \(\Delta_{12}\mathcal N=\mathcal N_1-\mathcal N_2\)
and \(\mathcal R_\varepsilon=\mathcal Q_\varepsilon-\Delta_{12}\mathcal N^{\rm lin}\).
By cyclicity and~\eqref{eq:box4-moving-compression}, for finite-rank \(Z\),
\[
 \operatorname{tr}(Z\mathcal R_\varepsilon)
 =\operatorname{tr}((D_\Pi Z)\mathcal Q_\varepsilon)
  -\operatorname{tr}((D_\Pi Z)\Delta_{12}\mathcal N^{\rm lin})
  +\operatorname{tr}\big(\Pi Z\Pi\,\Delta_{12}(\mathcal N-\mathcal N^{\rm lin})\big).
\]
Expand the last term by~\eqref{eq:box4-moving-expansion}. In the second
term, linearity of~\eqref{eq:box4-linear-source} gives
\begin{equation}\label{eq:response-polarization}
\mathcal{N}_1^{\mathrm{lin}}-\mathcal{N}_2^{\mathrm{lin}}
=(\mathcal{L}_f^-)^*\mathcal{T}_0^*\mathcal{L}_{h_1}^+
 +(\mathcal{L}_{h_2}^-)^*\mathcal{T}_0^*\mathcal{L}_f^+.
\end{equation}
Use the same smooth radius window for the quadratic term and its limiting
product. On a singular value band \(\|Z\|\le\lambda\),
\(D_\Pi Z=(I-\Pi)Z+\Pi Z(I-\Pi)=\sum_\nu s_\nu u_\nu v_\nu^*\)
has rank \(\le2\operatorname{rank}(I-\Pi)\) and norm \(\le2\lambda\).
For bounded \(W\), Cauchy--Schwarz gives, for \(0\le\theta\le1\),
\[
 |\operatorname{tr}((D_\Pi Z)A^*WB)|
 \le\|W\|
 \left(\sum_\nu s_\nu^{2\theta}\|Bu_\nu\|^2\right)^{1/2}
 \left(\sum_\nu s_\nu^{2-2\theta}\|Av_\nu\|^2\right)^{1/2}.
\]
Bound each sum by the squared Hilbert--Schmidt norm or rank times squared
operator norm, times the corresponding power of \(2\lambda\). This requires
no commutation of \(\Pi\) with angular cutoffs.

\smallskip\noindent\emph{A dimension-independent comparison.}
For a smooth real self-adjoint dyadic projection \(P_K\) and \(2<p\le4\),
take \(d=a^2/(2-a)\), \(\sigma=1-d<s\), \(z=2dt/a\), \(0\le t\le1\),
\(v_0=\sigma+(1+a)z\), \(T=K^\ell\). Suppose interpolation of incoming
Hilbert--Schmidt and operator bounds gives averaged trace error
\(K^{v_0+\epsilon}T^{-2d+\epsilon}\), and product comparison costs
\(K^{-1-d+z+\epsilon}T^{2d-az+\epsilon}\) for \(\ell>2\) and arbitrarily
small \(\epsilon>0\). Decay requires
\(\ell>\max(2,v_0/(2d))\) and \(2d(1-t)\ell<1+d-z\).
Since \(d\le1/6\) and \(v_0\ge1-d>4d\), test at \(\ell=v_0/(2d)\).
We obtain
\((2-a)[1+d-z-v_0(1-t)] =2a^2+(1-3a)(2+a)t+2a(1+a)t^2\).
This is positive for \(a\le1/3\) by coefficients. Otherwise \(3a-1\le a\)
and \((2+a)^2\le25/4<16a(1+a)\) give negative discriminant.
Thus even at \(t=1\) we may increase \(\ell\) slightly and take
\(\epsilon\) small locally in \(t\). At \(p=4\) this gives \(s>5/6\).

\smallskip\noindent\emph{Comparison of the thresholds for \(n\ge4\).}
For \(m=n-2\ge2\), \(x=1/p\), \(0<mx<1\), the second correction
in~\eqref{eq:geom} is below \(x/2\), so \(Q_n>1/2+(3m+2)x/4\).
The latter is at least one for \(p\le4\) and at least \(5/6\) for
\(4<p\le m+4\). In the latter range take \(5/6<s'<s\). H\"older
in the double integral gives \(W^{s,p}\subset W^{s',4}\) on bounded sets
since \(s-s'>0\). For \(p>n+2\) see Section~\ref{sk:geometry}.

In~\eqref{eq:linear} the first line is \(L_n\), the second exceeds \(Q_n\)
by \(1/125-2x/5\) plus the smaller correction. Both corrections increase
with \(m\) for \(mx<1\). At \(m=2\) the two differences are
\((1-44x+575x^2)/(125(1+6x))\) and \((3-27x+100x^2)/(125(3-2x))\),
positive by negative discriminants. If \(mx\ge1\) both lines exceed one.

By Section~\ref{sk:ranges},~\eqref{eq:rootbranch} means \(d=1-s<a/2\)
and \(F_m(d)=d((a/2-d)/m^2-x)+6(a/2-d)^2/(4m-3)>0\), with
\(F_m\) strictly decreasing on \([0,a/2]\). For \(p<4\),
\begin{align*}
 \frac{2F_2(3a^2/5)}{a^2}
 &=\frac35\left(-\frac{23a}{20}+\frac{57a^2}{50}\right)<0,\\
 \frac{2F_m(a^2/3)}{a^2}
 &\le\frac{2F_3(a^2/3)}{a^2}
 =\frac13\left(-\frac{2a}{9}+\frac{10a^2}{27}\right)<0\qquad(m\ge3).
\end{align*}
Thus the previous comparison suffices except possibly at \(m=2,\ a<1/3\),
where the incoming estimate with exponent \(\min(2a,(1+4a)/6)\)
would need to yield the same decay at \(d=3a^2/5\). Indeed then
\(1+d-z-v_0(1-t)=2d+(1-12a/5-9a^2/5)t+(6a/5)(1+a)t^2>0\)
by nonnegative coefficients.

For \(p\ge4\) assume a further response estimate at
\(D_*=17/64-x/64-4x^2/5\). To compare with~\eqref{eq:geom} let
\(q_0=80m(m+2)\), \(b_*=25m+24\), \(x_0=b_*/q_0\).
For \(0<x\le x_0\le1/8\), \(mx\le5/16\) and
\[
 Q_n=\tfrac12+x+x\max(u_1,u_2),\qquad
 u_1=\frac{3m}4-\frac{(m+12)x}{2(1+6x)},\qquad
 u_2=\frac{3m}4-\frac1{3-mx}.
\]
For \(u=u_i\) let \(f_u=-F_m(1/2-x-xu)/x
=(1-u/m^2)[1/2-(1+u)x]-6xu^2/(4m-3)\).
Here \(1\le u\le3m/4\), \(-u'\le(m+12)/2\), \(u+2xu'\ge0\).
For the last inequality use \(t(3+t)/(1+t)^2\le9/8\) at \(t=6x\)
in the first formula and \(mx\le5/16\) in the second. Hence
\(f_u'\le-15/16+(m+12)/(4m^2)\le-1/16\).
For \(x_0\le x\le1/4\) put \(V=1/2-x-D_*\).
Then \(F_m(D_*)/D_*=V/m^2-x+6V^2/(D_*(4m-3))\) decreases since
\(D_*>1/5\), \(0<V\le15/64\), \(-V'>1/2\), \(0<-D_*'<1/2\)
imply even \(V^2/D_*\) decreases.

At \(x_0\) write \(q=q_0\), \(b=b_*\), and \(xu_1,xu_2,V\) as \(W/R\)
in successive rows.
\[
\begin{array}{c|l}
 R&W\\\hline
 4q(q+6b)&3mb(q+6b)-2(m+12)b^2\\
 4q(3q-mb)&3mb(3q-mb)-4bq\\
 320q^2&75q^2-315bq+256b^2
\end{array}
\]
With \(U=R/2-bR/q-W\), put \(P=(4m-3)U(m^2bR/q-W)-6m^2W^2
=-m^2(4m-3)R^2F_m(U/R)\).
For the first two rows, expanding \(P/b\) in powers of \(m-2\) gives degree nine
with all coefficients at least \(64000\) and \(462250\), respectively.
For the third, \(P/256=388075105536\) at \(m=2\), and expansion of \(P/256\)
in powers of \(m-3\) gives degree ten with all coefficients at least \(40000000\).
These positive signs prove that~\eqref{eq:rootbranch} implies \(s>Q_n\)
up to \(x_0\) and \(s>1-D_*\) thereafter.

\smallskip\noindent\emph{Dimension three.}
For \(x\le1/4\), \(\max\{1/2+3x/4,3x\}\le1/2+x\), a lower bound for
both lines and both nonlinear thresholds. For \(1/4<x<1/2\) the two lines and
\(Q_3\) are at least \(1/2+27x/20\), since \(1/(3-x)\le2/5\).
The square-root threshold is at most this last number, as squaring reduces to
\(26x\le129x^2\). At equality in~\eqref{eq:rootbranch},
\(2F_1(d)=10d^2-(10a+1)d+3a^2=0\). Dividing by \(a\) and putting \(y=d/a\)
gives \(a=y/(3-10y+10y^2)\). We now turn to the finer three-dimensional estimate, in which the two incoming factors share a single test.

\smallskip\noindent\pdfbookmark[3]{The three-dimensional boundary and interpolation}{guide13}%
\emph{A refined sufficient order in dimension three.}
For \(V\) in Theorem~\ref{thm:overview-fractional}\textup{(iii)}
and~\eqref{eq:front}, read \(V=1-at\) wherever \(t\) is given.
Set \(b=a-.4\), \(u=10(a-1/4)\),
\begin{align*}
 10^7 P(u)={}&4140364+749980u-126960u^2+135594u^3\\
              &+114998u^4-172832u^5-59105u^6+75027u^7 .
\end{align*}
All decimals are exact rationals and adjacent formulae agree.
\begin{equation}\label{eq:front-table}
\renewcommand{\arraystretch}{1.18}
\begin{array}{ll}
\toprule
 a\text{ interval}&\text{Defining expression}\\ \midrule
 {}[0,.015]&t=.253166+.478a-22.6a^2+5170a^3-217000a^4\\
 {}[.015,.065]&t=.261714125+(a-.015)
  \left[\frac{262599}{400000}+\frac{3597241}{2168760}(.065-a)\right]\\
 {}[.065,r_1]&t=.26356+.4766a\\
 {}[r_1,1/6]&V=\frac65(1-a)V(1/6)\\
 {}[1/6,3/8]&t=P(u)\\
 {}[3/8,r_2]&V=V(3/8)\\
 {}[r_2,.385]&t=.50862+.717(a-.385)\\
 {}[.385,.4]&t=.51625+\frac{763}{1500}b\\
 {}[.4,.4432]&t=.51625+.2575b+1.41b^2\\
 {}[.4432,r_3]&V=.76510160742912\\
 {}[r_3,.5]&t\ \text{given by the four quadratics below}\\
 {}[.5,1]&V=.7355925\\
\bottomrule
\end{array}
\end{equation}
For adjacent columns \((l,t_l),(r,t_r)\) of the following array use
\(t=t_l+(a-l)(t_r-t_l)/(r-l)+q_l(a-l)(a-r)\) on \([l,r]\cap[r_3,.5]\).
\[
\begin{array}{c|ccccc}
 l&.44368&.4641&.4782&.4935&.5\\ \hline
 t_l&.5287901116&.538245&.537408&.5334&.528815\\
 q_l&1.07&1&-1.4&.6&\text{---}
\end{array}
\]
Solving the adjacent equalities on \((.166,1/6)\), \((.375,.385)\), \((.44368,.45)\)
gives \(r_1\approx .166596267602\), \(r_2\approx .375749180325\), \(r_3\approx .444072881953\),
respectively. Check opposite endpoint signs, comparing the increasing
\((1-a(.26356+.4766a))/(1-a)\) with \(\frac65 V(1/6)\) for the first,
and a strictly decreasing polynomial with a constant otherwise. For example,
\[
\begin{array}{c|cccc}
 p&4&3&8/3&5/2\\ \hline
 V(1-2/p)&.7355925&.8419068411\ldots&.8964909&.92544473078125 .
\end{array}
\]
At \(p=3\), \(u=5/6\) gives \(1-P(5/6)/3=2356800334757/2799360000000\).
Near \(p=2\), \(V=1-.253166a-.478a^2+O(a^3)\), so closure of the upper
region contains no point with \(sp=2,\ 0<s<1\).

On the connecting pieces use
\([\gamma]_{s_1,p_1}^{p_1}\le(2\|\gamma\|_\infty)^{p_1-p}[\gamma]_{s,p}^p\)
for \(p_1>p,\ s_1p_1=sp\), by the common denominator. Taking
\(1-2/p_1=1/6\) gives the factor \(\frac65(1-a)\). For \(p>p_1\)
use \(W^{s,p}\subset W^{s-\epsilon,p_1}\) on bounded sets. Constant
pieces allow this loss by strict margins at their left endpoints.
At \(a=1/2\) the scalar margins permit a fixed small increase in deficit
in a left neighborhood. Choose \(p_1<4\) with \(V(1-2/p_1)-V(1/2)\)
below this increase and embed at an order below \(V(1/2)\). This fixed
\(p_1<4\) suffices for the shell sums.

\smallskip\noindent\emph{A smooth upper approximation.}
Extend \(V\) constantly at both ends. On each piece \([l,r]\) one has
\(-3/2\le V'\le0\) a.e. To check this, write \(-V'\) and \(3/2+V'\) as
\(\sum_{k=0}^N c_kv^k\) with \(a=l+(r-l)v\). The Bernstein coefficients
\(B_i=\sum_{k=0}^i c_k\binom{i}{k}/\binom{N}{k}\) bound the polynomial
between their extremes by the partition of unity. Round the \(r_i\) outwards
by \(10^{-11}\) and bisect intervals with mixed signs.
For \(0<a<17/29\) set
\[
 e=10^{-7}a(1-a)^2,\qquad k(v)=\frac{315}{256}(1+v^2)^{-11/2},\qquad
 \widetilde V(a)=\frac e2+\int_{\mathbb R} V(a+ev)k(v)\,\mathrm dv .
\]
Substituting \(v/\sqrt{1+v^2}\) gives \(\int k=1\) and
\(\int|v|k(v)\,\mathrm dv=35/128\). Thus the convolution costs
at most \((3/2)(35/128)e\). Since \(a(1-a)^2\le4/27\),
\(23e/256\le\widetilde V(a)-V(a)\le233e/256<1.35\cdot10^{-8}\).
With \(y=a+ev\) the kernel \(315e^{10}/[256((y-a)^2+e^2)^{11/2}]\)
has a locally holomorphic branch in \(a\) with integrable majorant,
giving real analyticity. Taking a minimum with \(3x\) preserves the
one-sided error. Figure~\ref{fig:regions} uses \(V\) itself.

\smallskip\noindent\pdfbookmark[3]{Amplitude tests and short chords}{guide14}%
\emph{Amplitude tests for the response.}
For \(0<a\le1/2\) take \(d=at,\ t>0,\ \sigma=1-d\le s\),
targeting \(d=1-V(a)\) on directly estimated pieces.
For \(0\le z\le t,\ m_z=\sigma+2az,\ F_K=P_K f\), assume
\begin{equation}\label{eq:curve-iteration}
 \|F_K\|_{p'}\lesssim K^{-m_z},\qquad
 \|F_K\|_2\lesssim K^{-\sigma-az}.
\end{equation}
Cancellation and the \(W^{\sigma,p}\) translation bound give
\(\|F_K\|_p\lesssim K^{-\sigma}\). Thus the first estimate holds at
\(z=0\) by H\"older on a fixed ball strictly containing the support and
rapid kernel decay outside. The second follows by interpolation for every \(z\).

On the ball use \(E_i=\{1\le K^{m_z-(1+a)i}|F_K|<2\}\)
for \((1+a)i\log_2 K\in\mathbb Z\).
By~\eqref{eq:curve-iteration}, \(|E_i|\lesssim K^{-2i}\) since \(p'=2/(1+a)\).
For \(g_i=P_K[K^{p'm_z}|F_K|^{p'-2}F_K\,\mathbf1_{E_i}]\),
self-adjointness and the uniform \(L^1\) kernel bound give
\begin{align}
 \int f g_i&=K^{p'm_z}\int_{E_i}|F_K|^{p'}\ge0,\label{eq:curve-level}\\
 \|g_i\|_l&\lesssim K^{m_z+(1-a)i}|E_i|^{1/l}
 \lesssim K^{m_z-ai+(1-2/l)i}\qquad(1\le l\le\infty).\notag
\end{align}
Thus all moments measure \(f\) nonnegatively even at different radius scales.
For \(\delta>0\) the moments below \(i=-\delta\) sum to \(O(K^{-2\delta})\)
by finite volume, and those above \(z+\delta\) to at most
\(K^{p'm_z}\big(K^{-m_z+(1+a)(z+\delta)}\big)^{p'-p}\|F_K\|_p^p \lesssim K^{-2ap\delta}\),
up to a dyadic endpoint factor, since \((1+a)(p-p')=2ap\).
For small \(\delta\), a gain near \(0\le i\le z\) thus covers the remaining
\(O(\log K)\) levels. On directly estimated pieces \(a\ge1/6\) use separated
arcs up to \(z_0\), then short chords. For \(a\le r_1\) vary the short-chord
angular weight. Throughout take \(n=3,\ 2<p<4\) and
\[
 h=1-a,\quad c_a=1/2-a,\quad m=1/2-d,\quad
 L=(a-d)/h,\quad Q=2L=p\sigma-2,\quad r=t-z.
\]
Here unindexed \(h\) is scalar. In~\eqref{eq:curve-level} put
\(w=\sigma+2az-ai,\ v=w+i,\ J=1-2i/3,\ W=w-J\).
Allow \(T^\epsilon\) losses for arbitrarily small \(\epsilon>0\).
Average \(o\) with smooth probability density supported in a ball away
from the coefficients. In \(y=\Phi_o(X)=(X-o)/|X-o|^2\), the transformed
Dirichlet integral adds \(-\log|y|\) to both half-logarithms on the working
annulus. A common cutoff outside a larger annulus preserves equal data.
Between noncomparable bands the phase gradient dominates the frequency
sum, giving rapid decay by integration by parts.

\smallskip\noindent\emph{Recovering a band from short chords.}
Use \(\widehat g(k)=\int e^{-\mathrm i y\cdot k}g(y)\,dy\) here.
Write \(f_o=f\circ\Phi_o^{-1}\), \(H_o\) for the corrected sum.
Transport \(\chi g_i\,dX\), \(\chi=1\) near \(\operatorname{supp} f\),
and project its density onto an enlarged annulus at \(K\), obtaining \(g_o\).
The multiplier equals one near all transported frequencies, hence the phase
estimate gives \(O_N(K^{-N})\) error in every fixed Schwartz seminorm.
Similarly one may insert a wider original projection before transporting
any coefficient band \(V\), so~\eqref{eq:curve-iteration} persists even for \(m_z>1\).

Take \(K=T^\kappa,\ 0<\kappa<1/2\), and \(\tau=\lambda T\), with
a smooth probability density supported in \(1<\lambda<2\). For a uniform
normal \(\omega\) let \(E\) be extension by the waves \(e^{\mathrm i\tau c\cdot y}\)
on the unit circle perpendicular to \(\omega\), with probability arc length.
For two points \(b',c\) of this circle put
\begin{equation}\label{eq:short-test}
 k=\tau(b'-c),\qquad Z(b',c)=\frac{\tau}{2\pi}
 \sqrt{1-|k|^2/(4\tau^2)}\,\widehat g_o(k),\qquad
 \widehat\psi_o(k)=|k|^{-2}\widehat g_o(k).
\end{equation}
The kernel is self-adjoint. By~\cite[Step~1 of the proof of Lemma~5.6]{chenW12uniqueness}
the density of \(k\) for \(0<|k|<2\tau\) is
\((4\pi^2\tau |k|^2\sqrt{1-|k|^2/(4\tau^2)})^{-1}\).
Averaging in \(\tau\) gives \(O(T^{-1}|k|^{-2})\), since the inverse
square root has primitive \(\sqrt{\tau^2-|k|^2/4}\) for \(\tau>|k|/2\).
At each radius Fourier inversion gives
\[
 \mathbb E_\omega\operatorname{tr}(E^*U E Z)=\langle U,\psi_o\rangle,
 \qquad
 \langle\Delta f_o,\psi_o\rangle=-\int f g_i+O_N(K^{-N})
\]
for a multiplication operator \(U\) independent of the normal.
Also \(\|\partial^j\psi_o\|_l\lesssim K^{v-2+j-2i/l}\) and
\(\|\widehat g_o\|_1\lesssim K^{w+3/2}\) by~\eqref{eq:curve-level}.
We first estimate the deleted and compressed terms in the trace identity
and then separate the linear pairing from the quadratic term.
The small-\(a\) argument below modifies the angular weight before compression.

All amplitude decompositions are made before the center is chosen.
For a layer \(F\) of the normalized original band the transported, reprojected
layer, its Laplacian divided by \(V^2\), and for \(V\lesssim T\) its mollification
error multiplied by \((T/V)^2\), are dominated at \(\Phi_o X\) by
\(C_N V^3\langle V\,\cdot\rangle^{-N}*|F|(X)\).
This follows from the band kernels and the zero first moment of the mollifier,
also after a fixed number of \(\lambda\) derivatives. For the direct columns
\(g_H\) use instead the common majorant
\(C T^3\int_{|Y-X|\le C/T}|h_j(Y)-h_j(X)|\,dY+ CT^{-1}\mathbf1_{B'}(X)\)
on a fixed larger ball \(B'\), by cancellation. For the difference the
smooth correction drops out and the \(L^2\) norm is at most
\(C\sum_{V\ge1}\min(1,V/T)V^{-1+ar}\lesssim T^{-1+ar}\log(2T)\).
Thus these columns count as \(V=T\). All these majorants are independent
of the chart parameters. The same choice controls both signs.

\smallskip\noindent\pdfbookmark[3]{Body operators and the discarded rank}{guide15}%
\emph{Body operators and the rank of the discarded space.}
Use the same distribution of radius and normal for both signs. Set
\[
 D(\xi)=|\xi|^2-\tau^2-2\mathrm i\tau\omega\cdot\xi,\quad
 A_0=|D|^{-1/2},\quad \mathcal J=D/|D|,\quad X_0=\chi_0(\nabla,\tau) A_0 ,
\]
where \(\chi_0=1\) on the coefficient support. For one half-logarithm
\(H_1\) in this chart write \(H_\tau=\eta_{1/\tau}*H_1\),
\(r_\tau=H_1-H_\tau\), \(g_H=(r_\tau,\nabla H_\tau/\tau)\).
By the difference estimate, \(\|g_H\|_p\lesssim T^{-\sigma}\),
\(\|g_H\|_\infty\lesssim1\), also for any fixed number of radial derivatives.
The perturbation is \(X_0^*\mathcal M X_0\), with multiplication matrix
linear in \(g_H\) up to bounded smooth multiples of products of two
components. Its first variation and the positive linear source are
\[
 \mathcal K_1(H_1)=A_0(Dr_\tau+r_\tau D+\Delta H_1)A_0,\qquad
 \mathcal L^+=A_0[(\Delta H_1)E+D(r_\tau E)] .
\]
Use \(D^*\) for the negative source. These are the linear terms
of~\eqref{eq:box4-moving-perturbation} on smooth tests.
The higher order terms acting on \(E\)
are \(X_0^*G^\pm\), where \(G^\pm\) sums products
\(\tau(g_H)_j(g_H)_k b(g_H)E\) with bounded smooth
\(b\) and polynomial angular factors.

For \(0\le\mu\le1\) put
\(\mathcal N_\mu(F)=\|\mathbb E_\lambda F\|_{L^{1/(1-\mu)}_\omega}\)
for nonnegative \(F\). We use \(p<4-\mu\). When applying a bound proved with one normal
exponent we may lower that exponent by H\"older's inequality. Separate the high frequencies
\(|\xi|>R_0\tau\), \(R_0\) large, and decompose the rest into orthogonal
shells \(|D|/T^2\asymp T^{-d_j}\), combining \(|D|\le T\) at \(d_j=1\).
High frequencies have label \(d_j=0\) but form a separate block.
For a pair of shells other than high--high put
\(\eta=\tfrac\mu2\min(d_1,d_2),\quad R=c_a(d_1+d_2)-h\eta\).
For the linear block \(U\) we have
\begin{equation}\label{eq:band-body}
\begin{aligned}
 \mathcal N_\mu(\|U\|_{\mathfrak S_p}^p)
 &\lesssim_\epsilon T^{1-Q-pR+\epsilon},\\
 \mathcal N_\mu(\|U_f\|_{\mathfrak S_2}^2)
 &\lesssim_\epsilon T^{1+2ar-d_1-d_2+2\eta+\epsilon},
\end{aligned}
\end{equation}
where \(U_f\) uses the difference and~\eqref{eq:curve-iteration}.
For the low--low quadratic remainder use \(p/2\) and replace \(R\)
by \(c_a(d_1+d_2)\) in the first bound.

For the Laplacian term let the two relative widths be \(b_1\le b_2\)
and let the transferred frequency be \(v'\), with \(\theta=|v'|/T\).
In coordinates \(\xi/T=(u_1,u_2,u_3)\) along \(v'\) and the perpendicular
component of \(\omega\), put \(t_1=\omega\cdot\widehat v'\).
For \(\theta\gg b_2\) the coordinates
\(|\xi/T|^2-\lambda^2,\quad \theta^2-2\theta u_1,\quad t_1u_1+\sqrt{1-t_1^2}u_2\)
range over widths \(O(b_1),O(b_2),O(b_1)\), and
\(|t_1|\lesssim b_2/\theta\). The absolute Jacobian in
\((\lambda,u_1,u_2)\) is \(4\lambda\theta\sqrt{1-t_1^2}\).
Otherwise use the single thinner shell. Multiplying the volume by
\(|v'|^4/(T^4b_1b_2)\) and taking the normal norm gives
\(CT|v'|^2 b_1 b_2^{1-\mu}\). Thus at transfer scale \(V\lesssim T\)
the two operator bounds from \(L^2\) to the averaged Hilbert--Schmidt
norm and from \(L^\infty\) to the uniform operator norm are respectively
\(C T^{1/2}V b_1^{1/2}b_2^{(1-\mu)/2}, \quad C T^{-2}V^2(b_1b_2)^{-1/2}\).
Interpolation gives the first exponent. The second follows directly
using the \(L^2\) band order \(1-ar\). The inner sums converge since
\(c_a>0,\ 2c_a-\mu h/2>0\). For a single low leg the multiplier
bound \(\|g\partial^j A_0\|_{\mathfrak S_p}
\lesssim T^{3/p+j-1} b_1^{c_a}\|g\|_p\) on this shell follows by
interpolating the Hilbert--Schmidt kernel formula with the supremum bound.
Use it with \(\|DA_0\|\lesssim T b_2^{1/2}\) for the anticommutator,
or with \(\|X_0\|=O(1)\) on a high leg. Splitting a quadratic coefficient
into two factors and using Schatten H\"older gives the remaining estimate.

Let \(D_0\ge0\) be the allowance for increasing the rank, and
\(L_*=L-D_0>0\). For each shell pair remove the common span of the
right singular vectors for both media with singular values exceeding
\(T^{-R-hD_0-\epsilon'}\) for the linear part and
\(T^{-c_a(d_1+d_2)-2hD_0-\epsilon'}\) for the low--low remainder.
For the cross blocks use the first cutoff on the entire block.
When using the linear difference include its right vectors above
\(T^{-(d_1+d_2)/2+ar+L_*+\eta}\).
By~\eqref{eq:band-body} the total rank in \(\mathcal N_\mu\) costs
\(O_\epsilon(T^{1-2L_*+\epsilon})\), since \(ph=2\) and
\(\epsilon'\) can be arbitrarily small. Project both original blocks
on this same right subspace to obtain the corrections \(\mathcal F_j\).
The high--high block is coercive as in Section~\ref{sec:moving-compressed-response},
since \(\|\nabla H_\tau\|_\infty\lesssim\tau\). The remaining perturbation of
the block diagonal operator is \(O(T^{-\epsilon'}\log^2 T)\), so the corrected
inverse is bounded. With \(\mathcal K'=\mathcal K-\mathcal F\),
\[
 \mathcal W=\mathcal J^*-\mathcal J^*\mathcal K'\mathcal J^*
       +\mathcal J^*\mathcal K'\mathcal W\mathcal K'\mathcal J^* .
\]
The last term retains a row and a column gain. For \(\mu h/2\le c_a\)
each low end gains \(c_a d_j+hD_0\) powers of \(T\), up to logarithms.

For the remainder sources in~\eqref{eq:box4-moving-expansion} first
expand the difference of each product, placing it in one factor.
Each principal term has the form \(B=L_0 U\) where \(L_0\) is the
linear body matrix acting on \(\mathcal J^*\mathcal L^+\) or its negative
counterpart, or a single factor \(X_0^* g\) acting on
\(\tau(g_H)_j E\). Here \(g\) is a component times a bounded factor.
For every band and level of \(U\) add to~\eqref{eq:box4-eight-rows}
the row \((L_0)_{\rm large}U\), using the preceding cutoffs, with
\(d_2=0\) for direct columns. For a quadratic matrix written
\(X_0^*g_i g_j B'Y\), \(Y=X_0\mathcal J^*\mathcal L^+\) or its negative
counterpart, remove the part of the first factor exceeding one, composed
with \(g_j B'Y\). Composition never increases the discarded rank.
Take the joint kernel in each dyadic spectral band of \(|Z|\), grouping
the spectrum below \(e_0=T^{-C}\) together. The orthogonal sum gives
\(\Pi\). With \(N=2\operatorname{rank}(I-\Pi)\) we obtain
\begin{equation}\label{eq:band-projection}
\begin{aligned}
 \sup_o\mathcal N_\mu(N)&\lesssim_\epsilon T^{1-2L_*+\epsilon},
 &\Pi Z^2\Pi&\le4Z^2+e_0^2 I,\\
 D_\Pi Z&=ZB_\Pi+Z_0=B_\Pi^*Z+Z_0,
 &\|B_\Pi\|&\le4,\quad \operatorname{rank}B_\Pi\le N .
\end{aligned}
\end{equation}
Indeed invert \(Z\) on each nonbottom band, whose ratio of extreme
moduli is at most two. The bottom error has norm at most \(2e_0\)
and pairs with products of Hilbert--Schmidt operators of polynomial
growth. The \(O(\log T)\) bands cost only a logarithm. This projection
is measurable by spectral calculus applied to sums of row squares.
For rectangular tests only the common kernel of the rows is needed.
Lemma~\ref{lem:moving-compressed-response} applies at each fixed \(\tau\)
without any first derivatives of the unsmoothed coefficients.

\smallskip\noindent\emph{A column at a fixed observation point.}
Fix \(X\) in the original chart. Use the oriented tangent \(\nu\) at
\(c\) and the angle \(\phi\) of the frame about \(\nu\), with product
measure by rotation invariance. Denote the \(c\)-column of \(EZ\),
after division by \(e^{\mathrm i\tau c\cdot y}\), by \(\mathcal B_o(y)\).
A uniformly smooth weight on the incident waves is allowed.
Evaluate at \(y=\Phi_o X+\zeta/K\), \(|\zeta|\le2\), and split the
original test input at \(|Y-X|\asymp\rho\), including the inner ball
at \(\rho=K^{-1}\). For each piece, with any fixed derivatives in
\(\lambda,\phi,\zeta\) and up to two in \(\nu\) scaled by \((K\rho)^{-1}\),
we claim
\begin{equation}\label{eq:observed-column}
 \|\mathcal B_{o,\rho}(y)\|_{L^2_{o,\nu,\lambda,\phi}}
 \lesssim (K\rho)^{-1}\min(K^w,K^v\rho^{3/2}).
\end{equation}
Indeed, for signed chord length \(l\) the chord vector is
\(l\sqrt{1-l^2/(4\tau^2)}\,\nu-l^2 c/(2\tau)\).
The angular Jacobian cancels the prefactor of \(Z\) up to a smooth
factor. On \(|l|\asymp K\), replacing the vector by \(l\nu\) in the
phase leaves a smooth amplitude, since \(K^2/T\lesssim1\), also after
differentiation in \(l/K,\lambda,\phi,\zeta\). A direction derivative
of the remaining phase costs \(O(K\rho)\) after substitution of \(X\).

Put \(C=\Phi_o X\), \(n=(I-2\widehat C\widehat C^t)\nu\), with
\(\widehat C=C/|C|\). Direct subtraction gives
\[
 \nu\cdot(\Phi_o X-\Phi_o Y)
 =-\frac{n\cdot(Y-X)+(n\cdot C)|Y-X|^2}{|Y-o|^2}.
\]
Outside the inner ball set
\(U=\rho(Y-X)/|Y-X|^2\), \(b=l|Y-X|^2/(K\rho^2|Y-o|^2)\) and
\(q=\rho n\cdot C\). The phase is \(-K\rho b(n\cdot U+q)\) and
\(\mathrm dY\,\mathrm dl\) gives \(K\rho^3\) times a smooth density
on fixed annuli. Fourier expansion in \(U,b\) separates the amplitude
with summable supremum bounds. The reflected direction is uniform and,
for fixed \(n\), the density of \(q\) is \(O(\rho^{-1})\) by the regular
change \(o\mapsto C\). Plancherel in \(q\), polar coordinates \(K\rho b n\)
and Plancherel in \(U\) give the factor
\(K\rho^3\rho^{-1/2}(K\rho)^{-2}\rho^{-3/2}=(K\rho)^{-1}\)
on the local \(L^2\) norm of \(g_i\). Apply~\eqref{eq:curve-level}.
The inner ball uses the kernel bound \(O(K)\) and Cauchy--Schwarz.
Summing at \(\rho=K^{-2i/3}\) gives \(O(K^W)\) without direction
derivatives and \(O(K^w\log K)\) with one unscaled direction derivative.

\smallskip\noindent\pdfbookmark[3]{Plane sections and partial sums}{guide16}%
\emph{Plane sections and partial sums of singular values.}
Set \(F_Z=\sup_\lambda\|Z\|\). The two bounds needed for~\eqref{eq:short-test} are
\begin{equation}\label{eq:shell-norms}
 \|F_Z\|_{L^2_oL^\infty_\omega}\lesssim_\epsilon K^{w+\epsilon},
 \qquad \|F_Z\|_{L^2_{o,\omega}}\lesssim_\epsilon K^{w-1/4+\epsilon}.
\end{equation}
To prove the measurement estimates, split the frequency circle into
arcs of angular width \(K/T\). Removing the linear phase in signed
chord length leaves derivatives of the section direction in the scaled
arc coordinate costing \(O(K^2/T)\). A Fourier series in the scaled
variable has absolutely summable coefficients after retaining finitely
many position weights. One-dimensional Plancherel reduces the estimate
to the largest plane integral at an arbitrary offset and direction
\(\nu\perp\omega\). Only constantly many neighboring arcs interact
in each row and column.

Under inversion such a plane is a generalized sphere with normalized
defining polynomial \(F(X)=A|X|^2+b\cdot X+c\),
\(|b|^2-4Ac=1\), and \(F(o)=0\). A parameter ball of radius \(\rho\)
about \(F_0\) imposes \(|F_0(o)|\lesssim\rho\). Since
\(|\nabla F_0|^2=1+4A_0F_0\), the centers have volume \(O(\rho)\).
The condition on \(\nu\) gives
\(|\omega\cdot\nabla F_0(o)|\lesssim\rho\), costing another factor
\(\rho\) in the normal average. Thus even measurable choices of the
maximizing sections give measures with growth exponents one and two,
respectively. One may first maximize over finite nets and then pass to
the supremum. Finitely many additional inversions away from the supports
put the generalized spheres in bounded charts with radii separated from
zero. Smooth Jacobians use the same estimates by Fourier expansion.
The \(L^2\) wave estimate of~\cite[Theorem~1.2]{cho2017fractal} costs
\(1+\epsilon\) and \(3/4+\epsilon\) derivatives, respectively. The sphere
multiplier saves one derivative. Applying this to the band \(K\), including
the position weights, proves both bounds of~\eqref{eq:shell-norms}.
Write \(\mathcal K_{n'}(U)^2=\sum_{j\le n'}s_j(U)^2\), with decreasing
singular values. If \(\sup_o\mathcal N_\mu(n')\lesssim_\epsilon
T^{1-Q'+\epsilon}\), \(0\le\mu\le1/2\), and \(\|\Gamma\|_{L^2_o}\le1\),
\(\Gamma\ge0\), then for a nonnegative density of mass \(O(1)\)
and height \(O(T^{2Y})\), transported to \(D_o\), we have
\begin{equation}\label{eq:short-rank}
\begin{aligned}
 \mathbb E\Gamma\,\mathcal K_{n'}(\sqrt{D_o}E)^2
  &\lesssim_\epsilon T^{\phi_\mu(Q',Y)+\epsilon},\\
 \phi_\mu(Q',Y)&=\min\{0,\max(-Q'+2Y/(2+\mu),-(1+Q')/2+Y)\}.
\end{aligned}
\end{equation}
Here and below harmless factors \(T^\epsilon\) in the mass are allowed.
The estimate also holds for a density dominated by such a transport,
by the variational characterization of singular values.
Indeed, split the Gram operator \(E^*D_o E=N_0+N_\infty\) on arcs of frequency length \(\sqrt T\).
For neighboring arcs the carrier can again be removed. The residual
curvature costs \(O(1)\), so Plancherel on the tangent line gives
\(\|N_0\|\lesssim T^{-1}\sup_{\nu\perp\omega,b} \int_{\nu\cdot X=b}D_o(X)\,dS_X\).
For the other arcs the chord length is at least \(c\sqrt T\).
The radial and normal averages of its density at \(k\) are bounded by
\(C/(T|k|^2)\). Plancherel gives
\(\mathbb E_{\lambda,\omega}\|N_\infty\|_{\rm HS}^2
 \lesssim T^{-2+2Y}\). The partial trace is at most
\(n'\|N_0\|+\sqrt{n'}\|N_\infty\|_{\rm HS}\).
For measurable densities use a positive rapidly decaying majorant
at scale \(T^{-1}\) before taking plane integrals. This follows from
reproducing the bandlimited wave by convolution and then applying
Cauchy--Schwarz. The majorant may be pulled back to the original chart
by the uniform bi-Lipschitz bounds.
On a dyadic frequency band \(M\) the section maximum costs \(CM\) by
the kernel bound and the mass. The wave estimates above give
\(C_\epsilon M^{\epsilon}T^Y\) and \(C_\epsilon M^{-1/4+\epsilon}T^Y\)
in the two indicated norms, since \(\|D_o\|_2\lesssim T^Y\).
Interpolate with weight \(2\mu\) on the latter and split the sum at
\(M=T^{2Y/(2+\mu)}\). For \(\mu=0\) truncate at a sufficiently large power
of \(T\), using the smooth majorant for the tail. H\"older in the normal
and center variables now gives the first term of the maximum. The other
term follows by Cauchy--Schwarz at each center. The full trace gives zero
as an upper bound for the exponent. This proves~\eqref{eq:short-rank}.
In particular \(\phi_0\le-Q'+Y+(Q'-1)_+/2\).

There is an additional bound if \(Q'=2L\le1/2\). At fixed center the
largest section mass in direction \(\nu\), maximized over the intercept,
has \(L^3_\nu\) norm \(O_\epsilon(T^{2Y/3+\epsilon})\).
Indeed the absolute radial Fourier integral at \(M\) has \(L^\infty\)
bound \(CM\) and \(L^2_\nu\) bound \(CM^{-1/2}T^Y\) by polar coordinates.
Interpolate and sum as above. Rotate the partition into arcs uniformly.
On arcs with tangent section mass below \(H'\) the adjacent trace costs
\(C T^{-1}H'n'\), by Cauchy--Schwarz on neighboring arcs and summation
of the squared restricted projection norms. Each other arc costs its
full trace \(O(T^{-1/2})\). Every tangent is marginally uniform, so the
mean cost is bounded by \(C_\epsilon T^\epsilon(T^{-2L}H'+T^{2Y}(H')^{-3})\).
Taking \(H'=T^{(L+Y)/2}\) yields exponent \(-3L/2+Y/2\).
For \(Y\le3L\) the nonadjacent exponent is no larger, and for \(Y>3L\)
the full trace suffices. Thus with \(\mu=1/2\) one may also use
\(-2\max(0,L-.4Y,3L/4-Y/4)\) for \(\phi_\mu\).

\smallskip\noindent\emph{Keeping the same singular subspace.}
Write \([U]_2=(\mathbb E\|U\|_{\mathfrak S_2}^2)^{1/2}\), with
subscript \(\Gamma\) for a nonnegative chart weight of bounded
\(L^2_o\) norm inside the expectation. Set \(d_1=1-b,\ d_2=e\).
For an input band \(V\) put \(\min(V,T)=T^{1-u}\), so \(e\ge u\)
up to fixed factors. A normalized amplitude layer of \(V^\sigma P_V H_1\)
with supremum \(T^{h\Xi}\) has \(L^2\) norm \(\lesssim T^{-a\Xi}\)
by its \(p\)-moment. For the difference we may take
\(\Xi\ge z(1-u)\) by~\eqref{eq:curve-iteration}, increasing the
supremum bound if necessary. Reproject onto a slightly larger band
after splitting the original input. Write \(A'=du+a\Xi+e/2\).
For this layer the three bounds used below are
\begin{equation}\label{eq:band-legs}
\begin{aligned}
 [U]_{2,\Gamma}&\lesssim_\epsilon T^{d-A'+\epsilon},\\
 [\mathcal K_{n'}(U)]_{2,\Gamma}&\lesssim_\epsilon
 T^{d-A'+e-u-Q'/2+\Xi/2+(Q'-1)_+/4+\epsilon},\\
 [UZ]_2&\lesssim_\epsilon T^{d-A'+u-G_\Xi+\epsilon} K^W ,
\end{aligned}
\end{equation}
where \(\mathcal K_{n'}\) is as in~\eqref{eq:short-rank} and
\(\sup_o\mathbb E_{\lambda,\omega} n'\lesssim T^{1-Q'+\epsilon}\).
The last estimate is for short chords above the test band. Use
\(G_\Xi=0\) unless the improved column bound is used, in which case
\(G_\Xi=(\kappa(1-J)-\Xi)_+\), \(K=T^\kappa\).
Indeed, at body modulation \(M=T^{2-e}\), the factors before
\(V^{-\sigma}T^{-a\Xi}\) are respectively
\(\sqrt M V/T,\ V^2/\sqrt M\) times the section bound, and
\(\sqrt M\) times the measured column bound. For the first factor use
\(\Pr\{|D(\tau c+\xi)|\le M\}\lesssim\min(1,(M/(TV))^2)\).
The imaginary part confines the normal to an equatorial belt and
the real part confines \(\lambda c\) to a strip in its plane.
For the partial sum apply~\eqref{eq:short-rank} with \(\mu=0\) to
the squared input majorant multiplied by \(T^{2a\Xi}\), whose height is
\(O(T^{2\Xi})\). For the measured column fix \(\nu\).
The relative transform after multiplication by \(\mathcal B_o\) is
still supported at \(|\xi|\asymp V\) when \(V\gg K\). For each \(\xi\)
take the supremum of the transformed numerator in \(\lambda,\phi\)
by one derivative in each, leaving the denominator in the integral.
Plancherel and~\eqref{eq:observed-column} bound its norm by
\(C_\epsilon V^{2-\sigma} T^{-a\Xi+\epsilon}K^W\). If
\(T|\pi_{\nu^\perp}\xi|\ge|\xi|^2/8\), the map
\((\lambda,\phi)\mapsto|\xi|^2+2\tau(c-\mathrm i\omega)\cdot\xi\)
has density \(O(V^{-4})\) in the complex plane by polar coordinates.
Otherwise \(|D|\asymp V^2\). Thus \(|D|^{-1}\) integrates to
\(O(M V^{-4})\) on \(|D|\lesssim M\), giving the third bound.
The improvement \(G_\Xi\) is proved below. Direct columns use the same
estimates with \(e=u=0\), without the denominator.
In the bottom shell \(\|A_0\chi_0\|\lesssim T^{-1/2}\) by integrating \(|D|^{-1}\) on unit balls in its two normal coordinates.
For \(V\gg T\) first combine the numerators into
\(2\tau(c-\mathrm i\omega)\cdot\xi-D(\tau c+\xi)\widehat\eta(\xi/\tau)\).
After division by \(|D|^{1/2}\) this costs \(O(T)\) with normalized
derivatives. Fourier expansion on the rescaled annulus reduces it
to translates of direct columns, summable with the factor \(V^{-\sigma}\).

On a retained group of \(L_0\) of size \(T^{-R-hD_0-\rho}\),
\(\rho\ge0\), let \(B_\rho\) denote left orthogonal projection of
\(B\) onto that group. One may use the following gains, meaning that
\([B_\rho\Pi]_{2,\Gamma}\lesssim_\epsilon T^{d-M+\epsilon}\).
\[
\begin{aligned}
 M_0&=du+a\Xi+c_a(1-b)+he+hD_0+\rho-h\eta,\\
 F'&=m+aL_*-c_a b-c_a\Xi+(d+1)u-ae-a\rho/h+a\eta,\\
 A&=m+b/2-2c_a\Xi+(d-h/2)u .
\end{aligned}
\]
The first is immediate. For the second subtract
\((Q'-1)_+/4\) from the displayed gain, where
\(Q'=2L_*-p\rho+2\eta\). Indeed use~\eqref{eq:band-body} with
\(\mu=0\) to count the retained vectors and multiply the second
bound of~\eqref{eq:band-legs} by the group norm. The difference matrix
also gives \(m+az-b/2-c_a\Xi+(d+1)u\) before this correction, now
using its second moment for counting. In either case \(Q'\le Q+\mu e\).

For \(A\), apply the multiplication estimate to the whole block
before projecting. A shell of the field \(X_0 U\) has spatial \(L^2\)
and \(L^\infty\) norms with angular \(L^2\) inside bounded, respectively,
by \(T^{d-du-a\Xi+\epsilon}\) and \(T^{d-du+h\Xi+u/2+\epsilon}\).
To see the second, rescale the frequency by \(V\), write \(\delta=M/(TV)\),
\(\nu=V/T\), and localize the input to radius \(T^\epsilon/\delta\)
in rescaled spatial variables by integration by parts. For \(\delta\ge\nu\)
Cauchy--Schwarz on the shell of volume \(O(\delta^2)\) and the preceding
probability bound cost \(O_\epsilon(T^{2\epsilon}\delta^{-1/2})\)
after removing \(V\). For \(\delta<\nu\) invert the rescaled frequency
in the unit sphere. The denominator now has two transverse coordinates
relative to the line with direction \(c\times\omega\) and offset
\(-\nu c/(2\lambda)\). The transverse kernel has integral \(O(\delta)\)
in absolute value, and the density of offsets is \(O(\nu^{-2})\).
For an annular function \(F\) the line transform satisfies
\[
 \int_{|b'|\lesssim\nu}|\mathcal X_n F(b')|^2\,\mathrm db'\,\mathrm dn
 \lesssim \nu\|F\|_{H^{-1/2}}^2 .
\]
Indeed split into direction caps of width \(\nu\). Only boundedly
many meet each such line. The Fourier slice formula on a cap gains
\(\nu/|\xi|\) by great-circle length. In the transverse variables
convolve this weight with the normalized rapidly decreasing kernel
of width \(\nu^{-1}\), using the cap support and Cauchy--Schwarz.
This bounds the weight by \(C\nu/(\nu^{-1}+|\xi|)\). The cap cutoffs
sum in the corresponding negative half norm by duality and interpolation
of the synthesis bounds at orders zero and one with mass \(\nu^{-1}\).
Inversion on the annulus preserves that Sobolev order. Thus the cost
is at most \(C\delta\nu^{-1/2}\) times the localized spatial norm
with weight \(\langle X\rangle^{-1/2}\), which costs
\(O_\epsilon(T^\epsilon/\delta)\) times the input supremum.
Interpolating to spatial \(L^{2/a}\), multiplying by the \(L^p\)
coefficient of size \(T^{-\sigma}\) and using \(T^{(1-b)/2}\)
on the output proves \(A\).

\smallskip\noindent\emph{The central range and the excess in the rank count.}
For \(1/6\le a\le3/8\) use \(D_0=0\). Combining \(F'\) and \(M_0\)
with weights \(h,a\) eliminates \(\rho\), giving
\[
 F_0-h(Q+\mu e-1)_+/4,\qquad
 F_0=m-c_a b+\tfrac{3a-1}{2}\Xi+(d+h)u .
\]
We verify that the maximum with \(A,M_0\) is at least
\(m_*=am/(3/4-a)\), even when the normal moment for the rank
exceeds the one used to count the retained group. Put \(E'=e-u\).
If \((2-\mu)E'+\Xi\ge Q\), then \(M_0\ge F_0-\mu hu/2\).
Otherwise put \(P=(Q+\mu E'-1)_+/4\). In both cases we can use
\(F_0-\mu hu/2-hP\), taking \(P=0\) in the first case.
Averaging this with \(A\) with weight \(1/(2h)\) on the former gives
\(m+(2a-3/4)\Xi+(d-h/2+3/4-\mu/4)u-P/2\).
For \(P=0\) combine with \(M_0\ge a\Xi\) at the intersection
\(\Xi=m/(3/4-a)\). For \(a\le1/4\) we have \(Q\le1-\mu/2\),
so \(P=0\) automatically. Otherwise the central polynomial comparison
gives \(t>a+1/8\). For
\(\mu=\min(1,1-5(a-.333))\) this yields
\[
 \delta_*:=Q+\mu/2-1
 \le 2a(7/8-a)/(1-a)+\mu/2-1
 \le\min(1/10,3(3/8-a)/2)
\]
by clearing \(1-a\) on the two intervals. In the case \(P>0\),
\(\Xi<2\delta_*/\mu,\quad P\le\delta_*/[2(2-\mu)]\).
Since \(\mu\ge.79\), this gives
\(\Xi+P/[2(3/4-2a)]<1/2<m/(3/4-a)\), proving the gain.
Here \(a=3/8\) cannot occur when \(P>0\).

For \(V\le T^{1/3}\) use \(e\ge2/3\) and \(V^d\le T^{d/3}\)
directly in the first estimate, giving \(2(d+(1-\mu/2)h)/3\).
For high--high use \(\max(a\Xi,\sigma-2c_a\Xi)\ge a\sigma/h\).
A quadratic matrix with its first factor cut at one costs at most
\(T^{d_+-a\sigma/h+\epsilon}\), \(d_+=\max(d,a/2)\), since the
remaining coefficient lies in \(L^{2/a}\) with norm
\(O(T^{-a\sigma/h})\) and interpolation of the field bounds to
\(L^p\) costs \(T^{a/2}V^{d-a/2}\) before summation.
The three products without an inverse cost at most
\(T^{2d_+-\sigma\min(1,p-2)+\epsilon}\) in averaged trace norm
by spatial H\"older with exponents \(p,p,1/a\). The scalar checks
bound each exceptional contribution by the corresponding main bound.
Thus for the central range
\(\mathbb E\Gamma\|\Pi\mathcal R_\varepsilon\Pi\|_{\mathfrak S_1} \lesssim_\epsilon T^{2d-2m_*+\epsilon}\).
All group sums cost logarithms. Below any sufficiently large negative
power one uses the operator norm of the whole remaining tail. In the
linear source the sum over \(|D|/T^2<T^{-10}\) costs
\(O(T^{d-5})\) by the first estimate in~\eqref{eq:band-legs}, and
the elliptic tail beyond \(T^C\) is summable with \(TV^{-\sigma}\).

\smallskip\noindent\emph{Refinements at the two ends.}
For the small \(a\) sector use \(A_s=.675h,\ B_s=(p-2)A_s=1.35a\).
At relative modulation \(T^{-u'}\) split the normalized input at
\(T^{(B_s-u')/(p-2)}\) when \(u'\le B_s\). Above this height the
\(p\)-moment gains \(T^{-(B_s-u')/2}\) in \(L^2\), which together
with \(T^{-u'/2}\) gives \(T^{-B_s/2}\). At \(u'>B_s\) the shell alone
suffices. On the smaller inputs use the pointwise kernel estimate
\(O_\epsilon(T^{3u'/2+\epsilon})\) from spatial localization and
Plancherel. Since \(1/(p-2)>3/2\), the resulting field is bounded
by \(T^{d+A_s+\epsilon}\). On \(|g_H|\le T^{-\sigma+.676h}\)
cut the low multiplier \(X_0^*g_H\) at \(T^{-.676a}\).
The single-leg moment with exponent \(3.96\) gives rank \(O(T^{1-Q})\)
since \(.676a<(1-p/3.96)(\sigma-.676h)\).
On the complement cut at one and use the measure bound
\(T^{-.676hp}\). Add the composed rows for both cuts and the two
correction rows acting on the larger linear inputs. This gives
\(T^{d-B_s/2+\epsilon}\) for each projected remainder source. The
cross terms with a smaller field cost \(T^{2d+A_s-\sigma+\epsilon}\),
and two larger inputs use the bounded corrected matrix. Since
\(A_s+B_s<\sigma\), the compressed trace costs \(T^{2d-B_s+\epsilon}\).

For the larger \(a\) sectors it is useful to keep the measured and
unmeasured bounds on the same group. In particular
\[
 [B_\rho\Pi|Z|^{1/2}]_2^2
 \le [B_\rho\Pi]_2 [B_\rho\Pi Z]_2,\qquad
 [B_\rho\Pi Z]_2\lesssim_\epsilon
 T^{d-M_0+u-G_\Xi+\epsilon}K^W.
\]
The first inequality is Cauchy--Schwarz in the spectral resolution,
the second follows from~\eqref{eq:band-projection} and~\eqref{eq:band-legs}.
In the inverse identity use a difference on one end for the free
inverse, where shell labels agree. For the single correction the
difference may instead fall in the middle. With \(\bar b=(b+b')/2\)
the common right projection then gains
\((1-ar-L_*-\mu/2-\bar b)_+\) on the linear part and
\(2c_a(1-\bar b)+2hD_0\) on the quadratic part. The remaining inverse
term uses both row and column gains separately. These are the origins
of the distinct rank and inverse comparisons in the outer ranges.

\smallskip\noindent\pdfbookmark[3]{Separated arcs and the fourth moment}{guide17}%
\emph{Separated arcs at the beginning of the iteration.}
On the pieces with \(a\ge1/6\), for \(0\le z\le z_0\), take
\(T\asymp K\). Average independently over the rotated frame, the
normalized radius \(\lambda\) and a smooth compactly supported density
on the local M\"obius group near the identity. The conformal factor
of \(\Phi^{-1}\) multiplies both conductivities in the transformed
Dirichlet integral, so the transformed difference is \(f\circ\Phi^{-1}\).
As for inversion, the common exterior factor can be cut off smoothly
in the half-logarithms. All band and body bounds above are uniform
on this family.

Let \(B,C\) be circle points in two short arcs centered at orthogonal
directions. The image of a nonnegative smooth interior angular weight
\(m\) under \(q=\lambda(B-C)\) has smooth positive density
\(\varrho(q)\) on a smaller annulus by rotation and radial integration.
Subdivide the test band into finitely many narrow annuli and choose
\(T\) on each so that \(\psi(q)=1\) throughout the transported band,
with \(\psi\) compactly supported where \(\varrho>0\). For
\(G_\Phi=(g_i\circ\Phi^{-1})|\det D\Phi^{-1}|\), with a cutoff on
\(g_i\) equal to one near the support of \(f\), put
\[
 Z_{\rm f}=-\frac{T m\psi(q)}{(2\pi)^3|q|^2\varrho(q)}
                  \widehat G_\Phi(Tq),\qquad
 \mathcal L=-|Tq|^2\widehat{f\circ\Phi^{-1}}(Tq).
\]
In their averaged Hilbert--Schmidt pairing \(T^3\) cancels the
volume Jacobian. Fourier inversion recovers \(\int f g_i\) after
summation, up to arbitrary power decay by integration by parts off
the transported band.

\smallskip\noindent\emph{The fourth moment on the rectangle.}
With \([Z]_2^2=\mathbb E\|Z\|_{\rm HS}^2\) we claim
\begin{equation}\label{eq:long-fourth}
 [Z_{\rm f}]_2^2\lesssim T^{-1+2w},\qquad
 \mathbb E\|Z_{\rm f}\|_{\mathfrak S_4}^4
       \lesssim_\epsilon T^{-3+4w+2i+\epsilon}.
\end{equation}
The first bound is Plancherel. For the second take the product of
\(T^{-1}Z_{\rm f}\) with its adjoint. Split the two spatial inputs
\(x',y'\) at distance \(r\) dyadically, including the inner ball at
\(r=T^{-1}\). In this calculation write
\(M=(\Phi x'+\Phi y')/2,\quad D=(\Phi x'-\Phi y')/r,\quad N=Tr\).
The Jacobian in these coordinates contributes \(r^3\) times a smooth
density. Write \(B,B'\) as the points at angles \(\pm b\) from
\(B_0\), with \(t_B,t_C\) the unit tangents at \(B_0,C\).
The phase, up to sign, is \(N(P\cdot D+2\lambda r^{-1}\sin b\,t_B\cdot M)\),
where \(P=\lambda(\cos b\, B_0-C)\). We show that the squared
operator norm from \(L^2_{x',y'}\) to \(L^2\) of all parameters and
the two output angles, integrating in the input angle, is \(O(r^4N^{-7})\).

Outside the inner ball we may localize to \(|t_C\cdot D|\) sufficiently
small. On the complement repeated integration in the input angle gives
\(O_j(N^{-j})\) with the same smoothness in the scaled coordinates.
In the squared norm let the second input angle differ by \(u\),
let \(C_u\) be the corresponding point, and put \(R_u=\lambda(C_u-C)/u\),
\(R_0=\lambda t_C\). Primes on \(M,D\) denote the second pair and
\(\Delta\) the first minus the second. The normalized phase is
\(\Xi=P\cdot\Delta D+2\lambda r^{-1}\sin b\,t_B\cdot\Delta M +uR_u\cdot D'\).
Two variations will supply the needed nondegeneracy. At \(b=0\),
\(P\) has three independent coordinates by rotation and dilation.
On its fiber the differential of \(R_0\cdot D'\) has norm bounded
below if \(t_C\cdot D'=0\) and \(|D'|\asymp1\). Indeed take
\(C=e_1,t_C=e_2\). Vary the angles of \(C,B_0\) at opposite unit
speeds, adjusting \(\lambda\) to fix the chord. This detects
\(-\lambda D'_1\), and rotation about \(P\) detects a nonzero
multiple of \(D'_3\).

Next move \(\Phi\) by the infinitesimal conformal field
\(V_v(X)=2(v\cdot X)X-|X|^2v\) centered at \((M+M')/2\).
This is the derivative of
\((X-t|X|^2v)/(1-2t v\cdot X+t^2|v|^2|X|^2)\).
Writing \(\bar D=(D+D')/2\), quadraticity gives
\[
 \dot{\Delta D}=DV_v(\Delta M)\bar D,\quad
 \dot{\Delta M}=\tfrac{r^2}4 DV_v(\bar D)\Delta D,\quad
 \dot D'=-\tfrac12 DV_v(\Delta M)D'.
\]
Here \(P\cdot DV_v(U)D=2v\cdot S_{P,D}U\), where
\(S_{P,D}U=(P\cdot D)U+(P\cdot U)D-(U\cdot D)P\).
At \(b=0\), \(|S_{P,D}U|+|t_B\cdot U|\gtrsim|U|\).
Indeed the skew part has kernel perpendicular to the span of \(P,D\)
when they are independent. The only singular case is \(P\cdot D=0\).
At \(t_C\cdot D=0\) this makes \(D\) normal to the circle plane, and
\(t_B\) detects the kernel since \(P\cdot B_0\ne0\). Compactness
allows the small angular errors above.

For \(|b|\le c_*r\) use \(b/r\) as a free parameter. At zero, replacing
\(R_u\) by \(R_0\), the fiber variations first control \(|u|\) by the
parameter gradient of \(\Xi\), then variations of \(P\) control
\(|\Delta D|\). The \(b/r\) derivative controls \(t_B\cdot\Delta M\)
and the conformal variations control \(S_{P,\bar D}\Delta M\).
Replacing \(\bar D\) by \(D\) costs \(O(|\Delta D|)\).
Thus the gradient dominates \(d'=|\Delta M|+|\Delta D|+|u|\),
also for small \(c_*,|u|\) since the changes cost \(O(c_*d'+u^2)\).
Every higher derivative is \(O_j(d')\) by the mean value formula for
the normalized differences, which also makes \(d'\) comparable with
its value before applying \(\Phi\). Parameter integration by parts
bounds the squared operator kernel by
\(C_j r\int(1+Nd')^{-j}\,\mathrm du\).
Schur's test gives \(Cr^4N^{-7}\) from the Jacobian and seven
integrations. For \(N=1\) the support volumes suffice.

For \(|b|\asymp\delta\gtrsim c_*r\) write \(l=\delta/r\) and
\(W=(2\lambda\sin b/\delta)t_B\). Use \(P,W\) as six coordinates,
leaving a common angle. Indeed their plane and the sign of \(b\)
determine \(B_0\) up to orientation. In the limit \(\delta\to0\) with \(b/\delta\)
fixed one recovers \(\lambda=|P|^2/(2P\cdot B_0)\), then \(C,b/\delta\).
This smooth inverse persists on finitely many charts. Retain the factor
\(\delta\) from angular measure. At fixed \(u,\Phi\) the two frequency
maps are \(N(P,lW)\) and \(N(P-uR_u,lW)\). Their Jacobians are
comparable to \(N^6l^3\) since \(u\) is small. Hence the bilinear form
in the two spatial inputs costs
\(C r^3l^{-3}N^{-6}\)
times the product of their \(L^2\) norms by Cauchy--Schwarz and
Plancherel. Smooth amplitudes are allowed by Fourier series in the six
frequency coordinates and the two pairs \(M,D\). A smooth cutoff or
factor in the additional bounded variable \(l\Delta M\) is allowed
as well, since its Fourier modes merely translate the two frequencies.

To gain the remaining factor \(\min(1,l/N)\) on integration in \(u\),
only \(N>1\) needs attention. Where
\(|\Delta D|+l|\Delta M|\) exceeds a small fixed constant, the
\(P,W\) gradient of \(\Xi\) dominates this sum by shortening the input
arc. Integration by parts and Schur's test in \(D',lM'\) give
\(O(r^3l^{-3}N^{-7})\). Elsewhere attach to the conformal variations
the frequency changes
\[
 \dot P=-\tfrac{lr^2}4 DV_v(\bar D)^tW,\qquad
 \dot W=-2l^{-1} S_{P,\bar D}^{\,t}v .
\]
The first two terms of \(\Xi\) cancel under this differentiation.
For the last, \(l\,\frac{\mathrm d}{\mathrm dt}(R_u\cdot D')\) differs from
\(-2v\cdot S_{P,D'}\partial_W(R_u\cdot D')\) by
\(O(\delta^2+|\Delta D|+l|\Delta M|)\) for unit \(v\).
At \(\delta=u=t_C\cdot D'=0\) the gradient in \(W\) is nonzero
by the fiber calculation. If \(P\cdot D'=0\), rotation about \(P\)
changes \(W\) normally to the circle plane and detects \(D'_3\),
so the gradient has a nonzero normal component and cannot be in
the kernel of \(S_{P,D'}\). Thus the three derivatives for
\(v=e_j\) have a uniform lower bound in norm after scaling by \(l\).

All integrations by parts act at fixed original spatial inputs.
The resulting amplitudes retain bounded derivatives treating
\(l\Delta M\) as an extra variable. Indeed the mean of any smooth
field at \(M\pm rD/2\) equals its value at \(M\) plus \(r^2\)
times a smooth function, and \(lr^2\) is bounded. This controls
derivatives of \(l\Delta M\) by the mean value formula, while the
displayed variations control the scaled phase derivatives. Using
their sum of squares in the denominator gives amplitude bounds
\(C_j(1+N|u|/l)^{-j}\) in the preceding Plancherel estimate.
The nonstationary input angles already have arbitrary decay.
Including angular measure, the resulting bound is
\(C\delta r^3l^{-3}N^{-6}\min(1,l/N)\lesssim r^4N^{-7}/l\).
The angular bands have bounded overlap and \(\sum_\delta l^{-1}\lesssim1\).
Finally the squared norm of the spatial input is
\(O(r^3\|g_i\|_4^4)\) by translation and Cauchy--Schwarz. Summing
the output norms in \(r\) and restoring \(T^4\) gives
\(CT^{-3}(1+\log T)^2\|g_i\|_4^4\), proving~\eqref{eq:long-fourth}
by~\eqref{eq:curve-level}.

\smallskip\noindent\emph{The three bounds on the rectangle.}
Put \(h_0=a(2z-i)\), \(\rho=i+2a(z-i)+\epsilon_R\) and
\(r_0=i+a(z-i)+\epsilon_R\). Write \(G\) for the gain in
\(\mathbb E\|\Pi\mathcal R_\varepsilon\Pi\|_{\mathfrak S_1}
\lesssim_\epsilon T^{2d-G+\epsilon}\).
The comparisons used here are
\begin{equation}\label{eq:separated-tests}
 L_*>\rho,\qquad
 d+h_0+r_0<\min\{G,\ \sigma-h_0,\ (p-2)(\sigma-h_0)\}.
\end{equation}
First use the common projection on the full circle. Writing
\(\mathcal Q^{\rm nl}=\mathcal Q_\varepsilon-\mathcal L\) there,
\[
 \mathcal L=-\mathcal Q^{\rm nl}+\Delta_{12}\mathcal N^{\rm lin}
 +\Pi\mathcal R_\varepsilon\Pi+
 (\mathcal R_\varepsilon-\Pi\mathcal R_\varepsilon\Pi).
\]
Only now restrict to the rectangle. The last term has rank at most
\(2\operatorname{rank}(I-\Pi)\). We decompose the restricted operator
as \(\mathcal L=R_*+D_*+A_*\), with
\[
 \mathbb E\operatorname{rank}R_*\lesssim_\epsilon T^{1-2\rho+\epsilon},
 \quad [D_*]_2\lesssim T^{-1/2+d-h_0-\eta_0},\quad
 \mathbb E\|A_*\|_{\mathfrak S_1}\lesssim T^{d-h_0-r_0-\eta_0}
\]
for some \(\eta_0>0\). The last term gives \(R_*\) by
\eqref{eq:band-projection}, and the compressed term already qualifies
for \(A_*\) by~\eqref{eq:separated-tests}.

For the other terms fix the input tangent \(\nu\) at \(C\), rotate
the frame about it by \(\phi\), and let \(\theta\) be the circle angle
from \(C\) to \(B\). Then
\(k=\tau(B-C)=\tau\sin\theta\,\nu-\tau(1-\cos\theta)C\).
The Jacobian in \((\theta,\lambda,\phi)\) has modulus
\(T[\tau(1-\cos\theta)]^2\asymp T^3\). For \(F\) independent of
\(\theta\), take the supremum at fixed frequency in \(\lambda,\phi\),
apply one-dimensional Sobolev on intervals of length \(\delta\le1\)
in each, then Plancherel. This gives
\[
 \|\widehat F(k)\|_{L^2_{\rm rect}}
 \lesssim T^{-3/2}\delta^{-1}
 \sum_{\alpha,\beta=0}^1
 \|(\delta\partial_\lambda)^\alpha(\delta\partial_\phi)^\beta F\|
                 _{L^2_{\nu,\lambda,\phi,y}},
\]
with a slightly wider parameter window. Bounded angular factors
outside the transform are harmless.

Take \(\eta>0\) small. Each nonlinear free term is \(\tau^2 E^*(g_H)_j(g_H)_k b(g_H)E\)
up to bounded angular factors. The envelope
\(\sup_\lambda(|g_H|+|\partial_\lambda g_H|)\) has \(L^p\) and \(L^2\)
norms \(O(T^{-\sigma})\) by radial Sobolev and compact support.
Below height \(T^{-h_0-\eta}\) use the last display with \(\delta=1\).
This costs \(O(T^{1/2-\sigma-h_0-\eta})\) in mean square norm.
Above it split the two factors between Hilbert--Schmidt operators,
giving mean trace norm \(O(T^{2d-(p-2)(\sigma-h_0-\eta)})\).
These contribute to \(D_*,A_*\), respectively.

In \(\mathcal N^{\rm lin}=(\mathcal L^-)^*\mathcal J^*\mathcal L^+\)
insert a smooth square partition \(\sum\Lambda_\delta^2=1\)
at \(|D|\asymp\delta T^2\), \(\delta=T^{-u}\), including a separate
elliptic outer piece at \(u=0\). For a band \(U\) at \(V\) put
\(J_V=\min(V,T)\) and, in the column \(C\), set
\(Y=e^{-\mathrm i\tau C\cdot y} (\nabla,\tau)A_0\mathcal J^*\Lambda_\delta^2\mathcal L^+(U)\).
Then
\[
 [\Lambda_\delta\mathcal L^\pm(U)]_2\lesssim\delta^{1/2}J_V\|U\|_2,
 \qquad
 \sum_{\alpha,\beta=0}^1
 \|(\delta\partial_\lambda)^\alpha(\delta\partial_\phi)^\beta Y\|_2
 \lesssim J_V\|U\|_2 .
\]
Indeed the shell probability bound following~\eqref{eq:band-legs}
gives \(V^2(T\sqrt\delta)^{-1}\min(1,T\delta/V)\) for \(V\lesssim T\).
The extra multiplier costs \(\delta^{-1/2}\). At fixed relative frequency
the derivatives of the denominator are \(O(TV)\), those of the
numerator \(O(V^2)\), so scaled derivatives preserve the bounds.
For \(V\gg T\) the combined numerator there is \(O(TV)\) with these
derivatives and \(|D|\asymp V^2\). The negative column uses the adjoint.

Let \(u_*=d+h_0+r_0\). Shells with \(u>u_*+2\eta\) contribute
\(O(T^{2d-u_*-2\eta})\) to the mean trace norm by the first
bound and geometric summation. On each remaining shell split
\(P_V H_1\) at \(J_V|P_VH_1|/T=T^{-A}\), \(A=h_0+u+\eta<\sigma\),
then reproject both parts onto a slightly larger band. With
\(e_V=\min((V/T)^d,(T/V)^\sigma)\), the band estimate gives
\(J_V\|P_VH_1\|_q\lesssim T^d e_V\) for \(q=2,p\). On the large part the \(p\)-moment improves the \(L^2\)
bound to \(T^{d-(p-2)(\sigma-A)/2}e_V^{p/2}\).
Thus two large parts cost \(O(T^{2d-u-(p-2)(\sigma-A)})\)
in mean trace norm. The affine expression
\(u+(p-2)(\sigma-h_0-u-\eta)\) exceeds \(u_*\) at both endpoints
\(0,u_*+2\eta\) by~\eqref{eq:separated-tests}.

Otherwise put a small part \(U\) on the left by taking adjoints.
Band localization and mollifier cancellation give
\(\|g_U\|_\infty+\|\partial_\lambda g_U\|_\infty
\lesssim(J_V/T)\|U\|_\infty\lesssim T^{-A}\).
In the linear gradient form a derivative on the incident wave
contributes \(\tau\) times a direction factor, while the other
derivative belongs to \(Y\). Hence the entries are Fourier transforms
of \((g_U)_j Y_l\) at \(k\), multiplied by \(O(T)\) factors.
For the opposite band \(V'\) the rectangle estimate gives
\(CT\,T^{-3/2}\delta^{-1}T^{-A}T^d e_{V'} =CT^{-1/2+d-h_0-\eta}e_{V'}\).
This contributes to \(D_*\). The first shell bound and \(e_V\) allow
both band sums to be restricted to \(T^{-C}\le V,V'\le T^C\) with
arbitrary power accuracy. Logarithmic losses are absorbed by decreasing
\(\eta_0\).

Let \(P_*\) project onto the range of \(R_*\).
By~\eqref{eq:long-fourth} and Schatten H\"older,
\([P_* Z_{\rm f}]_2\lesssim_\epsilon
T^{-1/2+w+i/2-\rho/2+\epsilon}\).
The squared norm of the part of \(Z_{\rm f}\) above singular value
\(T^{-1+w+r_0}\) is bounded in expectation by the fourth moment
divided by the square of this threshold. The chord density and
\eqref{eq:curve-iteration} give \([\mathcal L]_2\lesssim T^{1/2-\sigma-az}\).
Thus pairing \(P_*\mathcal L\) with the whole test and
\((I-P_*)\mathcal L\) with its large part gives the strictly negative
powers \(a(z-i)+i/2-\rho/2\) and \(a(z-i)+i-r_0\), up to \(\epsilon\).
For the remaining pairing use the Hilbert--Schmidt bound on \(D_*\)
and the singular value cutoff against \(A_*\). Both products are
\(O(T^{-\eta_0})\) since \(w=\sigma+h_0\). This proves the desired
gain up to \(z_0\).

\smallskip\noindent\emph{Center averaging and spherical means.}
For \(F\) supported in frequency at \(|\xi|\asymp K\) and radii
in a compact subinterval of \((0,\infty)\), the three-dimensional
local smoothing estimate of~\cite[Theorem~1.1]{openai2026criticalwaves} gives
\[
 \left\|\int_{|y-c'|=r}F(y)\,\mathrm dS_y\right\|_{L^3_{c',r}}
 \lesssim_\epsilon K^{-1+\epsilon}\|F\|_3 .
\]
Indeed the sphere multiplier is \(4\pi r\sin(r|\xi|)/|\xi|\) by
polar integration. Split the sine into two half-waves and use the
\(O(K^{-1})\) multiplier bound for \(|\xi|^{-1}\) on the annulus.
For any cap width \(K^{-1/2}\le\upsilon\le1\) one may replace
\(\|F\|_3\) by \((\sum_\Gamma\|Q_\Gamma F\|_3^2)^{1/2}\) with smooth
enlarged cap projections. Multiply each half-wave by a Schwartz time
weight whose Fourier transform has compact support and whose modulus
is bounded below on the time interval. The normalized spectrum lies within
\(O(K^{-1})\) of the cone. Apply cone decoupling at thickness
\(\asymp\upsilon^2\)~\cite[Theorem~1.2]{bourgain2015decoupling},
then local smoothing on each cap. On \(|r|\asymp l\) the latter
costs \(C_\epsilon l^{1/3}K^{-1}(1+lK)^\epsilon\) times the supremum
of the time weight by scaling, summable over dyadic \(l\).
Sharp sector cutoffs in slope coordinates are products of half-space
projections, bounded on \(L^3\) by the one-dimensional Hilbert transform.

Here the plane averages in \((o,\nu,\theta)\) do give bounded density
in \((c',r)\). Indeed \(\nu\cdot\Phi_o X=\theta\) gives
\(F_0(X)=\nu\cdot(X-o)-\theta|X-o|^2=0\).
The change to \((F_0,o)\) on the incidence manifold \(F_0(o)=0\)
has smooth inverse \(\nu=\nabla F_0(o)\), \(-\theta\) the quadratic
coefficient. Projection onto the normalized polynomials
\(A|X|^2+b\cdot X+c\), \(|b|^2-4Ac=1\), is a submersion since
\(|\nabla F_0(o)|=1\). A further inversion about one of finitely
many exterior points \(q'\) with \(|F_0(q')|\gtrsim1\) makes
\(|A|\gtrsim1\) in the new chart. Such points exist by compactness.
Then \(c'=-b/(2A)\), \(r=1/(2|A|)\) are smooth coordinates on each
sign chart. Coarea contributes \(|X-o|^2\) on the original surface.
Expand smooth weights in the spatial variable first, taking summable
uniform bounds on the coefficients before using the density estimate.

\smallskip\noindent\pdfbookmark[3]{Restoring the short-chord test}{guide18}%
\emph{Restoring the omitted part of the short-chord test.}
Put \(A=2d+\kappa w,\ N_\Pi=2\operatorname{rank}(I-\Pi)\).
The linear term is treated separately. In the remaining free term the
coefficient after division by \(\tau^2\) is smooth in \(g_H\) and vanishes
to second order. Two applications of the fundamental theorem of calculus
write its difference as a sum of products \(g_f g_H\) times bounded
multipliers. In \(\Delta_{12}\mathcal N^{\rm lin}\) subtract one factor
at a time. Thus every product \(U_l^*M_0U_r\) has one difference input
and \(\|M_0\|\lesssim1\). In the latter product insert a smooth square
partition in modulation, which commutes with \(\mathcal J^*\).
By~\eqref{eq:band-projection} its trace against \(D_\Pi Z\) is bounded,
up to an arbitrarily small tail, by
\[
 C\min\{\mathcal K_{N_\Pi}(U_l)\|U_r Z\|_{\rm HS},
          \mathcal K_{N_\Pi}(U_r)\|U_l Z\|_{\rm HS}\}.
\]
Indeed move \(B_\Pi\) to the other factor and use its rank and norm,
then repeat with the adjoint. Neither estimate requires a new projection.

Use \(V_j=T^{1-b_j}\lesssim T\), with \(b_j=0\) on direct or elliptic
inputs. For normalized layers put \(y_j=\Xi_j\) as in~\eqref{eq:band-legs},
so \(y_f\ge z(1-b_f)\) on the difference input. Its squared density after
division by \(T^{-2ay_j}\) has mass \(O_\epsilon(T^\epsilon)\) and height
at most \(CT^{2y_j}\). At modulation \(T^{2-u}\), putting the partial
sum on the left costs \(V_l^2 T^{-1+u/2}\), while the measured input
costs \(T^{1-u/2}K^W\). These factors follow from~\eqref{eq:band-legs},
using~\eqref{eq:short-rank} before taking the square root. For elliptic
inputs both shell factors are \(T\) and the frequency tails sum.
Relative to \(T^A\) the gain in the exponent is therefore at least
\begin{equation}\label{eq:delete-side}
 d(b_l+b_r)+a(y_l+y_r)+\kappa J+b_l-b_r
             -\phi_\mu(2L_*,y_l)/2 .
\end{equation}
Take \(\mu\le1/2\) here, lowering the available normal exponent if necessary.

For comparable bands put \(b_l=b_r=b\) up to fixed factors. Raise
\(y_f\) to \(\max(y_f,z)\), paying at most \(azb\le db\) from the two
frequency gains. Write \(Y\le y\) for the resulting indices, so \(y\ge z\).
Use the smaller index in the partial sum. In the central range \(Q\le2/3\)
and \(\phi_{1/2}(Q,Y)\le-Q+.8Y\), giving precisely the exponent
\(\Delta-bd\) below. For \(a>3/8\) minimize
\(a(Y+\max(Y,z))-\phi_\mu(2L_*,Y)/2\).
Dropping the full trace alternative, the adjacent contribution is minimized
at \(0\) or \(z\), the other at \(z\). The three lower bounds to compare
with \(2d+\kappa W\) are consequently
\[
 L_*+az,\qquad L_*+(2a-1/(2+\mu))z,\qquad
 (1+2L_*)/4+(2a-1/2)z.
\]

For separated bands first use the two unrestricted Hilbert--Schmidt bounds.
For a second bound suppose \(y_l\le y_r\), put \(b=\min(b_l,b_r)\), and
write the product kernel as the Fourier transform of the left coefficient
times the field of the right source, with its incident wave removed.
The output chord has length comparable to \(\max(V_l,V_r)\) by frequency
support. At fixed tangent its axial and transverse coordinates are
\(\tau\sin\theta,\ \tau(1-\cos\theta)\). The Jacobian in
\((\theta,\tau)\) is the second coordinate, and rotation contributes
that coordinate once more. Thus the density in \((\theta,\lambda,\phi)\)
is \(O(T/\max(V_l,V_r)^4)\). In taking the supremum of the Fourier
transform use one Sobolev derivative in each of \(\lambda,\phi\) on
intervals of length \(T^{-u+b_r}\), since each derivative of the
denominator costs \(O(TV_r)\). Plancherel and the spatial \(L^2\) bound on \(X_0 U\) following~\eqref{eq:band-legs} give
\[
 [U_l^*M_0U_r]_2\lesssim_\epsilon
 T^{-3/2+2b+u-b_r+\epsilon}
 T^{d-db_l+hy_l}T^{d-db_r-ay_r}.
\]
Here the left factor comes from the gradient form, whose coefficients
are bounded by \(V_l\) times the input supremum also after a radius
derivative. Pair with \(2\sqrt{N_\Pi}F_Z\) first at fixed center.
Combining with the unrestricted bound, the gain relative to \(T^A\) is
\begin{equation}\label{eq:short-split}
 d(b_l+b_r)+a(y_l+y_r)+
 \max\{u,1+L_*-2b+b_r-y_l-u\},\qquad u\ge\max(b_l,b_r).
\end{equation}
In the central range this is at least \(2db+2ay_l+
\max\{b,(1+L-b-y_l)/2\}\). Minimize first at
\(b=(1+L-y_l)_+/3\) since \(2d<1/2\), then at the endpoints
\(y_l=0,1+L\). This gives \((1+L)\min(2a,(1+2d)/3)\).

For the next range \(3/8<a\le.4432\), the mean of the two entries
of the maximum in~\eqref{eq:short-split} gives the lower bound
\(R(b)=(1+L_*-b)/2+2db+(2a-1/2)z(1-b)\).
Indeed \(dv'+a\max(y_l,z(1-v'))\) is nondecreasing in \(v'\), and
\(a(y_l+\max(y_l,z(1-b)))-y_l/2\) is least at \(y_l=z(1-b)\).
Averaging~\eqref{eq:delete-side} with its reverse at \(\mu=0\)
cancels the frequency ratio and gives
\(S(b)=L_*+\kappa J+2db+(a-1/4)z(1-b)\).
It suffices to compare \(3A\) with \(2R+S\) at \(b=0,1\).

For \(a\ge r_3\) put \(Y'=2a-1/(2+\mu)\).
Here \(0<2a-1/2\le Y'\le a\) and
\((1-2L_*)/4\ge(1/2-1/(2+\mu))t\).
Thus the comparable minimum is at least \(L_*+Y' z\).
If \(b_l\ge b_r\), use~\eqref{eq:delete-side} with \(z(1-b_f)\)
in place of \(z\) and \(d\ge Y' z\). Otherwise write \(q'=b_r-b_l>0\).
Keeping the sign of the frequency ratio gives the two lower bounds
\[
 R(b)+(1/2+d-(2a-1/2)z)q',\quad
 L_*+\kappa J+2db+Y' z(1-b)+(d-Y'z-1)q'.
\]
Indeed the larger height is at least \(z(1-b-q')\).
Weight the first by \(2(1-d+az)/3\) and the second by the complementary
weight. The coefficient of \(q'\) is nonnegative and the rest is affine in \(b\).

For \(V\lesssim K\), summing the first shell estimate over \(M\lesssim TV\)
costs \(T^{-1/2}K^{3/2-\sigma}\). The companion is restricted to
\(M\lesssim TK\), hence costs \(T^d(K/T)^{1/2}\). The difference saves
at least \(K^{az}\) on either side. Thus this case costs
\(T^{d-1}K^{2-\sigma+w-az}\), and shells below \(T\) cost \(T^{A-1}\),
up to small powers. Finally \(U=E^*(\Delta P_V f_o)E\) satisfies
\([U]_2\lesssim T^{-1/2}V^{ar}\) by the chord density.
For \(V\gg K\) the fixed-tangent Jacobian above and~\eqref{eq:observed-column}
give \([UZ]_2\lesssim_\epsilon T^{1/2+\epsilon}V^{-1+ar}K^W\):
the two derivatives cancel the \(V^{-2}\) from the square root of the
density. The two trace bounds are \(T^{-L_*}V^{ar}K^w\) and
\(T^{1-L_*}V^{-1+ar}K^W\). They meet at \(V=TK^{-J}\gg K\),
so linear deletion requires \(ar+\kappa(w-arJ)<L_*\).

\smallskip\noindent\pdfbookmark[3]{The free pairing and angular estimates}{guide19}%
\emph{The free pairing on a moving band.}
For one smooth half-logarithm put \(F=\nabla H_\tau\).
The quadratic free coefficient is
\(\Delta(r_\tau^2)+2\operatorname{div}(r_\tau F)+|F|^2\).
Between free waves the linear-source product equals
\((\Delta H_1)D^{-1}(\Delta H_1)+2r_\tau\Delta H_1+r_\tau D r_\tau\).
Since \(2r_\tau D r_\tau=D r_\tau^2+r_\tau^2D+2|\nabla r_\tau|^2\)
and the outside \(D\)'s vanish, subtraction leaves
\(|\nabla H_1|^2-(\Delta H_1)D^{-1}(\Delta H_1)\).
In higher degrees, after removing \(j=0,1,2\) derivatives the
\(L^1\) cost is \(O(T^{2-j-\min(p,3)\sigma})\) by Taylor's formula.
Moving the derivatives to \(\psi_o\) gives \(O(T^{2-\min(p,3)\sigma}K^{v-2})\).

Set \(A'=\xi\cdot(\xi+k)\), \(Y=|\pi_{k^\perp}\xi|\) and let \(J_0\)
be the distribution function of \(\lambda^2\). The averaged quadratic
difference is
\begin{equation}\label{eq:band-pairing}
\begin{aligned}
 &(2\pi)^{-6}\iint M_T(\xi,k)\overline{\widehat H_o(\xi)}
       \widehat f_o(\xi+k)\widehat\psi_o(-k)\,d\xi\,dk,\\
 &M_T=A'-\operatorname{sgn}(A')|\xi||\xi+k|
 J_0\left(\frac{|k|^2}{4T^2}+\frac{(A')^2}{4T^2Y^2}\right).
\end{aligned}
\end{equation}
Indeed the angular denominator after multiplication by the circle
variable has coefficients \((\sqrt{\tau^2-|k|^2/4}-\tau)Y,A'\)
and \((\sqrt{\tau^2-|k|^2/4}+\tau)Y\). The discriminant is
\(|\xi|^2|\xi+k|^2\). A single root is inside precisely when
\(|A'|>2Y\sqrt{\tau^2-|k|^2/4}\), giving the stated residue.
The substitution \(\xi\mapsto-\xi-k\) gives symmetry for real inputs,
hence polarization. For \(|\xi|\gg T\) the terms combine to
\(-|k|^2Y^2/(A'+|\xi||\xi+k|)\). Cutting both inputs off smoothly at
a large multiple of \(T\) thus costs \(O(T^{-2\sigma}K^{w+3/2})\).
This cancellation and the bound \(2|\xi||\xi+k|\) on bounded bands
justify bounded smooth approximation at fixed \(T\). Sources converge
in Hilbert--Schmidt norm by the shell bounds and free coefficients
in the gradient form converge in \(L^1\). No data for the approximants
are used.

The \(A'\) term pairs the two truncated gradients with \(\psi_o\).
Above \(CK\) both frequencies are comparable, so \(L^p,L^{p'}\)
give \(O_\epsilon(T^{2ar+\epsilon}K^{v-2})\).
Below \(CK\) use two \(L^p\) norms and the test in \(L^{1/a}\)
to get \(O(K^{2d+v-2-2ai})\).
In the second term put \(k=\rho\nu,\ |\xi|\asymp V,\ |\xi+k|\asymp U\).
Its support imposes \(\sin\angle(\xi,\nu)\lesssim U/T\), and the reverse
bound with \(U,V\) exchanged. An angular restriction of width \(\ell\)
on the first input gains \(\ell\) by Cauchy--Schwarz in \(\xi\) and then
in \(\nu\), since the other \(L^2\) norm is translation invariant.
The radial integral costs \(K^{w-1/2}\) by polar coordinates.
For \(V\lesssim\sqrt T\) use \(U\lesssim\sqrt T\). Above this range
replace the term by
\(-|\xi|^2J_0(|\xi|^4/(4T^2Y^2))\) with error \(O(VK)\)
on the same enlarged caps, by differentiation on the transition.
Writing \(l=5/8\) or \(.59\) as specified below, the low bands,
replacement error and remaining bands up to \(T^l\) cost respectively
\[
 T^{-(1-d-ar)/2}K^{w-1/2},\qquad
 T^{-1+d+ar}K^{w+1/2},\qquad
 T^{l-1+l(d+ar)}K^{w-1/2}
\]
up to logarithms, using \(V\|H_{o,V}\|_2\lesssim V^d\) and
\(U\|f_{o,U}\|_2\lesssim U^{ar}\) above unit frequency.

\smallskip\noindent\emph{The two angular estimates.}
Let \(T^l\lesssim V\lesssim T,\ \ell=\min(1,V/T)\).
Divide out \(V^2\). The coefficient and test frequencies occupy parallel
boxes of sizes \(N,N\ell,N\ell\) with \(N=V,K\), respectively. The
derivatives in rescaled coordinates are bounded after removal of \(K^{-2}\),
since the angular cutoff is constant near the axis. A partition into caps
of radius \(\ell\) and Fourier series on these boxes separate the multipliers,
with rapidly summable coefficients and translations by integral multiples
of the dual scales. Write \(Q_I\) for such a cap projection. For original
inputs \(U,F,g\) in place of the two bands and \(g_i\), put
\(H_*=\max(1,(V\ell^2)^{-1})\). The trilinear form including
\(K^{-2}\) but excluding \(V^2\) has the two bounds
\[
 \begin{gathered}
 C K^{-2}\|U\|_2\|F\|_2\|g\|_\infty,\\
 C_\epsilon T^\epsilon K^{-2}\ell^{-1}
 \min\{1,(\sqrt K\ell\sqrt{H_*})^{3/2}\}
 \|U\|_\infty\|F\|_1\|g\|_\infty .
 \end{gathered}
\]
For the first, the second high input lies in an enlarged cap, so use
bounded overlap twice. For the second without the minimum, localize
to a ball of radius \(T^\epsilon/(N\ell)\) by kernel decay. Cauchy--Schwarz
in the cap volume \(O(N^3\ell^2)\) and Plancherel bound the pointwise
square function by \(C_\epsilon T^{2\epsilon}\ell^{-1/2}\) times the
input supremum. Apply this to \(U,g\). Polynomial translation costs are
absorbed by the Fourier coefficients.

To gain the minimum, return to the unsplit radial integral.
At \(y=\Phi_o X\) use the variables of~\eqref{eq:observed-column}
with \(\beta=n\cdot\Phi_o X\), keeping \(n\) and the transverse component
of \(\Phi_o X\) fixed. Changing \(\rho\) to \(\alpha=\rho/(K|Y'-o|^2)\)
gives phase \(-K\alpha(n\cdot(Y'-X)+\beta|Y'-X|^2)\) at the test point \(Y'\).
Each \(\beta\) derivative of a high frequency kernel costs at most
\(CH_*\) in its integrable majorant. In fact the axial argument
\(V\nu\cdot(\Phi_o X-\Phi_o X')\) differentiates to a bounded multiple of
itself plus \(O(V|X-X'|^2)\), and the transverse arguments cost
\(O(V\ell|X-X'|)\). The same bounds hold at higher orders with
Schwartz decay absorbing polynomial factors. Pull back both inputs before
differentiation. Thus repeated integration by parts confines \(Y'\)
to distance \(R=T^\epsilon\sqrt{H_*/K}\) up to rapid decay.
On this ball radial Cauchy--Schwarz and polar Plancherel give
\(C K^{-1/2}R^{3/2}\|g\|_\infty\) in \(L^2_\nu\) for the slice.
The high multiplier in \(L^2_\nu\) costs \(C_\epsilon T^\epsilon
\ell^{1/2}\|U\|_\infty\) by the preceding volume argument, now with
angular area \(O(\ell^2)\) per frequency. This proves the bound.
Interpolation with weight \(a\) on the second estimate and restoration
of the band norms give, up to small powers,
\begin{equation}\label{eq:cap-pair}
 K^{v-2}V^{2ar}\ell^{-a}\min\{1,(\sqrt K\ell\sqrt{H_*})^{3a/2}\}.
\end{equation}

For \(V\ell\gtrsim K\) there is a second estimate. First,
\begin{equation}\label{eq:cap-four}
 \int\Big(\sum_I|Q_I U|^2\Big)^2
 \lesssim_\epsilon T^\epsilon\|U\|_\infty^2\|U\|_2^2 .
\end{equation}
Neighboring directions use bounded overlap and the individual supremum
bound. For directions at unoriented angle \(\theta\gg\ell\), the Fourier
supports of their squared moduli intersect only in a ball of radius
\(C N\ell/\theta\). Smooth one square at \(R=\theta/(N\ell)\)
without changing the integral. At fixed first cap, all its partners at
this angle use a common input box of length \(O(R)\) and transverse
width \(O((N\ell)^{-1})\) up to \(T^\epsilon\) enlargements, because
rotation adds at most \(O(\theta/(N\ell))\) to the length.
On a ball of radius \(R\) transverse Bernstein gives a factor
\(C(RN\ell)^2\) on each global squared \(L^2\) norm. Summing by
Plancherel and dividing by \(R^3\) gives
\(C_\epsilon T^\epsilon\|U\|_\infty^2\) for the smoothed sum.
Schwartz tails are summed on translates of the ball. Integrate against
the first square and sum in the first cap and the dyadic angle.
Input truncation gives the local fourth integral
\(C_\epsilon T^\epsilon |B|\|U\|_\infty^4\) on balls of radius
at least \(1/(N\ell)\).

Apply this local estimate at \(V\) on cubes of side \(1/K\), taking
the supremum of the test square function there. Its fourth power
is bounded by a rapidly weighted local average by reproducing the
\(K\)-band. Sum the cubes and apply~\eqref{eq:cap-four} at \(K\).
H\"older gives the additional bound
\(C_\epsilon T^\epsilon K^{-2}\|U\|_\infty
\|F\|_{4/3}\|g\|_\infty^{1/2}\|g\|_2^{1/2}\).
Interpolate with the first bound with weight \(a\) on this one.
For \(F\) use the mean of the reciprocal exponents \(1/2,1/p'\).
The factor after \(K^{v-2}V^{2ar}\) can therefore be replaced by
\((V^zK^{-i})^{a/2}\).

Write \(V=T^\xi\). Where \(V\ell\gtrsim K\), the smaller
of \(1-\xi\) and \((z\xi-\kappa i)/2\), plus \(2r\xi\), is bounded
by its value at the crossing since \(r<1/2\).
This requires \(\kappa((2-v)(2+z)+a(1-2r)i)>a(4r+z)\).
Use this estimate above \(\xi=2/3,.69\), respectively, for the two
choices of \(l\). Below those cutoffs~\eqref{eq:cap-pair} gives,
after subtracting \(\kappa(v-2)\) and dividing by \(a\),
\[
 3\kappa/4+2r\xi+
 \begin{cases}1-7\xi/4,&\xi\le2/3,\\(\xi-1)/2,&\xi\ge2/3.\end{cases}
\]
The maximum is bounded by the value at \(l\), by checking the two
outer endpoints. Alternatively for \(l=5/8,\ \kappa<1/3\)
use~\eqref{eq:cap-pair} throughout. Where \(H_*=1\) the largest
power occurs at \(\ell=K^{-1/2}\). For \(H_*>1\) the excess divided
by \(a\) is at most \(1-7\xi/4+\kappa/4<0\).
This gives precisely \(\kappa(2-v+ar-a/2)>2ar\).
Together with the bounds for the compressed and deleted terms these
estimates give a power saving for \(\int f g_i\) whenever the indicated
strict scalar comparisons hold.

\smallskip\noindent\pdfbookmark[3]{The central polynomial and its parameters}{guide20}%
\emph{The comparison on the central polynomial piece.}
We detail how two complementary estimates for the discarded response give
a strict gain on \(1/6\le a\le3/8\). They use the same projection and the same
test. Let \(t=P(10(a-1/4))\), \(d=at\), \(\sigma=1-d\) and write
\[
 L=\frac{a-d}{1-a},\qquad Q=2L=\sigma p-2,\qquad
 r=t-z,\quad w=\sigma+2az-ai,\quad v=w+i,\quad J=1-2i/3 .
\]
Here \(0\le i\le z\le t\) are the amplitude and progress parameters of
\eqref{eq:curve-level}. Use \(K=T^\kappa\), \(\mathcal B=2d+\kappa(w-J)\).
For short chords the choices used in the comparison are \(\kappa=aN/D\) with
\[
 (N,D)=
 \begin{cases}
 (4r+z+10^{-8},\ (2-v)(2+z)+a(1-2r)i),&a\ge.304,\ z\le z_c,\\
 (2r+10^{-8},\ 2-v+ar-a/2),&\text{otherwise}.
 \end{cases}
\]
Here \(z_c=z_0+9(t-z_0)/16\). The short-chord interval is \(z_0\le z\le t\),
where \(z_0\) interpolates \(L-.000045\) quadratically at the two ends and
midpoint of each consecutive interval in the list
\[
 1/6,\ .175,\ .19,\ .2,\ 12/55,\ .235,\ .25,\ .27,\ .29,\
 .304,\ .32,\ .333,\ .35,\ .365,\ 3/8 .
\]
The long-chord comparison is required up to \(z_0\).

For two comparable input bands at \(T^{1-b}\), \(b\ge0\), let \(T^{2-u}\)
be the modulation size, \(0\le u\le1\). Denote the normalized input amplitude
exponents by \(Y\le y\), \(y\ge z\). These are independent of the test level \(i\).
The starting exponent for the error is bounded by \(\Delta-bd\), where
\(\Delta=\mathcal B-L-a(Y+y)+.4Y\).
A negative exponent gives the gain. It remains to consider \(\Delta\ge bd\).
Set \(\mu=\min(1,1-5(a-.333))\), \(\alpha=(2\mu-1)/4\).

\smallskip\noindent\emph{Wide modulation shells.}
Take \(N_\Pi=2\operatorname{rank}(I-\Pi)\). By~\eqref{eq:band-projection}
we have \(\sup_o\mathcal N_\mu(N_\Pi)\lesssim_\epsilon T^{1-Q+\epsilon}\).
Interpolating the bounds in~\eqref{eq:shell-norms} with weight
\(2\mu-1\) on the last gives
\(\|K^{-w+\alpha}F_Z\|_{L^2_oL^{1/(\mu-1/2)}_\omega}\lesssim T^\epsilon\).

For a shell factorization \(U_l^*M_0U_r\) with \(\|M_0\|\lesssim1\),
apply the singular vector bound with \(\theta=1/2\) and the variational
characterization of the partial sums to obtain
\(|\operatorname{tr}(U_l^*M_0U_rD_\Pi Z)| \lesssim F_Z\,\mathcal K_{N_\Pi}(U_l)\mathcal K_{N_\Pi}(U_r)\).
This controls both images of the same discarded operator regardless of the dependence
of \(Z\) on \(\Pi\). For adjacent arcs the reciprocal exponents in the normal
average are \(1-\mu,\mu-1/2,1/2\), summing to one. For separated arcs the
corresponding squared weight is allowed since \(2(\mu-1/2)+(1-\mu)=\mu\le1\).
Write \(G=K^{-w+\alpha}F_Z\). Use the adjacent and nonadjacent
parts of the Gram operator in the proof of~\eqref{eq:short-rank}.

On a band \(M\) the section maximum in \(L^2_{o,\omega}\) costs the
smaller of \(CM\) from the mass and \(C_\epsilon M^{-1/4+\epsilon}T^Y\)
from the wave estimate. Split at \(M=T^{.8Y}\) and use the three
exponents above. The near part weighted by \(G\) is at most
\(C_\epsilon T^{-Q+.8Y+\epsilon}\). For the other part apply
Cauchy--Schwarz to \(G\sqrt{N_\Pi}\) and \(\|N_\infty\|_{\rm HS}\)
to obtain \(C_\epsilon T^{-(1+Q)/2+Y+\epsilon}\).
The first bound dominates for \(Y\le5(1-Q)/2\). Above this threshold
use the full Hilbert--Schmidt bound, since \(Q\le2/3\).
The other factor has the same estimate with \(Y\) replaced by \(y\).

In the two partial sums each frequency numerator costs \(V_0^2\)
and the denominator costs \(T^{-1+u/2}\), where \(V_0=T^{1-b}\).
Thus compared with two \(V_0\) factors the cost is \(T^{u-2b}\).
We may drop the remaining gain \(bd\) in this bound. The resulting sufficient comparison for \(u<b+\delta\) is
\begin{equation}\label{eq:shell-wide}
 \mathcal B+\kappa(J-\alpha)+u-2b<2L+(a-.4)(Y+y).
\end{equation}

\smallskip\noindent\emph{Thin modulation shells.}
For \(u\ge b+\delta\), set \(\eta=T^{-\delta}\).
We replace the first squared bound by
\(T^{-Q+.8Y-.2\mu\delta+\epsilon}\) when \(b+\delta<1/2\) and
\begin{equation}\label{eq:shell-thin}
 (1+1.1\mu)\delta<.4Y,\qquad (3+.2\mu)\delta<.5-L-.2Y .
\end{equation}
The mechanism is a restriction to the band
\(|\omega\cdot\xi|\lesssim\eta T^{1-b}\) for the relative frequency.
On spatial cells of diameter \(\eta\) the normal changes by \(O(\eta)\).
The error from a separated frequency cutoff can be integrated by parts at scale
\(T^{1-b}\eta^2\), a positive power of \(T\). On an \(\eta\)-net of normals
a fixed frequency belongs to \(O(\eta^{-1})\) equatorial strips, by area comparison.
Write \(V_0=T^{1-b}\). The imaginary part of the modulated denominator
is \(-2T\lambda\,\omega\cdot\xi\) since the incident carrier is perpendicular
to \(\omega\). Localize the normalized input \(F\) in the original coordinates
on cells of diameter \(\eta\), writing \(m_A=\|F_A\|_2^2\) with \(\sum_A m_A\lesssim1\).
For each normal cell pull its center back by the orthogonal part of the
chart derivative at the spatial center, then choose the nearest direction
\(e\) of an \(\eta\)-net. Project \(F_A\) to the enlarged annulus and
\(|e\cdot\xi|\lesssim\eta V_0\), obtaining \(f_{Ae}\).
The error off the enlarged cell decays by the kernel bound, and integration
by parts inside gains \((V_0\eta^2)^{-1}\) at each step on the complementary
frequencies. Consequently
\[
 m_{Ae}=\|f_{Ae}\|_2^2\lesssim m_A,\qquad
 \sum_e m_{Ae}\lesssim\eta^{-1}m_A,\qquad \|f_{Ae}\|_\infty\lesssim T^Y .
\]
A positive convolution majorant for the square has kernel
\(C_jV_0^3\eta\langle V_0\pi_{e^\perp}X,V_0\eta\,e\cdot X\rangle^{-j}\).
The derivative of the chart varies by \(O(\eta)\), which preserves this
bound after a fixed enlargement. For fixed center and cell each \(e\) is
used only a bounded number of times. Thus summing the squared density
norms over normal cells costs at most \(CT^{2Y}\eta^{-1}\).
The nonadjacent part costs \(T^{-(1+Q)/2+Y+\delta/2+\epsilon}\),
within the required bound by~\eqref{eq:shell-thin}.

For adjacent arcs remove the carrier and smooth the densities positively
at scale \(T^{-1/2}\). Since \((V_0\eta)^{-1}\ll T^{-1/2}\), the projected
density \(D_{Ae}\) of mass \(O(m_{Ae})\) is bounded by a constant times
the corresponding smoothed full density \(D_A\) of mass \(O(m_A)\).
Both have height \(O(T^{2Y})\). This allows us to replace the projected
densities by the full ones when bounding the positive low frequencies
outside the cells retained below.

We next estimate the contribution from separated triples. In each selected
section retain the projected density on a fixed number of cells with largest
low frequency masses, enough to cover all cells meeting any two balls of radius
\(C\eta\). Let \(m_R\) be the remaining mass. For three successive choices
of cells, excluding the \(C\eta\)-balls of previously chosen points, there is
mass at least \(m_R\) at each choice. Thus the separated triples have total
weight at least \(m_R^3\). Write \(\Phi_o X=(X-o)/|X-o|^2\),
\(\xi_i=\Phi_o X_i\), \(p_i=\Phi_{X_1}X_i\) for \(i=2,3\) and \(o'=\Phi_{X_1}o\).
On fixed charts separated from the inversion centers,
\[
 |(\xi_2-\xi_1)\times(\xi_3-\xi_1)|
 \asymp\prod_{i<j}|X_i-X_j|\,\operatorname{dist}(o',\operatorname{line}(p_2,p_3)).
\]
Indeed the vectors \((\xi_i-\xi_1)/|\xi_i-\xi_1|^2\) are obtained from
\(p_i-o'\) by one similarity of ratio \(|X_1-o|^2\).
Use the area formula for the triangle with vertices \(o',p_2,p_3\)
and the inversion distance formula to recover the displayed comparison.
If the points lie within \(O(M^{-1})\) of one plane containing the direction
\(\omega\), the scalar product of the cross product with \(\omega\) is bounded
by \(C/M\) times the longest side. Cancel that side. The other two sides
are at least \(c\eta\) each. The normal band bound, followed by integration
of the reciprocal distance to a line over a fixed three-dimensional ball,
gives a parameter measure \(O(M^{-1}\eta^{-2})\).
With three kernels bounded by \(CM\) and a normalized total density, Fubini
gives \(\|m_R\|_3\lesssim M^{2/3}\eta^{-2/3}\).

For the retained cells the positive low-pass kernel has height \(O(M)\).
At fixed center their selected mass is bounded pointwise and has normal
mean \(O(\eta)\), by summing \(O(\eta^2)m_{Ae}\) over cells and directions.
Interpolation gives \(CM\eta^\mu\) in \(L^{1/\mu}_\omega\).
For a fixed pair \(A,e\) the parameter measure on a ball of radius
\(\rho\) is at most \(C\eta\rho^2\). The center contributes \(O(\rho)\)
as above and the intersection of a cap of radius \(O(\eta)\) with the
great-circle strip of width \(O(\rho)\) has area \(O(\eta\rho)\).
The high-pass remainder has mean square at most
\[
 C_\epsilon M^{-1/2+\epsilon}\eta T^{2Y}\sum_{A,e}m_{Ae}
 \lesssim_\epsilon M^{-1/2+\epsilon}T^{2Y}.
\]
Here one sums the wave estimate above \(M\) and uses first-order
cancellation of the low-pass difference below \(M\). Only a bounded
number of cells are retained at a parameter. For the other cells the
signed high-pass term of the full densities is the whole sum minus
the retained cells. The whole sum uses their bounded total mass and
height, and the retained sum uses the same estimate cell by cell.
This gives \(T^YM^{-1/4+\epsilon}\) for the remainder.
Take \(M=T^{.8Y+.8\mu\delta}\). The first two powers agree up to the
arbitrarily small loss. The third is at most \(T^{.8Y-.2\mu\delta}\)
by the first inequality of~\eqref{eq:shell-thin}. Coupled with the normal
rank bound this gives the saving \(.1\mu\delta\) after taking square roots.

\smallskip\noindent\emph{Closing the two comparisons.}
Write \(q=10/\mu\). For any remaining amplitudes satisfying
\[
 (1/d+q)\Delta<1/2,\quad
 (1+1.1\mu)q\Delta<.4Y,\quad
 (3+.2\mu)q\Delta<.5-L-.2Y,\quad
 (q+1)\Delta+.4y<L-\kappa(J-\alpha),
\]
choose \(\delta=q\Delta+\epsilon'\) with \(\epsilon'>0\) sufficiently small.
The first inequality uses \(b\le\Delta/d\) and ensures \(b+\delta<1/2\).
The next two give~\eqref{eq:shell-thin}, and \(\Delta-.1\mu\delta<0\).
In the wide case \(u-2b<\delta-b\le\delta\), so substituting the definition
of \(\Delta\) reduces~\eqref{eq:shell-wide} to the last strict comparison
with the small additional loss \(\epsilon'\). The alternatives thus allow a
common positive gain at fixed parameters.

\smallskip\noindent\emph{Admissible amplitudes.}
We verify the four comparisons just used. Write \(c=2a-.4\),
\(H_0=\mathcal B-L\), \(R_0=\kappa J+10^{-8}\) and \(X=(Y+y)/2\).
For \(a\le12/55\) use the following cutoffs, reading consecutive
intervals in order.
\[
\begin{array}{c|cccc}
a &[1/6,.175]&[.175,.19]&[.19,.2]&[.2,12/55]\\ \hline
 g_*&.0092&.007&.005&.0035\\
 Y_+&.282&.286&.29&.29
\end{array}
\]
In the range \(.12\le Y\le Y_+\) we may subtract
\(g=\min\{g_*,(.4Y-R_0)_+/6\}\) from the starting exponent.
Here is the argument when \(g>0\). Set
\(H_1=.8Y-2g-10^{-9}\), \(m=.8Y+8g+.0002\), \(\beta=m+.0001\).
Smooth the positive density at \(T^{-m}\). The maximal plane integral
of its smooth part has angular \(L^3\) norm cubed
\(\lesssim_\epsilon T^{2Y+\epsilon}\). Indeed on a band \(M\) use
the \(O(M)\) bound and \(O(M^{-1/2}T^Y)\) in \(L^2\) by polar
coordinates and Cauchy--Schwarz. The high-pass error costs
\(T^{Y-m/4+\epsilon}\) in the two-parameter section norm, below \(T^{H_1}\).
The positive smooth kernel allows changes of direction by \(4T^{-\beta}\)
with fixed enlargement of the chart.

At section height \(T^b\ge T^{H_1}\) (here \(b\) is a height exponent)
use caps of radius \(R=K^{-J}\). Call a cap dense if the enlarged
level occupies more than the fraction \(T^{-e_b}\) of its fivefold
dilate, where \(e_b=b-H_1+10^{-9}\). There are
\(O_\epsilon(R^{-2}T^{2Y-3b+e_b+\epsilon})\) such caps. Each confines
the normal to a strip of width \(O(R)\), so the \(L^2\) rank estimate
gives squared cost with exponent
\(-Q+b+(\kappa J+2Y-3b+e_b)/2\le -Q+.8Y-2g\).
On the other caps the measurement column gains \(T^{-e_b/2}\).
In fact put \(\rho_*=K^{-2i/3}\) and localize the two spatial points
at distance \(\rho\ge K^{-1}\), grouping the inner ball with the first band.
Substitute the observation point in the intercept before taking direction
derivatives. Each derivative of the phase costs \(O(K\rho)\).
The rescaled order-two Sobolev bound on caps of radius \(1/(K\rho)\)
therefore costs at most
\(C T^{-e_b/2}\max(1,\rho/\rho_*)\,(K\rho)^{-1} \min(K^w,K^v\rho^{3/2})\).
Indeed~\eqref{eq:observed-column} controls the rescaled Sobolev
norm. On caps of radius \(s'=(K\rho)^{-1}\) the occupied fraction
is \(O(T^{-e_b}\max(1,R/s')^2)\), by covering with \(R\)-caps if
\(s'\ge R\) and by inclusion otherwise. Here \(R/s'=\rho/\rho_*\).

Sum at \(\rho_*\) to get \(T^{-e_b/2}K^{w-J}\) up to logarithms.
Thus \(b-e_b=H_1-10^{-9}\) suffices in the squared bound. For the
term in which the projection mixes directions outside the enlarged
level, put \(A=2d+\kappa w\) and \(u_0=A-2aY+.0001\).
For \(u\ge u_0\) the Hilbert--Schmidt estimates give exponent
\(A-2aY-u<0\). Otherwise the actual chord has length at least
\(c'T^{1-\beta}\), since the measurement changes it by \(O(K)\).
The square root of the chord density with its inverse multiplier
is then \(O(T^{-3/2+2\beta})\). The exponent becomes
\(A-2aY-1-L+2\beta+u+Y<0\), checked at \(u_0\).
This step uses no preservation of angular support by the projection.

For \(a\le12/55\) the comparisons below and above the selected heights
are \(H_0<az+(a-.4)\cdot.12\) and
\(H_0<-.25L+(2a-.25)Y_+\). At the cap \(g=g_*\) use
\(\mathcal B<(1+10a)L/3+(1+c/.15)g_*\) for \(a\le.2\)
and \(H_0<cz+g_*\) otherwise. Indeed for \(a\le.2\) combine
\(2aY+L-.4Y+g_*\) with \(2aY+3L/4-Y/4\) from the rotated partition.
Their maximum is minimized at \(Y=5L/3+g_*/.15\). A remaining pair therefore
satisfies \(\Delta\ge0\) and, for \(a\le12/55\),
\(6\Delta\ge .4Y-R_0\).
Write \(X'=\max(X,z)\). Since \(X-Y\ge(z-X)_+\), we obtain
\[
 \Delta=H_0-cX-.4(X-Y)\le H_0-cX',\quad
 X'\le X_+=
 \begin{cases}
 (H_0+R_0/6)/(c+1/15),&1/6<a\le12/55,\\
 H_0/c,&a>12/55 .
 \end{cases}
\]
At \(a=1/6\) the cleared comparison gives \(H_0+R_0/6<0\)
and there is no remaining pair. On \(z\ge z_c\) the corresponding
cleared upper bound is strictly below \(z\). Elsewhere take
\[
 g_0=\begin{cases}H_0-cX_+,&a\le.2,\\ H_0-cz,&a>.2,\end{cases}
 \quad
 Y_-=\begin{cases}.12,&a\le.19,\\ z-(H_0-cz)/(.4-a),&a>.19.\end{cases}
\]
Then \(\Delta\le g_0\) and \(Y\ge Y_-\) since \(y\ge z\).
In the first three comparisons use \(g_0,Y_-,X_+\) as upper,
lower and upper bounds for \(\Delta,Y,Y\), respectively. For the last,
\((q+1)\Delta+.4y\le(q+1)(H_0-cX')+.4X'\).
The slope in \(X'\) is nonnegative up to \(12/55\) and nonpositive
thereafter, so take \(X_+\) and \(z\), respectively. This leaves four
scalar inequalities independent of the two input heights.

For the scalar comparisons on the central interval the one-variable Bernstein
test above applies in each variable after subdivision. In particular, after
clearing positive denominators the amplitude inequalities affine in \(i\)
only need to be checked at \(i=0,z\). Map each parameter interval to
\([0,1]\) and apply the Bernstein conversion first in \(a\), then in the
normalized progress variable. Start on the listed intervals with \(z\) interpolated between
\(z_0,z_c\) or \(z_c,t\). For a polynomial with Bernstein row
\((b_0,\ldots,b_N)\) form successive rows by replacing neighbors by
their arithmetic means. The first and last entries, the latter taken
in reverse order, give the two half-intervals by the binomial theorem.
Accept a rectangle when the smallest coefficient is positive.
Otherwise bisect the progress coordinate twice and the \(a\) coordinate
once in cyclic order, skipping a constant coordinate. This procedure
terminates by depth \(22\) for these comparisons. The central comparison uses \(65\,730\) positive
coefficients and constants, counted with repetitions.

\smallskip\noindent\emph{The separated arcs and the choice of scale.}
For the central polynomial use \(\mu=D_0=0\), \(G=2m_*\) in the
separated-arc estimate. For \(r_2\le a\le.4432\) use \(D_0=0\) and
\[
 z_0=\begin{cases}
 .30668+.7564(a-.385),& a\le.385,\\
 .29265-(1403/1500)(a-.4),& .385<a\le.4,\\
 .29265-1.3117(a-.4)-2.676(a-.4)^2,&a>.4 .
 \end{cases}
\]
For \(r_3\le a<1/2\) use \(D_0=.13\) for separated arcs and let
\(z_0\) be the cubic Taylor polynomial of \((2-6at-.000044)/(3-a)\)
at the left node of each quadratic. In both outer intervals take
\(\mu=0\) on separated arcs and
\(G=2m+\gamma z,\quad \gamma=\min(4a-3/2,(3a-1)/2)\).
We justify the gain \(\gamma z\) in~\eqref{eq:separated-tests}. Write \(c=c_a\) in scalar
comparisons and \(g=4a-3/2\). Weight \(F_0,A\) by \(4c/h,1-4c/h\).
This gives \(m+gb+(d-h/2+6c)u\ge m+gb\).
The corrected inverse minus \(\mathcal J^*\) gains
\((c+hD_0/2)(1-b)\) at each end by the shell cutoff, including the
single correction. Thus the two gains beyond \(2m\) total at least
\(2\min(g,c+hD_0/2)\ge\gamma z\).
For \(\mathcal J^*\) only equal \(b\)'s pair. Reassemble the amplitude
layers before differencing the two products. If the difference is in
the source, \(\Xi\ge z(1-u)\) in \(F_0\) gives the excess
\(\max\{2gb,(3a-1)z/2+(g-c)b\}\ge\gamma z\)
by comparing \(b=0,z/2\). For the linear body difference write
\(D_f=m+az-b/2-c\Xi+(d+1)u\), the second-moment gain above.
Combine \(D_f,F_0,A\) with weights \(\gamma/a,(4c-2c\gamma/a)/h\)
and the remainder. The \(\Xi\) coefficient vanishes, the \(u\)
coefficient is positive and the gain is at least
\(m+\gamma z+(g-2\gamma)b\), enough with the opposite end.
The low and high gains exceed \(m+\gamma z_0\), using the low
cutoffs \(T^{1/3},T^{19/50}\), respectively, on the two intervals.
Indeed the lower bounds to compare are \(2(d+h)/3\) or \(31(d+h)/50\)
and \(a\sigma/h\). The terms without an inverse use
\(\sigma>2(m+\gamma z_0)\).

Consequently the separated-arc tests reduce, with
\(\epsilon_R=1/50000\) on the central and last intervals and
\(10^{-8}\) on the intervening one, to
\[
 \begin{gathered}
 L_*>z_0+\epsilon_R,\qquad G(z_0)>d+(1+a)z_0+\epsilon_R,\\
 \theta(\sigma-2az_0)>d+3az_0+\epsilon_R,\qquad
 \theta(\sigma-az_0)>d+(1+a)z_0+\epsilon_R,\quad
 \theta\in\{1,2a/h\}.
 \end{gathered}
\]
Here one takes \(i=0,z\) and then \(z=z_0\).
On short chords write \(A'=2d+\kappa w\) locally.
On the central piece the trace and separated bands require
\[
 A'<2m_*,\qquad A'<2a(1+L),\qquad 3A'<(1+2d)(1+L).
\]
On the direct intervals between \(1/6\) and \(.4432\) use \(D_0=0\), \(\kappa<1/3\), with the two
choices of \((N,D)\) above. On the last four quadratics always use the
first choice, replacing \(10^{-8}\) by \(10^{-5}\), and
\(\kappa<19/50\). The common free-term comparisons are
\[
 \begin{aligned}
 2\sigma&>\kappa(w+3/2),&
 (1-d-ar)/2&>\kappa(w-1/2),\\
 1-d-ar&>\kappa(w+1/2),&
 1-l-l(d+ar)&>\kappa(w-1/2),
 \end{aligned}
\]
where \(l=5/8,.59\), respectively. We have \(2-v>2d\) in the
first case and \(2-v+2ai>2d\) in the second. For the first choice
of \((N,D)\) one checks \(\kappa(2-v)>2ar\) and
\(\kappa(2-v-3a/4)>a(2lr-C_l)\)
where \(C_l=3/32\) for \(l=5/8\) and
\(13/400\) for \(l=.59\).
The short-input and bottom tests are
\(d+\kappa(2-\sigma+w)<1\) and \(A'<1\). In the last range subtract
\(az\) inside the first parenthesis, using the \(L^2\) difference bound
on the input, hence a saving at least \(K^{az}\) after summation
over the bands up to \(K\) or on the opposite, higher input.

\smallskip\noindent\pdfbookmark[3]{Measured columns on the outer intervals}{guide21}%
\emph{Measured columns on the two outer intervals.}
We specify the spatial estimates needed in addition to
\eqref{eq:band-legs}. Write \(M\) for any available unmeasured gain
and \(M'\) for a gain in
\([B_\rho\Pi Z]_2\lesssim_\epsilon T^{d-M'+\epsilon}K^W\).
For the square of the norm with half the measurement on this side the exponent is
\(2d+\kappa W-M-M'\). On the same singular group one may use
\(M'\in\{M_0-u+G_\Xi,\ A-au-he/2+aG_\Xi\}\).
Indeed the input field with \(Z\), after removal of the carrier, has
\(L^2_X,L^\infty_X\) bounds with the parameter \(L^2\) norm inside,
after extracting \(T^{d-du}K^W\), of
\(T^{-a\Xi+u-G_\Xi},\quad T^{h\Xi+(e+u)/2}\)
up to small powers. The first follows from~\eqref{eq:band-legs}
by restoring \(X_0\). For the second put \(\delta=T^{1-e}/V\)
for \(V\lesssim T\). The multiplier on the relative annulus has
height \(O(V/\delta)\), derivative scale \(V\delta\), volume
\(O(V^3\delta^2)\), and \(L^2_{\lambda,\phi}\) norm \(O(T)\)
at fixed tangent and frequency by the denominator integral above.
Localize its input to radius \(T^\epsilon/(V\delta)\) by kernel decay.
Cauchy--Schwarz on the support, Sobolev in \(\lambda,\phi\) on the
input alone, Plancherel and~\eqref{eq:observed-column} give the factor
\(V^{3/2}\delta T(V\delta)^{-3/2}=T\delta^{-1/2}\)
before \(V^{-\sigma}\). Direct and elliptic columns use the same
estimate with \(u=e=0\). Interpolate with weights \(a,h\), multiply
by the \(L^p\) envelope and project on the left, using
\eqref{eq:band-projection} on the right. This proves the second option.

For \(a\ge.435\) use \(G_\Xi=(\beta-\Xi)_+\), \(\beta=\kappa(1-J)\).
In fact the demodulated column \(\mathcal B_o\) also satisfies
\(\|\mathcal B_o(y)\|_{L^2_{y,o,\nu,\lambda,\phi}}\lesssim K^{w-1}\)
on the working ball, including one derivative in each of
\(\lambda,\phi\). For the signed chord
\(k=\rho'(1-(\rho')^2/(4\tau^2))^{1/2}\nu-(\rho')^2c_{\rm in}/(2\tau)\),
where \(c_{\rm in}\) is the incident direction, the longitudinal
derivative is comparable to one. The other displacement and its
parameter derivatives cost \(O(K^2/T)\). Expand the transverse phase
on the fixed ball in a Fourier series with rapidly decreasing bounds.
Use the spatial \(L^2\) norm of the column on the ball before multiplying by the supremum of the
input. Longitudinal Plancherel followed by rotation
averaging leaves
\(C\sum_{|\alpha|\le2}\int|\xi|^{-2}
 |\partial^\alpha\widehat g_o(\xi)|^2\,d\xi\lesssim K^{2w-2}\).
The ratio to the first input bound is
\(T^{(a+h)\Xi}K^{J-1}\), proving the asserted saving.

\smallskip\noindent\emph{The interval \(r_2\le a\le.4432\).}
Use \(\mu=1/2\) through \(a=.41\), then \(\mu=1/a-2\).
At endpoints shared by two schemes use either one throughout.
Put \(\lambda_0=1/(3-\mu)\), \(h_\mu=(1-\mu/2)h\) and
\(P_e=(Q+\mu e-1)_+/4\).
In \(M_0\) one may drop \(\rho\) and bound \(\eta\) by \(\mu e/2\).
Taking weights \(\lambda_0,1-\lambda_0\) on the two options for
\(M'\) (temporarily dropping \(G_\Xi\)) eliminates \(e\).
Taking the maximum with the first option also gives
\(h_\mu[e-2\lambda_0(L+b-\Xi+u/2)]_+\).
Since \(Q\le1-\mu/2\), this pays for \(P_e\) except at most
\(\mu\lambda_0(2b+u)/4\).
For \(a\le.41\) instead use \(F_0-\mu hu/2\) for \(M\). If \(e-u\ge1/2\) this follows from \(M_0\), otherwise
\(P_e\le\mu u/4\). Substitution gives
\[
 M+M'\ge2m-.4(a-d)+(3-14c)b/10
       +(31a-11)\Xi/10+(40d+1-21a)u/20 .
\]
Thus the square exponent is at most
\(H_c=4d-1+\lambda_0(a-d)+\kappa W<0\) here.

Above \(.41\) put
\[
 \begin{aligned}
 X&=(3a-1)/2+\lambda_0a-2(1-\lambda_0)c,\\
 B_j&=(1-\lambda_0)/2-(1+\lambda_0)c-j\mu\lambda_0/2,\\
 U_j&=2d+h-(1-\lambda_0)(h/2+a)-\lambda_0-j\mu\lambda_0/4
 \qquad(j=h,1).
 \end{aligned}
\]
Using \(M=F_0-hP_e\) gives square exponent at most
\(H_c-B_h b-X\Xi-U_h u\).
For the source difference \(X\Xi+U_hu\ge Xz\).
For the body difference take \(X/a\) of \(D_f-P_e\) and
the rest of \(F_0-hP_e\). The bound becomes
\(H_c-Xz-(B_1-X)b-X\Xi/2-(U_1+X)u\).
Here \(0<X<a,\ U_h>Xt,\ U_1+X>0\).
Thus both differences cost at most \(H_c-Xz-(B_1-X)b\).

For \(a\le.435\) the ordinary bound is \(H_o-B_o b\),
\(H_o=H_c,\ B_o=B_h\). For \(.435\le a\le.4432\) use
\(H_o=4d-1+\kappa(W+hJ/2),\quad B_o=1/16\).
We prove the bound \(H_o-B_o b-(7a-3)\beta/2\) on this last interval.
If \(e\le2/3\), the localization radius used above is \(o(K^{-1})\).
Expand the column on that ball in \(K(y-\Phi_o X)\).
Each coefficient, including the \(\lambda,\phi\) derivatives, has
\(L^2\) norm \(O(K^W)\) and first tangent derivative
\(O_\epsilon(K^{w+\epsilon})\), with rapid decay in the series index.
Indeed on the distance shell \(\rho'\) the derivative costs
\(1+K\rho'\) after substitution of \(X\) in~\eqref{eq:observed-column}.
The integral of its squared parameter supremum on any great circle
is \(O_\epsilon(K^{2W+J+\epsilon})\) after center averaging, even
for a circle chosen separately at each center. This follows by
one-dimensional Sobolev in each parameter and the trace inequality
\(\int_{\rm circle}|b'|^2\lesssim\|b'\|_2(\|b'\|_2+\|\nabla b'\|_2)\)
on the sphere, obtained by integrating along meridians.
In the line-transform calculation for \(A\), extend the offset integral
to the full plane. Its Fourier slice weight is now at most this great
circle bound divided by the frequency length. The transverse kernel
still costs \(\delta\), cancelling the localized negative half norm,
and the square root of the offset density costs \(T^u\).
Thus the field supremum, after the same extraction, costs
\(T^{h\Xi+u}K^{J/2}\). Interpolating as above gives
\(M'=A-(a+h/2)u-h\kappa J/2+aG_\Xi\).
Since \(Q+2\mu/3<1\), adding \(F_0\) gives the claim by
\((7a-3)\Xi/2+aG_\Xi\ge (7a-3)\beta/2,\quad a>B_o,\quad 2d>a\).
If \(e>2/3\) use \(F_0-hP_e\) with \(M_0-u\), or the
bound with \(B_h\). Beyond \(2m+B_o b\) these give at least
\[
 \max\{2h_\mu/3-(a-d)-(2c+B_o)b,\ (B_h-B_o)b-\lambda_0(a-d)\}\ge0.
\]
Indeed substitution of \(\lambda_0(a-d)/(B_h-B_o)\) in the first
entry gives a positive value. Use \(hJ/2\ge(7a-3)(1-J)/2\).

For a pair take the mean of the two square exponents by
Cauchy--Schwarz. On \(\mathcal J^*\) the \(b\) coefficient is
nonpositive since \(B_o+B_1>X\). The rest of the inverse gains
\(\xi(1-b)\) per end, \(\xi=c-h\mu/4\), by
\(\min(1-b,1-b')\le1-(b+b')/2\) in the cutoff.
Thus above \(.41\) it suffices that
\[
 B_o\ge2\xi,\qquad H_o<2\xi,\qquad
 H_o+H_c<Xz+\mathbf1_{\{a\ge.435\}}(7a-3)\beta/2 .
\]
Throughout this interval check also \(A'<\sigma\) and
\(A'+\max(0,H_o)<2\min\{2(d+h_\mu)/3,a\sigma/h\}\).
These pay for the terms without an inverse and both exceptional ends
using the full norm of \(Z\). For deletion,~\eqref{eq:short-rank}
minimized at the two possible heights \(0,z\) and
\eqref{eq:short-split} at the endpoints of the band interval give
\[
 \begin{gathered}
 2d+\kappa W<\min\{L+az,(1+Q)/4+(2a-1/2)z\},\\
 3A'<\kappa J+\min\{1+2L+(5a-5/4)z,2L+6d\}.
 \end{gathered}
\]
Through \(a=.41\) include \(L+(2a-.4)z\) in the first minimum.
In this and the central range linear deletion uses
\(L>ar+\kappa(w-arJ)\).

\smallskip\noindent\pdfbookmark[3]{The last four quadratics}{guide22}%
\emph{A fourth moment for the last four quadratics.}
Here \(r_3\le a<1/2\), \(\mu=2c/h\) and \(Q+\mu<1\).
We need one further estimate on the field entering \(A\).
After division by \(V\), in \(\zeta=\xi/V\) its symbol is a
smooth function of
\(\zeta,(\pi_{\nu^\perp}(\zeta/|\zeta|^2)-b_0)/\delta\)
times \(\delta^{-1}\), with both arguments in fixed compact sets
away from \(\zeta=0\). Here \(b_0=-(V/T)c_{\rm in}/(2\lambda)\).
For input \(F\) independent of the parameters being averaged the
\(L^4\) norm in space of the parameter \(L^2\) norm is at most
\[
 C_\epsilon T^\epsilon\|F\|_\infty^{1/2}\|F\|_2^{1/2}
 \begin{cases}T^u,&\nu\text{ fixed},\\1,&\nu\text{ averaged}.\end{cases}
\]
We justify the uniformity in \(\delta\). Write \(q=V/T\).
For \(\delta\ll q\), tile the offset plane by \(\delta\)-squares,
integrating the fractional offset in a unit square. The tile area
cancels \(\delta^{-2}\) in the squared norm, leaving the density
\(O(q^{-2})\). The inverted line is a circular arc of curvature
\(\asymp q\). Cut it into pieces of length \(l=(\delta/q)^{1/2}\).
The corresponding boxes \(l,\delta,\delta\) have bounded overlap
for a fixed fractional offset and tangent, by inversion. The symbols
after removal of \(\delta^{-1}\) are smooth at those scales since
\(ql^2=\delta\). Split into finitely many classes with tangent and
curvature normal in fixed small caps. For each pair of curves in a
class the products of their pieces have bounded Fourier overlap.
Indeed in the common tangent and normal plane the graphs \(f_j\)
have \(f_j''\asymp q>0\). For a fixed sum \((s_1,s_2)\),
\(|f_1(v')+f_2(s_1-v')-s_2|\lesssim\delta\) restricts \(v'\)
to at most two intervals of length \(O(l)\). Plancherel on products
therefore reduces the fourth moment to the square function of the boxes.

Group the boxes by radial caps \(I\) of width \(\delta/l\).
Within a cap at fixed \(\nu\) their axes differ by \(O(\delta/l)\),
by differentiating inversion. Against a positive \(L^2\) test \(D\),
the sum of squares for this cap is bounded in integral by
\(C_\epsilon T^\epsilon\int |Q_I F|^2\mathcal M D\),
where \(Q_I\) enlarges the cap and \(\mathcal M\) takes maximal
smooth averages over rotations of dilates of dual boxes with summable weights.
To see this, tile by dual boxes,
reproduce each output by its smooth cutoff and bound its squared
supremum by the mean square over dilates with rapidly decreasing
weights. Restrict the input to the \(T^\epsilon\) dilate and use
Plancherel and overlap there. Kernel tails outside absorb any polynomial
number of boxes. The maximal average has \(L^2\) cost \(O(\log T)\). Rescale the long sides to one and on frequencies \(N\ge1\) cover the
short-axis directions by \(1/N\) caps. Scaled Sobolev on each cap
and Plancherel give a squared multiplier sum bounded by
\(C_j\sum_v(1+N|\widehat\xi\times v|+N\delta/l)^{-j}\),
which is bounded and rapidly decreasing above \(l/\delta\).
For a fixed cap the allowed \(\nu\)'s occupy area \(O(q^2)\),
cancelling the density on averaging. Now use~\eqref{eq:cap-four}
and duality. If \(\delta\gtrsim q\), use one box of length one and
width \(\delta\) on each of the two caps about \(\pm\nu\).
Their area cancels \(\delta^{-2}\) directly.

With no measurement this gives the field bound
\(T^{d-du+c\Xi+\epsilon}\) in spatial \(L^4\). With the measurement
and \(e\le.6\), partition into \(K^{-1}\) cubes since
\(V\delta\gtrsim T^{.4}\gg K\). Only a fixed enlargement of each cube
contributes up to rapid decay. By scaled Sobolev and
\eqref{eq:observed-column}, the column supremum on this enlargement,
including parameter derivatives, has \(L^2_{o,\nu}\) norm \(O(K^W)\).
Expand the localized input times the column in \(\lambda,\phi\).
Apply the fixed-\(\nu\) estimate to each coefficient and Minkowski
to move the remaining \(L^2\) outside. The fourth power on the cube
is bounded, up to small losses, by
\((V^dT^u K^W)^4T^{2h\Xi}\) times the squared local \(L^2\) norm of
the normalized input envelope. Those squared norms sum to
\(O(T^{-2a\Xi})\). Thus the measured fourth norm costs an extra
\(T^uK^W\). Interpolation with the corresponding supremum bounds
with weight \(2a\) on the fourth norm gives two additional options
\(M=A+au/2,\quad M'=m+b/2-2c\Xi+(d-1/2-a)u-ce\quad(e\le.6)\).

For the three terms without a body inverse, first difference the
product. Use \(L^{1/a}\) on the difference, interpolating its
\(L^2,L^p\) bounds with weight \((3a-1)/a\) on the former.
This saves \((3a-1)z\). On one ordinary outer field attach \(Z\).
The unmeasured second and fourth bounds with weights \(1-2a,2a\)
give \(T^{d-du}K^w\) in \(L^p\) after using the operator norm.
Interpolating the measured second and the unmeasured supremum
with weights \(h,a\) gives \(T^{d-du+(1-a/2)u}K^{w-hJ}\).
Split at \(u=\kappa J/2\) to save \(d\kappa J/2\).
For \(V\le T^{19/50}\) the first estimate suffices, splitting by
amplitude in each chart after retaining the enlarged band cutoff.
Thus these terms decay by
\(\sigma+(3a-1)z>2d+\kappa(w-dJ/2)\).

\smallskip\noindent\emph{Balancing rank and inverse on the last interval.}
With \(Y=2a-1/2\) we have \(Y'=Y+c/(1+4c)\).
Put \(\vartheta=2(1-d+az)/3\) and \(Y_\vartheta=\vartheta Y+(1-\vartheta)Y'\).
By~\eqref{eq:short-rank} and~\eqref{eq:short-split} we can choose
\(D_0\) just below the least of the five positive values
\[
 .16,\quad L+Y'z-2d-\kappa W,\quad L-ar-\kappa(w-arJ),\quad
 L+\frac{\kappa[(1-\vartheta)J-w]+E}{1-\vartheta/2},
 \qquad E=0,\ \vartheta/2+Y_\vartheta z-2d .
\]
The last two arise by interpolating the separated-band bounds with
weight \(\vartheta\) and taking the two extreme band positions.
Here \((1-Q)/4>(Y'-Y)t\), so the far-arc part of the partial trace
does not lower \(Y'\) at the crossing.

Write \(H_0=4d-1+\kappa W\). For \(0\le B\le.3\) put
\[
 \theta=\frac{3B+2c}{3-a},\quad y=2c+a\theta,\quad X=Y-c\theta-2y/3,
 \qquad H(B)=H_0+y(L_*+\mu/2)/3-X\beta .
\]
The ordinary square exponent is at most \(H(B)-Bb\).
Indeed take \(M=(1-\theta)F'+\theta A\) and weight
\(1-2y/(3h)\) on the first option for \(M'\), the rest on the second.
In \(M+M'\) the \(e\) coefficient vanishes. Beyond
\(2m-yL_*/3+Bb\) one gets
\[
 X\Xi+[2d+y/3-(1+h/2)\theta]u
       +y(\rho/h-\eta)/3+(1-2y/3)G_\Xi\ge X\beta-y\mu/6.
\]
The weights, the \(u\) coefficient and \(0<X<1-2y/3\) are checked at
\(B=0,.3\) by affinity.

For a difference the following table gives lower bounds for
\(M+M'-2m\). The first row takes \(F'\) and \(M_0-u+G_\Xi\), using
\(\Xi\ge z(1-u)\). In the second row combine \(M_0,F',D_f\)
with weights \(6c,(5/a-6)c,1-5c/a\) and use the measured fourth
norm. In the last row combine \(D_f,A+au/2\) with weights \(.6,.4\)
and use \(M_0-u+G_\Xi\). In each case substitute \(\eta\le\mu e/2\),
\(2d>Yt,5c,.4(1+c)\), and \(\Xi+G_\Xi\ge\beta\).
\[
\begin{array}{ll}
 \text{source}&D_U-2cb,\quad D_U=Yz-2cL_*\\
 \text{body},\ e\le.6&D_V,\quad D_V=(a-5c)z-cL_*-.3c\mu\\
 \text{body},\ e\ge.6&D_T-B_q b,\quad B_q=.1+c,\\
 &D_T=.6az+h[.6(1-\mu/2)-L_*]+(a-1.4c)\beta .
\end{array}
\]

Let \(H_o,H_c,H_b,H_q\) denote \(H\) at \(0,2c,.3,B_q\).
For the free inverse pair the three rows with \(2c,0,B_q\)
respectively, cancelling \(b\). The term with two corrections
uses \(2c\) on low ends and \(.3\) on high ends. The resulting tests are
\[
 H_0+H_c<D_U,\quad H_0+H_o<D_V,\quad H_0+H_q<D_T,\quad
 H_c<2c+2hD_0,\quad H_b+\max(0,H_o)<.3 .
\]
The last comparison covers a single correction with a high end.
On low shells difference the two outer factors and the intervening
corrected matrix successively. If an outer difference has \(b\ge1/2\),
use the ordinary bounds \(.3,0\) with the gain \(c(1-b)+hD_0\).
For \(b\le1/2\) use the table against \(0\), with the same gain.
Only two further comparisons result,
\(H_b+H_o<.15+c+2hD_0,\quad H_0+H_o<D_T+c+2hD_0-B_q/2\).
For the middle difference take \(.3\) on both sides. Putting
\(v'=1-ar-L_*-\mu/2\), the linear part costs at most
\(H_b-.3\bar b-(v'-\bar b)_+\le H_b-.3v'<0\).
The quadratic part with \(2c\) on both sides costs at most
\(H_c-2c-2hD_0\).
Finally for the exceptional ends one needs only
\(A'+\max(0,H_o)<2\min\{.62(d+h)+hD_0-h\mu/2,\ a\sigma/h\}\).
Here the low cutoff gives \(e\ge.62\) in \(M_0\).
All strict comparisons involving \(D_0\) hold at each of the five
formal values above and hence just below their minimum. To verify
the scalar signs, clear positive denominators and use the Bernstein
test on the listed \(a\) intervals, also splitting at
\(.41,.42,.43,.435,.436,.4425\). Normalize \(z\) to its interval.
Up to \(.4432\) split this coordinate at \(9/16\) and use \(i=0,z\)
by affinity after clearing. On the last quadratics retain \(i/z\)
as a third unit coordinate. Bisect mixed-sign boxes alternately in
progress and \(a\) until positive, using \(a\) alone for univariate
tests. The inequalities hold on the rational enlargements starting
at \(.375,.44368\) respectively. The endpoint \(a=.5\) is used
only for scalar comparisons.

\smallskip\noindent\pdfbookmark[3]{The interval near p = 2}{guide23}%
\emph{The interval \(0<a\le r_1\).}
Here short chords suffice for all \(z\), but we must damp the test
on sections carrying large input mass. Put \(q=L/a\), \(\kappa=ak\)
(\(k\) here is a scalar), \(H=T^{-R}\), \(M=T^{R+\epsilon}\) and
\(\beta=B/k\). All choices below satisfy
\[
 0<\kappa<R<.49,\quad 2\kappa+R<1,\qquad
 0<B<\min(1.35-2t,q-r).
\]
Use the small-input estimate above with \(D_0=\mu=0\).
On the large coefficient set the smaller field costs
\(T^{d+.675h-.676hp/2}\le T^{d-.675a}\) in mean square norm.
For a larger linear source the correction rows give
\(\mathcal K\mathcal J^*\mathcal L_{\rm large}\Pi=
\mathcal K'\mathcal J^*\mathcal L_{\rm large}\Pi\).
The two terms involving a larger field use this identity and its
adjoint, so only the bounded corrected matrix enters. Thus a test of norm
\(O(K^\beta)\) costs \(T^{2d-1.35a+aB}\) in the compressed remainder.
In the linear deletion use the first bound alone at each \(V\le4T\),
giving \(T^{-L+ar+aB}\).

There are two forms of the test. For \(a\le.0057\) put
\(z_0=t-.184(.370-t)\), for \(.0057<a\le.015\) put
\(z_0=t-.18(.370-t)\), and otherwise put \(z_0=t\).
For \(z\le z_0\) group the directions as follows. On each original
cube of side \(K^{-1/2}\) apply smooth antipodal annular caps of
width \(\upsilon=K^{-\alpha}\) to its part of the test, with
\(\alpha=z/2\) for \(a\le.0057\), otherwise
\(\alpha=\min(2z/3,.19)\). Group by the squared \(L^2\) norm of the
output divided by \(\upsilon^2\) times that of the input. Use dyadic
groups of size \(K^\vartheta\), grouping below two and above
\(K^\alpha\) at the respective endpoints.
By Plancherel at most \(O(\upsilon^{-2}K^{-\vartheta})\) caps occur
per cube. The sum recovers the test on the support of \(f\) up to
rapid decay. Each group has the original local \(L^2\) bounds down to
radius \(K^{-.8}\) by kernel decay since \(K^{.2}\upsilon\gg1\).

For the signed radial slices write
\(\widehat A_\pm(\nu,l)=\mathbf1_{\{\pm l>0\}}\widehat g_o(l\nu)\),
transforming in the intercept. Here \(g_o\) is the transported
group. We claim
\[
 \begin{aligned}
 \|A_\pm\|_{L^3_{o,\nu,\theta}}&\lesssim_\epsilon
 K^{w-1+(i+\alpha)/3+\epsilon},\\
 \|A_\pm(\nu,\nu\cdot\Phi_o X)\|_{L^2_{o,\nu}}
 &\lesssim_\epsilon K^{W+\epsilon},\quad
 W=w-1+2i/3-\tfrac12[\min(2i/3,\alpha)-\vartheta]_+ .
 \end{aligned}
\]
For the first use the spherical estimate and cone decoupling above at
width \(\upsilon\). After the additional inversion each output cap
has supremum \(O(K^v)\). Indeed on a \(K^{-1/2}\) cube the orthogonal
part of the derivative varies by \(o(\upsilon)\). Only boundedly many
reflected input caps meet an enlarged output cap. For the others
integration by parts gains
\(O((K^{1/2}+\upsilon^{-1})/(K\upsilon))\) per step.
The surviving kernels have bounded \(L^1\) norm. Interpolate with the
squared \(L^2\) sum \(O(K^{2w})\) and use the sixth root of the cap
count. For the second claim, on distance \(\rho\gtrsim K^{-1/2}\)
in~\eqref{eq:observed-column} the input direction must be within
\(O(\rho+\upsilon+K^{-1/2}/\rho)\) of the equator perpendicular
to the displacement of the cube center from \(X\).
Indeed the radial phase derivative restricts
\(|n\cdot(Y-X)+(n\cdot\Phi_o X)|Y-X|^2|\lesssim\rho\upsilon\),
and its spatial gradient fixes the direction up to \(O(\upsilon)\).
Outside these sets radial and spatial integration by parts gain
negative powers since \(K\rho\upsilon^2\gg1\).
Thus multiply the column bound by the smaller of one and
\(C K^{\vartheta/2}(\rho+\upsilon+K^{-1/2}/\rho)^{1/2}\)
by first restricting the original cap list and using orthogonality
(the last group needs no improvement). Maximize the first two terms
at \(\rho=K^{-2i/3}\). The center error costs at most
\(K^{w-1+i-1/4+\vartheta/2}\), sufficient since \(i/3+\alpha/2<1/4\).
Smaller balls use the unreduced bound down to \(K^{-.8}\), then
\(K^{-1/2}\) times the local \(L^2\) norm by radial Cauchy--Schwarz
and Plancherel. Normalized derivatives \(K^{-1}\partial_{\nu,\theta}\)
before evaluation give the same estimates by inserting position weights.

Replace \(A_\pm\) by \(A'_\pm\) by cutting at height \(K^\beta\)
and reprojecting onto the enlarged signed radial band and angular
frequencies \(\lesssim K\). For the latter extend radially to a fixed
annulus and use a smooth Euclidean low pass. Its cutoff can be chosen
above the angular phase gradient, giving rapid error on the original
slices. The joint kernel is bounded by
\(C_NK^3\langle K(\nu-\nu'),K(\theta-\theta')\rangle^{-N}\).
Thus the second estimate persists by Schur, since an intercept shift
\(b'/K\) costs only polynomial growth in \(b'\) in the column proof.
For \(J_\pm=A'_\pm-A_\pm\) the third moment gives
\[
 \|J_\pm\|_1\lesssim_\epsilon K^{3(w-1)+i+\alpha-2\beta+\epsilon},
 \qquad
 \|J_\pm\|_{3/2}\lesssim_\epsilon
 K^{2(w-1)+2(i+\alpha)/3-\beta+\epsilon}.
\]
In the unweighted linear pairing split \(F=K P'_K f\) at
\(K^{ar+z+\delta}\), \(\delta=h(z-i)+\delta'\), \(\delta'>0\).
Its lower part has \(L^3\) norm \(O(K^{ar+(z+\delta)/3})\),
its upper part \(L^2\) norm \(O(K^{ar-a\delta/h})\).
After reprojecting, transporting and taking slices with radial
multiplier \(l^2/K\), the same bounds hold up to small powers
by the ungrouped spherical estimate and Plancherel.
Pair with \(J_\pm\) in \(L^{3/2},L^2\), respectively. The powers are
at most \(z+2\alpha/3-ar+\delta'/3-\beta\) and \(-a\delta'/h\),
since \(5a<1\). We impose \(\beta>z+2\alpha/3-ar\).

For \(z>z_0\) use the affine test constructed below, without truncating
the slices. Its coefficients and all fixed center derivatives cost
\(K^{.582}\). Thus here \(\bar w=w+.582,\ W=\bar w-1+2i/3,\ \beta=2.11\);
in the grouped case \(\bar w=w\). In both cases put
\[
 W\le S_*-ar,\quad
 S_*=\begin{cases}2z/3+(\vartheta-\alpha)/2&\text{grouped},\\
                    2z/3+.582&\text{affine}.\end{cases}
\]
The upper bound follows by monotonicity in \(i\). For affine tests
we also have the requisite slice supremum since Cauchy--Schwarz
on the radial kernel costs \(K^{\bar w+1/2}\le K^{2.11}\).

\smallskip\noindent\pdfbookmark[3]{A common weight for both orders of deletion}{guide24}%
\emph{A common weight for the two orders of deletion.}
Split the normalized original inputs \(F\) at heights \(T^{h\Xi}\)
and set \(z'=z\) for the difference, zero otherwise.
On each layer, including the part below one, put \(Y=\max(\Xi,z')\),
\(V_0=\min(V,T)\) and use the measure
\[
 d\lambda_Y=(|F|^p+V_0^{2az'}|F|^2)\,dX,\qquad
 \mu_0=\min(T^{-2a\Xi},V_0^{-2az'}).
\]
Keep repeated indices separate. Total mass is \(O_\epsilon(T^\epsilon)\),
density \(O(T^{2Y})\), and \(|F|^2dX\le C\mu_0 d\lambda_Y\).
Also \(V_0V^{-\sigma}\sqrt{\mu_0}\le T^{d-aY}\).

Choose \(\iota=0,1\), \(m'=0\) or \(2\le m'\le3.6\). Put
\(b=am'/(1-am'/2)\), \(P=\kappa/2\),
\(\Lambda=\iota\kappa\alpha\), \(X_*=1/2-\iota\alpha\).
When \(m'=0\) take \(\iota=1\) for grouped tests and
\(\iota=\alpha=\vartheta=0\) for affine ones. Set
\[
 \begin{aligned}
 M_*(u)&=2aC+b[u-P-\Lambda]_+,\\
 S_Y&=2aC+\big[b\kappa X_*+
 \min\{2(Y-P-aC),am'(Y-P-aC)\}\big]_+,\\
 M_Y(u)&=\max\{2aC+2ar[u-\kappa]_+,\ \min(M_*(u),S_Y)\}.
 \end{aligned}
\]
Use \(C>kS_*\). For dyadic \(1\ge l\ge H\), including \(H\), write
\(u_l=-\log_T l\). Multiply the signed slices by
\[
 m_+=\exp\left[-(\log T)^2\sum_{Y,l}T^{-M_Y(u_l)}
  \int\frac{\mathrm i\,d\lambda_Y(Y')}
  {|Y'-o|^2(\theta-\nu\cdot\Phi_o Y')+\mathrm i l}\right],
 \qquad m_-=\overline{m_+}.
\]
Grouped tests also use the measure specified below with \(M_*\)
and \(l\ge K^{-1}\). Use~\eqref{eq:short-test} with \(\widehat g_o(l\nu)\)
replaced by the radial transform of \(\sum_\pm m_\pm A'_\pm\)
cut smoothly at \(2M\). The real part of each integrand is positive.
Derivatives of order \(j\ge1\) cost \(O(l^{-j})\) times that real part.
Hence \(|\partial^j m_\pm|\lesssim_j H^{-j}|m_\pm|^{1/2}\).
The weights preserve signed support by the identity
\(\mathrm i/(x+\mathrm i l)=\int_0^\infty e^{-lv+\mathrm ivx}\,dv\)
and the convolution expansion of the exponential. Thus the band stays above \(c'K\).
Tails above \(M\) are rapid by \(MH=T^\epsilon\).
Expansion on arcs of length \(M\) as before gives \(\|Z\|\lesssim K^\beta\)
since \(M^2/T\ll1\). In the column formula Taylor expand the direction in signed length
divided by \(\tau\) before radial inversion. Each order costs
at most \(O((TH^2)^{-1})\) by the derivative bounds. Thus the column
estimate remains \(O_\epsilon(T^\epsilon K^W)\).

For the linear error omit any collection of scales and layers.
The squared difference of weights is bounded by twice the sum of the
moduli of the omitted exponents. Integrating against \(|A'_\pm|^2\)
costs \(O_\epsilon(T^\epsilon K^{2W}\sum T^{-M_Y(u_l)})\).
Indeed on an intercept interval of width \(l'\ge l\) about
\(\nu\cdot\Phi_o Y'\), bound the kernel by \(1/l'\) on the
corresponding annulus. The slice integral is bounded by \(C(l')^{-2}\)
times its evaluated integral over \(B(Y',Cl')\) by the section area,
so the volume cancels all three powers. On a chord band \(V\)
the opposite factor costs \(V\|P'_V f_o\|_2\lesssim V^{ar}\).
For \(V\lesssim KT^\epsilon\) omit all terms, otherwise only
\(l<T^{\epsilon/2}/V\), since the remaining product has rapid
Fourier decay there. Hence \(C>kS_*\) and the lower bound in \(M_Y\)
pay for the error on every band.

On each arc of length \(M\) with tangent \(\nu_j\) take the multiplier
in arc length retaining frequencies \(-\theta\) where
\[
 \sum_Y T^{-M_Y(R)}\int
 \frac{H\,d\lambda_Y(Y')}{H^2+(\theta-\nu_j\cdot\Phi_o Y')^2}\le1.
\]
Sandwich by a smooth square partition and sum to get a contraction
\(A_1\). Then \((I-A_1)Z\) is rapidly small in Hilbert--Schmidt norm.
Indeed at an excluded intercept the weight is exponentially small
in \((\log T)^2\) throughout an \(H\)-neighborhood by comparison of
positive kernels. The tangent varies by \(O(M/T)=o(H)\), and outside
this neighborhood arc integration by parts gains \((MH)^{-1}\).
By the two representations of \(D_\Pi Z\) the same restriction is
available on its unmeasured side in either order, without commuting
\(A_1\) through \(\Pi\).
After dividing by \(\mu_0\) the squared input mass in a retained
\(H\)-slab is \(O(HT^{M_Y(R)})\), also after convolution on
\(V^{-1}\ll H\). The adjacent arc Gram norm is therefore at most
\(CT^{-1}MHT^{M_Y(R)}\) by the tangent Fourier kernel
\(M\langle M(\xi+\nu_j\cdot y)\rangle^{-N}\).
Other arcs have mean square Hilbert--Schmidt norm at most
\(CT^{-1}M^{-2}T^{2Y+\epsilon}\) by the chord density after dropping
the contractions in each block. Thus the partial trace exponent is
\(\min(0,\max(M_Y(R)-2aq,Y-R-aq))\).

Put \(U=t+k(S_*-ar)/2\) and
\(D'=\max\{2r(R-\kappa),bkX_*-m'(P+aC)+(m'-2)z\}\)
with only the first entry at \(m'=0\).
For comparable bands use the smaller \(Y\) on the unmeasured side.
The exponent is at most \(a(2U-Y-\max(Y,z))\) plus half the
partial trace exponent. Above \(U\) use the full trace. Below it
the second branch is largest at \(U\) since \(2a<1/2\).
For the first use \(M_Y(R)/a\le2C+D'+2Y+2[Y-z]_+\), by maximizing
\((m'-2)Y-2[Y-z]_+\) at \(z\). Thus it suffices that
\(R>U-aq,\quad 2U+C+D'/2<q+z\).
For separated bands~\eqref{eq:short-split} with the full test norm
gives at least \(2aY+\max(u,1+aq-3u-Y)\ge
(1+aq)\min(2a,1/4)>2d+aB\).
If one input lies below \(O(M)\), both lie at modulation \(O(TM)\),
costing \(T^{2d-1+aB}M\) by the shell estimate. All these exponents
are strict after allowing the small losses.

\smallskip\noindent\emph{Signed averages with the weight.}
Set \(\mu'=1/4+\iota\vartheta/2+bX_*/2\) for grouped tests,
\(\mu'=.370\) for affine tests. We prove a bound
\(T^{2ar+O(\epsilon)}K^{z-ar-\mu'}\) for the quadratic pairing.
It is important here to keep its sign until after averaging.

First use the free symbol calculation with chord cutoff \(M\).
By radial Plancherel the transformed slices have \(L^2_{\nu,l}\)
norm \(O(K^{\bar w-1})\), and
\(\|\psi_o\|_\infty\lesssim K^{\bar w-1/2}\) by one-dimensional
Bernstein on the slices before weighting. The cubic error costs
\(T^{2-p\sigma}K^{\bar w-1/2}\) by boundedness and the \(p\)-moment.
The tail above a large multiple of \(T\) costs
\(M^3 K^\beta T^{-2\sigma}\) by the combined symbol bound.
Below \(\sqrt T\) the cap radius is \(O(T^{-1/2})\). Above it the
two frequencies are comparable and replacing the cap symbol by
its value at zero chord costs \(O(VM)\) on caps of width
\(\ell=\min(1,V/T)\). Cauchy--Schwarz first in frequency, then in
direction using the cap area, then in signed length costs altogether
\(C_\epsilon T^{2d+\epsilon} K^{\bar w-1} (T^{-1/2} M^{1/2}+T^{-1} M^{3/2})\).
These errors decay under the comparisons below.

For grouped tests first dispose of \(m_\pm J_\pm\). For the two
gradient bands \(V,U'\lesssim M\) the envelope norms in \(p,p'\)
cost \(V^d(U')^{d-2az}\lesssim T^{ae+O(\epsilon)}\),
\(e=\max(2r,tR)\). The remaining pairs are comparable by the chord
cutoff and cost \(T^{2ar}\). For caps \(\ell\ge K^{-1}\) the kernel
is confined to \(o(H)\) up to rapid tails since \(V\ell H\gtrsim
T^{1-2\kappa-R}\). To construct the additional measure,
at the center of each \(H\)-cube put the product of the two local
envelope norms on its fixed enlargement divided by \(T^{ae+O(\epsilon)}\),
summing over band pairs. Its mass is logarithmic by H\"older.
For each intercept interval of length \(K^{-1}\) its mass times the
weight there is \(O(T^{M_*(\kappa)}/K)\) by the real part at that
scale. Reproducing \(J_\pm\) by a smooth band kernel bounds the sum
of the interval suprema by \(CK\) times its \(L^1\) norm in intercept.
The resulting bound is \(T^{ae+M_*(\kappa)+O(\epsilon)}
K^{3(w-1)+i+\alpha-2\beta}\). This decays provided
\(e+2C+k(bX_*+z+\alpha-3ar)<2B\).
Narrower caps cost \(T^{2ar}K^{W-h}\), by interpolating the
\(L^2\) angular area gain \(\ell\) with the uniform \(L^\infty\)
kernel bound to obtain \(\ell^h\). This also suffices for the
uncut term, using \(K^{-2}\) and \(K^{W-2h}\) in the affine case.

For the remaining term substitute \(\theta=\nu\cdot\Phi_o X\).
In the variables of~\eqref{eq:observed-column} keep \(n\) and
the transverse component of \(\Phi_o X\) fixed, and vary
\(v'=n\cdot\Phi_o X\). Then the real denominator coordinate at \(Y'\)
is \(-n\cdot(Y'-X)-v'|Y'-X|^2\). The positive weight is consequently
holomorphic and bounded by one for \(\Im v'\le0\).
Changing the radial frequency to \(K\alpha'|Y-o|^2\) gives phase
\(-K\alpha'[n\cdot(Y-X)+v'|Y-X|^2]\), \(\alpha'\asymp1\).
Move the \(v'\) integral down \(T^{-\epsilon}\), conjugating on
the negative branch. Only move the weight and phase. For the smooth
amplitude use its Taylor polynomial in the imaginary displacement
through degree \(N-1\). Differentiating the shifted integral in depth
and integrating by parts in \(v'\) leaves an error at most
\(T^{-N\epsilon}\|\partial_{v'}^N\mathrm{amplitude}\|_1/N!\).
The characteristic scale of this derivative is uniform. Indeed
pull both coefficient inputs back before differentiating. For displacement
\(d'\) the normalized axial and transverse kernel coordinates have
derivatives bounded by polynomials in those coordinates plus
\(O(V|d'|^2)\), absorbed since \(V\ell^2\gtrsim1\).
Thus derivative order does not increase the fixed power of \(T\).
The exponential damping removes \(|Y-X|=\rho>T^\epsilon K^{-1/2}\).

For grouped tests only directions of area
\(O(T^{3\epsilon}K^{-\vartheta})\) remain on each observation cube. The spatial phase gradient selects the reflected caps of the
\(O(T^{3\epsilon})\) neighboring input cubes. For \(\rho\ge K^{-.8}\)
integration by parts off these caps gains
\(O((\rho^{-1}+K^{1/2}+\upsilon^{-1})/(K\upsilon))\) per step.
Smaller distances cost \(K^{v-1.7}\) by the local slice estimate.
On each remaining shell the fixed-center slice norm in direction
costs \(K^{v-1/2}\rho^{3/2}\). With \(b=0\) the area gain alone
now suffices.

For \(b>0\) put \(\gamma'=T^\epsilon/(K\rho)=T^{-y'}\).
We can assume \(K\rho\ell>T^{2\epsilon}\) and
\(\gamma'\ll T^{-\Lambda}\), since otherwise
\(K^{1/2}\rho^{3/2}\ell^h\lesssim T^{O(\epsilon)}K^{-\mu'}\).
Omit from the weight only terms with
\(l<\gamma'|Y'-X|\) and \(|Y'-X|<T^\epsilon\gamma'\).
On the shifted contour each retained term has effective width at least
\(\gamma'|Y'-X|\). Hence its weight costs \(O(1/\gamma')\) per
direction derivative by the positive real part. The other kernels
cost \(O(1/\ell)\). Integration by parts in \((\alpha',n)\), where
the phase gradient is \(\gtrsim K\rho\), gives rapid decay.
Estimate the difference of weights on the real axis.

For \(|Y'-X|\asymp T^{-u}\) in this difference,
\(u\ge y'-O(\epsilon)\), \(u_l\ge u+y'\) up to fixed factors.
Freeze \(X\) at its \(H\)-cube center \(X_C\) in upper bounds.
On each selected direction cap of width \(T^{-\Lambda}\)
(use the full sphere if \(\iota=0\)), with center \(\nu_0\), put
\(d'=\Phi_o X_C-\Phi_o Y'\) and
\(l_0\asymp T^{-u-\Lambda}+|\nu_0\cdot d'|\).
The retained real part controls the integral of \(1/l_0\) against
this layer's measure times \(T^{-M_Y(u+\Lambda)}\).
The angular mean of \(\min(l^{-1},|\nu\cdot d'|^{-1})\)
is \(O((\log T)/l_0)\) by the equatorial strip area.
Multiplying by the retained exponential and using \(x e^{-x}\lesssim1\)
bounds the mean square difference by \(O_\epsilon(T^{-\delta+\epsilon})\),
where
\[
 \delta=M_Y(u+y')-\min\{M_Y(u+\Lambda),2(Y-u)\}
       \ge b\kappa X_*-2[P-y']_+-O(\epsilon).
\]
The second alternative uses density \(T^{2Y}\) and section area
\(O(T^{-2u})\). For the atomic measure omit it and use \(M_*\).
For \(M_*\) the lower bound follows by subtracting its two linear
pieces. If \(S_Y\) is active use
\(S_Y\ge b\kappa X_*+ \min\{M_*(u+\Lambda),\,2(Y-\max(P,u))\}\),
obtained by intersecting \(bx\) and \(2(Y-P-x-aC)\) on \(x\ge0\)
and testing at \([u-P]_+\).

Use this majorant on the whole cube, first integrating its square in
direction, then summing the local \(L^p\) costs of the cap multiplier
by bounded overlap. Cauchy--Schwarz against the slice and H\"older
against the difference give, beyond \(T^{2ar+O(\epsilon)}K^{v-1}\),
\(K^{1/2}\rho^{3/2}T^{-\delta/2}K^{-\iota\vartheta/2} \lesssim T^{O(\epsilon)}K^{-\mu'}\).
This follows from \(\rho\le T^\epsilon K^{-1/2}\) and
\(T^{-y'}=T^\epsilon/(K\rho)\). For the averaged potential alone
the same bound holds pointwise without the two coefficient costs.

\smallskip\noindent\pdfbookmark[3]{The affine test and low gradients}{guide25}%
\emph{The affine test when \(z>z_0\).}
Here \(a\le.015\). Set
\[
 h_0=K^{-.5},\quad r_0=K^{-.582},\quad b_0=K^{-.586},
 \quad \delta_0=K^{-.411},\quad l_0=K^{-.908}.
\]
Smoothly localize the original test to \(b_0\)-cubes, then to
antipodal caps about \(e_\gamma\) of width \(\delta_0\), cut back
to slightly larger cubes and partition into slabs of width \(l_0\)
normal to \(e_\gamma\). Denote the pieces by \(g_\pi\), their centers
by \(Y_\pi\) and squared \(L^2\) norms by \(m_\pi\). Since
\(K\delta_0 b_0=K^{.003}\) and \(Kl_0=K^{.092}\), cap and band
enlargements absorb the cutoff errors with rapid tails. The final
slab cutoff shifts frequencies only along the cap axis.
After transport the enlarged caps are reflected by the orthogonal
part of \(D\Phi_o(Y_\pi)\), by integration by parts off the enlarged
caps. For any subcollection and bounded coefficients,
\[
 \Big\|\sum_\pi c_\pi g_\pi\Big\|_2^2\lesssim
 \sum_\pi |c_\pi|^2m_\pi+O_N(K^{-N}),\qquad
 \sum_{Y_\pi\in B(X,\rho)}m_\pi
 \lesssim\min(K^{2w},K^{2v}(\rho+b_0)^3).
\]
Use spatial overlap of slabs, frequency overlap of caps, then spatial
overlap of cubes, in that order. In particular these estimates give
the asserted affine column bound for smooth center-dependent coefficients
of size \(K^{.582}\) after Fourier expansion in the center.
Below \(b_0\) use the fixed-center bound
\(K^{v+.082} b_0^{3/2}\lesssim K^W\).

Group \(Y_\pi\) into \(h_0\)-cubes. In one such cube consider all
centers \(X\) of \(K^{-2}\)-observation cubes within \(10T^\epsilon h_0\).
Say \(\pi\) meets \(X\) if
\(|e_\gamma\cdot(Y_\pi-X)|\le C_0l_0\).
We can choose real \(s_\pi\perp e_\gamma,\ |s_\pi|\le1/r_0\) so that
simultaneously at these centers
\[
 \sum_\gamma\delta_0
 \left(\sum_{\pi\text{ in }\gamma\text{ meeting }X}
 m_\pi|1+(X-Y_\pi)\cdot s_\pi|^2\right)^{1/2}
 \lesssim T^{O(\epsilon)}K^v h_0^{3/2} K^{-.122}.
\]
Indeed give these centers any probability distribution. For each cap
group the axial coordinates into intervals of length \(l_0\).
Let \(\xi\) be the barycenter of the centers in the interval enlarged
by \(C_0l_0\) on both sides, ignoring zero mass. For \(d'=Y_\pi-\xi\)
take \(s_\pi\) to be the projection of \(d'/|d'|^2\) onto
\(e_\gamma^\perp\) if \(|d'|\ge r_0\), zero otherwise.
On meeting packets the absolute factor is bounded by
\(\mathbf1_{\{|Y_\pi-X|\le2r_0\}}+(|X-\xi|+C_0l_0)/r_0\).
The first term gives relative cost \((r_0/h_0)^{3/2}\).
For the barycenter term apply Cauchy--Schwarz over caps and intervals.
The square of the integral of \(|X-\xi|\) in one enlarged interval
is bounded by half the integral of \(|X-X'|^2\) over its pairs.
The sum of \(\delta_0^2\) for intervals containing both centers is
\(O(l_0/|X-X'|)\) by equatorial area since
\(\delta_0 T^\epsilon h_0\lesssim l_0\).
Thus its relative cost is \(O((T^\epsilon h_0 l_0)^{1/2}/r_0)\).
The two savings are \(.123,.122\).
The functions on the left are convex in the product of disks.
Separating their joint upper image from the asserted bound vector
would give a nonnegative separating vector, hence a probability
distribution contradicting the average estimate. This proves the
simultaneous assertion.

Write \(y_\pi=\Phi_o Y_\pi\), \(v_\pi=D\Phi_o(Y_\pi)^{-t}s_\pi\).
We realize the factor
\(1+(y-y_\pi)^t(I-\nu\nu^t)v_\pi\)
using finitely many tests with the same weight. In addition to the
ordinary positive incident wave at \(b'\) take that wave times
\((\omega+\mathrm i b')\cdot y\). It solves the free equation since
\((\omega+\mathrm i b')^2=0\) in the bilinear product.
Insert both sets of rows in the common kernel. For the \(j\)th
component the linear source differs from that of \(y_j H_1\) by
\(-2A_0((\partial_j H_1)E)+ A_0D\big[((y_jH_1)_\tau-y_j H_\tau)E\big]\).
Its mean square norm is \(O(T^{-1/2})\). Indeed use the averaged
inverse denominator \(O((TV)^{-1})\) for \(V\lesssim T\), the
elliptic bound above \(T\), and the odd mollifier commutator
\(O_N(T^{-1}\min(1,V/T)\langle V/T\rangle^{-N})\).
After \(X_0\) this costs \(O(1)\), hence can be included in the
larger inputs. The deletion error costs \(T^{d-1/2+aB}\).

Multiply the kernel for coefficient \(v_{\pi,l}\) by the conjugate
\(l\)th component of \(\omega+\mathrm i(b'+c)/|b'+c|\), taking
self-adjoint real and imaginary parts separately. After restoring
the deleted terms replace \(b'\) in the incident amplitude by
\((b'+c)/|b'+c|\). The cost is
\(O_\epsilon(T^{2d-1+\epsilon}MK^\beta+
 T^{d-1+\epsilon}M^{3/2}K^\beta)\) by the trace and linear
Hilbert--Schmidt bounds. For \(e=(b'+c)/|b'+c|\) the tensor
\((\omega+\mathrm i e)(\omega-\mathrm i e)^t\) has symmetric part
\(I-\nu\nu^t\). The skew part changes sign with the orientation,
whereas the scalar denominator average is unchanged by reflection. Thus the
matrix average is \(I-\nu\nu^t\). Add the ordinary tests with
coefficients \(-y_{\pi,j}v_{\pi,l}\) times this matrix entry, and
the original ordinary test. In each test sum the packets first.

For clarity, with \(P'=y_j\) the quadratic identity has the terms
\(P'|\nabla H_1|^2-(\Delta H_1)D^{-1}(P'\Delta H_1)\)
between the waves, plus \(-E^*r_\tau^2D(P'E)/2\).
This follows by expanding \(r_\tau D r_\tau\) as above. The last
term costs \(O(T^{1-2\sigma}K^\beta)\).
Use \(P'\Delta H_1=\Delta(P'H_1)-2\partial_j H_1\).
The first derivative in the gradient product cancels by
\(2H_1\partial_j H_1=\partial_j(H_1^2)\).
Its inverse term has symbol bounded by the opposite frequency times
the cap cutoff, so costs \(O_\epsilon(T^{-1/2+d+\epsilon}
M^{1/2}K^{\bar w-1})\) by the same angular estimate.
Commuting \(P'\) through the cap multiplier costs \(1/(V\ell)\),
with the \(\ell^{-1}\) cancelled by the square root of angular area.
The total per band is \(O(K^{\bar w-1/2}V^{1-2\sigma})\)
above \(\sqrt T\). These estimates pass from smooth approximants
by summable tails. In the unweighted linear term the cross derivative
vanishes by \(\xi^t(I-\widehat\xi\widehat\xi^t)=0\).
Commuting the position factor through the enlarged band projection
times this symbol costs \(O(K^{w-1+.582})\).
On each packet support \(|y-y_\pi|/r_0\lesssim K^{-.004}\). The three overlap bounds above, applied before the common multiplier,
give total \(L^2\) error \(O(K^{w-.004})\).
Its pairing decays since \(w-1+ar\le az<.004\).

After the center shift only \(O(T^{3\epsilon})\) neighboring large
cubes contribute. For each observation cube centered at \(X\), only
meeting packets in a reflected \(\delta_0\)-cap contribute, since
\(\delta_0 T^\epsilon h_0+T^{2\epsilon}h_0^2\lesssim l_0\). Otherwise integrate by parts in radial frequency.
On that cap the realized factor differs from
\(1+(X-Y_\pi)\cdot s_\pi\) by
\(O((K^{-2}+T^{2\epsilon}h_0^2+\delta_0T^\epsilon h_0)/r_0)\)
by conformality. Separate the nine entries of the change of projection
before using Plancherel. In each cap the fixed-center slice bound
is \(K^{-1/2}\) times the weighted packet square sum, square rooted.
The \(L^2\) direction norm of the other factor gains \(\delta_0\)
on each observation cube by the cap area and the localized \(L^p\)
kernel bound, since \(V\ell K^{-2}\gtrsim TK^{-6}\gg1\).
Sum over directions first by the simultaneous estimate, then over
observation cubes by overlap. Beyond \(T^{2ar+O(\epsilon)}\) this
costs \(K^{v-1/2} h_0^{3/2}K^{-.122}=K^{v-1-.372}\).
This proves the claimed bound with \(\mu'=.370\), including the
pointwise version for the averaged potential.

\smallskip\noindent\emph{The low gradients and the scalar tests.}
For the untruncated slices move the two gradient cutoffs at \(O(M)\)
to the original coordinates before averaging. Using a sufficiently
wide original cutoff changes only comparable pairs near \(M\),
by integration by parts off the transported bands.
The averaged pullback \(B_0\) of the potential, including the smooth
chart and compensation factors, satisfies
\[
 \|B_0\|_\infty\lesssim T^{O(\epsilon)}K^{v_*-1-\mu'},\qquad
 \|\nabla B_0\|_2\lesssim K^{\bar w-1}
\]
by the pointwise estimate and radial Plancherel, where \(v_*=v\)
for grouped tests and \(v_*=1+z-ar\) otherwise. Its frequencies
below \(c'K\) have rapid decay by the signed support and the
nonstationary change of variables. If the background band \(V\)
is at most a fixed multiple of the difference band \(U'\), use
\(V^d(U')^{d-2az}\lesssim T^{2ar}\). Otherwise \(B_0\) is tested
at \(V\gtrsim K\). Interpolating these two bounds on that band
to \(L^{1/a}\), then using \(p,p\) on the gradients, costs beyond
the first bound at most
\(V^{2d-2a}K^{2a(\bar w-v_*+\mu')}\lesssim1\),
since \(t+\bar w-v_*+\mu'<1\). This completes the signed estimate.

We finish with the scalar comparisons.
In addition to the displayed inequalities require
\[
 k(\mu'-z+ar)>2r,\qquad kw_*<2q,\qquad
 R/2+2d+\kappa w_*<1/2,\qquad
 w_*=\tfrac12+a(z-r)+\bar w-w .
\]
The first pays for the signed average. The others pay for the
cubic and low bands. For the remaining tails use
\(3R+aB<2\sigma\), \(3R/2+2d+\kappa w_*<1\) and
\(\kappa w_*<(2\sigma-1)/2\), following from \(t<.35,\ a<.18\),
\(\kappa<1/3,\ R<.49,\ \kappa w_*<.188\).
For the affine case take \(k=.312,.306\) on the two intervals
cut at \(.0057\), respectively, with \(R=.44\), \(m'=0\),
\(B=2.11k\). Check the strict tests at \(C=kS_*\) before increasing
\(C\) slightly. They include \(az<.004,\ 6\kappa<1\) and
\(t+.952-z+az<1\).

For grouped tests evaluate the remaining strict comparisons at
\[
 k=\frac{2r}{\mu'-z+ar},\quad C=kS_*,\quad
 R=\max(ak,U-aq),\quad B=\min(1.35-2t,q-r)
\]
with positive denominator. Substitute both branches of \(R,B\)
in upper or lower tests as appropriate, including both branches of
\(e=\max(2r,tR)\). Equivalently the deletion comparison for the
first term of \(D'\) is
\(q+z-2t>2k(S_*-ar)+rR\).
Besides these tests check
\(k(z+2\alpha/3-ar)<B\) and the strict cost for \(J_\pm\) above.
The four equalities can then be perturbed in order by raising
\(k,C,R\) and lowering \(B\), including when \(r=0\).

For an exact subdivision use \(a\)-nodes
\(0,.0057,.015,.0491,.065,.16667\), splitting the progress
interval at \(.285\) when interior. This is where \(\alpha\) switches,
and \(t(.0491)=.285\). Normalize both coordinates affinely to unit
intervals with \(z\) ranging between its prescribed endpoints at
the given \(a\). Put \(\vartheta=x\alpha\).
Clear \(h(1-am'/2)(\mu'-z+ar)\), cancelling
\(b(1-am'/2)=am'\). The tests are affine in \(x\).
Use the Bernstein coefficients at \(x=0,1\) with degrees
\((3\deg(t)+3,3)\) in the normalized variables.
For each choice of \(\iota,m'\) intersect the open intervals where
the interpolation of the two coefficient minima for each test is
positive. Use \(m'=0\) with \(\iota=1\) and otherwise both choices
of \(\iota\) with \(m'=j/100,\ 200\le j\le360\).
If the union does not cover \([0,1]\), bisect the rectangle,
alternating progress and \(a\), beginning with progress.
It suffices to use depth \(23\). Rectangles with \(a=0\) on their
edge are included in this polynomial check only.
For the affine tests the same degrees suffice without subdivision.

Thus every directly estimated piece gives a positive power saving in
\eqref{eq:curve-level}. At fixed \(a\) the strict inequalities hold on
a neighborhood of the chosen parameters. The angular groups are summed
before invoking positivity of the normalized moment. Their logarithmic
number and all dyadic losses are absorbed by decreasing the gain.
The estimates persist under a small change of the working order at
fixed \(a\), as required on the connecting pieces of~\eqref{eq:front-table}.

\begin{proposition}[Iteration of the normalized moments]\label{prop:curve-moments}
For the directly estimated pieces of~\eqref{eq:front-table}, the difference
of the two extended half-logarithms satisfies, for some \(\epsilon>0\),
\[
 f\in H^1(\mathbb R^3)\cap W^{1+d+\epsilon,p'}(\mathbb R^3).
\]
\end{proposition}
\begin{proof}
A finite cover of \(0\le i\le z\le t\) gives a uniform positive moment
gain under~\eqref{eq:curve-iteration}, covering the intermediate levels
for small fixed \(\delta\). Sum~\eqref{eq:curve-level}, add both tails
and absorb the logarithm to obtain
\(K^{p'm_z}\|F_K\|_{p'}^{p'}\lesssim K^{-\eta_1}\) uniformly in \(z\),
\(\eta_1>0\). Increase \(m_z\) by \(\eta_1/p'\), interpolating again for
the second bound, until \(m_t=\sigma+2d=1+d\). One further step gives
\(\|F_K\|_{p'}\lesssim K^{-1-d-2\epsilon}\),
\(\|F_K\|_2\lesssim K^{-1-\epsilon}\) for some \(0<\epsilon<1-d\).
The second is summable after one derivative. For the first, split the
difference integral at \(1/K\). The annular bound
\(\|\Delta_y\nabla F_K\|_{p'}\lesssim K\min(1,K|y|)\|F_K\|_{p'}\)
gives \([\nabla F_K]_{d+\epsilon,p'}\lesssim K^{1+d+\epsilon}\|F_K\|_{p'}\),
also summable. The smooth low band belongs to both spaces.
\end{proof}

\smallskip\noindent\pdfbookmark[3]{Passage to the energy identity}{guide26}%
\emph{Passage to the energy identity.}
Let \(2<p<\infty,\ 0<d=1-\sigma<1/2,\ \sigma p>2\).
Use convergent smooth low frequency cutoffs \(H_T,f_T\) of compactly
supported \(H\in W^{\sigma,p}\cap L^\infty\),
\(f\in H^1\cap W^{1+d+\epsilon,p'}\). For real \(\varphi\in C_c^\infty\)
we prove in dimension three the following identity, from which the argument
for \(f=0\) works in any dimension.
\begin{equation}\label{eq:curve-fixed}
 \int\nabla f\cdot\nabla\varphi
 =\lim_{T\to\infty}\int\nabla H_T\cdot\psi_T\nabla f_T ,
\end{equation}
where \(e_T=\psi_T-\varphi\) is uniformly bounded, tends to zero in \(L^{r_0}\),
and \(\|\Delta_y e_T\|_{r_0}\le C\min(1,|y|^\beta)\) for some \(\beta>d\),
with \(1/r_0=1/2-1/p\). By the preceding proof
\(V^{2-\sigma}\|P_V f\|_{p'}=O(V^{-2\epsilon})\) is summable.

On directly estimated pieces \(a\ge1/6\) use inversion charts and
\(g_T=-\Delta\psi_T\),
\(\widehat\psi_T(k)=\vartheta(k/T^\delta)\widehat\varphi(k)\)
with a real even smooth cutoff equal to one near zero and small \(\delta>0\).
Then \(\psi_T-\varphi\) decays rapidly in Schwartz seminorms.
Rebuild the common projection. Rapid chord decay gives bounded probe norm
by Schur and bounded columns on compact sets after removing the carrier,
including fixed radius and rotation derivatives. At zero use
\(\widehat g_T=|k|^2\widehat\psi_T\).

Use the terminal estimates at \(z=t,\ i=0\), so \(r=0,\ w=1+d\)
and \(W=d>0\). In the central comparison one can also use \(i=t\),
where \(w=1,\ W=2t/3>0\). Replace the measurement factors \(K^w,K^W\)
by constants and the short-input cutoff by \(CT^\delta\).
The gain \(G_\Xi\) vanishes at \(i=0\). On the central pieces \(d<m_*\). For comparable bands the
unweighted gain is at least \((1+10a)L/3\) if \(a\le.2\), by the
rotated partition at \(Y=5L/3\), and \(L+(2a-.4)t\) otherwise.
Both exceed \(2d\) by the same one-variable Bernstein test.
The separated bounds improve on setting the test powers to zero. For the linear deletion use the ordinary chord density
\(O(T^{-1}|k|^{-2})\) after radius averaging. The Hilbert--Schmidt
bound is \(O(T^{-1/2}\|\nabla f\|_2)\), hence its cost against the
discarded probe is \(O_\epsilon(T^{-L_*+\epsilon})\) by
\eqref{eq:band-projection}. In the large \(a\) calculation the same
terminal choice removes the positive test exponents \(w,W,w-dJ/2\).
The short input requires only \(d+\delta(2-\sigma)<1\).
Hence projected and deleted terms vanish with this scale-dependent projection.
Apply~\eqref{eq:band-pairing} to \(\psi_T\) by Fourier inversion with
the same radius density, using continuity of \(\widehat\psi_T\) at zero.
The far elliptic tail costs \(O_\varphi(T^{-2\sigma})\) by
rationalizing \(A'-|\xi||\xi+k|\). The Taylor remainder costs
\(O_\varphi(T^{2-\min(p,3)\sigma})\) by the same derivative transfer. On adjacent high input bands \(V\gg 1+|k|\) the
multiplier has convolution norm \(O(V^2)\). Indeed for \(V\lesssim T\)
the nonconstant transition is on two boxes of longitudinal scale \(V\)
and transverse scale \(V^2/T\), with bounded rescaled derivatives after
division by \(V^2\). On the axis the distribution function is constant.
The band pairing is therefore bounded by
\(CV^{2-\sigma}\|P_{\sim V}f\|_{p'}\), uniformly summable.
For every fixed band the correction to \(A'\) tends to zero almost
everywhere. The other bands \(V\lesssim1+|k|\) cost a polynomial in
\(\langle k\rangle\) by Plancherel. The rapid decay in \(k\) gives the
limit in the averaged pairing.

Arbitrary smooth bounded center weights are allowed. Dual convergence
below has a common majorant on the compact family of charts. Hence each
limiting test identity holds at almost every center. By \(C^2\) continuity,
a countable dense family on a compact exhaustion gives a single center
for all tests in~\eqref{eq:curve-fixed}. We suppress the chart index below.

For \(0<a\le r_1\) the unrestricted comparable-band sum is insufficient.
In original coordinates at \(z=t\) take \(R=.44,\ M=T^{R+\epsilon}\),
all \(M_Y(u)=.01a\), without auxiliary atoms. Set \(g=-\Delta\varphi\),
\(\mathcal R_\nu g(\theta)=\int_{\nu\cdot y=\theta}g(y)\,\mathrm dS_y\),
\(A_T=(\operatorname{Re}m_+)\mathcal R_\nu g\), using denominator
\(\theta-\nu\cdot Y'+\mathrm i l\) in the weight, and
\[
 \widehat g_T(\rho\nu)=\vartheta(\rho/M)
              \mathcal F_{\theta}A_T(\nu,\rho),\qquad
 \widehat\psi_T(k)=|k|^{-2}\widehat g_T(k).
\]
Simultaneous reversal of \(\nu,\theta\) preserves the slice, so the
two signed representations agree. The point \(k=0\) is immaterial.
The arc and column bounds are now \(O_\varphi(1)\).
The original slice is smooth and compactly supported, derivatives of
the weight cost \(O(T^R)\) per order, and \(M^2/T=o(1)\).
The same retained sections apply to its real part.
The compressed exponent is \(2d-1.35a<0\). In the comparable-band
argument put \(U=t,\ C=.005,\ D'=0\). Then
\(R>t-aq\) and \(2t+.005<q+t\), using \(t<.35\) and \(q=(1-t)/h\).
The separated bands use \((1+aq)\min(2a,1/4)>2d\), the short bands
use \(2d+R<1\), and linear deletion gains \(L\).

The square of the change of weight is bounded by twice the sum of
the moduli of its exponents. Integrating each kernel in \(\theta\)
on the fixed support costs \(O_\varphi(\log(2/l))\), uniformly in
the direction and point. Consequently
\[
 \sup_\nu\|A_T(\nu,\cdot)-\mathcal R_\nu g\|_2
 \lesssim_{\epsilon,\varphi}T^{-.005a+\epsilon},\qquad
 \||k|^{-1}(\widehat g_T-\widehat g)\|_2=o(1).
\]
The second assertion follows by polar coordinates and one-dimensional
Plancherel, using rapid decay above \(M\). It gives the linear limit by
\(f\in H^1\). Radial inversion gives \(\|\psi_T\|_\infty\lesssim_\varphi1\)
by convolution of the slice with a uniformly integrable kernel.
For \(U\ge1\), \(\|P_U e_T\|_2\lesssim U^{-1}\), hence
\(\|P_U e_T\|_{2/a}\lesssim U^{-a}\), and every fixed band tends to
zero. Near zero use Hausdorff--Young, since \(|k|^{-2}\) is locally
in \(L^{(2/a)'}\) and the transformed slices are uniformly bounded
and converge on bounded sets. Summing with \(\min(1,U|y|)\) proves
the asserted translation bound for \(d<\beta<a\).

Finally apply~\eqref{eq:band-pairing}. The cubic and far errors are
\(O_\varphi(T^{2-p\sigma}+M^3 T^{-2\sigma})\).
The low angular and replacement errors are bounded, up to small powers,
by \(T^{2d}(T^{-1/2}M^{1/2}+T^{-1}M^{3/2})\), as in the weighted
calculation. For \(V\gtrsim\sqrt T\) use radial inversion in the
remaining angular term. At each direction its cap kernel divided by
\(V^2\) has bounded \(L^1\) norm by the rescaled box estimate. With
the bounded slice, H\"older in \(p,p'\) now gives at most
\(C_\varphi\sum_{\sqrt T\lesssim V\lesssim T}V^{-2\epsilon}=o(1)\)
by Proposition~\ref{prop:curve-moments} and its band gain. This leaves
exactly the gradient product in~\eqref{eq:curve-fixed}.

To deduce \(f=0\) from~\eqref{eq:curve-fixed}, use H\"older with
\(1/p'=1/2+1/r_0\). For \(F\in X=L^2\cap W^{d,p'}\),
\(\|\Delta_y(bF)\|_{p'} \le\|b\|_\infty\|\Delta_yF\|_{p'}+\|\Delta_y b\|_{r_0}\|F\|_2\).
Thus \(e_T\) acts uniformly from \(X\) to \(W^{d,p'}\)
since \(\int_0^1u^{(\beta-d)p'-1}\,\mathrm du<\infty\).
For fixed \(y\), \(e_T(\cdot+y)\Delta_y F\to0\) in \(L^{p'}\) by
boundedness and convergence in measure, while \(F\Delta_y e_T\to0\)
there by \(L^{r_0}\) convergence. Dominated convergence in the
difference integral and at order zero yields \(e_T F\to0\) in \(W^{d,p'}\).
As \(\nabla f_T\to\nabla f\) in \(X\),
\(\psi_T\nabla f_T\to\varphi\nabla f\) in \(W^{d,p'}\).

Pairing \(\nabla H\) with a test field \(F\) on overlapping bands costs
\(C(V^\sigma\|P_V H\|_p)(V^d\|\widetilde P_V F\|_{p'})\)
with a wider cutoff, since \(\sigma+d=1\).
For \(0<\rho<1,\ 1<l<\infty\), cancellation and Jensen bound
\(\sum_V V^{\rho l}\|P_V u\|_l^l\) by a constant times
\[
 \int \|\Delta_y u\|_l^l
      \sum_{V\ge1\ {\rm dyadic}} V^{n+\rho l}(1+V|y|)^{-N}\,\mathrm dy
 \lesssim [u]_{\rho,l}^l,\qquad N>n+\rho l .
\]
Here split at \(V|y|=1\). H\"older in \(V\) and the low band give
\(\|\nabla H\|_{(W^{d,p'})^*}\lesssim\|H\|_{W^{\sigma,p}}\),
hence strong dual convergence of \(\nabla H_T\). Thus
\(\int\nabla f\cdot\nabla\varphi=\langle\nabla H,\varphi\nabla f\rangle\).
Testing with \(e^{H_i}\phi\), for uniformly bounded smooth mollifications
\(H_i\to H\) in \(W^{\sigma,p}\) and \(\phi\in C_c^\infty\), gives
\[
 \int e^{H_i}\nabla f\cdot\nabla\phi
 =\langle\nabla(H-H_i),e^{H_i}\phi\nabla f\rangle .
\]
The \(L^{r_0}\) translation differences of \(e^{H_i}\phi\) have order
\(\min(\sigma,\sigma p/r_0)>d\) by finite volume or interpolation with
the uniform bound, since \(d<1/2\) and \(\sigma p/r_0=\sigma p/2-\sigma>1-\sigma\).
Thus \(e^{H_i}\phi\nabla f\) stays bounded in \(W^{d,p'}\).
Passing to the limit by duality and dominated convergence gives
\(\operatorname{div}(e^H\nabla f)=0\). Test with \(f\) by density.
Then \(\int e^H|\nabla f|^2=0\) and compact support gives \(f=0\).

\begin{proof}[Conclusion of the proof of Theorem~\ref{thm:overview-fractional}\textup{(iii)}]
At \(x=0\) use part \textup{(ii)}. For \(0<x\le x_B\) the strict
inequality in~\eqref{eq:region-unique} gives continuation
and~\eqref{eq:geometry-finite} by Section~\ref{sk:geometry}, hence uniqueness
by Proposition~\ref{prop:geometry-transfer}. For \(x_B<x\le x_C\)
the critical argument includes \(s=3x\). For \(x_C<x<1/2\),
Proposition~\ref{prop:curve-moments},~\eqref{eq:curve-fixed} and the energy
identity give \(s=V(1-2x)\), including the connecting pieces by the two
embeddings above. Higher orders follow by inclusion on bounded Lipschitz domains.
\end{proof}

\clearpage
\section{Uniqueness at the half-order endpoint}\label{app:half}
For Theorem~\ref{thm:overview-fractional}\textup{(ii)} we continue the mixed kernel off the diagonal
(Section~\ref{sec:halfAC}), test on moving spheres (Sections~\ref{sec:halfDE}--\ref{sec:halfH})
and compare vanishing orders (Section~\ref{sec:halfI}).

\begingroup
\subsection{Continuation of the mixed Green kernel}\label{sec:halfAC}

As in Section~\ref{sk:geometry}, \(D=B_5\), \(E=D\setminus\overline B_1\),
\(a_i=1\) in \(E\), \(n\ge3\). Assume \(a_i\in C^{0,1/2}(\overline D)\),
\(0<\lambda\le a_i\le\Lambda\). A mixed solution is an \(H^1_{\rm loc}\)
weak solution of \(P_{1,X}u=P_{2,Y}u=0\). We show that
\begin{equation}\label{ac:exterior}
 \mathcal G(X,Y)=G_1(X,Y)\quad(Y\in E),\qquad
 \mathcal G(X,Y)=G_2(X,Y)\quad(X\in E),\qquad X\ne Y,
\end{equation}
extends uniquely as a mixed solution to \(D^2\setminus\{X=Y\}\).

\smallskip\noindent\emph{Local geometry and the two estimates.}
Center \(z=(X_1,X_2)\in\mathbb R^{2n}\) at contact. Rescale to make
\([a_i]_{C^{0,1/2}}\le\varepsilon\le1\), extend in the metric \(|X_i-X_i'|^{1/2}\)
and truncate to \([\lambda,\Lambda]\). Set \(\nabla_c=\nabla_1+\nabla_2\),
\(\xi_c=\xi_1+\xi_2\). For smooth real \(\rho\) vanishing at zero with
\(c_0\le |g_i|=|\nabla_i\rho(0)|\le C_0\), \(g_i=\nabla_i\rho(0)\),
the joint characteristics satisfy
\(\zeta_i=\xi_i+\mathrm i g_i\), \(\zeta_i\cdot\zeta_i=0\),
i.e. \(\xi_i\perp g_i\), \(|\xi_i|=|g_i|\).
Take \(0<\delta\le1\), \(0\le B\le1/4\), and a smooth multiplier \(Z(\xi_c)\)
with \(\delta\le Z\le C_Z\), equal to one for \(|\xi_c|\ge1\) and satisfying
\(|\xi_c|\le C_Z(Z+B)\) at lower frequencies. Assume that for some \(\alpha>0\)
\begin{equation}\label{ac:tangent}
 \rho''(0)[V,\overline V]\ge\alpha Z^2 |d|^2,\qquad
 V=(d_1\zeta_1,d_2\zeta_2),\quad d\in\mathbb C^2,\quad
 \sum_i d_i|g_i|^2=0 .
\end{equation}

\begin{lemma}\label{ac:continuation}
A mixed solution given on the side \(\rho>0\) near zero extends to a neighborhood of
zero if
\begin{equation}\label{ac:small}
 \varepsilon(\delta^{-1/2}+B/\delta)<c_* .
\end{equation}
The constant \(c_*>0\) depends only on \(n,\lambda,\Lambda,c_0,C_0,C_Z,\alpha\).
The neighborhood may depend on the full local geometry and on the open set of
definition, independently of the solution.
\end{lemma}

\begin{proof}
Set \(\Phi_0=(e^{L\rho}-1)/L-\mu|z|^2\). At zero the exponential adds
\(L\big|\sum_i d_i|g_i|^2\big|^2\) to the Hessian form.
Split \(d\) into tangent and normal parts as in~\eqref{ac:tangent}.
Spend \(\alpha\delta^2/4\) on the tangent part to absorb the cross term,
then take \(L\) large and \(0<\mu\ll\alpha\delta^2\). Compactness gives
the bound with \(\alpha/2\) for all \(d\) on the new characteristics near
a small closed ball \(\overline U\) about zero. For \(0\le\chi\le1\)
in \(C_c^\infty(U)\), one near zero, put \(\Phi=\Phi_t=\Phi_0+t\chi\).
For \(0\le t\le t_*\) small the bound persists with \(\alpha/4\) and
\(c_0/2\le|\nabla_i\Phi|\le 2C_0\). Cut off \(\Phi_0\) nonnegatively on a
slightly larger ball. Since \(\Phi_0(0)=0\), the global gradient bound
depends only on \(n,C_0\). Constants marked \({\rm loc}\) may depend
on \(\delta,B\), cutoffs and higher derivatives but are uniform in \(t\).

On \(L^2(\mathbb R^{2n})\) define by closed forms
\[
 L_{i,h}=a_i^{-1/2}h^2 P_i a_i^{-1/2},\qquad
 R_{i,h}=(C+L_{i,h})^{-1},\qquad B_{i,h}=C I-C^2R_{i,h}.
\]
The form domain is given by \(u=a_i^{-1/2}v\in H^1_{h,i}\), with norm
\((\|u\|_2^2+\|h\nabla_i u\|_2^2)^{1/2}\).
Fix \(C\ge1+\sup_{i,t}\|\nabla_i\Phi_t\|_\infty^2\). Superscript \(\Phi\) denotes conjugation by
\(e^{\Phi/h}\). The real part of the conjugated \(C+L_{i,h}\) form is
\(\int a_i(|h\nabla_i u|^2+(C-|\nabla_i\Phi|^2)|u|^2)\),
giving uniform \(L^2\) bounds for \(R_{i,h}^\Phi\). A cutoff commutator
introduces \(h\nabla_i\psi\), so applying the energy estimate on both sides
gives \(\|[B_{i,h}^\Phi,\psi]\|\lesssim_\psi h\).

The \(B_i=B_{i,h}^\Phi\) commute since the original operators act on separate variables.
Thus \(D_0 w=(B_1w,B_2w)\), \(D_1v=B_2v_1-B_1v_2\) satisfy \(D_1D_0=0\).
Use \(\mathcal D=D_0\) on scalars and \(\mathcal D=(D_0^*,D_1)\) on pairs,
where the adjoint is in ordinary \(L^2\). In both cases, with
\(Z_h=Z(-\mathrm i h\nabla_c)\), we claim
\begin{equation}\label{ac:estimate}
 \sqrt h\,\|Z_h^{1/2}w\|_2
 \le C_* \|Z_h^{-1/2}\mathcal D w\|_2,\qquad
 \operatorname{supp}w\subset\overline U,\quad 0<h<h_{\rm loc}.
\end{equation}
Only \(h_{\rm loc}\) may depend on higher derivatives and \(\delta\).

\smallskip\noindent\emph{Constant coefficients.}
Take \(a_i=1\), writing \(\mathcal D^0\) for the system. For
\(L=([B_i^*,B_j])_{i,j=1,2}\), \(S=\sum_i B_iB_i^*\) and
\(J=\left(\begin{smallmatrix}0&1\\-1&0\end{smallmatrix}\right)\), expansion gives
\[
 D_0^*D_0=S+\operatorname{tr}L,\qquad
 D_0D_0^*+D_1^*D_1=S I+J L J^t .
\]
Indeed the upper right entry is \(-L_{21}\), giving the same commutator sign.

In semiclassical Weyl quantization write
\[
 p_i=(\xi_i+\mathrm i\nabla_i\Phi)^2,\qquad r_i=(C+p_i)^{-1},
 \qquad b_i=Cp_i r_i .
\]
Here \(p_i\) is the exact symbol of the conjugated \(-h^2\Delta_i\).
Since \(\Re(C+p_i)\gtrsim\langle\xi_i\rangle^2\) and \(\{p_i,r_i\}=0\),
the calculus of~\cite[Chapter~4]{zworski2012semiclassical} with orders
\(\langle\xi_i\rangle^{\pm2}\) gives
\[
 (C+\operatorname{Op}_h^w(p_i))\operatorname{Op}_h^w(r_i)
 =I+O_{\rm loc}(h^2),\qquad B_i^0=\operatorname{Op}_h^w(b_i)+O_{\rm loc}(h^2)
\]
in operator norm, using the actual conjugated inverse for the second formula.
With \(\{\xi_j,z_j\}=1\) this gives
\[
 L=h\operatorname{Op}_h^w(\ell)+O_{\rm loc}(h^2),\qquad
 \ell_{ij}=\tfrac1{\mathrm i}\{\bar b_i,b_j\},\qquad
 \ell_{ij}\big|_{p_1=p_2=0}=8\Phi''_{ij}[\bar\zeta_i,\zeta_j] .
\]
Here \(\zeta_i=\xi_i+\mathrm i\nabla_i\Phi\). The convexified Hessian bound gives
\(\ell\ge2\alpha Z^2 I\) at the joint zeros. For
\(M=\operatorname{tr}\ell\) or \(J\ell J^t\), \(s_b=\sum_i|b_i|^2\), one has
\(M+K_{\rm loc}s_b I\ge\alpha Z^2 I\) near \(\overline U\). Indeed
\(|b_i|\) is bounded below at large \(|\xi_i|\), and on bounded sets
use compactness and \(\delta>0\). Extend the inequality globally by
adding a smooth nonnegative scalar matrix vanishing near \(\overline U\).
After subtracting \(\alpha Z^2 I/2\), the positive square root has all
derivatives bounded. Quantizing it and multiplying by its adjoint costs
\(O_{\rm loc}(h)\). Since \(S=\operatorname{Op}_h^w(s_b)+O_{\rm loc}(h)\),
adding \(K_{\rm loc}hS\) to the commutator leaves \((1-K_{\rm loc}h)S\ge0\), giving
\(\|\mathcal D^0 w\|_2^2 \ge(\alpha h/2)\|Z_h w\|_2^2-C_{\rm loc}h^2\|w\|_2^2\).
Apply this to \(Z_h^{-1/2}w\) cut off on slightly enlarged supports.
Since \(Z^{-1/2}-1\) is smooth and compactly supported in center frequency,
its kernel decays rapidly along simultaneous translations, giving cutoff
error \(O_{\rm loc}(h^N)\|w\|_2\) for every \(N\). Commuting
\(Z_h^{-1/2}\) through \(\mathcal D^0\) costs \(O_{\rm loc}(h)\).
Absorption gives~\eqref{ac:estimate} for \(\mathcal D^0\).

\smallskip\noindent\emph{Perturbing the two conjugated inverses.}
In one variable suppress the index \(i\), and let \(\vartheta\) be an even
nonnegative smooth unit mass supported in the unit ball. Put
\[
 a_h=\vartheta_h*a,\quad q=\sqrt{a_h},\quad m=\sqrt{a/a_h},\quad
 E_h=m^2-1,\quad d_h=h\nabla\log q .
\]
Then \(\|E_h\|_\infty+\|d_h\|_\infty+\|h\nabla d_h\|_\infty\lesssim\varepsilon\sqrt h\).
Writing \(Q=q^{-1}h^2Pq^{-1}\) gives \(R^\Phi=m(Q^\Phi+C m^2)^{-1}m\).
For \(T_\pm=h\nabla\pm\nabla\Phi\), the \(Q^\Phi\) form is
\(\int(1+E_h)(T_-u-d_hu)\cdot\overline{(T_+v-d_hv)}\).
In the linear \(d_h\) terms the weight derivatives cancel, leaving
\(h\operatorname{div}d_h\) by parts. Higher orders cost \(O(\varepsilon^2h)\)
from \(H^1_{h,i}\) to its dual. Expanding \(m\) and the resolvent about
the flat inverse \(R_0^\Phi\) gives in \(L^2\) operator norm
\begin{align*}
 R^\Phi-R_0^\Phi={}&\tfrac12(E_h R_0^\Phi+R_0^\Phi E_h)\\
 &-R_0^\Phi\big(T_+^*E_h T_-+h\operatorname{div}d_h+CE_h\big)R_0^\Phi
 +O(\varepsilon^2h).
\end{align*}
For the quadratic remainder use the energy inverse between two form perturbations.
The same argument with \(-\Phi\) handles the adjoints.

Each linear pairing is of the form \(\int A\,Tu\,\overline{Sv}\) where
\(A=E_h\) or \(h\operatorname{div}d_h\), and the factors \(T,S\) are the identity,
flat resolvents or their first scaled derivatives with the weight terms.
They have uniform \(L^2\) bounds, and commuting them with \(h\nabla_c\)
costs \(O_{\rm loc}(h)\) by differentiating the flat resolvent equation.
Both multipliers admit the representation
\[
 A=h\nabla_c\cdot V+O(\varepsilon^2 h),\qquad
 \|V\|_\infty\lesssim\varepsilon\sqrt h .
\]
For the second take \(V=d_h\). For \(E_h\) take
\[
 V(X)=\frac1{a_h(X)}\int v\vartheta(v)\int_0^1
       [a(X-\tau hv)-a(X)]\,\mathrm d\tau\,\mathrm dv .
\]
Indeed the subtraction integrates to zero by evenness, while differentiating
\(1/a_h\) contributes only a quadratic error since \(a=a(X_i)\).

Split both inputs at \(|\xi_c|=1\) in semiclassical frequency.
Write \(\|u\|_Z=\|Z_h^{1/2}u\|_2\). If either input is high, the pairing
is bounded by \(C\varepsilon\sqrt{h/\delta}\|u\|_Z\|v\|_Z\), since \(Z=1\)
on that part. For two low inputs use \(|\xi_c|\lesssim Z+B\) to obtain
\(\|h\nabla_c Tu\|_2 \le [C(1+B/\sqrt\delta)+C_{\rm loc}h/\sqrt\delta]\|u\|_Z\).
Integrate by parts once in the center variable and use
\(\|Sv\|_2\lesssim\delta^{-1/2}\|v\|_Z\) on the undifferentiated factor.
The quadratic error costs \(O(\varepsilon^2h/\delta)\). We obtain
\[
 \|Z_h^{-1/2}(\mathcal D-\mathcal D^0)Z_h^{-1/2}\|
 \le C\varepsilon\sqrt h\,(\delta^{-1/2}+B/\delta)+C_{\rm loc}h .
\]
First use~\eqref{ac:small}, then decrease \(h_{\rm loc}\). Absorption proves
\eqref{ac:estimate}. At fixed geometry it implies
\(\sqrt h\|w\|_2\lesssim_{\rm loc}\|\mathcal D w\|_2\).

\smallskip\noindent\emph{Simultaneous minimization.}
Set \(A=\sqrt{a_1a_2}\), \(h=1/k\). For \(0<b\ll t_*\), multiply the given
solution \(u_+\) by a smooth cutoff \(\theta\) compactly supported on the
given side and one near \(\{\Phi_0\ge b/2\}\). Extend \(H=\theta u_+\)
by zero. Then \(B_{i,h}=C R_{i,h}L_{i,h}\) gives
\(\|e^{k\Phi_0}B_{i,h}AH\|_2\le C_H e^{kb}\). Indeed \(P_iH\) is a sum
of an \(L^2\) term and a divergence supported where \(\Phi_0\le b/2\),
each containing a derivative of \(\theta\). The other variable contributes
only \(\sqrt{a_j}\), so the conjugated energy estimate applies.

Minimize over \(v\in A H+L^2(\overline U)\), with variations extended by zero,
\(F_k(t)=\min_v\sum_i\|e^{k\Phi_t} B_{i,h}v\|_2^2\).
At fixed \(k\) the weight is bounded and invertible. The scalar estimate gives
injectivity and closed range on variations, hence a unique minimizer
\(v_{k,t}\), smooth in \(t\) by inversion of the positive normal operator.
The residual \(V_i=e^{k\Phi_t}B_{i,h}v_{k,t}\) satisfies \(D_0^*V=0\) on
\(U\) by stationarity and \(D_1V=0\) globally by commutation. Apply the
pair estimate to \(\psi V\), \(\psi\in C_c^\infty(U)\) one near
\(\operatorname{supp}\chi\). The commutator bound and stationarity give
\[
 \sqrt h\,\|\psi V\|_2\lesssim_{\rm loc}h\|V\|_2,\qquad
 F_k'(t)=2k\int\chi|V|^2\lesssim_{\rm loc} F_k(t).
\]
Integrating from \(0\) to \(t_*\) and testing first with \(AH\) yields
\(F_k(t_*)\le C_H e^{2kb}\), with \(C_H\) independent of \(k\).

For \(\Phi_*=\Phi_{t_*}\), \(v_k=v_{k,t_*}\), \(h'=1/(k+1)\), spectral calculus gives
\(B_{i,h}=[I+C((h/h')^2-1)R_{i,h}]B_{i,h'}\).
The bracket is bounded in the weight \(e^{k\Phi_*}\) and consecutive weights have
bounded ratio. Since \(v_k-v_{k+1}\) is supported in \(\overline U\), the scalar estimate gives
\(\|e^{k\Phi_*}(v_k-v_{k+1})\|_2\le C_H\sqrt k\, e^{kb}\).
This is summable after removing the weight on compact subsets of \(\{\Phi_*>b\}\).
Write the local \(L^2\) limit as \(Au\). The same estimate on \(v_k-AH\)
at \(\Phi_0\le\Phi_*\) gives \(u=u_+\) on \(\{\Phi_0>b\}\).
Now \(w_{i,k}=C R_{i,h}v_k=v_k-B_{i,h}v_k/C\) has the same limit, and
\(h^{-2}L_{i,h}w_{i,k}=h^{-2} B_{i,h}v_k\to0\) locally in \(L^2\).
The interior energy estimate on \(w_{i,k}/A\) in variable \(i\) and weak
convergence give \(P_i u=0\) there. A small ball about zero lies in
\(\{\Phi_*>b\}\) and meets \(\{\Phi_0>b\}\) if \(b\) is sufficiently small.
Open-set unique continuation, justified next, gives agreement throughout the
connected overlap on the given side.
\end{proof}

\smallskip\noindent\emph{Propagation for a single equation.}
Open-set unique continuation for a half-H\"older scalar conductivity
also follows from~\cite[Theorem~1.2]{liu2026boundary}. We give the quantitative local
form used below. Keep just one variable in the scalar estimate with \(Z=1\).
For a fixed smooth weight \(\phi\) with gradient bounded above and away from zero,
the positivity condition is
\[
 \phi''[\xi,\xi]+\phi''[\nabla\phi,\nabla\phi]\ge c>0
 \qquad(\xi\perp\nabla\phi,\ |\xi|=|\nabla\phi|).
\]
After rescaling to make the seminorm small, test with
\(\sqrt a\,\theta v\) for a solution \(v\). Let \(O\subset\{\theta=1,\ \phi\ge m\}\). Split \(\operatorname{supp}\nabla\theta\)
into two compact pieces in \(D'\) and \(S'\subset D'\) where
\(\phi\le m-d\) and \(\phi\le m+b\), respectively, \(d,b>0\).
Each cutoff term gains \(h\), so the energy and interior Caccioppoli
estimates give in \(L^2\)
\begin{equation}\label{ac:single}
 \|v\|_O\lesssim e^{-kd}\|v\|_{D'}+e^{kb}\|v\|_{S'},\qquad k\ge k_0 .
\end{equation}
Balancing the two terms gives
\(\|v\|_O\lesssim\|v\|_{D'}^{1-\theta_0}\|v\|_{S'}^{\theta_0}\),
\(\theta_0=d/(b+d)\), using \(\|v\|_{D'}\) directly if the balancing
parameter is too small. At tangency to a ball of vanishing, take inward
coordinate \(t\), scaling its boundary below \(t=|z'|^2\).
Then \(\phi=t-2|z'|^2+8t^2\) satisfies positivity locally and is negative
outside the ball except at contact. On the cutoff transition outside the
ball its maximum is strictly negative. Letting \(k\to\infty\) propagates
vanishing across contact. Chains of balls give open-set continuation,
hence also continuation on overlapping boxes by applying it in each variable.

\smallskip\noindent\emph{Starting the continuation.}
The two kernels in~\eqref{ac:exterior} agree by Section~\ref{sk:geometry}.
Approximate a pole by uniform probability on an \(\epsilon\)-ball.
The variational solution \(v\ge0\) satisfies
\(\|\nabla\min(v,t)\|_2^2\lesssim t\). Sobolev gives
\(|\{v>t\}|\lesssim t^{-n/(n-2)}\), hence \(\int_{B_R}v\lesssim R^2\).
On interior balls away from the pole, local boundedness and Schauder estimates
give \(|v|\lesssim r^{2-n}\), \(|\nabla v|\lesssim r^{1-n}\) at distance
\(r>2\epsilon\) on fixed compact sets. The dual energy norm of the source is
\(O(\epsilon^{1-n/2})\), so \(\|\nabla v\|_{L^1(B_{2\epsilon})}=O(\epsilon)\)
about the pole. Passing to the point source is justified in the weak equation,
and testing against the variational solution for each smooth source identifies
the limit. Symmetry follows by testing the two regularizations against one another.
On separated product boxes the sum of the two equations is uniformly elliptic
with block diagonal coefficient. It gives interior \(C^{1,1/2}\) regularity
of a mixed solution. Difference quotients in one variable still solve the
equation in the other. Interior estimates for differences of these quotients
give continuous mixed first derivatives on smaller boxes.

In \(K=\{|X'|<5/2,\ |X_n|<5/2\}\Subset D\), for \(-1\le t_0\le1\), put
\(s_X=t_0-X_n\), \(s_Y=t_0-Y_n\), \(s=\min(s_X,s_Y)\) and \(r=|X-Y|>0\).
Outside \(K^2\) use the exterior kernel.
The base \((X',Y',X_n-Y_n)\) and \(s\) form bi-Lipschitz coordinates.
The fibers translate both points vertically, keeping \(r\) fixed.
At \(t_0=1\) the side \(s<0\) is known. We seek an advance from \(s<0\)
to \(s<\sigma\) with \(\sigma>0\) independent of \(t_0\).

At \(s=0\), say \(s_Y=0\), first take \(X,Y\in\overline B_2\). Use units
\(l=\lambda_0\min(1,r)\), with fixed \(0<\lambda_0<1/100\) sufficiently small
for the weights below. Let \(D_2\) be the unit ball about \(Y\) in these units.
Let \(D_1\) be the unit tube from \(X\) first four units horizontally away from
\(Y'\), then vertically to two units above the plane. Either horizontal direction
can be used when the projections coincide. These sets are separated since
\(r/l\ge1/\lambda_0\) and the final vertical segment has horizontal separation
at least four. They lie in \(K\) in physical coordinates. The path has length
at most \(6+4/\lambda_0\). We construct small target balls \(O_i\) centered at
the original points and sets \(S_i\) above the plane such that
\begin{equation}\label{ac:interpolate}
 \|v_i\|_{O_i}\le C_i\|v_i\|_{D_i}^{1-\theta_i}\|v_i\|_{S_i}^{\theta_i},
 \qquad \theta_1+\theta_2>1
\end{equation}
for all solutions in \(D_i\).

Take \(S_1\) to be the ball of radius \(1/8\) at the upper endpoint of the path.
In a chain along the tube with steps at most \(1/8\), use the radial weight
\(|z|^{-1}\) centered at each successive point on \(1/16<|z|<3/4\).
The radial and a tangential second derivative sum to \(|z|^{-3}>0\).
Turn on the cutoff between radii \(1/16,1/8\) and off between \(1/2,2/3\).
Then~\eqref{ac:single} controls the ball of radius \(1/4\) from that of radius
\(1/8\) and the tube norm. Iteration gives a uniform \(\theta_1>0\).
For \(D_2\) write \((z',t)\) relative to \(Y\), with \(t\) positive upwards.
In \(|z'|,|t|<2d_0\) for small fixed \(d_0\), take
\(\phi=t-|z'|^2+4t^2\), \(S_2=B_{1/2}\cap\{t>\beta\}\) and
\(O_2=B_{3\beta}\), where \(0<\beta\ll d_0^2\).
Cut off at the sides and bottom between distances \(d_0,2d_0\) and at the top
in \(4\beta<t<5\beta\). The side and bottom weights are at most \(-c d_0^2\),
the upper weight at most \(6\beta\), and the target weight at least \(-4\beta\).
Thus \(\theta_2\to1\) as \(\beta\downarrow0\). The weight is fixed before
choosing \(\beta\), so we can first fix \(\lambda_0,\theta_1\), then \(\beta\).
There is an open overlap of \(O_2\) with \(S_2\).

The closures of \(S_1\times D_2\) and \(D_1\times S_2\) lie in the known
region, and restriction to \(S_1\) is injective by unique continuation.
Now~\eqref{ac:interpolate} gives~\eqref{eq:arm-sum} with
\(\theta_1+\theta_2>1\). The resulting mixed solution agrees with the old
one on \(O_1\times(O_2\cap S_2)\), hence on the connected overlap with \(s<0\).

\smallskip\noindent\emph{Gluing along common translations.}
The target boxes contain vertical cylinders of height and width \(\gtrsim l\)
straddling \(s=0\). Using the exterior kernel when either point lies
outside \(\overline B_2\), we reach, for some \(C_1\ge1\) independent of height,
\begin{equation}\label{ac:layer}
             s<\min(r/C_1,1/C_1).
\end{equation}
More generally consider \(s<H(r)\) with \(H\) continuous, nondecreasing
and valued in \([0,1]\). Shrink each cylinder base so every fiber straddles
the graph. From any new point in an overlap, decreasing \(s\) within the
overlap reaches the old domain. Unique continuation identifies the extensions.

Agreement with~\eqref{ac:exterior} persists. For instance, if \(X\in E\) and
\(s\ge0\), translate \(X'\) in a unit direction perpendicular to \(X'\) with
nonnegative dot product with \(X'-Y'\), until \(|X'|>2\) if needed.
Such a direction exists since \(n\ge3\). Both \(|X|\) and \(r\) are nondecreasing.
Then translate both points upwards until \(s<0\), staying inside \(K^2\) and
keeping \(X\in E\). The paths stay in the advanced domain. The same reasoning
applies to \(Y\in E\), giving agreement by open-set unique continuation.
For a continuous increasing family of graphs with active interior contacts
in a compact set off the diagonal, local extension at each contact suffices.
At the supremum of attainable parameters take the union on the open limiting
domain. Finitely many smaller cylinder bases cover the active graph, including
incipient contacts. Their uniform excess height permits further advance by
continuity unless the final parameter is reached.

\smallskip\noindent\emph{A quadratic profile with a positive tail.}
Fix \(s_0<1/(4C_1)\) sufficiently small and let \(A=4C_1/s_0\).
For \(0<\eta\ll s_0\), define a smooth increasing radius \(R=\exp(-F)\).
For \(u\ge\eta\) take \(R(u)=Au^2\). Below \(\eta\) interpolate \(F''\)
smoothly between \(2/u^2\) and \(1/\eta\), using \(1/\eta\) for
\(u\le3\eta/4\), and integrate down from \(\eta\) with matching data.
Thus on \(-s_0/4\le u\le\eta\),
\begin{equation}\label{ac:tail}
 0<R\le A\eta^2,\qquad |F'|\asymp1/\eta,\qquad
 F''\ge1/\eta,\qquad R'=R|F'|>0 .
\end{equation}
The range of \(R\) on the real line is \((0,\infty)\). Advance along the graphs
\[
 H_t(r)=\max\{\min(s_0,r/C_1),\ \min(s_0,t+R^{-1}(r))\},
 \qquad -s_0\le t\le s_0/4 .
\]
The graph at \(-s_0\) is covered by~\eqref{ac:layer}, since
\(R(s+s_0)\ge C_1s\) for \(0\le s\le s_0\).
Since \(R(s_0-t)>C_1s_0\), active contacts have \(0\le s\le s_0\),
\(R(-s_0/4)\le r=R(s-t)\le C_1s_0\), away from the diagonal at fixed \(\eta\).
Interchanging variables if needed, take \(s=s_Y\) at contact.
The side \(\rho=\log|X-Y|+F(s_Y-t)>0\) is known since \(s\le s_Y\).
Scaling by \(d=r\) gives seminorm at most \(M_0\sqrt d\)
in Lemma~\ref{ac:continuation}, \(M_0=\max_i[a_i]_{C^{0,1/2}}\).

\smallskip\noindent\emph{The Hessian on the joint characteristic set.}
Put \(e=(X-Y)/r\), \(b=-R'(s_Y-t)e_n\), \(L=|e+b|\ge1\), since
\(e\cdot b\ge0\). In the rescaled variables the gradients are \(e,-(e+b)\) and
\[
 \rho''[U,\bar U]=|U_1-U_2|^2-2|e\cdot(U_1-U_2)|^2
              +d^2F''\,|e_n\cdot U_2|^2 .
\]
The constraint in~\eqref{ac:tangent} is \(d_1+L^2 d_2=0\).
Normalize by \(d_1=-\mathrm i,\ d_2=\mathrm i/L^2\). All possibilities take the form
\[
 \begin{gathered}
 U_1=e+\mathrm i v,\qquad U_2=q+\mathrm i w,\qquad q=(e+b)/L^2,\\
 v\perp e,\quad |v|=1,\quad w\perp q,\quad |w|=1/L,\quad
 \xi_c=-v+L^2w .
 \end{gathered}
\]
Write \(A_0=e\cdot q\), \(W=\Pi_{e^\perp}w\), \(H=|W|\) and
\(T=\operatorname{span}_{\mathbb R}\{q,w\}\).
Since \(Lq,Lw\) are orthonormal and \(e+b\in T\),
\begin{align*}
 &0<A_0\le H\le1/L,\qquad H^2-A_0^2=L^{-2}|\Pi_{T^\perp}b|^2,\\
 &|b\cdot U_2|^2=(1-A_0)^2+|e\cdot w|^2=L^{-2}|\Pi_T b|^2 .
\end{align*}
The relative part of the Hessian is therefore
\begin{align*}
 D_{\rm rel}&=|U_1-U_2|^2-2|e\cdot(U_1-U_2)|^2\\
 &=2(A_0+H^2-A_0^2-v\cdot W)\\
 &=2(H-A_0)(H+A_0-1)+H|v-W/H|^2 .
\end{align*}
For small \(|b|\), \(A_0,H\) are close to one and hence
\begin{equation}\label{ac:relative}
 D_{\rm rel}\gtrsim|\Pi_{T^\perp}b|^2+|v-W/H|^2,\qquad
 |\xi_c|\le |v-W/H|+C|b|.
\end{equation}
The last bound uses \(w\perp(e+b)\) and \(L=1+O(|b|)\).

For \(u=s-t\ge\eta\), \(|b|=2Au\le16C_1\), \(d=Au^2\) and
\(d^2F''=|b|^2/2\). Thus the full form is
\(D_{\rm rel}+|b\cdot U_2|^2/2\).
If \(A_0\ge1/2\), both terms of \(D_{\rm rel}\) in the last expansion
are nonnegative. Also \(A_0=(1+e\cdot b)/(1+2e\cdot b+|b|^2)<1\)
for \(b\ne0\). If \(0<A_0<1/2\), the first term is at least
\(-2(1/2-A_0)^2\), and
\(\tfrac12(1-A_0)^2-2(1/2-A_0)^2=A_0(1-3A_0/2)>0\).
Compactness away from \(b=0\), and~\eqref{ac:relative} near zero, give
\(\rho''[U,\bar U]\gtrsim_{C_1}|b|^2+|\xi_c|^2\).
Choose \(B=0\), \(\delta=\min(|b|,1)/4\) and \(Z\) smoothly comparable to
\(\min(1,\sqrt{|b|^2+|\xi_c|^2})\), equal to one outside the unit ball.
The normalizing vector \((d_1,d_2)\) has length between one and \(\sqrt2\),
so~\eqref{ac:tangent} holds. Since \(d/|b|=u/2\le s_0\) and \(d\le C_1s_0\),
the cost in~\eqref{ac:small} is at most \(C(C_1)M_0\sqrt{s_0}\).
We can therefore fix \(s_0\) once \(C_1\) is known.

For \(u<\eta\), \(|b|\asymp d/\eta\lesssim A\eta\).
Take \(\delta=d/\sqrt\eta\le |b|\). By~\eqref{ac:tail} and~\eqref{ac:relative},
\begin{align*}
 \rho''[U,\bar U]&\gtrsim|\Pi_{T^\perp}b|^2+|v-W/H|^2
                       +(\delta/|b|)^2|\Pi_T b|^2\\
 &\gtrsim\delta^2+(|\xi_c|-C|b|)_+^2 .
\end{align*}
Set \(B=2C|b|\le1/4\), increasing \(C\) if necessary. Choose \(Z=\delta\)
for \(|\xi_c|\le B\), smoothly comparable to \(\min(1,|\xi_c|)\) for
\(|\xi_c|\ge2B\) and equal to one outside the unit ball. In between interpolate
within \([\delta,\delta+|\xi_c|]\). This ensures \(|\xi_c|\lesssim Z+B\)
at low frequencies and~\eqref{ac:tangent} with fixed constants. The cost is
\(M_0\sqrt d\,(\delta^{-1/2}+B/\delta) \lesssim M_0(\eta^{1/4}+\sqrt{A\eta})\).
This is uniformly small for \(\eta\) small after fixing \(s_0\).
Thus we reach \(t=s_0/4\). For \(s<s_0/4\), \(R(s-s_0/4)\le A\eta^2\),
so every off-diagonal pair there has a neighborhood covered for small
\(\eta\). Extensions agree by continuation back to \(s<0\) along common
fibers. Lowering \(t_0\) by \(\sigma=s_0/4\) repeatedly down to \(-1\)
and using~\eqref{ac:exterior} proves existence, and connectedness gives uniqueness.
\endgroup

\begingroup
\newcommand{\R}{\mathbb R}
\newcommand{\one}{\mathbf{1}}
\newcommand{\dd}{\,\mathrm d}
\newcommand{\eps}{\varepsilon}
\newcommand{\dv}{\operatorname{div}}
\newcommand{\TP}{\mathcal T}
\newcommand{\Sph}{\mathbb S}
\newcommand{\cG}{\mathcal G}

\subsection{Transfer on moving spheres and a weighted estimate}\label{sec:halfDE}

\smallskip\noindent\emph{Values and derivatives of the transferred solution.}
For \(v\) solving the first equation near the closure of a ball
\(D'\Subset B_3\), put for \(y\in D'\)
\[
 \TP_y v=\int_{\partial D'} a_1(X)
   \big(\cG(X,y)\partial_\nu v(X)-v(X)\partial_{\nu_X}\cG(X,y)\big)
                 \dd S_X .
\]
By Green's identity this is the cutoff formula in the proof of
Proposition~\ref{prop:geometry-transfer}, so the sphere can shrink about \(y\).
The mixed derivatives from Section~\ref{sec:halfAC} allow differentiation
in \(y_i\) at fixed sphere, denoted by \(\TP_{i,y}v\).
Taking a sphere in the common exterior gives by~\eqref{ac:exterior}
\begin{equation}\label{half:D.1}
 \TP_y H_1g=H_2g(y),\qquad
 \TP_{i,y} H_1g=\partial_i H_2g(y)\qquad(y\in B_3).
\end{equation}

On \(\partial B(y,r(y))\) subtract the outward conormal derivative of
\(\cG(\cdot,y)\) from that of its interior extension by the first equation.
Multiplying by sphere area gives \(\mu\). Do the same for \(\partial_{y_i}\cG\)
to get \(p_i^{\rm phys}\). Green's identity with normalized \(\dd\omega\) gives
\[
 \big(\TP_y v,\TP_{i,y}v\big)
  =\int_{\Sph^{n-1}}(\mu,p_i^{\rm phys})(y,\omega)
              v(y+r(y)\omega)\dd\omega .
\]
Thus we differentiate before moving the sphere. For radii bounded below
and closed balls in a compact interior set, these densities are bounded
by the separated estimates and boundary \(C^{1,\beta}\) regularity, \(0<\beta<1/2\).
Pullback to the unit ball gives continuous parameter dependence by variational
continuity and compactness at a smaller exponent.

\smallskip\noindent\emph{Radii and normalization.}
In original coordinates take \(f(y)=-A e^{\kappa y_1}\), \(r(y)=\delta e^{f(y)}\)
with a new small \(\delta\). Take \(\kappa\) large, then \(A\) so
\(B_z=A\kappa e^{\kappa z_1}\gg1\) and \(c=\kappa/B_z\le c_*\)
for \(z\in\overline B_{3/2}\), with \(c_*\) absolutely small.
In coordinates \(x=B_z(y-z)\) the rescaled radius is given by
\[
 \tau=B_z\delta e^{f(z)},\qquad
 \varphi(x)=-(e^{cx_1}-1)/c,\qquad r=\tau e^\varphi .
\]
Cut off \(\varphi\) smoothly outside \(B_4\), so \(r/\tau\) and its reciprocal
have uniform smooth bounds. Outside a large fixed ball smoothly interpolate
the rescaled conductivities with their central constants. The resulting coefficients
\(\alpha\) (first) and \(a\) (second) retain ellipticity and have \(C^{0,1/2}\) distances to the
respective constants bounded by
\begin{equation}\label{half:D.2}
 \eps=C_n M_{\rm coeff}B_z^{-1/2},\qquad
 \eps/\sqrt c=C_n M_{\rm coeff}/\sqrt\kappa ,
\end{equation}
where \(M_{\rm coeff}\) bounds the original H\"older norms. We take
\(\eps\le1\). The pullbacks of the densities are denoted by \(\mu\) and
\(p_i^0=B_z^{-1}p_i^{\rm phys}\), with the derivative scaling included.
All the spheres and the slightly larger test balls used locally lie where
the rescaled coefficients are unchanged.

Let \(B Y_k=kY_k\) on spherical harmonics of degree \(k\), set \(H=1+B\)
and fix \(0<\eta<1/8\), for example \(\eta=1/16\). Our goal, with norms
on \(B_{7/4}\times\Sph^{n-1}\) in the original coordinates, is
\begin{equation}\label{half:D.3}
 \mathcal A_\delta:=\|H^{-\eta}\mu\|_2+
   \delta\sum_i\|H^{-1-\eta}p_i^{\rm phys}\|_2\le C\delta^{-N}.
\end{equation}
Fix the finite cover before letting \(\delta\to0\).
Unless indicated, local constants are uniform in \(c,\tau\), depending only
on dimension, ellipticity, \(\eta\), cutoffs and fixed geometry.

\smallskip\noindent\emph{Angular degree and center frequency.}
Use \(L^2(\R^n_x\times\Sph^{n-1})\), writing \(\|\cdot\|\) for its norm.
Let \(A_i\) differentiate the ordinary harmonic extension in the
\(i\)-th coordinate and restrict the result to the sphere. This lowers the
degree by one. With \(\partial_i=\partial_{x_i}\), \(\varphi_i=\partial_i\varphi\), put
\[
 \begin{gathered}
 A_i=(\nabla_S)_i+\omega_i B,\quad
 D_i=\partial_i+\varphi_iB+r^{-1}A_i^*,\quad
 T_i=-D_i^*=\partial_i-\varphi_iB-r^{-1}A_i,\\
 P_0=r\sum_iD_i^2,\quad M=\langle D_x\rangle,\quad L=H/\tau,\quad
 P=L+M,\quad Q=\frac{H+M}{1+M/L}\asymp H+\min(M,L),\\
 X_0=\sqrt{Q/H},\qquad X=(1+M/L)X_0,\qquad W=(H+\tau M)^{-1}Q^{-1/2}.
 \end{gathered}
\]
Here \(M\) has Fourier symbol \(\langle\xi\rangle=(1+|\xi|^2)^{1/2}\)
in the center variable. Define
\[
 \begin{array}{ll}
 \|w\|_{\mathsf X}=\|H^{-\eta}Xw\|,&
 \|w\|_{\mathsf U}=\|H^{-\eta}w\|,\\
 \|p\|_{\mathsf Z}=\|H^{-\eta}L^{-1}X_0p\|,&
 \|p\|_{\mathsf V}=\|H^{-\eta}L^{-1}p\|,\\
 \|e\|_{\mathsf E}=\|H^{-\eta}Q^{-1/2}e\|,&
 \|F\|_{\mathsf F}=\|H^{-\eta}P^{-1}Q^{-1/2}F\| .
 \end{array}
\]
Write \(\ell=1+k\) at one degree and \(L_K=K/\tau\) on a dyadic angular
band \(H\asymp K\). Bounded shifts of angular degree preserve comparable
weights. Fixed smooth compactly supported center multipliers, possibly
plus a constant, are bounded on all these spaces by convolution, since
the ratios of the weights under frequency translation grow at most
polynomially in the translation. From \(\|A_i^*\|\lesssim\ell\) at degree
\(k\), \(M/L\lesssim\sqrt\tau X\) and \(W\tau=P^{-1}Q^{-1/2}\), we get
\begin{equation}\label{half:D.4}
 \begin{aligned}
  \|D_iw\|_{\mathsf Z}&\lesssim\|w\|_{\mathsf X},&
  \|D_iw\|_{\mathsf V}&\lesssim \|w\|_{\mathsf U}+\sqrt\tau\|w\|_{\mathsf X},\\
  \|H^{-\eta}WrD_i e\|&\lesssim\|e\|_{\mathsf E},&
  \|H^{-\eta}WrF\|&\lesssim\|F\|_{\mathsf F}.
 \end{aligned}
\end{equation}
In particular \(Q\) stays comparable to \(L\) for \(M\gg L\), allowing
the use of frequency cutoffs in the coefficient estimates below.

\smallskip\noindent\emph{Raising and lowering the angular degree.}
First let \(v\) be smooth, supported in \(B_3\) in the center variable
and of a single angular degree \(k\). Set \(d=k+(n-2)/2\) and
\(N_k=n(n+2)\cdots(n+2k-2)\), \(N_0=1\). On homogeneous harmonic
polynomials of degree \(k\) the squared Fischer norm is \(N_k\) times
the squared norm for spherical probability measure. Indeed, integration
against a standard Gaussian gives the Fischer inner product by contraction
of the trace-free tensors, and the radial moment is \(N_k\).
Use \(\|\cdot\|_{\rm F}\) for the Fischer norm including center integration.
With polynomial coordinate \(Z\) write \(a_i'=\partial_{Z_i}\) and put
\[
 \begin{gathered}
 D_{i,k}^{\pm}=\pm\partial_i+k\varphi_i,\qquad
 T_k^+=\sum_i A_i^*D_{i,k}^+,\qquad L_k^-=\sum_i A_iD_{i,k}^-,\\
 R_\pm=\sum_i a_i'D_{i,k}^\pm,\qquad b=e^{cx_1}.
 \end{gathered}
\]
Since multiplication by \(Z_i\) is adjoint to \(a_i'\) in Fischer norm,
\(A_i^*=(2d+2)\Pi Z_i\) on degree \(k\), where \(\Pi\) is harmonic
projection. The only nonzero center commutator is
\([D_{1,k}^-,D_{1,k}^+]=2kcb\). We claim
\begin{equation}\label{half:E.1}
\begin{aligned}
 \frac{N_k}{2+2/d}\big(\|T_k^+v\|^2-\|L_k^-v\|^2\big)
 &=d\|D_k^+v\|_{\rm F}^2-\|R_+v\|_{\rm F}^2\\
 &\quad+2dkc\|\sqrt b\,a_1'v\|_{\rm F}^2+
                       \frac d{d+1}\|R_-v\|_{\rm F}^2,\\
 \|R_+v\|_{\rm F}^2
 &\le k\|D_k^-v\|_{\rm F}^2+2kc\|\sqrt b\,a_1'v\|_{\rm F}^2
 \le k\|D_k^+v\|_{\rm F}^2 .
\end{aligned}
\end{equation}
For \(Y=\sum_i Z_i D_{i,k}^+v\) one has
\(\Delta_ZY=2R_+v\) and \(\Delta_Z(|Z|^2R_+v)=4dR_+v\).
Thus \(\Pi Y=Y-|Z|^2R_+v/(2d)\), with squared norm loss
\(\|R_+v\|_{\rm F}^2/d\). In \(\|Y\|_{\rm F}^2\) transfer the factors
\(Z_i\) to their adjoints. Besides \(\|D_k^+v\|_{\rm F}^2\), center
integration by parts gives \(\|R_-v\|_{\rm F}^2+
2kc\|\sqrt b\,a_1'v\|_{\rm F}^2\). Subtracting the lowering contribution
\(N_k\|L_k^-v\|^2=2d\|R_-v\|_{\rm F}^2\) proves the first identity.
For the second, reverse the order of the center derivatives in the
expansion of \(\|R_+v\|_{\rm F}^2\). The cross terms are bounded by
Cauchy--Schwarz and \(\sum_i\|a_i'v\|_{\rm F}^2=k\|v\|_{\rm F}^2\).
Use this identity again with \(\sqrt b\,v\) and
\(\|D_k^+v\|_{\rm F}^2-\|D_k^-v\|_{\rm F}^2=2kc\|\sqrt b\,v\|_{\rm F}^2\).

As \(R_++R_-=-2kb a_1'\), we also have
\(\|R_+v\|_{\rm F}^2\le2\|R_-v\|_{\rm F}^2+ Ck^2\|\sqrt b\,a_1'v\|_{\rm F}^2\).
Use this last bound on a fraction \(\lambda c\) of the negative term
in~\eqref{half:E.1} and the second line of~\eqref{half:E.1} on the rest.
For a sufficiently small fixed \(\lambda>0\) the positive terms absorb
both losses. Using
\(\|D_k^+v\|^2\gtrsim\|\nabla v\|^2+k^2\|v\|^2\) gives the first of
the following two simultaneous lower bounds. For the second take a small
fixed fraction in place of \(\lambda c\), permitting a loss
\(Ck^3\|v\|^2\). At \(k=0\) the raising term is \(n\|\nabla v\|^2\).
\begin{equation}\label{half:E.2}
 \|T_k^+v\|^2-\|L_k^-v\|^2\ \ge
 \begin{cases}
 c'c(\ell\|\nabla v\|^2+\ell^3\|v\|^2)-C\one_{k=0}\|v\|^2,\\
 c'\ell\|\nabla v\|^2-C\ell^3\|v\|^2 .
 \end{cases}
\end{equation}

\smallskip\noindent\emph{Including the second derivatives in the center.}
For a finite angular sum define \(U_k=r\sum_i(D_{i,k}^+)^2\), and
let \(T^+,L^-,U\) act by the corresponding operators on each input degree.
Since \(\sum_i(A_i^*)^2=0\) and \(D_{i,k+1}^+r^{-1}=r^{-1}D_{i,k}^+\),
\(P_0=2T^++U\). Compare
\(\|(2T^++U)v\|^2\) with \(\|(2L^-+U^*)v\|^2\).
After subtracting four times the sum of the left sides of~\eqref{half:E.2},
the terms of equal and adjacent degrees arise respectively from
\[
 [U_k^*-U_k,U_k],\qquad
 \sum_i A_i\big(D_{i,k}^-U_{k+1}-U_kD_{i,k+1}^-\big).
\]
In fact
\[
 U_k=r(\Delta+2k\nabla\varphi\cdot\nabla+k\Delta\varphi+
             k^2|\nabla\varphi|^2),\qquad
 U_k^*=r\sum_i(D_{i,k-1}^-)^2 .
\]
In the first commutator \(U_k^*-U_k\) has order at most one.
In the second expression the third derivatives cancel by equality of
the principal terms. Expanding the differences in \(k\), the coefficients
of derivatives of order \(j=0,1,2\), together with their first derivatives
and including the angular operator norms, are bounded by
\(C\tau^2\ell^{3-j}\) and \(C\tau\ell^{3-j}\), respectively.
Integrating once by parts bounds the total error by
\(C\tau\sum_k(\ell\|\nabla v_k\|^2+\ell^3\|v_k\|^2)\).

Take \(\tau\ll c\) and let \(\mathcal Y=(H+\tau M)(H+M)/\sqrt H\).
For each fixed \(N\) we obtain
\begin{equation}\label{half:E.3}
 \begin{aligned}
 \sqrt c\,\|\mathcal Y v\|&\le C\|P_0v\|+C\|v_0\|,\\
 \|\one_{H\le N}\sqrt H Mv\|
  &\le C\|P_0v\|+C_N\|\one_{H\le N}v\| .
 \end{aligned}
\end{equation}
Indeed the first lower bound controls the part \(\sqrt H(H+M)\).
To control \(\tau M^2/\sqrt H\) isolate \(r\Delta v\) in \(P_0v\).
After multiplication by \(H^{-1/2}\) the remaining terms are bounded
by \(C\|\sqrt H(H+M)v\|\). For the second line use the second lower
bound at \(H\le N\) and the first above \(N\) to absorb the errors.
Both constants multiplying \(\|P_0v\|\) are independent of \(c,N\).

\smallskip\noindent\emph{Lowering the order.}
For a large fixed \(J\), put \(D=H+J\) locally and use the multiplier
\(m_J(H,\xi)=D^{-\eta-1/2}(D^2+\tau^2|\xi|^2)^{-1/4} (D^2+|\xi|^2)^{-1/4}\).
Then \(m_J\asymp_J H^{-\eta}W\), \(\mathcal YW=X\). Its logarithmic
derivatives in \(\xi,H\) are bounded by \(C/(D+|\xi|)\) and \(C/D\),
respectively. Thus translating \(\xi\) by \(\lambda\) changes the weight
ratio from one by at most \(C\langle\lambda\rangle^5/(D+M(\xi))\).
For \(|\lambda|\le(D+|\xi|)/2\) integrate the derivative bound, and
otherwise use the polynomial bound on the ratio. A unit angular shift
costs \(C/D\). Applying both estimates to \(2T^+\), and only the center
estimate to \(U\), gives by convolution
\begin{equation}\label{half:E.4}
 \|[P_0,m_J]m_J^{-1}v\|\le C
 \left\|\left(\frac{H(H+M)}{H+J}
       +\frac{\tau(H+M)^2}{H+J+M}\right)v\right\|
\end{equation}
with \(C\) independent of \(J\).
Relative to \(\mathcal Y\), the second weight is at most \(\tau\), and
the first is at most \(1/\sqrt N\) for \(H>N\).
Given \(c\), take \(N\gg1/c\), then \(\tau\) small, and use the first
line of~\eqref{half:E.3}. At \(H\le N\) the derivative part of the first
weight relative to \(\sqrt H M\) is at most \(1/(2\sqrt J)\).
The second line of~\eqref{half:E.3} now permits a choice of \(J\)
independent of \(c\), giving, for \(v\) supported in \(B_3\),
\(\|[P_0,m_J]m_J^{-1}v\| \le\tfrac14\|P_0v\|+C_c\|\one_{H\le N}v\|\).

Finally let \(w\) be supported in \(B_2\), \(v=m_Jw\), and choose
\(\chi_1\in C_c^\infty(B_3)\) equal to one near \(\overline B_2\).
Treat \(|\xi|\lesssim D\) as one block of scale \(m=D\) and use dyadic
blocks \(|\xi|\asymp m>D\) elsewhere. The symbol on each block has
uniformly bounded rescaled derivatives of every order. The convolution
kernel and its first two spatial derivatives are therefore bounded by
\(C_jm^{n+2}(1+m|x|)^{-j}\). The separation of the supports gives
arbitrary angular decay after summation. More precisely, for any \(p>0\),
\[
 \|\mathcal Y((1-\chi_1)v)\|+\|[P_0,\chi_1]v\|
 +\|[P_0,m_J]m_J^{-1}((1-\chi_1)v)\|
 \le C_{p,J}\|H^{-p}w\| ,
\]
using~\eqref{half:E.4} for the last term. Apply~\eqref{half:E.3} to
\(\chi_1v\), commute \(m_J\) through \(P_0\) and absorb the term with
coefficient \(1/4\). This bounds \(\sqrt c\|\mathcal Yv\|\) by
\(C\|m_JP_0w\|+C_{c,p,J}\|H^{-p}w\|\). Take \(p>\eta\) and absorb the
high angular tail by increasing the finite cutoff. Since \(J\) is fixed,
\begin{equation}\label{half:E.5}
 \sqrt c\,\|w\|_{\mathsf X}\le
 C\|H^{-\eta}WP_0w\|+C_c\|\one_{H\le N_c}w\| .
\end{equation}
For finite norms on both sides one may first truncate by a smooth angular
cutoff \(\zeta(H/N)\). Only the one-degree raising term contributes a
commutator. It gains \(O(H^{-1})\) for \(H\asymp N\), and its weighted
norm on the right is at most \(C_\tau\) times the \(\mathsf X\) norm
on this band, which tends to zero. For finitely many angular degrees,
\(X\asymp_\tau 1+M/H\), and \(W\) lowers the center order by one at
high frequencies. Center mollification therefore gives the required
approximation in both norms.

\subsection{Tests on fixed balls and the frequency of the center}\label{sec:halfFG}

We transfer solutions for \(\alpha\) to obtain two equations for \(a\).
Differentiating the tests at fixed Dirichlet domain before averaging over domains
avoids differentiating \(\mu,p_i^0\) on a moving sphere.

\smallskip\noindent\emph{Test solutions.}
Let \(S_N\) be a real even smooth Fourier cutoff, equal to one on
\(\{|\xi|\le N\}\) and zero on \(\{|\xi|\ge2N\}\).
Take a smooth dyadic partition of unity \(P_K=P_K(H)\), \(K\ge1\), with the lowest
degrees included in \(P_1\). Adjacent values of its symbol differ by \(O(K^{-1})\).
Write
\[
 L_K=K/\tau,\qquad
 \alpha_K=S_{L_K}\alpha,\qquad b_K=\alpha_K^{-1/2},\qquad b_0(x)=\alpha(x)^{-1/2}.
\]
Since \(\|\alpha-\alpha_K\|_\infty\lesssim\eps L_K^{-1/2}\),
all \(\alpha_K\) are uniformly positive for small \(\tau\).
For \(g=\sum_{1+k\asymp K}g_k\), define the harmonic polynomial
\(F_x[g](x+\rho\omega)=\sum_k(\rho/r)^k g_k(x,\omega)\).
Use the test balls
\[
 D=B(z,R),\qquad z=x+rv/K,\qquad R=r(1+t_{\rm b}/K),\qquad
 |v|<1/4,\quad 2<t_{\rm b}<3 .
\]
Let \(V_{D,x}[g]\) solve the first equation in \(D\) with data \(b_K(X)F_x[g](X)\).
At fixed \(D,K,X\), \(\partial_{x_i}V_{D,x}[g](X)=V_{D,x}[T_i g](X)\).
Indeed differentiating \(r^{-k}\), the translated polynomial and its coefficients
gives \(-k\varphi_i,\allowbreak -r^{-1}A_i,\allowbreak \partial_i\), respectively. The factor
\(b_K(X)\) stays fixed even when the degree drops.

For a smooth probability density \(m(v,t_{\rm b})\) compactly supported in
the indicated set let \(m_x(z,R)=(K/r)^{n+1}m(K(z-x)/r,K(R/r-1))\).
Taking center derivatives at fixed \(z,R\), put
\begin{align*}
 J_K g&=\int m_x(z,R)V_{D,x}[g](x+r\omega)\dd z\dd R,\\
 R_{iK}g&=\int (\partial_i m_x)(z,R)V_{D,x}[g](x+r\omega)\dd z\dd R,\\
 J&=\sum_K J_KP_K,\qquad
 R_i=\sum_K\big(R_{iK}P_K+J_K[T_i,P_K]\big).
\end{align*}
After returning to \(v,t_{\rm b}\), the measure
\(L_K^{-1}(\partial_i m_x)\dd z\dd R\) has uniformly smooth density of
integral zero. The commutator is \(-r^{-1}[A_i,P_K]\), of norm
\(O(L_K/K)\) on a slightly enlarged shell. Its sum over \(K\) vanishes.

\smallskip\noindent\emph{Two weak identities.}
Take \(\chi\in C_c^\infty(B_2)\) equal to one on \(B_1\). Write
\(u=\chi\mu\), \(p_i=\chi p_i^0\), \(U=J^*u\), \(P_i=J^*p_i\).
In this calculation \(P_i\) with a coordinate index denotes a corrected
density. The identities are
\begin{equation}\label{half:F.1}
 \begin{aligned}
 P_i&=D_iU+e_i,& e_i&=-R_i^*u-(\partial_i\chi)J^*\mu,\\
 \sum_i D_i(aP_i)&=F,& F&=\sum_i R_i^*(a p_i)
                       +\sum_i(\partial_i\chi)J^*(a p_i^0).
 \end{aligned}
\end{equation}
For the first, differentiate \(\TP_x V_{D,x}[P_Kg]\) with \(D\) fixed.
Differentiating the transfer gives the density \(p_i^0\), and differentiating
the input gives \(T_iP_Kg\). Integration by parts in \(x\) against \(\chi m_x\)
and summation using \(T_iP_K=P_KT_i+[T_i,P_K]\) yield
\[
 \langle P_i,g\rangle=-\langle U,T_i g\rangle
             -\langle u,R_i g\rangle-\langle(\partial_i\chi)J^*\mu,g\rangle .
\]
Since \(T_i=-D_i^*\), this is the first equation. For the second, the
transfer of each fixed solution is \(a\)-harmonic. In its weak equation the
three terms from differentiating the input, the averaging density and \(\chi\)
give, after summing,
\[
 0=\sum_i\big(\langle aP_i,T_i g\rangle+
        \langle a p_i,R_i g\rangle+
        \langle(\partial_i\chi)J^*(a p_i^0),g\rangle\big).
\]
These operations are justified first for smooth center tests with finitely
many angular degrees. For fixed \(D,K\) the boundary functions are linear
combinations of finitely many polynomials times a fixed multiplier. One can
apply the weak equations to the corresponding fixed solutions before taking
the combinations. The evaluation sphere stays at distance \(\gtrsim r/K\)
from the boundary of \(D\).

We shall prove, for \(\nu=\eta,1+\eta\), that
\begin{equation}\label{half:F.2}
 \begin{aligned}
 \|H^\nu(J-b_0)g\|&\lesssim\eps\sqrt\tau\,\|H^\nu g\|,\\
 \|H^\nu X_0^{-1}m_1 R_i m_2g\|&\lesssim\eps\|H^\nu\sqrt Q\,g\|,\\
 \|H^\nu R_i m_2g\|&\lesssim\eps\tau^{-1/2}\|H^\nu\sqrt Q\,g\|.
 \end{aligned}
\end{equation}
Each \(m_j\) acts diagonally in the angular degrees by multiplication by a
function of \(x\), with uniformly bounded \(C^{0,1/2}\) norm. Constants may
depend on those bounds. Retaining the multipliers in these positions avoids
an endpoint multiplier assumption on the full Sobolev space.

\smallskip\noindent\emph{Cancellation in the interior correction.}
Use the coordinates \(\xi=(X-z)/R\) in the unit ball. The evaluation
surface is \(\Sigma=\{q+b\omega\}\), where \(q=-v/(K+t_{\rm b})\),
\(b=K/(K+t_{\rm b})\ge1/4\). It lies at distance comparable to
\(h=1/K\) from the boundary. In the fixed-shell calculation write
\(L=K/\tau\), \(d=\eps/\sqrt L\), and
\[
 a_D(\xi)=\alpha(z+R\xi),\quad A_0(\xi)=\alpha_K(z+R\xi),\quad
 B_0=A_0^{-1/2},\quad D_0=a_D-A_0.
\]
Temporarily write \(F,V\) for the rescaled polynomial and solution and
normalize \(\|g(x,\cdot)\|_2=1\). The identity
\(\dv(A_0\nabla(B_0F))=-(\Delta\sqrt{A_0})F\) follows by cancellation of the
two first derivatives of \(F\), since \(\Delta F=0\). Consequently
\begin{equation}\label{half:F.3}
 -\dv\big(a_D\nabla(V-B_0F)\big)
   =\dv\big(D_0\nabla(B_0F)\big)-(\Delta\sqrt{A_0})F.
\end{equation}
Take the zero Dirichlet solution \(v_0\) of
\(-\Delta v_0=\dv(D_0\nabla F)-\tfrac12(\Delta A_0)F\).
Let \(\rho=1-|\xi|\), \(s_h=h+\rho\). The cutoff bounds, \(RL\asymp K\)
and homogeneity give, for some fixed \(\lambda>0\),
\begin{equation}\label{half:F.4}
 \begin{aligned}
 \|D_0\|_\infty&\lesssim d,\qquad
 \|\nabla^j A_0\|_\infty\lesssim_j dK^j\quad(j\ge1),\\
 \|e^{\lambda K\rho}\nabla^j F\|_2&\lesssim_j K^{j-1/2}
                      \qquad(0\le j\le2).
 \end{aligned}
\end{equation}
Indeed \(F(q+\sigma\omega)=\sum_k(\sigma/b)^k g_k(\omega)\). Each derivative
lowers the degree by one and costs \(O(K)\). Enlarge the domain of angular
integration to the full sphere about \(q\), using
\(\rho\le1+|q|-\sigma\) and \((1+|q|)/b=1+O(K^{-1})\).
Orthogonality and exponential integration in \(\sigma\) give the last
estimate for small \(\lambda\). Bounded degrees follow directly.
Testing the equation for \(v_0\) with \(v_0\) and using the zero-trace
Hardy inequality gives \(\|\nabla v_0\|_2\lesssim d\sqrt K\).

\smallskip\noindent\emph{An estimate uniform over concentric spheres.}
For the Dirichlet Green operator \(G\) of the ordinary Laplacian in the unit
ball, restricted from the source sphere \(S_t\) to the target sphere \(S_s\)
with actual surface measures, we have
\[
 \|G\|_{2\to2}\le1-t,\qquad
 \|\nabla_{\rm source}G\|_{2\to2}\lesssim1\qquad(s\ne t).
\]
The second kernel acts on vector fields by contraction. Set
\(u_*=\min(s,t)\), \(v_*=\max(s,t)\), \(m_l=2l+n-2\). Relative to spherical
harmonics orthonormal for area on the unit sphere, the degree \(l\) radial
coefficient comes from the two harmonic powers, the zero boundary condition
and a unit flux jump. It is
\[
 g_l=\frac{u_*^l v_*^{-l-n+2}-(st)^l}{m_l},\qquad
 (st)^{(n-1)/2} g_l
 =v_*(u_*/v_*)^{l+(n-1)/2}\frac{1-v_*^{m_l}}{m_l}\le1-t.
\]
Differentiating the two powers gives
\[
 (st)^{(n-1)/2}
 \big(|\partial_t g_l|+t^{-1}\sqrt{l(l+n-2)}\,g_l\big)
 \lesssim (v_*/t)(u_*/v_*)^{l+(n-1)/2}\le1 ,
\]
where the last inequality uses \(n\ge3\). Orthogonality of radial harmonics
and of normalized tangential gradients gives the vector estimate by Bessel's
inequality. Apply these bounds first to smooth approximations and then pass
to the energy solution. By~\eqref{half:F.4} and Cauchy--Schwarz,
\[
 \int_0^1\|\nabla F\|_{L^2(S_t)}\dd t\lesssim1,\qquad
 \int_0^1(1-t)\|F\|_{L^2(S_t)}\dd t\lesssim K^{-2}.
\]
It follows that \(\sup_s\|v_0\|_{L^2(S_s)}\lesssim d\).
Integration against \(s_h^{-1}\), followed by testing with \(s_h v_0\), gives
\begin{equation}\label{half:F.5}
 \|s_h^{-1/2}v_0\|_2+\|s_h^{1/2}\nabla v_0\|_2
       \lesssim d\sqrt{1+\log(2K)} .
\end{equation}
Indeed \(|\nabla s_h|\le1\) bounds the cross term by the product of the
two norms. The divergence and scalar sources multiplied by \(s_h^{1/2}\)
and \(s_h^{3/2}\), respectively, have volume norms \(O(d)\) by~\eqref{half:F.4}.
The logarithm in~\eqref{half:F.5} involves only the angular scale.

\smallskip\noindent\emph{Quadratic remainder.}
Average \(a_D\) with a smooth positive compactly supported mollifier at the
variable radius \(h+1-|\xi|^2\asymp s_h\), using the same local extension
of the coefficient. Denote the average by \(A\), and put
\(B'=A^{-1/2}\), \(m=A^{-3/2}\). Subtracting the value at the center before
differentiating the kernel gives
\[
 |a_D-A|+|A-A_0|\lesssim d\sqrt{K s_h},\qquad
 |\nabla^j A|\lesssim_j d\sqrt K\,s_h^{1/2-j}\qquad(j\ge1).
\]
Use \(a_Dm=B'+(a_D-A)m\) and~\eqref{half:F.3} to write the weak equation
for the zero-trace remainder \(w'=V-B_0F-mv_0\) as
\begin{align*}
 -\dv(a_D\nabla w')&=\dv E_1+E_0,\\
 E_1&=(B_0-B')D_0\nabla F+D_0F\nabla B_0
          +(a_D-A)m\nabla v_0+a_Dv_0\nabla m,\\
 E_0&=\tfrac12(B'-B_0)(\Delta A_0)F
      +\tfrac14 A_0^{-3/2}|\nabla A_0|^2 F
      +\nabla B'\cdot(D_0\nabla F+\nabla v_0).
\end{align*}
In particular the last product results from replacing \(B'\Delta v_0\)
by its source and moving \(B'\) inside the divergence. No derivative of
\(a_D\) occurs outside a divergence. By Hardy's inequality
and~\eqref{half:F.4}--\eqref{half:F.5},
\begin{equation}\label{half:F.6}
 \|\nabla w'\|_2\lesssim\|E_1\|_2+\|\rho E_0\|_2
              \lesssim d^2\sqrt{K}\sqrt{1+\log(2K)} .
\end{equation}
For instance the terms containing \((a_D-A)\nabla v_0\) and \(v_0\nabla m\)
are bounded by \(Cd\sqrt K\) times the sum of the two norms in~\eqref{half:F.5}.
The terms involving \(F\) use exponential decay to absorb fixed powers of
\(1+K\rho\). On any boundary layer \(\rho\asymp h\) containing \(\Sigma\)
we obtain
\[
 \|F\|_{2,{\rm layer}}\lesssim\sqrt h,\qquad
 \|v_0\|_{2,{\rm layer}}\lesssim d\sqrt h,\qquad
 \|w'\|_{2,{\rm layer}}\lesssim d^2\sqrt{h(1+\log(2K))}.
\]
The last inequality follows from~\eqref{half:F.6} and the vanishing trace.

\smallskip\noindent\emph{Traces on the displaced sphere.}
Cover \(\Sigma\) by the half-sized concentric subballs of balls \(B_j\)
of radius \(\lambda_0 h\), with \(\lambda_0\) small enough that \(16B_j\)
lie in the layer and have bounded overlap. Let \([\,\cdot\,]_j\)
denote the \(C^{1,\beta}\) norm on \(B_j\) scaled by \(h\), with
\(\beta=3/8\). The subscript \(2j\) denotes the same norm on \(2B_j\).
In the scaled equation a divergence source costs \(h\) times its scaled
\(C^\beta\) norm and a scalar source costs \(h^2\) times this norm, as is
seen by taking a local primitive in one direction. Successive interior
estimates yield
\begin{align*}
 [F]_{4j}&\lesssim h^{-n/2}\|F\|_{L^2(16B_j)},\\
 [v_0]_{2j}&\lesssim h^{-n/2}\|v_0\|_{L^2(8B_j)}+d[F]_{4j},\\
 [w']_j&\lesssim h^{-n/2}\|w'\|_{L^2(2B_j)}
                  +d[v_0]_{2j}+d^2[F]_{4j}.
\end{align*}
For the last line use the displayed formulae for \(E_1,E_0\). In the layer
the scaled half-H\"older norms of \(a_D-A,D_0\) are \(O(d)\), as are the
scaled positive-order derivatives of the smooth averages. Hence
\[
 \sum_j h^{n-1}[v_0]_j^2\lesssim d^2,\qquad
 \sum_j h^{n-1}[w']_j^2\lesssim d^4(1+\log(2K)).
\]
For \(\zeta=1/4\) these sums control the squared trace norms with angular
weight \((1+H/K)^{1+\zeta}\). In the difference quotient of the tangential
gradient, distances below a small multiple of \(h\) give the radial integral
\(\int_0^{c' h}t^{2\beta-2\zeta-1}\dd t\), finite since \(\beta>\zeta\).
For the remaining distances use the \(L^2\) norm of the gradient. The
factor \(h^{2+2\zeta}\) restores the stated scaling, using the equivalence
of the spectral and Sobolev norms on the sphere.

Set \(C_0=S_L(\alpha^{-3/2})\). In the layer
\(m-C_0(z+R\xi)\) has scaled \(C^{1,\beta}\) norm \(O(d)\).
Including its product with \(v_0\) in the remainder, we obtain on \(\Sigma\)
\begin{equation}\label{half:F.7}
 \begin{aligned}
 V&=B_0F+C_0(z+R\xi)v_0+w,\\
 \|(1+H/K)^{1+\zeta}w\|&\lesssim d^2\sqrt{1+\log(2K)} .
 \end{aligned}
\end{equation}
Here the angular variable of the trace is \(\omega\) in \(\xi=q+b\omega\).

\smallskip\noindent\emph{Keeping track of physical frequencies.}
After subtracting the constant used in the exterior extension, decompose
\(\alpha\) into physical dyadic bands \(\alpha_{[N]}\) with \(N\ge1\),
the first containing zero frequency. Use square brackets to distinguish this
band from a low-pass cutoff. Denote by \(v_{0,N}\) the corresponding part
of the solution \(v_0\), which is linear in \(\alpha\). Set
\[
 t=N/L,\qquad d_N=\eps N^{-1/2}\min(t^2,1),\qquad
 D(t)=t^{-1/2}\min(t^2,1),\qquad d_N=d D(t).
\]
For \(0<\beta'<1\) and \(0\le p<1+\beta'\), restoring the input norm gives
\begin{equation}\label{half:F.8}
 \|(1+H/K)^p(v_{0,N}|_\Sigma)\|_2
       \lesssim_{\beta',p} d_N(1+t)^{\beta'}\|g(x,\cdot)\|_2 .
\end{equation}
When \(N\ll L\), the divergence term vanishes and the scalar coefficient
is \(O(\eps N^{-1/2}(RN)^2)=O(K^2d_N)\). For \(N\gg L\), only the
divergence source remains, with coefficient bounded by \(Cd_N\).
Both estimates apply in the transition. Bernstein's inequality costs at most
\((1+t)^{\beta'}\) in the scaled \(C^{\beta'}\) norms. The energy and Hardy
bounds give \(Cd_N\sqrt K\|g(x,\cdot)\|_2\) for the gradient and
\(Cd_N\sqrt h\|g(x,\cdot)\|_2\) for the layer norm of \(v_{0,N}\).
The constant-coefficient interior estimate now allows every \(\beta'<1\),
and the preceding trace argument proves~\eqref{half:F.8}. The same estimate
holds after multiplication by \(C_0(x+r\omega)\), whose first two angular
derivatives scaled by \(K^{-1}\) per derivative are bounded.

It remains to account for the boundary term \(B_0F\) in~\eqref{half:F.7}.
For \(R_{iK}\) its contribution vanishes by the zero integral of the
differentiated averaging density. For the commutator, group
\(J_K[T_i,P_K]\) at a fixed input shell \(K_0\). The neighboring commutators
sum to zero on this shell, leaving only
\((b_K-b_{K_0})(x+r\omega)\) in the boundary term. The integral form of
the difference of the inverse square roots gives
\[
 b_K-b_{K_0}=-\tfrac12 S_L(\alpha^{-3/2})(\alpha_K-\alpha_{K_0})+e_K,
 \qquad \|\partial^j e_K\|_\infty\lesssim_j d^2L^j\quad(0\le j\le2).
\]
Indeed the averaged derivative differs from the displayed smoothed derivative
by \(O(d)\), and both its positive derivatives and those of the smoothed
derivative are \(O_j(dL^j)\). The inner difference obeys the same bounds.
The first term satisfies the bound in~\eqref{half:F.8} at \(N\asymp L\),
and the remainder satisfies that in~\eqref{half:F.7}.

\smallskip\noindent\emph{Summation over angular shells.}
For input and output shells \(K,K'\), let
\[
 \rho_0=1/16,\qquad \beta_1=1/3,\qquad \beta_2=7/8,\qquad
 \mathfrak a(K',K)=\min\{(K'/K)^\eta,(K/K')^{\rho_0}\}.
\]
The dyadic matrix \(\mathfrak a\) has bounded row and column sums.
An output weight \((1+H/K)^{\nu+\rho_0}\) therefore gives a summable
matrix factor \(\mathfrak a(K',K)\) after inserting the output weight
\(H^\nu\) and dividing by \(K^\nu\). By the trace estimates the norm
of \(J_K-b_0(x)\) from this input shell to the angular norm weighted
by \((1+H/K)^{1+\zeta}\) is \(O(\eps\sqrt\tau)\). Indeed the boundary
factor \(b_K(x+r\omega)-b_0(x)\) has this supremum bound by half-H\"older
continuity, and its first two scaled angular derivatives cost \(O(d)\).
Since \(\nu+\rho_0<1+\zeta\), the first line of~\eqref{half:F.2} follows.

For \(R_i\), differentiating the density or taking the angular commutator
costs at most \(CL\). Thus at fixed center the bounds for a unit input are
\begin{equation}\label{half:G.1}
 \begin{array}{lll}
 \text{remainder}& C\eps^2\sqrt{1+\log(2K)}
          &\text{with weight }(1+H/K)^{1+\zeta},\\
 \text{linear band }N&C\eps\sqrt L\, D(t)(1+t)^{\beta'}
          &\text{with weight }(1+H/K)^p,\quad p<1+\beta'.
 \end{array}
\end{equation}
The two angular diagonal multipliers preserve these estimates without
center derivatives. Integrate in \(x\). For the remainder, the input
normalization by \(\sqrt Q\gtrsim\sqrt K\) suffices, since
\(\sqrt{(1+\log(2K))/K}\) is bounded. For the linear term take
\(\beta'=\beta_1\) and \(p=\nu+\rho_0\). The sum of
\(D(t)(1+t)^{\beta_1}\) over dyadic \(t\) is bounded, and
\(\sqrt{L/K}=\tau^{-1/2}\) gives the third line of~\eqref{half:F.2}.

For the second line first combine the inputs with \(M\ge c_1N\)
before applying \(m_2\), where \(c_1>0\) is small and fixed. This
includes the lowest physical band. Here \(X_0^{-1}\le1\) and
\(\sqrt Q\gtrsim\sqrt{\min(N,L)}\) on the input. The normalized bound is
\(C\eps\mathfrak a(K',K)D(t)(1+t)^{\beta_1}\max(1,t^{-1/2})\),
summable as \(O(t)\) at zero and \(O(t^{-1/6})\) at infinity.

\smallskip\noindent\emph{Separation in the center variable.}
For \(M<c_1N\) truncate both diagonal multipliers in center frequency
at \(c_1N\). The discarded tails cost \(O(N^{-1/2})\) in the supremum
norm, so~\eqref{half:G.1} bounds their contribution by
\begin{equation}\label{half:G.2}
 C\eps\mathfrak a(K',K)
 \frac{\sqrt L}{\sqrt K\sqrt N}D(t)(1+t)^{\beta_1}.
\end{equation}
The extra factor \(K^{-1/2}t^{-1/2}\) preserves summability.
Truncate \(C_0(x+r\omega)\) in physical frequency at \(c_1N\).
Its tail vanishes for \(N\gg L\) and scaled angular derivatives
of orders \(j=0,1,2\) cost \(C\sum_{c_1N\lesssim I\lesssim L} I^{-1/2}(I/L)^j\lesssim N^{-1/2}\).
Smooth geometric amplitudes have rapidly decreasing tails.

For fixed \(v,t_{\rm b}\), the unit-ball Green operator, the surface of
restriction and the map from the angular input to the rescaled polynomial
are independent of \(x\). A physical band enters in the form
\[
 l_N\big(x+\tau e^{\varphi(x)}v'\big),\qquad
 v'=v/K+(1+t_{\rm b}/K)\xi,\qquad |v'|\le6 .
\]
Here \(l_N\) is a band difference, \((I-S_L)\alpha_{[N]}\), or a second
derivative of \(S_L\alpha_{[N]}\), with the factor \(R^2\) kept separately
in the latter case. Choose \(c_1\ll c_2\ll1\) and \(\tau\) sufficiently small
that the differential of the argument differs from the identity by less
than \(1/10\). Removing center frequencies below \(c_2N\) in this expression
gives an error satisfying the coefficient bounds of~\eqref{half:F.8} with
an additional \(O_j(N^{-j})\) for every \(j\).

Subtract the translation with \(\varphi=0\), which lacks such low frequencies,
and cut both terms off identically outside \(\operatorname{supp}\varphi\).
For \(|\xi'|\asymp N\), \(|\xi''|<2c_2N\), the phase
\(x\cdot(\xi'-\xi'')+\tau e^{\varphi(x)}v'\cdot\xi'\) has gradient
\(\gtrsim N\) and higher derivatives \(O_j(N)\).
Repeated integration by parts absorbs the low output volume \(O(N^n)\)
and the factor \(O(N^{n/2})\) passing from \(L^2\) to Fourier \(L^1\).
Each derivative in \(\xi\) costs at
most an extra factor \(C\tau N\), as allowed by the scaling
in~\eqref{half:F.8}. In the reverse separation, remove center frequencies
above \(c_2N/8\) from the physically truncated \(C_0(x+r\omega)\).
After subtracting its constant part, the corresponding phase gradient
is bounded below by \(c'|\xi''|\), and integration over \(\xi''\) is
convergent after sufficiently many integrations by parts.

Choose \(c_1\) so the input and retained low factors have combined center
bandwidth below \(c_2N/2\). The unit-ball inverse, restriction and angular
projections preserve center Fourier support, so \(M_{\rm out}\gtrsim N\)
and \(X_0^{-1}(K',M_{\rm out})\lesssim\sqrt\tau+\sqrt{K'/N}\).
The first term with \(\beta_1\) in~\eqref{half:G.1} gives
\(C\eps\mathfrak a(K',K)D(t)(1+t)^{\beta_1}\).
For the second summand choose \(p=\nu+1/2+\rho_0<1+\beta_2\).
The extra half angular derivative absorbs \(\sqrt{K'/K}\) when \(K'\ge K\),
and that factor is at most one otherwise. The resulting bound is
\(C\eps\mathfrak a(K',K)t^{-1/2}D(t)(1+t)^{\beta_2}\).
Its orders at zero and infinity are \(t\) and \(t^{-1/8}\), respectively.
Summing first over the physical bands, then applying the row and column
bounds in the two angular indices, proves the second line of~\eqref{half:F.2}.
In particular, for \(K\ll N\ll L\), the second derivative in~\eqref{half:F.3}
yields the factor \(N/L\) in the normalized estimate and prevents a
logarithmic loss in \(\tau\).

For use with the second coefficient, the last two estimates
of~\eqref{half:F.2} have the following dual forms, with the order
of the multipliers fixed.
\begin{equation}\label{half:G.dual}
 \begin{aligned}
 \|H^{-\nu}Q^{-1/2}m_2^*R_i^*m_1^*z\|
       &\lesssim\eps\|H^{-\nu}X_0z\|,\\
 \|H^{-\nu}Q^{-1/2}m_2^*R_i^*z\|
       &\lesssim\eps\tau^{-1/2}\|H^{-\nu}z\|.
 \end{aligned}
\end{equation}

\subsection{The square root of the second conductivity}\label{sec:halfH}

\smallskip\noindent\emph{Estimates for the densities and the flux.}
To use the two equations in~\eqref{half:F.1}, set
\[
 \mathcal S=\bigoplus_k s_k,\qquad s_k=S_{(k+1)/\tau}\sqrt a,\qquad
 G_i=[D_i,\mathcal S],\qquad w=\mathcal S U .
\]
Here \(s_k\) acts by multiplication at degree \(k\).
Since \(\|s_k-\sqrt a\|_\infty\lesssim\eps L^{-1/2}\), these functions
are uniformly positive for small \(\tau\), and the half-H\"older seminorms
of \(s_k\) and \(s_k^{-1}\) are \(O(\eps)\). Write
\[
 B_\chi=\|H^{-\eta-1/2}(\nabla\chi)J^*\mu\|
 +\sum_i\|H^{-\eta-1/2}L^{-1}(\nabla\chi)J^*p_i^0\| .
\]
For an angular diagonal multiplier \(m\) whose center functions have
uniformly bounded \(C^{0,1/2}\) norms, we claim
\begin{equation}\label{half:H.1}
 \begin{aligned}
 \|me\|_{\mathsf E}+\|mF\|_{\mathsf F}
   &\lesssim\eps\|w\|_{\mathsf X}+B_\chi,\\
 \|u\|_{\mathsf U}+\|p\|_{\mathsf V}
   &\lesssim\|w\|_{\mathsf X}+\sqrt\tau B_\chi .
 \end{aligned}
\end{equation}
We first check finiteness for fixed \(\tau\). The original \(u,p\) are
in \(L^2\). By duality the first and third estimates in~\eqref{half:F.2}
give \(U\in\mathsf U\), \(P_i\in\mathsf V\) and \(e_i\in\mathsf E\).
Thus \(D_iU=P_i-e_i\) implies \(H^{-1-\eta}\partial_iU\in L^2\).
The same holds for \(w\), since
\(\|\partial_i s_k\|_\infty\lesssim\eps\sqrt L\).
As \(X\lesssim_\tau 1+M/H\), we have \(\|w\|_{\mathsf X}<\infty\).

On both \(\mathsf U\) and \(\mathsf V\), \(J^*-b_0\) has norm
\(O(\eps\sqrt\tau)\) by~\eqref{half:F.2}. The positive lower bound for
\(b_0\) gives \(\|u\|_{\mathsf U}\lesssim\|w\|_{\mathsf U}\) and
\[
 u=b_0^{-1}\mathcal S^{-1}w+u^r,\qquad
 \|u^r\|_{\mathsf U}\lesssim\eps\sqrt\tau\|w\|_{\mathsf U}.
\]
Apply~\eqref{half:G.dual} with \(\nu=\eta\) to
\(mR_i^*b_0^{-1}\mathcal S^{-1}w\). The right side is bounded by
\(C\eps\|H^{-\eta}X_0 w\|\le C\eps\|w\|_{\mathsf X}\).
For \(mR_i^*u^r\) use the dual of the third line of~\eqref{half:F.2},
whose factor \(\tau^{-1/2}\) cancels the gain in the remainder.
Since \(Q\ge H\), the cutoff term is controlled by \(B_\chi\).
This proves the estimate for \(me\).

On degree \(k\), \(G_i\) has a diagonal term \(\partial_i s_k\) and a
term \(r^{-1}(s_k-s_{k+1})A_i^*\) raising the degree by one.
Differentiation of the smoothing kernel in its scale gives
\(\|s_k-s_{k+1}\|_\infty\lesssim\eps/(\ell\sqrt L)\), so the two terms
have norms at most \(C\eps\sqrt L\). We obtain
\begin{equation}\label{half:H.2}
 \begin{aligned}
 P_i&=\mathcal S^{-1}D_iw+P_i^r,\qquad
      P_i^r=-\mathcal S^{-1}G_i U+e_i,\\
 p_i&=b_0^{-1}\mathcal S^{-1}D_iw+p_i^r,\\
 \|P_i^r\|_{\mathsf V}+\|p_i^r\|_{\mathsf V}
  &\lesssim\sqrt\tau(\eps\|w\|_{\mathsf X}+B_\chi).
 \end{aligned}
\end{equation}
Indeed \(L^{-1}\sqrt Q\lesssim L^{-1/2}\le\sqrt\tau\) controls
the contribution of \(e_i\), and \(L^{-1}G_i\) costs at most
\(C\eps\sqrt\tau\). Estimate the leading term in \(\mathsf V\)
by~\eqref{half:D.4}. Now \(P_i=J^*p_i\) implies
\(\|p_i\|_{\mathsf V}\lesssim\|P_i\|_{\mathsf V}\), and
\(p_i^r=b_0^{-1}(P_i^r-(J^*-b_0)p_i)\) gives the other remainder bound.

For \(mR_i^*(a p_i)\), first bound \(P^{-1}\) by \(L^{-1}=\tau/H\)
in the output norm. Apply the two dual estimates with \(\nu=1+\eta\).
For the leading term keep \(a b_0^{-1}\mathcal S^{-1}\) inside
the estimate as the input multiplier. This gives
\(C\eps\|D_iw\|_{\mathsf Z}\). For the remainder the cost is
\(C\eps\tau^{-1/2}\|p_i^r\|_{\mathsf V}\).
In the cutoff term \(a\) commutes with the pointwise angular operator
\(J^*\), so \(Q\ge H\) gives the bound \(CB_\chi\).
This proves~\eqref{half:H.1}.

\smallskip\noindent\emph{Cancellation of first derivatives.}
Differentiating \(D_iw=\mathcal S P_i+G_iU-\mathcal S e_i\), use
\[
 D_i(\mathcal S P_i)=\mathcal S^{-1}D_i(\mathcal S^2 P_i)
                  -\mathcal S^{-1}G_i\mathcal S P_i .
\]
Inserting both identities of~\eqref{half:F.1} yields, in distributions,
\begin{equation}\label{half:H.3}
\begin{aligned}
 P_0 w={}&r\mathcal S^{-1} F
     -r\mathcal S^{-1}\sum_i D_i\big((a-\mathcal S^2)P_i\big)\\
 &+r\sum_i[D_i,G_i]U+r\sum_i(G_i-\mathcal S^{-1}G_i\mathcal S)P_i\\
 &-r\sum_i\big(G_i e_i+D_i(\mathcal S e_i)\big).
\end{aligned}
\end{equation}
In particular the rough coefficient \(a\) stays inside a divergence.

\smallskip\noindent\emph{Second commutators.}
Regarding \(\ell\) as continuous, for \(p\ge1\) we have
\(\|\nabla^j\partial_\ell^p S_{\ell/\tau}\sqrt a\|_\infty \lesssim_{j,p}\eps\,\ell^{-p}L^{j-1/2}\).
The differentiated symbol is supported at \(M\asymp L\), and its kernel
annihilates constants. Integrating in \(\ell\) gives the corresponding
bounds and frequency localization for forward differences
\(\Delta_k^p s_k\), \(p=1,2\). With \(C_i=r^{-1}A_i^*\), the part
raising the degree by two is exactly
\([C_i,[C_i,\mathcal S]]v_k =(s_k-2s_{k+1}+s_{k+2})C_i^2v_k\).
Since \([B,C_i]=C_i\), after removing bounded normalized angular
operators and uniformly smooth factors the terms raising degree involve
only \(L\Delta_k\partial_i s_k\), \(L\Delta_k s_k\) and
\(L^2\Delta_k^2 s_k\). Each is \(O(\eps L^{3/2})\) at \(M\asymp L\).
The diagonal term \(\partial_i^2s_k\) decomposes into dyadic center
bands \(1\le J\lesssim L\) with norms at most \(C\eps J^{3/2}\).

For any of these band functions \(b_J\), with \(J\) here denoting
the center frequency scale, we have
\begin{equation}\label{half:H.4}
 \|P^{-1}Q^{-1/2} b_Js_k^{-1} w_k\|
                 \lesssim\eps(J/L)\|X w_k\| .
\end{equation}
When \(J\lesssim\ell\), use \(P\ge L\) and \(Q\ge\ell\).
For \(J\gg\ell\), inputs with \(M\gtrsim J\) gain
\(X\gtrsim\sqrt{J/\ell}\). For the remaining inputs cut \(s_k^{-1}\)
off at frequency \(c'J\), where \(c'\) and the input cutoff constant
are small compared with the inner radius of the band. The discarded
tail is \(O(\eps/\sqrt J)\) in supremum norm. In the retained product
the output has \(M\gtrsim J\), hence \(Q^{-1/2}\lesssim J^{-1/2}\).
This proves~\eqref{half:H.4} in both cases. Summing \(J/L\) and then
squaring and summing over \(k\), we obtain
\(\|[D_i,G_i]U\|_{\mathsf F}\lesssim\eps\|w\|_{\mathsf X}\).

The diagonal part of \(G_i-\mathcal S^{-1}G_i\mathcal S\) vanishes,
and the raising part gains another factor
\((s_{k+1}-s_k)/s_{k+1}\), giving a bound \(C\eps^2/\ell\).
For \(G_i e_i\) use the bound \(C\eps\sqrt L\) and \(Q\lesssim L\)
on the input. Consequently
\[
 \|(G_i-\mathcal S^{-1}G_i\mathcal S)P_i\|_{\mathsf F}
 +\|G_i e_i\|_{\mathsf F}
 \lesssim\eps^2\|P_i\|_{\mathsf V}+\eps\|e_i\|_{\mathsf E}.
\]

\smallskip\noindent\emph{The part above the smoothing scale.}
Put \(d_k=a-s_k^2\). Then
\[
 d_k=(I-S_L)a+d_k^{(2)},\qquad
 \|d_k^{(2)}\|_\infty\lesssim\eps^2/L,\qquad
 \|d_k\|_\infty\lesssim\eps/\sqrt L .
\]
Indeed, for \(v=\sqrt a\) the quadratic term at \(x\) is
\(S_L((v-v(x))^2)(x)-(S_Lv(x)-v(x))^2\).
Use the first absolute moment of the smoothing kernel.
We claim
\begin{equation}\label{half:H.5}
 \|\mathcal S^{-1}(a-\mathcal S^2)P_i\|_{\mathsf E}
                   \lesssim\eps\|w\|_{\mathsf X}+B_\chi .
\end{equation}
For \(P_i^r\) in~\eqref{half:H.2} the cost from \(\mathsf V\) to
\(\mathsf E\) is at most \(C\ell^{-1/2}\eps L^{-1/2}L
=C\eps/\sqrt\tau\), which cancels the gain in that estimate.
For the leading term we estimate \(s_k^{-2}d_k(D_iw)_k\) using
\(\|D_iw\|_{\mathsf Z}\). The quadratic part costs at most
\(C\eps^2/\sqrt\ell\). For \((I-S_L)a\) and input frequencies
\(M\ge c'L\), we have \(X_0\gtrsim\sqrt{L/\ell}\), and the cost
is bounded by \(C\ell^{-1/2}\eps L^{-1/2}L\sqrt{\ell/L}=C\eps\).
For \(M<c'L\), cut \(s_k^{-2}\) off at \(c'L\). The tail is
\(O(\eps/\sqrt L)\), giving the quadratic bound again.
Taking \(c'\) sufficiently small, the retained product has output
frequency \(\gtrsim L\). Thus \(Q^{-1/2}\lesssim L^{-1/2}\),
giving the same \(C\eps\) bound. This proves~\eqref{half:H.5}
by~\eqref{half:D.4}.

For \(v=(a-\mathcal S^2)P_i\) write
\(\mathcal S^{-1}D_i v =D_i(\mathcal S^{-1}v)+\mathcal S^{-1}G_i\mathcal S^{-1}v\).
Use~\eqref{half:D.4} and~\eqref{half:H.5} for the first term.
In the second the product of \(G_i\) with the coefficient difference
costs \(O(\eps^2)\) at each degree, so the \(\mathsf F\) norm is
bounded by \(C\eps^2\|P_i\|_{\mathsf V}\).
Applying~\eqref{half:H.1} with \(m=\mathcal S^{-1}\) for \(F\) and
\(m=\mathcal S\) for \(e_i\), and using the preceding commutator
bounds in~\eqref{half:H.3}, we conclude that
\begin{equation}\label{half:H.6}
 \|H^{-\eta}W P_0 w\|\le C\eps\|w\|_{\mathsf X}+C B_\chi .
\end{equation}
The leading constant is independent of \(c\). By~\eqref{half:D.2}
we may first choose \(\kappa\) large enough to absorb the first term
in~\eqref{half:E.5}, then fix \(A\) and the finite cover, and finally
take \(\delta\) small enough for all the local estimates.

\subsection{Low angular degrees and recovery of the conductivity}\label{sec:halfI}

\smallskip\noindent\emph{Prescribed leading terms.}
Choose orthonormal bases \(P_{k,l}\) of spherical harmonics through degree
\(m\) and extend them homogeneously. The leading-term and Runge constructions
in the proof of Proposition~\ref{prop:geometry-transfer} apply at every center
by the uniform H\"older bound and~\cite[Theorem~1.2]{liu2026boundary}. They give global
solutions \(b_{k,l;y}\) whose data are continuous combinations of a fixed
finite list locally in \(y\). For irrational \(1/3<\sigma<1/2\),
\begin{equation}\label{half:I.2}
 b_{0;y}=1,\qquad
 r^{-k}b_{k,l;y}(y+r\,\cdot)=P_{k,l}+O(r^\sigma)
 \quad\text{in } C^{1,\beta}(B_{3/2}),\quad 1\le k\le m,\quad \eta<\beta<1/2 .
\end{equation}
Indeed, the mean estimate there gives the error in \(L^1(B_2)\). Its
divergence source has vector field \((a(y)-a(y+r\,\cdot))\nabla P_{k,l}\)
of \(C^{0,\beta}(B_2)\) norm \(O(r^{1/2})\). Interior Schauder estimates
give~\eqref{half:I.2} uniformly on a smaller neighborhood of centers.

\smallskip\noindent\emph{Absorbing the low angular degrees.}
Write \(O_{\rm pol}\) for a quantity bounded by \(C\delta^{-N}\), with
constants allowed to depend on the parameters already fixed. For every
fixed \(m\), in the original coordinates we claim
\begin{equation}\label{half:I.3}
 \|\one_{H\le m}\mu\|_2+
 \delta\sum_i\|\one_{H\le m}p_i^{\rm phys}\|_2
 \le O_{\rm pol}+C_m\delta^\sigma\mathcal A_\delta .
\end{equation}
On the unit sphere~\eqref{half:I.2} at \(r=r(y)\) gives \(O(r^\sigma)\)
error in \(H^{1+\eta}\) by angular differences since \(\beta>\eta\).
In~\eqref{half:D.1} differentiate at fixed data before combining at \(y\).
Values and first derivatives in the second medium remain bounded before
division by \(r^k\) by finiteness of the list. Pair trace errors with the
negative angular norms in~\eqref{half:D.3} and sum over a finite cover,
using \(r(y)\asymp\delta\), to obtain~\eqref{half:I.3}.

For \(3/2\le |y|\le7/4\) both equations are ordinary Laplace equations
near the entire small ball. By~\eqref{ac:exterior} the transfer and its
derivative here give the value and gradient of the original harmonic
function. The corresponding densities are \(1\) and \(n\omega_i/r(y)\),
as follows by testing arbitrary spherical harmonics. This contributes
only \(O_{\rm pol}\). Cover \(\overline B_{3/2}\) by the rescaled unit
balls of Section~\ref{sec:halfDE}, with all physical cutoff supports in
\(B_{7/4}\). For each \(\lambda>0\), simultaneously in these finitely
many balls, we have for sufficiently small \(\delta\)
\(B_\chi+\|\one_{H\le N_c}w\|\le\lambda\mathcal A_\delta+O_{\rm pol}\).
Indeed first use the extra \(H^{-1/2}\) in \(B_\chi\) to make the
tail above a fixed degree arbitrarily small relative to \(\mathcal A_\delta\).
By the dual of the first estimate in~\eqref{half:F.2}, replacing \(J^*\)
by \(b_0\) costs at most \(C\eps\sqrt\tau\,\mathcal A_\delta\) after the
fixed changes of scale. All remaining factors preserve angular degree.
Apply~\eqref{half:I.3} at the fixed cutoff and decrease \(\delta\).

With the choices following~\eqref{half:H.6}, combining~\eqref{half:E.5}
and~\eqref{half:H.6} gives \(\|w\|_{\mathsf X}\le C_c(B_\chi+\|\one_{H\le N_c}w\|)\).
Recover the densities by~\eqref{half:H.1} on each unit ball. Taking \(\lambda\)
small relative to the cover and rescaling constants yields
\(\mathcal A_\delta\le\mathcal A_\delta/2+O_{\rm pol}\), proving~\eqref{half:D.3}
by finiteness at each \(\delta>0\). Transposition interchanges the media.

\smallskip\noindent\emph{Finite order of the transfer.}
The rescaled interior estimate for any local solution gives
\(\|v(y+r\,\cdot)\|_{H^\eta(\Sph^{n-1})}
\lesssim\sup_{B(y,2r)}|v|\).
Use this in~\eqref{half:D.1}, integrate the square over \(B(z,\delta)\)
and apply~\eqref{half:D.3}. Local boundedness in the second medium gives
\begin{equation}\label{half:I.4}
 |H_2g(z)|\le C\delta^{-N-n/2}\sup_{B(z,C'\delta)}|H_1g|,
 \qquad z\in B_{3/2}.
\end{equation}
The constants are uniform in the boundary data and a reverse bound holds
with the same exponent after increasing \(N\).

\begin{proof}[Conclusion of the proof of Theorem~\ref{thm:overview-fractional}\textup{(ii)}]
By~\eqref{half:I.4} and its transpose, vanishing to integer order
\(k>N+n/2\) in either medium forces zero value in the other at that center
in \(U=B_{3/2}\). As in the proof of Proposition~\ref{prop:geometry-transfer},
\eqref{eq:leading-translate} and the Fischer pairing therefore give
\(H_1g=H_2g\) on \(U\). The same support argument makes \(a_2/a_1\)
constant there, hence one by the common exterior. Restrict to \(\Omega\).
\end{proof}

\endgroup

\clearpage

\section*{Relation to earlier versions}
The \(W^{1,2}\) uniqueness result, formerly Theorem~1.4 in versions~1--3 of the present paper, now appears with a revised proof in~\cite[Theorem~1.2 and Section~5]{chenW12uniqueness}.

\section*{Generative AI disclosure}
We used GPT to explore the borderline between uniqueness and nonuniqueness in the fractional Sobolev scale \(W^{s,p}\).
The authors independently checked and finalized all mathematical statements, proofs, and references and take full responsibility for the content of the paper.

\bibliographystyle{plain}
\renewcommand{\bibliofont}{\footnotesize\spaceskip=.3333em plus .24em minus .1111em\relax}
\bibliography{references}
\end{document}